\documentclass[11pt,a4paper]{article}
\usepackage[T1]{fontenc}
\usepackage[utf8]{inputenc}
\usepackage{lmodern}
\usepackage[a4paper,left=1.9cm,right=1.9cm,top=1.9cm,bottom=2.1cm,footskip=26pt]{geometry}
\usepackage{amsmath,amssymb,amsthm,mathtools,mathrsfs}
\usepackage{booktabs,array,enumitem,microtype,titlesec,etoolbox,multicol}
\usepackage{tikz}
\usetikzlibrary{arrows.meta,calc,positioning,decorations.markings}

\makeatletter
\definecolor{coideal}{RGB}{200,24,40}
\definecolor{heis}{RGB}{24,96,190}
\definecolor{dashc}{gray}{0.30}
\newcommand{\sdu}{4.5mm}
\tikzset{
  sd/.style={baseline=-0.62ex,x=\sdu,y=\sdu,line cap=round,line join=round},
  k/.style={black,line width=0.72pt},
  r/.style={coideal,line width=0.72pt},
  b/.style={heis,line width=0.72pt},
  da/.style={dashc,line width=0.55pt,dash pattern=on 1.5pt off 1.2pt,line cap=butt},
  n/.style={inner sep=0.5pt,outer sep=0pt},
  halo/.style={white,line width=3.4pt,line cap=butt},
  te/.style={-{Stealth[length=3.7pt,width=3.9pt]}},
}
\newcommand{\sdend}[1]{$\scriptscriptstyle #1$}
\newcommand{\sdlab}[1]{$\scriptstyle #1$}
\newcommand{\sddot}[2]{\fill[#1] (#2) circle[radius=1.4pt];}
\newcommand{\sd@L}[4]{
  \def\sd@tmp{#4}\ifx\sd@tmp\@empty\else\node[n,anchor=#3] at (#1,#2){\sdlab{#4}};\fi}
\newcommand{\sd@E}[4]{\def\sd@tmp{#4}\ifx\sd@tmp\@empty\else\node[n,anchor=#3] at ({#1},{#2}){\sdend{#4}};\fi}
\def\sd@defflag#1{
  \pgfkeys{/sd/#1/.code={\expandafter\def\csname sd@f@#1\endcsname{1}\expandafter\def\csname sd@l@#1\endcsname{##1}},/sd/#1/.default={}}%
  \pgfkeys{/sd/y#1/.code={\expandafter\def\csname sd@f@#1\endcsname{2}\expandafter\def\csname sd@l@#1\endcsname{##1}},/sd/y#1/.default={}}}
\pgfkeys{/sd/.is family}
\@for\sd@fl:=dbl,dbr,dtl,dtr,dl,dr,low,up,mid,lowl,upl,midl,cupl,cupr,capl,capr,cupj,capj,dmtl,dmtr,dmbl,dmbr\do{\expandafter\sd@defflag\expandafter{\sd@fl}}
\pgfkeys{/sd/.cd,
  c/.store in=\sd@c, x/.store in=\sd@x,
  bl/.store in=\sd@bl, br/.store in=\sd@br, tl/.store in=\sd@tl, tr/.store in=\sd@tr,
  e/.code={\def\sd@bl{#1}\def\sd@br{#1}\def\sd@tl{#1}\def\sd@tr{#1}},
  E/.code args={#1,#2;#3,#4}{\def\sd@bl{#1}\def\sd@br{#2}\def\sd@tl{#3}\def\sd@tr{#4}},
  nj/.code={\def\sd@nj{1}}, a/.store in=\sd@a, aa/.store in=\sd@aa,
  l/.store in=\sd@l, rr/.store in=\sd@rr, in/.store in=\sd@in,
  ml/.store in=\sd@ml, mr/.store in=\sd@mr, rg/.store in=\sd@rg,
  cc/.store in=\sd@cc, sh/.store in=\sd@sh, y/.code={\def\sd@dc{coideal}}, z/.code={\def\sd@dc{heis}},
}
\newcommand{\sd@reset}{%
  \def\sd@c{k}\def\sd@cc{}\def\sd@x{p}\def\sd@bl{}\def\sd@br{}\def\sd@tl{}\def\sd@tr{}%
  \def\sd@nj{0}\def\sd@a{}\def\sd@aa{}\def\sd@l{}\def\sd@rr{}\def\sd@in{}\def\sd@ml{}\def\sd@mr{}\def\sd@rg{}\def\sd@dc{black}\def\sd@sh{.66}%
  \sd@clr{dbl}\sd@clr{dbr}\sd@clr{dtl}\sd@clr{dtr}\sd@clr{dl}\sd@clr{dr}\sd@clr{low}\sd@clr{up}\sd@clr{mid}%
  \sd@clr{lowl}\sd@clr{upl}\sd@clr{midl}\sd@clr{cupl}\sd@clr{cupr}\sd@clr{capl}\sd@clr{capr}\sd@clr{cupj}\sd@clr{capj}\sd@clr{dmtl}\sd@clr{dmtr}\sd@clr{dmbl}\sd@clr{dmbr}}
\def\sd@num#1{\csname sd@f@#1\endcsname}
\def\sd@clr#1{\expandafter\def\csname sd@f@#1\endcsname{0}\expandafter\def\csname sd@l@#1\endcsname{}}
\newcommand{\sd@set}[1]{\sd@reset\pgfqkeys{/sd}{#1}}
\newcommand{\sd@pic}[2][]{\ensuremath{\mathord{\tikz[sd,#1]{#2}}}}
\newcommand{\sd@D}[5]{\ifnum\csname sd@f@#1\endcsname>0
   \ifnum\csname sd@f@#1\endcsname=2 \sddot{coideal}{#2,#3}\else\sddot{\sd@dc}{#2,#3}\fi
   \expandafter\ifx\csname sd@l@#1\endcsname\@empty\else\node[n,anchor=#4] at ($(#2,#3)+(#5,0)$){\sdlab{\csname sd@l@#1\endcsname}};\fi\fi}
\newcommand{\sd@J}[5]{\ifnum\csname sd@f@#1\endcsname>0
   \draw[da] (#2)--(#3);
   \ifnum\csname sd@f@#1\endcsname=2 \sddot{coideal}{#2}\sddot{coideal}{#3}\else\sddot{\sd@dc}{#2}\sddot{\sd@dc}{#3}\fi
   \expandafter\ifx\csname sd@l@#1\endcsname\@empty\else\node[n,anchor=#4] at (#5){\sdlab{\csname sd@l@#1\endcsname}};\fi\fi}
\def\sd@split#1{\expandafter\sd@splitx#1..\relax}\def\sd@splitx#1#2#3\relax{\def\sd@ta{#1}\def\sd@tb{#2}}
\newcommand{\sd@ln}[4]{\if u#4\draw[#1,te] (#2)--(#3);\else\if d#4\draw[#1,te] (#3)--(#2);\else\draw[#1] (#2)--(#3);\fi\fi}
\newcommand{\sd@cr}[5]{\begin{scope}[shift={(#1,#2)}]
  \if p#5\draw[k] (-#3,#4)--(#3,-#4);\draw[halo] (-.5*#3,-.5*#4)--(.5*#3,.5*#4);\draw[k] (-#3,-#4)--(#3,#4);\fi
  \if n#5\draw[k] (-#3,-#4)--(#3,#4);\draw[halo] (-.5*#3,.5*#4)--(.5*#3,-.5*#4);\draw[k] (-#3,#4)--(#3,-#4);\fi
  \if r#5\sd@ln{r}{-#3,-#4}{#3,#4}{\sd@ta}\sd@ln{r}{#3,-#4}{-#3,#4}{\sd@tb}\fi
  \if b#5\sd@ln{b}{-#3,-#4}{#3,#4}{\sd@ta}\sd@ln{b}{#3,-#4}{-#3,#4}{\sd@tb}\fi
  \end{scope}}
\newcommand{\sd@ends}[3]{\sd@E{-#1-.05}{-#2}{north}{\sd@bl}\sd@E{#1+.10}{-#2}{north}{\sd@br}\sd@E{-#1-.05}{#3}{south}{\sd@tl}\sd@E{#1+.10}{#3}{south}{\sd@tr}}
\newcommand{\sd@go}[1]{\begingroup\sd@set{#1}\sd@split{\sd@a}}
\newcommand{\X}[1][]{\sd@go{#1}\sd@pic{%
    \sd@cr{0}{0}{.55}{.62}{\sd@x}%
    \sd@J{low}{-.40,-.45}{.40,-.45}{west}{\sd@sh,-.48}\sd@J{lowl}{-.40,-.45}{.40,-.45}{east}{-\sd@sh,-.48}%
    \sd@J{up}{-.40,.45}{.40,.45}{west}{\sd@sh,.48}\sd@J{upl}{-.40,.45}{.40,.45}{east}{-\sd@sh,.48}%
    \sd@D{dbl}{-.35}{-.395}{east}{-.18,0}\sd@D{dbr}{.35}{-.395}{west}{.18,0}%
    \sd@D{dtl}{-.35}{.395}{east}{-.18,0}\sd@D{dtr}{.35}{.395}{west}{.18,0}%
    \sd@D{dmtl}{-.20}{.225}{east}{-.20,-.02}\sd@D{dmtr}{.20}{.225}{west}{.20,-.02}\sd@D{dmbl}{-.20}{-.225}{east}{-.20,.02}\sd@D{dmbr}{.20}{-.225}{west}{.20,.02}%
    \sd@ends{.55}{.66}{.66}}\endgroup}
\newcommand{\II}[1][]{\sd@go{#1}\sd@pic{%
    \sd@ln{\sd@c}{-.40,-.62}{-.40,.62}{\sd@ta}\sd@ln{\sd@c}{.40,-.62}{.40,.62}{\sd@tb}%
    \sd@J{mid}{-.40,0}{.40,0}{west}{.62,0}\sd@J{midl}{-.40,0}{.40,0}{east}{-.62,0}%
    \sd@J{low}{-.40,-.32}{.40,-.32}{west}{.56,-.34}\sd@J{up}{-.40,.32}{.40,.32}{west}{.56,.34}%
    \sd@D{dl}{-.40}{0}{east}{-.18,0}\sd@D{dr}{.40}{0}{west}{.18,0}%
    \sd@ends{.40}{.66}{.66}}\endgroup}
\newcommand{\I}[1][]{\sd@go{#1}\sd@pic{%
    \sd@ln{\sd@c}{0,-.62}{0,.62}{\sd@ta}%
    \sd@D{dl}{0}{0}{east}{-.18,0}\sd@D{dr}{0}{0}{west}{.18,0}%
    \sd@E{0}{-.66}{north}{\sd@bl}\sd@E{0}{.66}{south}{\sd@tl}\sd@L{.2}{0}{west}{\sd@rg}}\endgroup}
\newcommand{\IT}[3][]{\sd@go{#1}\sd@pic{\sd@ln{\sd@c}{0,-.62}{0,.62}{\sd@ta}\sddot{\sd@dc}{0,.27}\sddot{\sd@dc}{0,-.27}\sd@L{.2}{.29}{west}{#2}\sd@L{.2}{-.29}{west}{#3}%
    \sd@E{0}{-.66}{north}{\sd@bl}\sd@E{0}{.66}{south}{\sd@tl}}\endgroup}
\newcommand{\sd@cu}[6]{
  \def\sd@pth{(#2,#4)--(#2,{#6+.5*(#3-#2)}) arc[start angle=180,end angle=360,radius={.5*(#3-#2)}]--(#3,#5)}%
  \if r\sd@aa\draw[#1,te] \sd@pth;\else\if l\sd@aa\draw[#1,te] (#3,#5)--(#3,{#6+.5*(#3-#2)}) arc[start angle=0,end angle=-180,radius={.5*(#3-#2)}]--(#2,#4);\else\draw[#1] \sd@pth;\fi\fi}
\newcommand{\sd@ca}[6]{
  \def\sd@pth{(#2,#4)--(#2,{#6-.5*(#3-#2)}) arc[start angle=180,end angle=0,radius={.5*(#3-#2)}]--(#3,#5)}%
  \if r\sd@aa\draw[#1,te] \sd@pth;\else\if l\sd@aa\draw[#1,te] (#3,#5)--(#3,{#6-.5*(#3-#2)}) arc[start angle=0,end angle=180,radius={.5*(#3-#2)}]--(#2,#4);\else\draw[#1] \sd@pth;\fi\fi}
\def\sd@one{\ifx\sd@a\@empty\def\sd@aa{.}\else\let\sd@aa\sd@a\fi}
\newcommand{\CU}[1][]{\sd@go{#1}\sd@one\sd@pic{%
    \sd@cu{\sd@c}{-.44}{.44}{.50}{.50}{-.42}%
    \sd@J{mid}{-.44,.16}{.44,.16}{west}{.66,.16}\sd@J{midl}{-.44,.16}{.44,.16}{east}{-.60,.16}%
    \sd@D{dl}{-.44}{.14}{east}{-.18,0}\sd@D{dr}{.44}{.14}{west}{.18,0}%
    \sd@E{-.52}{.54}{south}{\sd@tl}\sd@E{.56}{.54}{south}{\sd@tr}\sd@L{.62}{.1}{west}{\sd@rg}}\endgroup}
\newcommand{\CA}[1][]{\sd@go{#1}\sd@one\sd@pic{%
    \sd@ca{\sd@c}{-.44}{.44}{-.50}{-.50}{.42}%
    \sd@J{mid}{-.44,-.16}{.44,-.16}{west}{.60,-.16}\sd@J{midl}{-.44,-.16}{.44,-.16}{east}{-.60,-.16}%
    \sd@D{dl}{-.44}{-.14}{east}{-.18,0}\sd@D{dr}{.44}{-.14}{west}{.18,0}%
    \sd@E{-.52}{-.54}{north}{\sd@bl}\sd@E{.56}{-.54}{north}{\sd@br}\sd@L{.62}{-.1}{west}{\sd@rg}}\endgroup}
\newcommand{\CC}[1][]{\sd@go{#1}\ifx\sd@cc\@empty\let\sd@cc\sd@c\fi\sd@pic{%
    \let\sd@aa\sd@ta\sd@cu{\sd@c}{-.42}{.42}{.78}{.78}{.10}%
    \let\sd@aa\sd@tb\sd@ca{\sd@cc}{-.42}{.42}{-.78}{-.78}{-.10}%
    \ifnum\sd@nj=0 \draw[da] (-.42,.52)--(-.42,-.52);\sddot{\sd@dc}{-.42,.52}\sddot{\sd@dc}{-.42,-.52}\fi
    \sd@J{up}{-.42,.55}{.42,.55}{west}{.58,.58}\sd@J{upl}{-.42,.55}{.42,.55}{east}{-.58,.58}%
    \sd@J{low}{-.42,-.55}{.42,-.55}{west}{.58,-.58}\sd@J{lowl}{-.42,-.55}{.42,-.55}{east}{-.58,-.58}%
    \sd@D{dtl}{-.42}{.55}{east}{-.18,0}\sd@D{dtr}{.42}{.55}{west}{.18,0}%
    \sd@D{dbl}{-.42}{-.55}{east}{-.18,0}\sd@D{dbr}{.42}{-.55}{west}{.18,0}%
    \sd@ends{.42}{.82}{.82}}\endgroup}
\newcommand{\sd@circ}[3]{\draw[\sd@c] (#1,#2) circle[radius=#3];}
\newcommand{\CUO}[1][]{\sd@go{#1}\def\sd@aa{.}\sd@pic{%
    \sd@cu{\sd@c}{-.42}{.42}{.92}{.92}{.22}\sd@circ{0}{-.36}{.40}%
    \ifnum\sd@nj=0 \draw[da] (-.42,.66)--(-.42,-.36);\sddot{\sd@dc}{-.42,.66}\sddot{\sd@dc}{-.40,-.36}\fi
    \sd@E{-.42}{.96}{south}{\sd@tl}\sd@E{.42}{.96}{south}{\sd@tr}%
    \sd@E{0}{-.36}{center}{\sd@in}\sd@E{-.52}{-.62}{east}{\sd@l}\sd@E{.50}{-.36}{west}{\sd@rr}}\endgroup}
\newcommand{\CAO}[1][]{\sd@go{#1}\def\sd@aa{.}\sd@pic{%
    \sd@ca{\sd@c}{-.42}{.42}{-.92}{-.92}{-.22}\sd@circ{0}{.36}{.40}%
    \ifnum\sd@nj=0 \draw[da] (-.42,-.66)--(-.42,.36);\sddot{\sd@dc}{-.42,-.66}\sddot{\sd@dc}{-.40,.36}\fi
    \sd@E{-.42}{-.96}{north}{\sd@bl}\sd@E{.42}{-.96}{north}{\sd@br}%
    \sd@E{0}{.36}{center}{\sd@in}\sd@E{-.52}{.62}{east}{\sd@l}\sd@E{.50}{.36}{west}{\sd@rr}}\endgroup}
\newcommand{\CCO}[1][]{\sd@go{#1}\def\sd@aa{.}\sd@pic{%
    \sd@cu{\sd@c}{-.42}{.42}{1.18}{1.18}{.50}\sd@circ{0}{0}{.36}\sd@ca{\sd@c}{-.42}{.42}{-1.18}{-1.18}{-.50}%
    \ifnum\sd@nj=0 \draw[da] (-.42,.94)--(-.42,-.94);\sddot{\sd@dc}{-.42,.94}\sddot{\sd@dc}{-.36,0}\sddot{\sd@dc}{-.42,-.94}\fi
    \sd@E{0}{0}{center}{\sd@in}\sd@E{-.54}{0}{east}{\sd@l}\sd@E{.46}{0}{west}{\sd@rr}%
    \sd@ends{.42}{1.22}{1.22}}\endgroup}
\newcommand{\XU}[1][]{\sd@go{#1}\sd@pic{%
    \def\sd@pa{(-.50,.72)--(.36,-.20)}\def\sd@pb{(-.36,-.20)--(.50,.72)}%
    \def\sd@pc{(.36,-.20)..controls(.66,-.52)and(.36,-.76)..(0,-.76)..controls(-.36,-.76)and(-.66,-.52)..(-.36,-.20)}%
    \if p\sd@x\draw[k] \sd@pa \sd@pc;\draw[halo] (-.20,-.03)--(.20,.40);\draw[k] \sd@pb;\fi
    \if n\sd@x\draw[k] \sd@pb \sd@pc;\draw[halo] (.20,-.03)--(-.20,.40);\draw[k] \sd@pa;\fi
    \if r\sd@x\if r\sd@ta\draw[r,te] (.50,.72)--(-.36,-.20)..controls(-.66,-.52)and(-.36,-.76)..(0,-.76)..controls(.36,-.76)and(.66,-.52)..(.36,-.20)--(-.50,.72);\else
      \if l\sd@ta\draw[r,te] (-.50,.72)--(.36,-.20)..controls(.66,-.52)and(.36,-.76)..(0,-.76)..controls(-.36,-.76)and(-.66,-.52)..(-.36,-.20)--(.50,.72);\else\draw[r] \sd@pa \sd@pc \sd@pb;\fi\fi\fi
    \sd@J{low}{-.47,-.44}{.47,-.44}{west}{.72,-.48}\sd@J{lowl}{-.47,-.44}{.47,-.44}{east}{-.66,-.46}%
    \sd@J{up}{-.34,.55}{.34,.55}{west}{.56,.56}\sd@J{upl}{-.34,.55}{.34,.55}{east}{-.56,.56}%
    \sd@D{dl}{-.47}{-.44}{east}{-.18,0}\sd@D{dr}{.47}{-.44}{west}{.18,0}%
    \sd@D{dtl}{-.32}{.53}{east}{-.18,0}\sd@D{dtr}{.32}{.53}{west}{.18,0}%
    \ifnum\numexpr\sd@num{lowl}+\sd@num{dl}>0 \sd@E{-.48}{.00}{east}{\sd@l}\else\sd@E{-.60}{-.30}{east}{\sd@l}\fi
    \ifnum\numexpr\sd@num{low}+\sd@num{dr}>0 \sd@E{.48}{.00}{west}{\sd@rr}\else\sd@E{.60}{-.30}{west}{\sd@rr}\fi%
    \sd@E{-.50}{.76}{south}{\sd@tl}\sd@E{.50}{.76}{south}{\sd@tr}}\endgroup}
\newcommand{\XA}[1][]{\sd@go{#1}\sd@pic{%
    \def\sd@pa{(-.50,-.72)--(.36,.20)}\def\sd@pb{(-.36,.20)--(.50,-.72)}%
    \def\sd@pc{(.36,.20)..controls(.66,.52)and(.36,.76)..(0,.76)..controls(-.36,.76)and(-.66,.52)..(-.36,.20)}%
    \if p\sd@x\draw[k] \sd@pb \sd@pc;\draw[halo] (-.20,-.40)--(.20,.03);\draw[k] \sd@pa;\fi
    \if n\sd@x\draw[k] \sd@pa \sd@pc;\draw[halo] (.20,-.40)--(-.20,.03);\draw[k] \sd@pb;\fi
    \if r\sd@x\if r\sd@ta\draw[r,te] (-.50,-.72)--(.36,.20)..controls(.66,.52)and(.36,.76)..(0,.76)..controls(-.36,.76)and(-.66,.52)..(-.36,.20)--(.50,-.72);\else
      \if l\sd@ta\draw[r,te] (.50,-.72)--(-.36,.20)..controls(-.66,.52)and(-.36,.76)..(0,.76)..controls(.36,.76)and(.66,.52)..(.36,.20)--(-.50,-.72);\else\draw[r] \sd@pa \sd@pc \sd@pb;\fi\fi\fi
    \sd@J{up}{-.47,.44}{.47,.44}{west}{.66,.46}\sd@J{upl}{-.47,.44}{.47,.44}{east}{-.66,.46}%
    \sd@D{dl}{-.47}{.44}{east}{-.18,0}\sd@D{dr}{.47}{.44}{west}{.18,0}%
    \sd@D{dbl}{-.32}{-.53}{east}{-.18,0}\sd@D{dbr}{.32}{-.53}{west}{.18,0}%
    \sd@E{-.60}{.30}{east}{\sd@l}\sd@E{.60}{.30}{west}{\sd@rr}%
    \sd@E{-.50}{-.76}{north}{\sd@bl}\sd@E{.50}{-.76}{north}{\sd@br}}\endgroup}
\newcommand{\XX}[1][]{\sd@go{#1}\expandafter\sd@kinds\sd@x..\relax\sd@pic{%
    \let\sd@sa\sd@ta\let\sd@sb\sd@tb
    \sd@noarr\ifx\sd@sa\sd@dott\else\sd@botarr\fi\sd@cr{0}{-.55}{.46}{.55}{\sd@ka}%
    \sd@noarr\ifx\sd@sb\sd@dott\else\sd@toparr\fi\sd@cr{0}{.55}{.46}{.55}{\sd@kb}%
    \sd@J{low}{-.35,-.97}{.35,-.97}{west}{\sd@sh,-.95}\sd@J{lowl}{-.35,-.97}{.35,-.97}{east}{-\sd@sh,-.95}%
    \sd@J{mid}{-.46,0}{.46,0}{west}{.62,0}\sd@J{midl}{-.46,0}{.46,0}{east}{-.62,0}%
    \sd@J{up}{-.35,.97}{.35,.97}{west}{\sd@sh,.95}\sd@J{upl}{-.35,.97}{.35,.97}{east}{-\sd@sh,.95}%
    \sd@D{dl}{-.46}{0}{east}{-.18,0}\sd@D{dr}{.46}{0}{west}{.18,0}%
    \sd@D{dbl}{-.32}{-.93}{east}{-.18,0}\sd@D{dbr}{.32}{-.93}{west}{.18,0}\sd@D{dtl}{-.32}{.93}{east}{-.18,0}\sd@D{dtr}{.32}{.93}{west}{.18,0}%
    \sd@E{-.56}{0}{east}{\sd@ml}\ifnum\sd@num{mid}>0 \sd@E{.38}{.40}{west}{\sd@mr}\else\sd@E{.56}{0}{west}{\sd@mr}\fi\sd@ends{.46}{1.14}{1.14}}\endgroup}
\def\sd@dott{.}
\def\sd@kinds#1#2#3\relax{\def\sd@ka{#1}\def\sd@kb{#2}}
\def\sd@noarr{\def\sd@ta{.}\def\sd@tb{.}}
\def\sd@botarr{\if d\sd@sa\def\sd@ta{d}\fi\if d\sd@sb\def\sd@tb{d}\fi}
\def\sd@toparr{\if u\sd@sb\def\sd@ta{u}\fi\if u\sd@sa\def\sd@tb{u}\fi\if d\sd@sa\def\sd@tb{.}\fi}
\newcommand{\OO}[1][]{\sd@go{#1}\sd@pic{%
    \if r\sd@ta\draw[\sd@c,te] (0,.44) arc[start angle=90,end angle=-268,radius=.44];\else\if l\sd@ta\draw[\sd@c,te] (0,.44) arc[start angle=90,end angle=448,radius=.44];\else\sd@circ{0}{0}{.44}\fi\fi
    \sd@D{dl}{-.44}{0}{east}{-.18,0}\sd@D{dr}{.44}{0}{west}{.18,0}%
    \sd@E{0}{0}{center}{\sd@in}\sd@E{-.32}{-.42}{north east}{\sd@l}\sd@E{.30}{-.44}{north west}{\sd@rr}\sd@L{.62}{.30}{west}{\sd@rg}}\endgroup}
\newcommand{\RR}[1][]{\sd@go{#1}\let\sd@sa\sd@ta\let\sd@sb\sd@tb\ifx\sd@cc\@empty\let\sd@cc\sd@c\fi\ifx\sd@aa\@empty\def\sd@aa{..}\fi\sd@split{\sd@aa}\sd@pic{%
    \sd@cr{0}{0}{.42}{.46}{\sd@x}%
    \draw[\sd@cc] (.42,-.46)--(.42,-.92);\draw[\sd@cc] (-.42,.46)--(-.42,.92);
    \let\sd@aa\sd@sa\sd@cu{\sd@cc}{-1.18}{-.42}{.92}{-.46}{-.84}%
    \let\sd@aa\sd@sb\sd@ca{\sd@cc}{.42}{1.18}{.46}{-.92}{.84}%
    \ifnum\sd@num{low}>0 \draw[da] (.33,-.38)--(1.32,-.38);\fi\sd@J{low}{-.33,-.38}{.33,-.38}{west}{1.36,-.40}%
    \ifnum\sd@num{lowl}>0 \draw[da] (-.33,-.38)--(-1.32,-.38);\fi\sd@J{lowl}{-.33,-.38}{.33,-.38}{east}{-1.36,-.40}%
    \sd@D{cupl}{-1.18}{-.20}{east}{-.16,0}\sd@D{cupr}{-.44}{-.52}{north east}{.46,-.40}%
    \sd@D{capr}{1.18}{.24}{west}{.16,0}\sd@D{capl}{.44}{.52}{south west}{-.46,.40}%
    \sd@E{-1.18}{.96}{south}{\sd@tl}\sd@E{-.42}{.96}{south}{\sd@tr}\sd@E{.42}{-.96}{north}{\sd@bl}\sd@E{1.18}{-.96}{north}{\sd@br}\sd@L{1.34}{.60}{west}{\sd@rg}}\endgroup}
\newcommand{\RL}[1][]{\sd@go{#1}\let\sd@sa\sd@ta\let\sd@sb\sd@tb\ifx\sd@cc\@empty\let\sd@cc\sd@c\fi\ifx\sd@aa\@empty\def\sd@aa{..}\fi\sd@split{\sd@aa}\sd@pic{%
    \sd@cr{0}{0}{.42}{.46}{\sd@x}%
    \draw[\sd@cc] (-.42,-.46)--(-.42,-.92);\draw[\sd@cc] (.42,.46)--(.42,.92);
    \let\sd@aa\sd@sa\sd@cu{\sd@cc}{.42}{1.18}{-.46}{.92}{-.84}%
    \let\sd@aa\sd@sb\sd@ca{\sd@cc}{-1.18}{-.42}{-.92}{.46}{.84}%
    \ifnum\sd@num{low}>0 \draw[da] (.33,-.38)--(1.32,-.38);\fi\sd@J{low}{-.33,-.38}{.33,-.38}{west}{1.36,-.40}%
    \ifnum\sd@num{lowl}>0 \draw[da] (-.33,-.38)--(-1.32,-.38);\fi\sd@J{lowl}{-.33,-.38}{.33,-.38}{east}{-1.36,-.40}%
    \sd@D{cupr}{1.18}{-.20}{west}{.16,0}\sd@D{cupl}{.44}{-.52}{north west}{-.46,-.40}%
    \sd@D{capl}{-1.18}{.24}{east}{-.16,0}\sd@D{capr}{-.44}{.52}{south east}{.46,.40}%
    \sd@E{-1.18}{-.96}{north}{\sd@bl}\sd@E{-.42}{-.96}{north}{\sd@br}\sd@E{.42}{.96}{south}{\sd@tl}\sd@E{1.18}{.96}{south}{\sd@tr}\sd@L{1.34}{.60}{west}{\sd@rg}}\endgroup}
\newcommand{\sd@tip}[3]{\if l#1\draw[\sd@cc,te] ({#2+.02},#3)--({#2-.16},#3);\fi\if r#1\draw[\sd@cc,te] ({#2-.02},#3)--({#2+.16},#3);\fi}
\newcommand{\XUC}[1][]{\sd@go{#1}\def\sd@aa{.}\sd@pic{%
    \begin{scope}[shift={(0,.50)}]\def\sd@pa{(-.50,.72)--(.36,-.20)}\def\sd@pb{(-.36,-.20)--(.50,.72)}%
    \def\sd@pc{(.36,-.20)..controls(.66,-.52)and(.36,-.76)..(0,-.76)..controls(-.36,-.76)and(-.66,-.52)..(-.36,-.20)}%
    \if n\sd@x\draw[k] \sd@pb \sd@pc;\draw[halo] (.20,-.03)--(-.20,.40);\draw[k] \sd@pa;\else\draw[k] \sd@pa \sd@pc;\draw[halo] (-.20,-.03)--(.20,.40);\draw[k] \sd@pb;\fi\end{scope}
    \sd@ca{k}{-.42}{.42}{-1.22}{-1.22}{-.46}\ifnum\sd@nj=0 \draw[da] (-.47,.06)--(-.42,-.94);\sddot{\sd@dc}{-.47,.06}\sddot{\sd@dc}{-.42,-.94}\fi%
    \sd@E{.60}{.10}{west}{\sd@rr}\sd@E{-.55}{1.26}{south}{\sd@tl}\sd@E{.60}{1.26}{south}{\sd@tr}\sd@E{-.47}{-1.26}{north}{\sd@bl}\sd@E{.52}{-1.26}{north}{\sd@br}}\endgroup}
\newcommand{\CXA}[1][]{\sd@go{#1}\def\sd@aa{.}\sd@pic{%
    \begin{scope}[shift={(0,-.50)}]\def\sd@pa{(-.50,-.72)--(.36,.20)}\def\sd@pb{(-.36,.20)--(.50,-.72)}%
    \def\sd@pc{(.36,.20)..controls(.66,.52)and(.36,.76)..(0,.76)..controls(-.36,.76)and(-.66,.52)..(-.36,.20)}%
    \draw[k] \sd@pb \sd@pc;\draw[halo] (-.20,-.40)--(.20,.03);\draw[k] \sd@pa;\end{scope}
    \sd@cu{k}{-.42}{.42}{1.22}{1.22}{.46}\ifnum\sd@nj=0 \draw[da] (-.47,-.06)--(-.42,.94);\sddot{\sd@dc}{-.47,-.06}\sddot{\sd@dc}{-.42,.94}\fi%
    \sd@E{.60}{-.10}{west}{\sd@rr}\sd@E{-.47}{1.26}{south}{\sd@tl}\sd@E{.52}{1.26}{south}{\sd@tr}\sd@E{-.55}{-1.26}{north}{\sd@bl}\sd@E{.60}{-1.26}{north}{\sd@br}}\endgroup}
\newcommand{\RC}[1][]{\sd@go{#1}\def\sd@aa{.}\sd@pic{%
    \sd@ca{\sd@c}{-1.18}{-.42}{-.92}{.46}{.84}\sd@cu{\sd@c}{-.42}{.42}{.46}{.92}{.08}%
    \sd@ca{\sd@c}{-.42}{.42}{-.92}{-.46}{-.08}\sd@cu{\sd@c}{.42}{1.18}{-.46}{.92}{-.84}%
    \ifnum\sd@nj=0 \draw[da] (-.42,.46)--(-.42,-.46);\sddot{\sd@dc}{-.42,.46}\sddot{\sd@dc}{-.42,-.46}\fi
    \sd@D{cupr}{1.18}{-.20}{west}{.16,0}\sd@D{cupl}{.44}{-.52}{north west}{-.46,-.40}%
    \sd@D{capl}{-1.18}{.24}{east}{-.16,0}\sd@D{capr}{-.44}{.52}{south east}{.46,.40}%
    \sd@L{1.34}{.1}{west}{\sd@rg}%
    \sd@E{-1.18}{-.96}{north}{\sd@bl}\sd@E{-.42}{-.96}{north}{\sd@br}\sd@E{.42}{.96}{south}{\sd@tl}\sd@E{1.18}{.96}{south}{\sd@tr}}\endgroup}
\newcommand{\MR}[1][]{\sd@go{#1}\let\sd@sa\sd@ta\let\sd@sb\sd@tb\ifx\sd@cc\@empty\let\sd@cc\sd@c\fi\sd@noarr\sd@pic{%
    \sd@cr{0}{0}{.40}{.42}{\sd@x}%
    \def\sd@aa{.}\sd@cu{\sd@cc}{-1.10}{-.40}{.02}{-.42}{-.74}\sd@cu{\sd@cc}{-1.80}{.40}{.02}{-.42}{-1.50}%
    \sd@ca{\sd@cc}{.40}{1.10}{.42}{-.02}{.74}\sd@ca{\sd@cc}{-.40}{1.80}{.42}{-.02}{1.50}%
    \sd@tip{\sd@sa}{-.75}{-.74}\sd@tip{\sd@sa}{-.70}{-1.50}\sd@tip{\sd@sb}{.75}{.74}\sd@tip{\sd@sb}{.70}{1.50}%
    \sd@J{low}{-.31,-.33}{.31,-.33}{west}{.54,-.74}\sd@J{up}{-.31,.33}{.31,.33}{east}{-.54,.74}%
    \sd@E{-1.64}{.06}{south east}{\sd@tl}\sd@E{-1.04}{.06}{south}{\sd@tr}\sd@E{1.06}{-.06}{north}{\sd@bl}\sd@E{1.66}{-.06}{north west}{\sd@br}\sd@L{2.0}{.2}{west}{\sd@rg}}\endgroup}
\newcommand{\ML}[1][]{\sd@go{#1}\let\sd@sa\sd@ta\let\sd@sb\sd@tb\ifx\sd@cc\@empty\let\sd@cc\sd@c\fi\sd@noarr\sd@pic{%
    \sd@cr{0}{0}{.40}{.42}{\sd@x}%
    \def\sd@aa{.}\sd@cu{\sd@cc}{.40}{1.10}{-.42}{.02}{-.74}\sd@cu{\sd@cc}{-.40}{1.80}{-.42}{.02}{-1.50}%
    \sd@ca{\sd@cc}{-1.10}{-.40}{-.02}{.42}{.74}\sd@ca{\sd@cc}{-1.80}{.40}{-.02}{.42}{1.50}%
    \sd@tip{\sd@sa}{.75}{-.74}\sd@tip{\sd@sa}{.70}{-1.50}\sd@tip{\sd@sb}{-.75}{.74}\sd@tip{\sd@sb}{-.70}{1.50}%
    \sd@J{low}{-.31,-.33}{.31,-.33}{east}{-.54,-.74}\sd@J{up}{-.31,.33}{.31,.33}{west}{.54,.74}%
    \sd@E{-1.64}{-.06}{north east}{\sd@bl}\sd@E{-1.04}{-.06}{north}{\sd@br}\sd@E{1.06}{.06}{south}{\sd@tl}\sd@E{1.66}{.06}{south west}{\sd@tr}\sd@L{2.0}{-.2}{west}{\sd@rg}}\endgroup}
\newcommand{\OM}[1][]{\sd@go{#1}\ifx\sd@in\@empty\def\sd@in{\Omega}\fi\sd@pic{%
    \draw[k] (-.38,-.72)--(-.38,-.24) (.38,-.72)--(.38,-.24) (-.38,.24)--(-.38,.72) (.38,.24)--(.38,.72);
    \draw[k,fill=white] (-.66,-.25) rectangle (.66,.25);\node[n] at (0,0){$\scriptstyle \sd@in$};
    \sd@J{low}{-.38,-.50}{.38,-.50}{west}{.54,-.52}\sd@J{up}{-.38,.50}{.38,.50}{west}{.54,.52}%
    \sd@D{dbl}{-.38}{-.50}{east}{-.18,0}\sd@D{dbr}{.38}{-.50}{west}{.18,0}\sd@D{dtl}{-.38}{.50}{east}{-.18,0}\sd@D{dtr}{.38}{.50}{west}{.18,0}%
    \sd@ends{.38}{.76}{.76}}\endgroup}
\newcommand{\CJ}[1][]{\sd@go{#1}\sd@pic{
    \def\sd@aa{.}\sd@ca{\sd@c}{-1.10}{-.36}{-.70}{-.10}{.36}\draw[\sd@c] (-.36,-.10)--(-.36,-.70);
    \sd@cu{\sd@c}{.36}{1.10}{.10}{.70}{-.36}\draw[\sd@c] (.36,.10)--(.36,.70);
    \sd@J{mid}{-.36,-.02}{.36,.02}{west}{1.22,-.10}%
    \sd@E{-1.10}{-.74}{north}{\sd@bl}\sd@E{-.36}{-.74}{north}{\sd@br}\sd@E{.36}{.74}{south}{\sd@tl}\sd@E{1.10}{.74}{south}{\sd@tr}}\endgroup}
\newcommand{\sd@pm}[3]{\draw[line width=.5pt,fill=white] (#1,#2) circle[radius=.21];\node[n] at (#1,#2){$\scriptscriptstyle #3$};}
\newcommand{\Ipm}[2][]{\sd@go{c=r,#1}\sd@pic{\sd@ln{\sd@c}{0,-.62}{0,.62}{\sd@ta}\sd@pm{0}{0}{#2}%
    \sd@E{0}{-.66}{north}{\sd@bl}\sd@E{0}{.66}{south}{\sd@tl}\sd@L{.32}{0}{west}{\sd@rg}}\endgroup}
\newcommand{\FB}[2][u]{\sd@pic{\draw[r] (0,0) circle[radius=.38];\node[n] at (0,0){$\scriptscriptstyle #1$};\node[n,anchor=east] at (-.46,-.06){\sdend{#2}};}}
\newcommand{\CCpm}[3][]{\sd@go{c=r,nj,#1}\sd@pic{%
    \let\sd@aa\sd@ta\sd@cu{\sd@c}{-.42}{.42}{.78}{.78}{.10}\let\sd@aa\sd@tb\sd@ca{\sd@c}{-.42}{.42}{-.78}{-.78}{-.10}%
    \if l#3\sd@pm{-.42}{.50}{#2}\sd@pm{-.42}{-.50}{#2}\else\sd@pm{.42}{.50}{#2}\sd@pm{.42}{-.50}{#2}\fi
    \sd@ends{.42}{.82}{.82}}\endgroup}
\newcommand{\CApm}[3][]{\sd@go{c=r,#1}\sd@one\sd@pic{\sd@ca{\sd@c}{-.44}{.44}{-.50}{-.50}{.42}\if l#3\sd@pm{-.44}{-.12}{#2}\else\sd@pm{.44}{-.12}{#2}\fi
    \sd@E{-.52}{-.54}{north}{\sd@bl}\sd@E{.56}{-.54}{north}{\sd@br}\sd@L{.62}{-.1}{west}{\sd@rg}}\endgroup}
\newcommand{\CUpm}[3][]{\sd@go{c=r,#1}\sd@one\sd@pic{\sd@cu{\sd@c}{-.44}{.44}{.50}{.50}{-.42}\if l#3\sd@pm{-.44}{.12}{#2}\else\sd@pm{.44}{.12}{#2}\fi
    \sd@E{-.52}{.54}{south}{\sd@tl}\sd@E{.56}{.54}{south}{\sd@tr}\sd@L{.62}{.1}{west}{\sd@rg}}\endgroup}
\newcommand{\OOpm}[2][]{\sd@go{#1}\sd@pic{\if r\sd@ta\draw[\sd@c,te] (0,.44) arc[start angle=90,end angle=-268,radius=.44];\else\if l\sd@ta\draw[\sd@c,te] (0,.44) arc[start angle=90,end angle=448,radius=.44];\else\sd@circ{0}{0}{.44}\fi\fi
    \sd@pm{.44}{0}{#2}\sd@E{0}{0}{center}{\sd@in}\sd@E{-.40}{-.38}{north east}{\sd@l}\sd@E{.40}{-.38}{north west}{\sd@rr}\sd@L{.74}{0}{west}{\sd@rg}}\endgroup}
\newcommand{\XApm}[3][]{\sd@go{x=r,#1}\sd@pic{%
    \def\sd@pa{(-.50,-.72)--(.36,.20)}\def\sd@pb{(-.36,.20)--(.50,-.72)}%
    \def\sd@pc{(.36,.20)..controls(.66,.52)and(.36,.76)..(0,.76)..controls(-.36,.76)and(-.66,.52)..(-.36,.20)}%
    \if l\sd@ta\draw[r,te] (.50,-.72)--(-.36,.20)..controls(-.66,.52)and(-.36,.76)..(0,.76)..controls(.36,.76)and(.66,.52)..(.36,.20)--(-.50,-.72);\else\if r\sd@ta\draw[r,te] (-.50,-.72)--(.36,.20)..controls(.66,.52)and(.36,.76)..(0,.76)..controls(-.36,.76)and(-.66,.52)..(-.36,.20)--(.50,-.72);\else\draw[r] \sd@pa \sd@pc \sd@pb;\fi\fi
    \if r#3\sd@pm{.47}{.42}{#2}\fi\if b#3\sd@pm{-.33}{-.54}{#2}\fi
    \sd@E{-.50}{-.76}{north}{\sd@bl}\sd@E{.50}{-.76}{north}{\sd@br}}\endgroup}
\newcommand{\CB}[1][]{\sd@go{c=r,#1}\sd@pic{\draw[\sd@c] (-.30,-.66)..controls(-.30,-.10)and(-.05,.34)..(.28,.34)..controls(.62,.34)and(.62,-.34)..(.28,-.34)..controls(-.05,-.34)and(-.30,.10)..(-.30,.66);
    \sd@E{-.30}{-.70}{north}{\sd@bl}\sd@E{-.30}{.70}{south}{\sd@tl}}\endgroup}
\newcommand{\SN}[2][]{\sd@go{#1}\def\sd@aa{.}\sd@pic{\if l#2\sd@cu{\sd@c}{-.72}{0}{.70}{0}{-.40}\sd@ca{\sd@c}{0}{.72}{0}{-.70}{.40}\sd@E{.72}{-.74}{north}{\sd@bl}\else
    \sd@ca{\sd@c}{-.72}{0}{-.70}{0}{.40}\sd@cu{\sd@c}{0}{.72}{0}{.70}{-.40}\sd@E{-.72}{-.74}{north}{\sd@bl}\fi}\endgroup}
\newcommand{\KU}[2][]{\sd@go{#1}\def\sd@aa{.}\sd@pic{\sd@cu{\sd@c}{-.60}{.60}{.62}{.62}{-.42}\if k\sd@c
      \if l#2\draw[halo] (-.62,-.45)--(-.20,.24);\draw[k] (-.82,-.72)..controls(-.70,-.55)and(-.02,.20)..(0,.62);\else\draw[halo] (.62,-.45)--(.20,.24);\draw[k] (.82,-.72)..controls(.70,-.55)and(.02,.20)..(0,.62);\fi
     \else\if l#2\draw[\sd@c] (-.82,-.72)..controls(-.70,-.55)and(-.02,.20)..(0,.62);\else\draw[\sd@c] (.82,-.72)..controls(.70,-.55)and(.02,.20)..(0,.62);\fi\fi
     \sd@E{-.60}{.66}{south}{\sd@tl}\sd@E{0}{.66}{south}{\sd@tr}}\endgroup}
\newcommand{\KA}[2][]{\sd@go{#1}\def\sd@aa{.}\sd@pic{%
     \if l#2\draw[\sd@c] (-.82,.72)..controls(-.70,.55)and(-.02,-.20)..(0,-.62);\else\draw[\sd@c] (.82,.72)..controls(.70,.55)and(.02,-.20)..(0,-.62);\fi
     \if k\sd@c\if l#2\draw[halo] (-.58,-.05) arc[start angle=175,end angle=120,radius=.60];\else\draw[halo] (.58,-.05) arc[start angle=5,end angle=60,radius=.60];\fi\fi
     \sd@ca{\sd@c}{-.60}{.60}{-.62}{-.62}{.42}%
     \sd@E{0}{-.66}{north}{\sd@bl}\sd@E{.60}{-.66}{north}{\sd@br}}\endgroup}
\newcommand{\BR}[2][]{\sd@go{x=r,#1}\sd@pic{\if p\sd@x \draw[k] (.80,-.80)--(-.80,.80);\if l#2\draw[halo] (-.44,-.46)..controls(-.66,-.16)and(-.66,.16)..(-.30,.56);\draw[k] (0,-.80)..controls(-.80,-.30)and(-.80,.30)..(0,.80);\else
        \draw[halo] (.30,-.56)..controls(.66,-.16)and(.66,.16)..(.44,.46);\draw[k] (0,-.80)..controls(.80,-.30)and(.80,.30)..(0,.80);\fi
        \draw[halo] (-.62,-.62)--(.62,.62);\draw[k] (-.80,-.80)--(.80,.80);%
     \else \if u\sd@ta\tikzset{brr/.style={\sd@x,te}}\else\tikzset{brr/.style={\sd@x}}\fi
      \draw[brr] (-.80,-.80)--(.80,.80);\draw[brr] (.80,-.80)--(-.80,.80);\if l#2\draw[brr] (0,-.80)..controls(-.80,-.30)and(-.80,.30)..(0,.80);\else\draw[brr] (0,-.80)..controls(.80,-.30)and(.80,.30)..(0,.80);\fi\fi
     \ifnum\sd@num{low}>0 \draw[da] (-.64,-.64)--(.64,-.64);\sddot{\sd@dc}{-.64,-.64}\sddot{\sd@dc}{.64,-.64}\if l#2\sddot{\sd@dc}{-.23,-.64}\else\sddot{\sd@dc}{.23,-.64}\fi\sd@L{.86}{-.64}{west}{\csname sd@l@low\endcsname}\fi
     \ifnum\sd@num{up}>0 \draw[da] (-.56,.56)--(.56,.56);\sddot{\sd@dc}{-.56,.56}\sddot{\sd@dc}{.56,.56}\if l#2\sddot{\sd@dc}{-.31,.56}\else\sddot{\sd@dc}{.31,.56}\fi\sd@L{.86}{.56}{west}{\csname sd@l@up\endcsname}\fi
     \sd@E{-.80}{-.84}{north}{\sd@bl}\sd@E{0}{-.84}{north}{\sd@br}\sd@E{.80}{-.84}{north}{\sd@tl}}\endgroup}
\newcommand{\III}[1][]{\sd@go{#1}\sd@pic{\if u\sd@ta\draw[\sd@c,te] (-.60,-.62)--(-.60,.62);\draw[\sd@c,te] (0,-.62)--(0,.62);\draw[\sd@c,te] (.60,-.62)--(.60,.62);\else\draw[\sd@c] (-.60,-.62)--(-.60,.62) (0,-.62)--(0,.62) (.60,-.62)--(.60,.62);\fi
     \ifnum\sd@num{mid}>0 \draw[da] (-.60,0)--(.60,0);\sddot{\sd@dc}{-.60,0}\sddot{\sd@dc}{0,0}\sddot{\sd@dc}{.60,0}\sd@L{.80}{0}{west}{\csname sd@l@mid\endcsname}\fi
     \sd@E{-.60}{-.66}{north}{\sd@bl}\sd@E{0}{-.66}{north}{\sd@br}\sd@E{.60}{-.66}{north}{\sd@tl}}\endgroup}
\newcommand{\TC}[3]{\sd@pic{\draw[r] (-.85,.80)--(.85,-.80);\draw[r] (-.85,-.80)--(-.85,-.55) arc[start angle=180,end angle=0,radius=.32]--(-.21,-.80);\draw[r] (.21,.80)--(.21,.55) arc[start angle=180,end angle=360,radius=.32]--(.85,.80);
     \draw[da] (-.28,-.37)--(.28,.37);\sddot{coideal}{-.28,-.37}\sddot{coideal}{0,0}\sddot{coideal}{.28,.37}
     \node[n,anchor=north] at (-.85,-.84){\sdend{#1}};\node[n,anchor=south] at (.21,.84){\sdend{#2}};\node[n,anchor=north] at (.85,-.84){\sdend{#3}};}}
\newcommand{\TD}[3]{\sd@pic{\draw[r] (-.85,-.80)--(.85,.80);\draw[r] (.21,-.80)--(.21,-.55) arc[start angle=180,end angle=0,radius=.32]--(.85,-.80);\draw[r] (-.85,.80)--(-.85,.55) arc[start angle=180,end angle=360,radius=.32]--(-.21,.80);
     \draw[da] (-.28,.37)--(.28,-.37);\sddot{coideal}{-.28,.37}\sddot{coideal}{0,0}\sddot{coideal}{.28,-.37}
     \node[n,anchor=north] at (-.85,-.84){\sdend{#1}};\node[n,anchor=north] at (.21,-.84){\sdend{#2}};\node[n,anchor=south] at (-.85,.84){\sdend{#3}};}}
\newcommand{\OOml}[2][]{\sd@go{#1}\sd@pic{\if r\sd@ta\draw[\sd@c,te] (0,.44) arc[start angle=90,end angle=-268,radius=.44];\else\if l\sd@ta\draw[\sd@c,te] (0,.44) arc[start angle=90,end angle=448,radius=.44];\else\sd@circ{0}{0}{.44}\fi\fi
    \sd@pm{-.44}{0}{#2}\sd@E{0}{0}{center}{\sd@in}\sd@E{-.40}{-.38}{north east}{\sd@l}\sd@E{.40}{-.38}{north west}{\sd@rr}\sd@L{.60}{0}{west}{\sd@rg}}\endgroup}
\newcommand{\XUpm}[3][]{\sd@go{x=r,#1}\sd@pic{%
    \def\sd@pa{(-.50,.72)--(.36,-.20)}\def\sd@pb{(-.36,-.20)--(.50,.72)}%
    \def\sd@pc{(.36,-.20)..controls(.66,-.52)and(.36,-.76)..(0,-.76)..controls(-.36,-.76)and(-.66,-.52)..(-.36,-.20)}%
    \if r\sd@ta\draw[r,te] (.50,.72)--(-.36,-.20)..controls(-.66,-.52)and(-.36,-.76)..(0,-.76)..controls(.36,-.76)and(.66,-.52)..(.36,-.20)--(-.50,.72);\else\if l\sd@ta\draw[r,te] (-.50,.72)--(.36,-.20)..controls(.66,-.52)and(.36,-.76)..(0,-.76)..controls(-.36,-.76)and(-.66,-.52)..(-.36,-.20)--(.50,.72);\else\draw[r] \sd@pa \sd@pc \sd@pb;\fi\fi
    \if l#3\sd@pm{-.47}{-.42}{#2}\fi\if r#3\sd@pm{.47}{-.42}{#2}\fi\if s#3\sd@pm{-.27}{.48}{#2}\fi\if t#3\sd@pm{.27}{.48}{#2}\fi
    \sd@E{-.50}{.76}{south}{\sd@tl}\sd@E{.50}{.76}{south}{\sd@tr}}\endgroup}

\newcommand{\eq}{\penalty120\mathrel{=}\nobreak}
\newcommand{\pl}{\penalty60\mathbin{+}\nobreak}
\newcommand{\mi}{\penalty60\mathbin{-}\nobreak}
\newcommand{\tl}[1]{\textstyle #1}   

\newcommand{\nx}{,\allowbreak\qquad}
\newcommand{\nxs}{,\allowbreak\quad}

\newcommand{\eqy}[1]{\penalty20\mathrel{\flow@eq{#1}}\nobreak}
\newdimen\flow@w
\newcommand{\flow@eq}[1]{\setbox0\hbox{$\scriptstyle\;#1\;$}\flow@w=\wd0 \ifdim\flow@w<1.0em\flow@w=1.0em\fi
  \mathop{\hbox to\flow@w{\hss$\m@th=$\kern-.45em\cleaders\hbox{$\m@th\kern-.2em=\kern-.2em$}\hskip\dimexpr\flow@w-1.15em\relax\kern-.45em$\m@th=$\hss}}\limits^{\hbox to\flow@w{\hss\box0\hss}}}
\newskip\flowskip \flowskip=3pt plus 1.5pt minus 1pt
\newenvironment{flow}{\par\addvspace{\flowskip}\begingroup
  \lineskiplimit=3pt\lineskip=3.5pt\baselineskip=12pt
  \parindent=0pt\leftskip=.9em\rightskip=0pt plus 1fil\parfillskip=0pt
  \relpenalty=10000\binoppenalty=10000\hyphenpenalty=10000\exhyphenpenalty=10000
  \medmuskip=3.2mu plus 2mu minus 1.5mu\thickmuskip=4mu plus 2.5mu minus 1mu
  \clubpenalty=20\widowpenalty=40\linepenalty=200\tolerance=9000\hbadness=10000\pretolerance=-1
  \noindent\hskip-.9em\hskip.9em$\displaystyle}{$\par\endgroup\addvspace{\flowskip}\@endpetrue}
\newcommand{\fno}[1]{\refstepcounter{equation}\label{#1}\hskip0pt\hbox{}\nobreak\hskip.6em plus 1fill\nobreak\hbox{$\m@th\textup{(\theequation)}$}}
\newenvironment{flown}[1]{\def\flow@lab{#1}\begin{flow}}{$\fno{\flow@lab}$\end{flow}}
\newcommand{\fqed}{$\hskip0pt\hbox{}\nobreak\hskip.6em plus 1fill\nobreak\qedhere$}
\makeatother

\usepackage[colorlinks,linkcolor=heis!80!black,citecolor=heis!80!black,urlcolor=heis!80!black,bookmarksnumbered]{hyperref}
\hypersetup{pdftitle={Affine and cyclotomic Kauffman categorification via quasi-split type AIII i-Kac-Moody 2-representations},pdfauthor={Mengmeng Gao, Wenjie Hao, Hebing Rui, Linliang Song}}

\newtheoremstyle{cpt}{4pt plus 1.5pt minus 1pt}{3pt plus 1.5pt minus 1pt}{\itshape}{}{\bfseries}{.}{.45em}{}
\newtheoremstyle{cdf}{4pt plus 1.5pt minus 1pt}{3pt plus 1.5pt minus 1pt}{\normalfont}{}{\bfseries}{.}{.45em}{}
\theoremstyle{cpt}
\newtheorem{maintheorem}{Theorem}

\newtheorem{theorem}{Theorem}[section]
\newtheorem{proposition}[theorem]{Proposition}
\newtheorem{lemma}[theorem]{Lemma}
\newtheorem{corollary}[theorem]{Corollary}
\newtheorem*{unnumberedlemma}{Lemma}
\theoremstyle{cdf}
\newtheorem{definition}[theorem]{Definition}
\newtheorem{remark}[theorem]{Remark}
\newtheorem{hypothesis}[theorem]{Hypothesis}
\makeatletter
\renewenvironment{proof}[1][\proofname]{\par\pushQED{\qed}\normalfont\topsep2pt plus 1pt\relax
  \trivlist\item[\hskip\labelsep\itshape#1\@addpunct{.}]\ignorespaces}{\popQED\endtrivlist\@endpefalse}
\makeatother
\titleformat{\section}{\normalfont\large\bfseries}{\thesection}{.8em}{}
\titleformat{\subsection}{\normalfont\normalsize\bfseries}{\thesubsection}{.7em}{}
\titleformat{\subsubsection}{\normalfont\normalsize\bfseries}{\thesubsubsection}{.6em}{}
\titlespacing*{\section}{0pt}{11pt plus 3pt minus 2pt}{4pt plus 1pt}
\titlespacing*{\subsection}{0pt}{8pt plus 2pt minus 2pt}{3pt plus 1pt}
\titlespacing*{\subsubsection}{0pt}{6pt plus 2pt minus 1pt}{2pt plus 1pt}
\setlist{nosep,leftmargin=1.9em}
\allowdisplaybreaks[2]
\newcommand{\step}[1]{\smallskip\noindent\textit{#1}\enspace}
\newcommand{\head}[1]{\par\smallskip\noindent\textbf{#1}\enspace}
\newcommand{\inum}[1]{\refstepcounter{equation}\label{#1}\hbox{\enspace\textup{(\theequation)}}}
\newcommand{\AK}{\mathcal{A\hspace{-.05em}K}}
\newcommand{\Ui}{\mathcal U^{\imath}}
\newcommand{\cM}{\mathcal M}\newcommand{\cN}{\mathcal N}
\newcommand{\cO}{\mathcal O}\newcommand{\cR}{\mathcal R}
\newcommand{\cH}{\mathscr H}

\newcommand{\C}{\mathbb C}\newcommand{\Z}{\mathbb Z}\newcommand{\N}{\mathbb N}
\newcommand{\sE}{\mathsf E}\newcommand{\sF}{\mathsf F}
\newcommand{\al}{\alpha}\newcommand{\ka}{\kappa}\newcommand{\vs}{\varsigma}\newcommand{\eps}{\epsilon}
\newcommand{\ze}{\zeta}\newcommand{\si}{\sigma}\newcommand{\la}{\lambda}
\newcommand{\fc}{\mathfrak c}\newcommand{\fm}{\mathfrak m}\newcommand{\fn}{\mathfrak n}
\newcommand{\fS}{\mathfrak S}
\DeclareMathOperator{\End}{End}\DeclareMathOperator{\Hom}{Hom}\DeclareMathOperator{\ord}{ord}
\DeclareMathOperator{\im}{im}\DeclareMathOperator{\Id}{Id}
\DeclareMathOperator{\coev}{coev}\DeclareMathOperator{\ev}{ev}\DeclareMathOperator{\supp}{supp}
\newcommand{\op}{\mathrm{op}}\newcommand{\circl}{\mathrm{circ}}
\newcommand{\bone}{\mathbf 1}
\newcommand{\ba}{\overline}
\newcommand{\iv}{^{-1}}
\newcommand{\cf}[2]{\bigl[#1\bigr]_{#2}}
\newcommand{\Cf}[2]{\Bigl[#1\Bigr]_{#2}}
\newcommand{\bi}{\boldsymbol i}\newcommand{\bj}{\boldsymbol j}
\newcommand{\hR}{\widehat R}\newcommand{\hH}{\widehat H}\newcommand{\ha}{\widehat a}
\newcommand{\QH}{Q_{\mathrm H}}
\newcommand{\tO}{\widetilde{\cO}}
\newcommand{\lan}{\langle}\newcommand{\ran}{\rangle}

\newcommand{\braidbox}[2]{%
  \begin{tikzpicture}[x=3.35mm,y=3.4mm,baseline=-.65ex]
    \draw[k] (0,-1)--(0,-.48) (1,-1)--(1,-.48) (2,-1)--(2,-.48)
             (0,1)--(0,.48) (1,1)--(1,.48) (2,1)--(2,.48);
    \draw[k] (-.38,-.48) rectangle (2.38,.48);
    \node[inner sep=0pt] at (1,0) {$\scriptstyle\Delta$};
    \ifnum#1>0 \sddot{black}{{#1-1},-.77}\fi
    \ifnum#2>0 \sddot{black}{{#2-1},.77}\fi
  \end{tikzpicture}}
\newcommand{\matchperm}[3]{%
  \begin{tikzpicture}[x=4.25mm,y=3.35mm,baseline=-.65ex]
    \draw[r] (1,-1.15)--(#1,1.15) (3,-1.15)--(#3,1.15);
    \ifnum#1=3\ifnum#3=1
      \draw[r] (2,-1.15)..controls(1.02,-.5)and(1.02,.5)..(2,1.15);
    \else \draw[r] (2,-1.15)--(#2,1.15);\fi
    \else \draw[r] (2,-1.15)--(#2,1.15);\fi
  \end{tikzpicture}}
\newcommand{\matchpair}[1]{%
  \ifcase#1\or
    \draw[r] (2,-1.15)..controls(2,-.49)and(3,-.49)..(3,-1.15);
  \or
    \draw[r] (1,-1.15)..controls(1,-.23)and(3,-.23)..(3,-1.15);
  \or
    \draw[r] (1,-1.15)..controls(1,-.49)and(2,-.49)..(2,-1.15);
  \fi}
\newcommand{\matchturn}[2]{%
  \begin{tikzpicture}[x=4.25mm,y=3.35mm,baseline=-.65ex]
    \matchpair{#1}
    \begin{scope}[yscale=-1]\matchpair{#2}\end{scope}
    \draw[r] (#1,-1.15)..controls(#1,-.12)and(#2,.12)..(#2,1.15);
  \end{tikzpicture}}
\newcommand{\finiteenddots}[1]{%
 \vcenter{\hbox{\begin{tikzpicture}[x=5.7mm,y=4.5mm]
   \if p#1%
     \draw[r] (1,-1.15)--(3,1.15) (2,-1.15)--(1,1.15) (3,-1.15)--(2,1.15);
   \else
     \matchpair{1}
     \begin{scope}[yscale=-1]\matchpair{3}\end{scope}
     \draw[r] (1,-1.15)..controls(1,-.12)and(3,.12)..(3,1.15);
   \fi
   \sddot{coideal}{3,-1.15}\sddot{coideal}{1,1.15}
   \node[anchor=west,inner sep=2.4pt] at (3,-1.15) {$\scriptstyle v_s$};
   \node[anchor=east,inner sep=2.4pt] at (1,1.15) {$\scriptstyle v_t$};
 \end{tikzpicture}}}}
\definecolor{gfix}{RGB}{0,120,110}\definecolor{gex}{RGB}{205,110,10}\definecolor{garc}{RGB}{120,80,170}
\tikzset{gv/.style={circle,inner sep=0pt,minimum size=3.2pt,fill=heis},gf/.style={gv,fill=gfix},gx/.style={gv,fill=gex},
  gl/.style={font=\scriptsize,inner sep=1pt},ga/.style={garc,line width=.45pt},ge/.style={line width=.6pt},
  ty/.style={circle,draw=heis,line width=.7pt,inner sep=0pt,minimum size=11.5pt,font=\scriptsize,text=heis},
  tf/.style={ty,draw=gfix,text=gfix},tx/.style={ty,draw=gex,text=gex},
  oa/.style={postaction={decorate,decoration={markings,mark=at position .62 with {\arrow{Stealth[length=3.4pt,width=3.4pt]}}}}}}
\usetikzlibrary{decorations.markings}
\newcommand{\foldpath}[4][1.02]{\foreach \k/\t/\l [count=\n from 0] in {#4}{\node[\k] (p\n) at ({#2+#1*\n},#3){\t};\node[gl,below=1.5pt of p\n]{$\scriptscriptstyle\l$};
   \ifnum\n>0 \pgfmathtruncatemacro{\m}{\n-1}\draw[ge] (p\m)--(p\n);\fi}}
\begin{document}

\begin{center}
{\Large Affine and cyclotomic Kauffman categorification\\[2pt] via quasi-split type AIII $\imath$-Kac--Moody 2-representations\par}
\vspace{7pt}{Mengmeng Gao, Wenjie Hao, Hebing Rui, and Linliang Song\par}
\vspace{3pt}{\small School of Mathematical Sciences, Tongji University, Shanghai 200092, China\par}
\end{center}
\begin{quote}\small
\textbf{Abstract.} We construct $\Z$-gradings on cyclotomic Kauffman
categories over $\C$ at every positive level. The induced gradings
on cyclotomic Birman--Murakami--Wenzl (BMW) algebras are compatible
with adding a strand. For $\ord(q^2)>2$, we treat both $\mathbf u$-admissible
values of the BMW parameter $t$ when the $u_j$ all lie in $q^{2\Z}$
or all in $q^{2\Z+1}$. We obtain the gradings from cyclotomic quotients of
principal $2$-representations of quasi-split type~AIII. At roots
of unity the construction covers all three reflected affine types.
When $q$ has infinite order, we identify the cyclotomic Kauffman and
Brauer categories for integral or half-integral charges. This gives
an isomorphism of Brundan--Kleshchev type between the corresponding
towers of cyclotomic BMW and Nazarov--Wenzl algebras. For prescribed
spectra and central characters, a monoidal isomorphism of completed
diagram categories yields mutually inverse constructions of affine
Kauffman actions and generalized nilpotent coideal actions.
\end{quote}
{\small\setlength{\columnsep}{18pt}\setcounter{tocdepth}{2}
\makeatletter
\renewcommand*\l@section[2]{\addpenalty{-300}\vskip2pt\@dottedtocline{1}{0em}{1.3em}{\bfseries#1}{\bfseries#2}}
\renewcommand*\l@subsection{\@dottedtocline{2}{1.3em}{2em}}
\makeatother
\renewcommand{\contentsname}{}
\begin{multicols}{2}\makeatletter\@starttoc{toc}\makeatother\end{multicols}}

\section{Introduction}\label{sec:intro}

We construct compatible $\Z$-gradings on the tower of cyclotomic
Birman--Murakami--Wenzl (BMW) algebras at every positive level.
They come from a single grading on all morphism spaces of the
cyclotomic Kauffman category. When $q$ has infinite order, we
identify this category with a cyclotomic Brauer category and hence
the BMW tower with a tower of cyclotomic Nazarov--Wenzl algebras.

Our aim in constructing these gradings is to compute the graded
decomposition numbers of cyclotomic BMW algebras at roots of unity.
Gao, Rui and Song~\cite[Theorem~D]{GRSBMW} use
Theorem~\ref{thm:finite-cyc} to prove a graded analogue of Ariki's
theorem. They identify the classes of self-dual indecomposable
projectives for the cyclotomic Kauffman category with the
$\imath$-canonical basis of an irreducible highest weight module
of affine type~$A$.

Brundan and Kleshchev~\cite{BK} graded the blocks of cyclotomic
Hecke algebras by identifying them with cyclotomic quiver Hecke
algebras. Gao, Rui and Song~\cite[p.~73]{GRS3} proposed a coideal
analogue for cyclotomic Kauffman categories when $q$ has infinite
order. We establish this analogue for $\ord(q^2)>2$, including
the three reflected affine types at roots of unity.

A cup in the affine Kauffman category $\AK$ pairs the eigenvalues
$i$ and $i^{-1}$ of the dot $X$. We use
\[
 \chi_i(X)=2\,\frac{X-i}{X+i},\qquad
 \chi_{i^{-1}}(X^{-1})=-\chi_i(X).
\]

\head{The grading.}
Fix $q\in\C^\times$ with $e=\ord(q^2)>2$, possibly infinite, and
take $I=q^{2\Z}$ or $q^{2\Z+1}$. Let $\Ui$ be the $\imath$-Kac--Moody
$2$-category of quasi-split type~AIII~\cite{BSWW,BWW} for the
type~$A$ graph on $I$ with edges joining $i$ to $q^2i$ and involution
$\tau i=i^{-1}$. For $\ell\ge1$ and $\mathbf u\in I^\ell$ put
$P=\prod_{j=1}^{\ell}u_j$ and $m_i=\#\{j:u_j=i\}$.
The crossing $T$ and cup--cap $E$ satisfy $TE=ET=t^{-1}E$.
The two $\mathbf u$-admissible values of $t$ are
\[
 t_*=bq^{-(s+b)/2}P
 \in\begin{cases}
   \{P,-P\}&\text{if $\ell$ is odd},\\
   \{q^{-1}P,-qP\}&\text{if $\ell$ is even},
 \end{cases}
 \qquad b=\pm1,\quad s=(-1)^\ell b.
\]
Let $\mathcal C$ be the cyclotomic Kauffman category over $\C$ with
$t=t_*$ and the corresponding circle parameters of Rui and
Xu~\cite[Definition~2.27 and Lemma~2.28]{RX}.
Gao, Rui and Song~\cite[Corollary~6.22]{GRS1} identify
$\End_{\mathcal C}(n)$ with the cyclotomic BMW algebra
$W_{\ell,n}(q,\mathbf u,t_*)$.

Write $\bar\Lambda_i$ for the class of the fundamental weight
$\Lambda_i$ in $X^\imath$ and set $\bar\Lambda_i=0$ for $i\notin I$.
Let $\mathcal Q$ be the cyclotomic quotient of the principal
$2$-representation of $\Ui$ with vacuum weight
\[
 \lambda_*=\sum_{i\in I}m_i\bar\Lambda_i+
              \frac{1-s}{2}\bar\Lambda_q+
              \frac{1-b}{2}\bar\Lambda_{-q}
\]
and first-dot exponents $m_i$ (Definition~\ref{def:cyc-red}).
For $e=\infty$, $I=q^{2\Z+1}$ and $b=-1$ we use the odd weights
of Section~\ref{sec:cyc-other}. Let $X_n$ be the direct sum of the
nonzero words of length $n$ in the generators $B_i$,
\[
 X_n=\bigoplus_{(i_n,\ldots,i_1)\in I^n}
          B_{i_n}\cdots B_{i_1}1_{\lambda_*}\qquad(n\ge0).
\]

\begin{maintheorem}[Cyclotomic grading]\label{main:grading}
The assignment $n\mapsto X_n$ extends to a fully faithful
$\C$-linear functor $\mathcal C\to\mathcal Q$. The induced
$\Z$-grading on $\mathcal C$ is preserved by $f\mapsto1_1\otimes f$.
As graded algebras,
\[
 W_{\ell,n}(q,\mathbf u,t_*)\cong\End_{\mathcal C}(n)
              \cong\End_{\mathcal Q}(X_n)\qquad(n\ge1).
\]
The joint primary idempotents have degree zero and $\chi_i(X)$
has degree two on colour $i$.
\end{maintheorem}

\head{The two towers.}
Suppose $e=\infty$. Take $\mathbf a\in D^\ell$ with $D=\Z$ or
$\tfrac12+\Z$ and put $u_j=q^{2a_j}$. Write $\mathcal B_{\mathbf a}$
for the cyclotomic Brauer category with charges $\mathbf a$
and $NW_{\ell,n}(\mathbf a)$ for its rank-$n$ endomorphism
algebra, the cyclotomic Nazarov--Wenzl algebra~\cite{AMR,RS}.

\begin{maintheorem}[Brundan--Kleshchev type isomorphism]\label{main:tower}
Put $\epsilon=1$ for $D=\Z$ and $\epsilon=b$ for $D=\tfrac12+\Z$.
For the gradings induced by the common coideal quotient, there is
a graded isomorphism $\mathcal C\xrightarrow{\sim}\mathcal B_{\epsilon\mathbf a}$
fixing the objects and commuting with $f\mapsto1_1\otimes f$.
It induces graded algebra isomorphisms
\[
 W_{\ell,n}(q,\mathbf u,t_*)\cong NW_{\ell,n}(\epsilon\mathbf a)
       \qquad(n\ge1).
\]
If $x$ denotes the Brauer dot, the maps on primary summands are given by
\[
 e_{q^{2r}}\longmapsto e^{\rm B}_{\epsilon r},\qquad
 \chi_{q^{2r}}(X)e_{q^{2r}}\longmapsto
        (\epsilon x-r)e^{\rm B}_{\epsilon r}\qquad(r\in D).
\]
\end{maintheorem}

\head{Affine actions.}
For $e=\infty$ take the weight labels $\Lambda$ of Section~\ref{sec:comparison}.
On the integral chain fix branches of \eqref{eq:branch}.
On the half-integral chain take even weights and assume
$t_L\in q^{2\Z+1}$ for every simple object $L$
(Hypothesis~\ref{hyp:tL}). For $e<\infty$ take the weight component
$\Lambda$ of Section~\ref{sec:finite-vacuum}, allowing $\ell=0$.
Write $\cO_\lambda$ for the scalar circle character at $\lambda\in\Lambda$.

\begin{maintheorem}[Affine comparison]\label{main:affine}
There is a monoidal isomorphism
$\Phi\colon\mathcal K\xrightarrow{\sim}\mathcal U$ between the
completed Kauffman and coideal diagram categories, continuous
in both directions. On locally Schurian or locally finite Abelian
categories it gives mutually inverse constructions between
\begin{itemize}
\item[(i)] $\AK$-actions with dot spectrum in $I$ and
$\cO_L\in\{\cO_\lambda:\lambda\in\Lambda\}$ for each simple $L$, and
\item[(ii)] generalized nilpotent $\Ui$-actions supported on $\Lambda$.
\end{itemize}
For the generalized $i$-eigensummand $G[i]$ of the Kauffman
strand and the coideal dot $y_i$ we have
\[
 B_i=G[i],\qquad y_i=\chi_i(X|_{G[i]}),\qquad
 X|_{B_i}=i\,\frac{2+y_i}{2-y_i}.
\]
\end{maintheorem}

\head{Our approach.}
Our proof of Theorem~\ref{main:affine} relies on the topological
method developed by Brundan, Savage and Webster~\cite{BSW3} for the
affine Brauer category. They realize this category as a dense
monoidal subcategory of a category constructed from the completed
coideal $2$-category and recover the coideal action by continuity.

In the quantum case, we use the Cayley coordinate $\chi_i(X)$ in
place of the additive coordinate $x-i$. We derive explicit formulas
for the cups, caps, crossings and bubbles in this coordinate. We
define the topology on the Kauffman morphism spaces directly by
completing the circle coefficients and expanding the dot variables
at their prescribed colours. Using the filtration by crossing
number as in \cite[Lemma~9.1]{BSW3}, we obtain an explicit
continuous inverse to $\Phi$ (see~\eqref{eq:comparison-inverse}).

\head{The Brauer case.}
For affine Brauer actions, Gao, Rui and Song~\cite[Theorem~A]{GRS3}
and Gao, Rui, Song and Wu~\cite[Theorem~A]{GRSW} treat half-integral
and integral spectra, respectively. Brundan, Savage and
Webster~\cite[Theorems~9.9 and~10.8]{BSW3} allow arbitrary spectra
and deformed cyclotomic quotients.

For the cyclotomic comparisons, see
\cite[Definition~10.3 and Theorem~10.8]{GRSW} and
\cite[Proposition~4.10]{BrauerIC}. For half-integral charges at
even level, the first-dot exponent at $-\tfrac12$ in
Theorem~\ref{main:tower} is its multiplicity in $\epsilon\mathbf a$,
one less than in \cite[(8.8)]{GRS3} (see \cite[Remark~4.11]{BrauerIC}).

\head{Organization.}
Sections~\ref{sec:coideal}--\ref{sec:rec} give the presentations
and changes of generators. For $e=\infty$ we prove
Theorem~\ref{main:affine} in Section~\ref{sec:comparison} and
deduce Theorem~\ref{main:grading} by passing to cyclotomic quotients
in Sections~\ref{sec:cyc-comparison}--\ref{sec:cyc-other}.
Section~\ref{sec:degenerate} proves Theorem~\ref{main:tower}.
Section~\ref{sec:finite-comparison} proves Theorems~\ref{main:affine}
and~\ref{main:grading} at roots of unity.

\head{Conventions.}
We read diagrams upwards and products from right to left, with
the input weight on the right. Kauffman strands are black and
coideal strands red. On a black strand, the colour $i$ selects the generalized
$i$-eigensummand of $X$. An uncoloured strand carries all colours.
Blue denotes the linear dot $z=x/i-1$ in Section~\ref{sec:typeA}.
An integer beside a dot is its exponent. We evaluate labels and
coefficients at the dot $x$ or, along a dashed line, at
$x_1,x_2,\ldots$ from left to right or top to bottom.

We expand spectral series at infinity unless specified otherwise.
Write $\cf{F(u)}{(u-i)^r}$ for a Laurent coefficient at $i$ and
$\cf{F(u)}{u^{<0}}$, $\cf{F(u)}{u^{\ge r}}$ for the indicated
parts at infinity.

\head{Use of generative AI.}
In October 2026, we used generative AI to produce a first draft of
our treatment of the quantum case. The draft drew on our hand
calculations for half-integral spectra in both the degenerate and
quantum settings, our preliminary work on integral spectra, and the
topological method of Brundan, Savage and Webster~\cite{BSW3}. We
subsequently checked and refined the arguments through extensive
calculations by hand.

\section{Type AIII root data and coideal 2-categories}\label{sec:coideal}
We work over $\C$. Fix $q\in\C^\times$ and set
\[
 Q=q^2,\qquad \ze=q-q\iv,\qquad e=\ord(Q)\in\{3,4,\ldots\}\cup\{\infty\}.
\]

\subsection{Spectral graphs and the five types}
For the integral and half-integral parametrizations take $a=0$ and
$a=1$, respectively. The spectral graph has vertex set $I$,
involution $\tau$ and Cartan matrix $(c_{ij})$ given by
\[
 I=q^{a+2\Z},\qquad \tau i=i\iv,\qquad
 c_{ij}=2\delta_{ij}-\delta_{i,Qj}-\delta_{i,Q\iv j}.
\]
In $a+2\Z$ the edges join $k$ to $k+2$ and $\tau$ sends $k$ to $-k$.
Since $q^{k-l}=Q^{(k-l)/2}$, we read the exponents modulo $2e$
for $e<\infty$. Each orbit has a unique representative
$q^k$ with $k\in(a+2\Z)\cap[0,e]$. Set
\[
 J=\{q^k:k\in a+2\Z,\ 0<k<e\},\qquad
 S=I\cap\{1,-1\},\qquad I=J\sqcup S\sqcup\tau J .
\]
The colours in $J$ are positive, those in $\tau J$ negative and
those in $S$ fixed.

\begin{definition}[Local types]\label{def:types}
The folded graph has the $\tau$-orbits as vertices, with two distinct
orbits adjacent if an edge joins them. An orbit has type $0$,
$\tfrac12$ or $A$ according as it is a singleton, an adjacent pair
or a nonadjacent pair \cite[Section~2.2]{GRSW}.
\end{definition}

For $k,l\in(a+2\Z)\cap(0,e)$, adjacency of $q^k$ and $q^{-l}$
forces $k+l=2$ or, for $e<\infty$, $k+l=2e-2$. Hence $k=l=1$
or $k=l=e-1$. For $i\in J$ with representative exponent $k$ put
\[
 \delta_i=-c_{i,\tau i}=\bone_{i^2\in\{Q,Q\iv\}},\qquad
 \ka_i=\bone_{i^2=Q}=\bone_{k=1}.
\]
At an exchanged edge $(\delta_i,\ka_i)$ is $(1,1)$ for $k=1$
and $(1,0)$ for $k=e-1$.

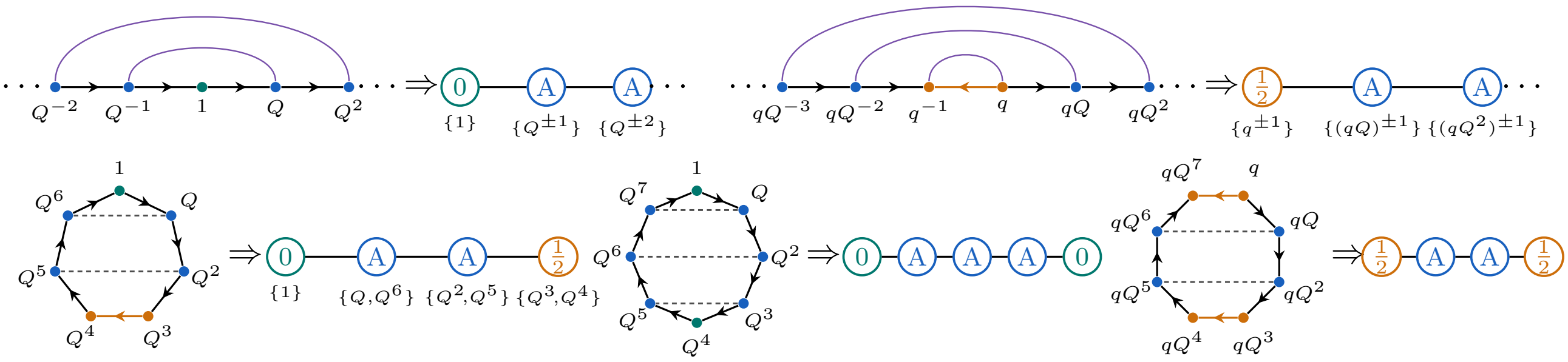
\begin{figure}[ht]\centering
\begin{tikzpicture}[x=1cm,y=1cm]
\begin{scope}[shift={(1.95,0)},x=.80cm]
\foreach \n/\l/\s in {-2/Q^{-2}/gv,-1/Q^{-1}/gv,0/1/gf,1/Q/gv,2/Q^2/gv}{\node[\s] (a\n) at (\n,0){};\node[gl,below=1pt of a\n]{$\scriptstyle\l$};}
\foreach \n/\m in {-2/-1,-1/0,0/1,1/2}{\draw[ge,oa] (a\n)--(a\m);}
\foreach \n/\h in {1/.55,2/1.0}{\draw[ga] (a\n)..controls(\n,\h)and(-\n,\h)..(a-\n);}
\node at (-2.42,0){$\cdots$};\node at (2.42,0){$\cdots$};
\end{scope}
\node at (4.34,0){$\Rightarrow$};\foldpath[.94]{4.76}{0}{tf/0/{\{1\}},ty/A/{\{Q^{\pm1}\}},ty/A/{\{Q^{\pm2}\}}}\node at (7.05,0){$\cdots$};
\begin{scope}[shift={(10.27,0)},x=.80cm]
\foreach \n/\l/\s in {-3/qQ^{-3}/gv,-2/qQ^{-2}/gv,-1/q^{-1}/gx,0/q/gx,1/qQ/gv,2/qQ^2/gv}{\node[\s] (b\n) at (\n+.5,0){};\node[gl,below=1pt of b\n]{$\scriptstyle\l$};}
\foreach \n/\m in {-3/-2,-2/-1,0/1,1/2}{\draw[ge,oa] (b\n)--(b\m);}\draw[ge,oa,gex] (b0)--(b-1);
\foreach \n/\m/\h in {0/-1/.45,1/-2/.8,2/-3/1.15}{\draw[ga] (b\n)..controls(\n+.5,\h)and(\m+.5,\h)..(b\m);}
\node at (-2.92,0){$\cdots$};\node at (2.92,0){$\cdots$};
\end{scope}
\node at (13.06,0){$\Rightarrow$};\foldpath[1.20]{13.50}{0}{tx/{$\frac12$}/{\{q^{\pm1}\}},ty/A/{\{(qQ)^{\pm1}\}},ty/A/{\{(qQ^2)^{\pm1}\}}}\node at (16.36,0){$\cdots$};
\begin{scope}[shift={(1.05,-1.85)}]
\foreach \n/\l/\s in {0/1/gf,1/Q/gv,2/Q^2/gv,3/Q^3/gx,4/Q^4/gx,5/Q^5/gv,6/Q^6/gv}{\node[\s] (c\n) at (90-360*\n/7:.72){};\node[gl] at (90-360*\n/7:.97){$\scriptstyle\l$};}
\foreach \n/\m in {0/1,1/2,2/3,4/5,5/6,6/0}{\draw[ge,oa] (c\n)--(c\m);}\draw[ge,oa,gex] (c3)--(c4);
\draw[da] (c1)--(c6) (c2)--(c5);\end{scope}
\node at (2.42,-1.85){$\Rightarrow$};\foldpath[.99]{2.86}{-1.85}{tf/0/{\{1\}},ty/A/{\{Q,Q^6\}},ty/A/{\{Q^2\!,Q^5\}},tx/{$\frac12$}/{\{Q^3\!,Q^4\}}}
\begin{scope}[shift={(7.34,-1.85)}]
\foreach \n/\l/\s in {0/1/gf,1/Q/gv,2/Q^2/gv,3/Q^3/gv,4/Q^4/gf,5/Q^5/gv,6/Q^6/gv,7/Q^7/gv}{\node[\s] (d\n) at (90-45*\n:.72){};\node[gl] at (90-45*\n:.97){$\scriptstyle\l$};}
\foreach \n/\m in {0/1,1/2,2/3,3/4,4/5,5/6,6/7,7/0}{\draw[ge,oa] (d\n)--(d\m);}
\draw[da] (d1)--(d7) (d2)--(d6) (d3)--(d5);\end{scope}
\node at (8.72,-1.85){$\Rightarrow$};\foldpath[.60]{9.14}{-1.85}{tf/0/{},ty/A/{},ty/A/{},ty/A/{},tf/0/{}}
\begin{scope}[shift={(13.02,-1.85)}]
\foreach \n/\l/\s in {0/q/gx,1/qQ/gv,2/qQ^2/gv,3/qQ^3/gx,4/qQ^4/gx,5/qQ^5/gv,6/qQ^6/gv,7/qQ^7/gx}{\node[\s] (h\n) at (67.5-45*\n:.72){};\node[gl] at (67.5-45*\n:1.02){$\scriptstyle\l$};}
\foreach \n/\m in {0/1,1/2,2/3,4/5,5/6,6/7}{\draw[ge,oa] (h\n)--(h\m);}\draw[ge,oa,gex] (h3)--(h4);\draw[ge,oa,gex] (h0)--(h7);
\draw[da] (h1)--(h6) (h2)--(h5);\end{scope}
\node at (14.44,-1.85){$\Rightarrow$};\foldpath[.59]{14.80}{-1.85}{tx/{$\frac12$}/{},ty/A/{},ty/A/{},tx/{$\frac12$}/{}}
\end{tikzpicture}
\caption{The five types and their folded paths. Arcs and dashed lines
join inverse colours.}\label{fig:types}
\end{figure}

Singletons occur at $k=0$ or $k=e$. In increasing order of
$k$ we obtain the paths in Figure~\ref{fig:types}. We write $A^r$
for $r$ consecutive vertices of type $A$ and omit $A^0$. The two
paths for odd $e$ agree up to reversal.
\[
\renewcommand{\arraystretch}{1.22}
\begin{array}{c|cc}
 e & a=0 & a=1\\ \hline
 \infty & 0\!-\!A\!-\!\cdots & \tfrac12\!-\!A\!-\!\cdots\\
 2m+1 & 0\!-\!A^{m-1}\!-\!\tfrac12 & \tfrac12\!-\!A^{m-1}\!-\!0\\
 2m   & 0\!-\!A^{m-1}\!-\!0 & \tfrac12\!-\!A^{m-2}\!-\!\tfrac12
\end{array}
\]

\subsection{Weights and parameters}\label{sec:weights}
\head{Root datum.}
For $e<\infty$ choose a $\tau$-orbit $K\subset I$. Set
\begin{equation}\label{eq:X}
 X=\bigoplus_{i\in I}\Z\Lambda_i\oplus\Z D,\qquad
 \al_j=\sum_{i\in I}c_{ij}\Lambda_i+2\cdot\bone_{j\in K}D ,
\end{equation}
omitting the $D$-terms for $e=\infty$. Take the restricted dual $Y$
with coordinate functionals $\al_i^\vee$ and, for $e<\infty$, $D^\vee$.
The involution $\tau\Lambda_i=\Lambda_{\tau i}$, $\tau D=D$
satisfies $\tau\al_i=\al_{\tau i}$ and
$\tau^*\al_i^\vee=\al_{\tau i}^\vee$.

The simple roots are independent. Indeed, in
$\sum_j n_j\al_j=0$ the coefficient of $\Lambda_i$ gives
\[
 n_{Qi}-n_i=n_i-n_{Q\iv i}.
\]
On the infinite chain finite support forces $n_i=0$. On a cycle
the differences sum to zero, so $n_i=n$ for all $i$ and the
$D$-coordinate gives $2|K|n=0$.

\head{Weights.}
Write $\ba\mu$ for the class of $\mu\in X$ in
$X^\imath=X/(1+\tau)X$ and set $Y^\imath=\ker(1+\tau^*)$.
Since $\ba\Lambda_{\tau i}=-\ba\Lambda_i$, the orbit decomposition gives
\[
 X^\imath=
 \bigoplus_{i\in J}\Z\ba\Lambda_i\oplus
 \bigoplus_{\rho\in S}(\Z/2\Z)\ba\Lambda_\rho\oplus
 (\Z/2\Z)\ba D ,
\]
where the last summand occurs only for $e<\infty$.
For $\nu\in X^\imath$ with lift $\widehat\nu$ put
\begin{equation}\label{eq:nui}
 \nu_i=\lan\al_i^\vee-\al_{\tau i}^\vee,\widehat\nu\ran,\qquad
 p_\rho(\nu)=\lan\al_\rho^\vee,\widehat\nu\ran\bmod 2
 \qquad(i\in I,\ \rho\in S).
\end{equation}
Thus $\nu_{\tau i}=-\nu_i$ and $\nu_\rho=0$, while $p_\rho(\nu)$
is the $\ba\Lambda_\rho$-coordinate. The lift $\widehat\nu-\al_j$ gives
\[
 (\nu-\ba\al_j)_i=\nu_i-c_{ij}+c_{\tau i,j},\qquad
 p_\rho(\nu-\ba\al_j)\equiv p_\rho(\nu)-c_{\rho j}\pmod2 .
\]
Since $\tau(Q\rho)=Q\iv\rho$, we have
$\ba\al_\rho=2\ba\Lambda_\rho-\ba\Lambda_{Q\rho}-\ba\Lambda_{Q\iv\rho}=0$.
For $e<\infty$ all root translations preserve the $\ba D$-coordinate
by \eqref{eq:X}.

\head{Parameters.}
Orient the edges by $i\to Qi$, except that each exchanged edge
is oriented $i\to\tau i$ for $i\in J$. Since $\tau(Qi)=Q\iv\tau i$,
we have $i\to j$ if and only if $\tau j\to\tau i$. Put
\[
 t_{ij}=(-1)^{\bone_{j\to i}},\qquad
 Q_{ij}(z,w)=
 \begin{cases}
 t_{ij}(z-w)^{-c_{ij}}&i\ne j,\\
 0&i=j,
 \end{cases}
 \qquad Q^\imath_{ij}=(-1)^{\delta_{i,\tau j}}Q_{ij}.
\]
Then $t_{ii}=1$ and
\[
 Q_{ji}(w,z)=Q_{ij}(z,w),\quad
 Q_{\tau i,\tau j}(z,w)=Q_{ij}(-z,-w),\quad
 t_{\tau i,\tau j}=(-1)^{c_{ij}}t_{ij}.
\]

For the braid relation \eqref{eq:braid} we use the constant divided differences
\[
 \Delta^\imath_{ij}:=
 \frac{Q^\imath_{ij}(x,y)-Q^\imath_{ij}(z,y)}{x-z}
 =(-1)^{\delta_{i,\tau j}}t_{ij}\,\bone_{c_{ij}=-1}.
\]

Choose characters $\fc_i\colon X\to\C^\times$ such that
\begin{equation}\label{eq:char}
 \fc_i(\al_j)=t_{ij}\quad(i,j\in I),\qquad
 \fc_{\tau i}(\tau\mu)=(-1)^{\lan\al_i^\vee,\mu\ran}\fc_i(\mu)
 \quad(i\ne\tau i).
\end{equation}
For $i\in J\sqcup S$, linear independence of the simple roots
gives a linear form $f_i$ on $X\otimes_\Z\mathbb Q$ with
$f_i(\al_j)=\bone_{j\to i}$. Set
$\fc_i(\mu)=\exp(\pi\sqrt{-1}\,f_i(\mu))$ and define $\fc_{\tau i}$
for $i\in J$ by the second identity. This rule is involutive since
$\tau^*\al_{\tau i}^\vee=\al_i^\vee$, and
\[
 \fc_{\tau i}(\al_{\tau j})=(-1)^{c_{ij}}t_{ij}=t_{\tau i,\tau j}.
\]

For $\rho\in S$ and $i\in J$ take the shifts $\vs_j$ and
bubble scalars $\eps_j$ given by
\begin{equation}\label{eq:eps}
 \begin{array}{c|ccc}
  j&\rho&i&\tau i\\ \hline
  \vs_j&-1&\ka_i&\delta_i-\ka_i\\
  \eps_j&-\tfrac12&1&(-1)^{\ka_i+1}t_{\tau i,i}2^{\delta_i}
 \end{array}
\end{equation}
In particular, $q\to q\iv$ on the half-integral chain gives
$(\eps_q,\eps_{q\iv})=(1,-2)$. We have
$\vs_i+\vs_{\tau i}=-c_{i,\tau i}$, $\vs_i\ge0$ for $i\ne\tau i$
and $r_{ij}=\fc_i(\al_j)/t_{ij}=1$. For $i\ne\tau i$,
\[
 z^{c_{i,\tau i}}Q_{\tau i,i}(z,-z)
 =t_{\tau i,i}2^{-c_{i,\tau i}}
 =(-1)^{\vs_i+1}\eps_i\eps_{\tau i}.
\]
The last equality follows from \eqref{eq:eps} for $i\in J$.
Interchanging $i$ and $\tau i$ multiplies both sides by
$(-1)^{c_{i,\tau i}}$. This verifies
\cite[Hypothesis~3.3 and (3.19)]{BWW}.

\subsection{Generators and defining relations}\label{sec:redrelations}
We use \cite[Definition~3.5]{BWW} with the bubble convention of
\cite[Section~2]{GRSW}. For $\nu\in X^\imath$ put
\begin{equation}\label{eq:ga}
 \gamma_i(\nu)=(-1)^{\lan\al_{\tau i}^\vee,\widehat\nu\ran}
     \frac{\fc_i(\widehat\nu)}{\fc_{\tau i}(\widehat\nu)},\qquad
 a_i(\nu)=\eps_i\gamma_i(\nu),\qquad d_i=d_i(\nu)=\vs_i-\nu_i .
\end{equation}
By \eqref{eq:char},
\[
 \gamma_i(\nu)=
 \begin{cases}
 \fc_i((1-\tau)\widehat\nu)&i\ne\tau i,\\
 (-1)^{p_i(\nu)}&i=\tau i,
 \end{cases}
 \qquad
 \gamma_i(\nu)\gamma_{\tau i}(\nu)=(-1)^{\nu_i}.
\]
This is independent of the lift since $(1-\tau)(1+\tau)=0$ and
$\al_\rho^\vee(1+\tau)=2\al_\rho^\vee$ for $\rho\in S$. Put
\begin{equation}\label{eq:Rij}
 R_{ij}(z,w)=t_{ij}(z-w)^{-c_{ij}}=
 \begin{cases}
 Q_{ij}(z,w)&i\ne j,\\
 (z-w)^{-2}&i=j.
 \end{cases}
\end{equation}

\begin{definition}[The coideal 2-category]\label{def:coideal}
The graded additive $\C$-linear strict $2$-category
$\Ui{}^{,\mathrm{gr}}$ has objects $\nu\in X^\imath$
with zero $\ba D$-coordinate if $e<\infty$. Its generating
$1$-morphisms are
\[
 B_i1_\nu=1_{\nu-\ba\al_i}B_i\colon
 \nu\longrightarrow\nu-\ba\al_i\qquad(i\in I).
\]
Its generating $2$-morphisms are given in Table~\ref{tab:gen},
subject to \eqref{eq:lead}--\eqref{eq:braid}. Write $\Ui$ for the
underlying ungraded $2$-category.
\end{definition}





\begin{table}[ht]\centering\small
\setlength{\tabcolsep}{3.6pt}\footnotesize
\begin{tabular}{@{}lccccc@{}}\toprule
Diagram&$\I[c=r,bl=i,ydr]$&$\CA[c=r,bl=\tau i,br=i]$&$\CU[c=r,tl=\tau i,tr=i]$&$\FB[n]{\tau i}$&$\X[x=r,bl=i,br=j,tl=j,tr=i]$\\[8pt]
2-morphism&$y_i:B_i1_\nu\Rightarrow B_i1_\nu$&$\ev_i:B_{\tau i}B_i1_\nu\Rightarrow1_\nu$&$\coev_i:1_\nu\Rightarrow B_{\tau i}B_i1_\nu$&$b_{i,n}(\nu):1_\nu\Rightarrow1_\nu$&$\psi_{ij}:B_iB_j1_\nu\Rightarrow B_jB_i1_\nu$\\
Degree&$2$&$1+d_i$&$1+d_i$&$2n$, $0\le n\le d_i$&$-c_{ij}$\\\bottomrule
\end{tabular}
\caption{Generating $2$-morphisms and their degrees at right weight $\nu$.}
\label{tab:gen}
\end{table}

At a cup or cap the colour changes from $i$ to $\tau i$.
The rightmost weight determines all region labels.
In \eqref{eq:square}, $x,y$ denote the dots from left to right.
We use the resolvents
\begin{flow}
\Ipm{-}\eq(u-y)\iv\eq\sum_{n\ge0}y^nu^{-n-1}\nx
\Ipm{+}\eq(u+y)\iv\eq\sum_{n\ge0}(-y)^nu^{-n-1}.
\end{flow}
The actual circle $C_i$, the formal part $F_i$ and the complete
bubble $B_i$ are given by
\begin{equation}\label{eq:FB}
\begin{aligned}
 C_i(\nu;u)&=\OOpm[c=r,l=\tau i,rr=i,rg=\nu]{-}
 =\sum_{r\ge0}\ev_i(1\otimes y_i^r)\coev_i\,u^{-r-1},\\
 F_i(\nu;u)&=\FB{\tau i}=

 \begin{cases}
 \displaystyle\sum_{n=0}^{d_i}b_{i,n}(\nu)u^{d_i-n}&i\ne\tau i,\\[4pt]
 -\dfrac{1}{2u}1_\nu&i=\tau i,
 \end{cases}\\
 B_i(\nu;u)&=C_i(\nu;u)+F_i(\nu;u).
\end{aligned}
\end{equation}
An empty sum is zero. We impose the following relations
coefficientwise at $u=\infty$.
\begin{flow}
\cf{B_i(\nu;u)}{u^{\ge d_i}}\eq a_i(\nu)u^{d_i}1_\nu\inum{eq:lead}\nx
B_i(\nu;u)B_{\tau i}(\nu;-u)\eq-R_{i,\tau i}(u,-u)1_\nu\inum{eq:prod}\nx
B_i(\nu-\ba\al_j;u)\;\I[c=r,bl=j,ydr={R_{ij}(u,y)}]\eq\I[c=r,bl=j,ydl={R_{\tau i,j}(-u,y)}]\;B_i(\nu;u).\inum{eq:slideB}
\end{flow}

\begin{flow}
\SN[c=r,bl=i]{l}\eq\I[c=r,bl=i]\eq\SN[c=r,bl=i]{r}\inum{eq:snake}\nx
\CU[c=r,ydl,tl=i]\eq-\,\CU[c=r,ydr,tl=i]\nxs\CA[c=r,ydl,bl=i]\eq-\,\CA[c=r,ydr,bl=i]\inum{eq:dotbend}\nx
\KU[c=r,tl=i,tr=j]{r}\eq\KU[c=r,tl=i,tr=j]{l}\nxs\KA[c=r,bl=j,br=i]{l}\eq\KA[c=r,bl=j,br=i]{r}\inum{eq:rot}\nx
\X[x=r,ydbl,bl=i,br=j]\mi\X[x=r,ydtr,bl=i,br=j]\eq\delta_{i,j}\II[c=r,bl=i,br=j]\mi\delta_{i,\tau j}\CC[c=r,nj,bl=i,tl=j]\eq\X[x=r,ydtl,bl=i,br=j]\mi\X[x=r,ydbr,bl=i,br=j]\inum{eq:dotslide}\nx
\CB[bl=i]\eq\Cf{\,\Ipm[bl=i]{+}\;\FB{i}\,}{u\iv}\inum{eq:curl}\nx
{\XX[x=rr,bl=i,br=j]=\II[c=r,y,mid={Q^\imath_{ij}(x,y)},bl=i,br=j]+\delta_{i,\tau j}\Cf{\CCpm[bl=i,tl=i]{-}{l}\,\FB{j}\,}{u\iv}\inum{eq:square}}
\end{flow}
\begin{flown}{eq:braid}
\BR[bl=i,br=j,tl=k]{l}\mi\BR[bl=i,br=j,tl=k]{r}\eq\delta_{i,k}\III[c=r,y,mid={\Delta^\imath_{ij}},bl=i,br=j,tl=k]
\pl\delta_{i,\tau j}\delta_{j,\tau k}\Cf{\CCpm[bl=i,tl=i]{-}{l}\,\FB{j}\,\Ipm[bl=k]{-}\mi\Ipm[bl=i]{+}\,\FB{i}\,\CCpm[bl=j,tl=j]{+}{r}\,}{u\iv}
\mi\delta_{i,\tau j}\,\TC{i}{j}{k}{\scriptstyle\Delta^\imath_{jk}}
\mi\delta_{j,\tau k}\,\TD{i}{j}{k}{\scriptstyle\Delta^\imath_{ji}}.
\end{flown}
All relations are homogeneous for $\deg u=2$, since
\[
 d_i(\nu-\ba\al_j)=d_i(\nu)+c_{ij}-c_{\tau i,j},\qquad
 d_i+d_{\tau i}=-c_{i,\tau i},\qquad \deg B_i(\nu;u)=2d_i .
\]

\head{Bubble normalization.}
Put $\widehat B_i(\nu;u)=a_i(\nu)\iv B_i(\nu;u)$ and
$\widehat R_{ij}=t_{ij}\iv R_{ij}$. Using the lift
$\widehat\nu-\al_j$ in \eqref{eq:ga} gives
\begin{equation}\label{eq:gammashift}
 \frac{a_i(\nu-\ba\al_j)}{a_i(\nu)}
 =\frac{\gamma_i(\nu-\ba\al_j)}{\gamma_i(\nu)}
 =(-1)^{c_{\tau i,j}}\frac{t_{\tau i,j}}{t_{ij}}
 =\frac{t_{i,\tau j}}{t_{ij}} .
\end{equation}
In this normalization \eqref{eq:prod} and \eqref{eq:slideB} read
\[
\begin{aligned}
 \widehat B_{\tau i}(\nu;u)\widehat B_i(\nu;-u)
 &=-\frac{R_{\tau i,i}(u,-u)}{a_{\tau i}(\nu)a_i(\nu)}1_\nu
 =(-1)^{d_i}u^{-c_{i,\tau i}}1_\nu,\\
 \widehat B_i(\nu-\ba\al_j;u)\;\I[c=r,bl=j,ydr={\widehat R_{ij}(u,y)}]
 &=(-1)^{c_{\tau i,j}}\I[c=r,bl=j,ydl={\widehat R_{\tau i,j}(-u,y)}]\;
      \widehat B_i(\nu;u).
\end{aligned}
\]
These are the relations in \cite[(3.31)--(3.32)]{BWW}. The first line
uses \eqref{eq:eps} and \eqref{eq:ga}, with $-(2u)^{-2}/(\tfrac14)=-u^{-2}$
at a fixed vertex. Hence by \eqref{eq:lead},
\[
 z_i(u):=u^{-d_i}\widehat B_i(\nu;u)=1_\nu+\sum_{r\ge1}z_i^{(r)}u^{-r},\qquad
 z_i(u)z_{\tau i}(-u)=1_\nu .
\]

\head{The matching basis.}
For $\bi=(i_1,\ldots,i_m)$ put $B_{\bi}=B_{i_m}\cdots B_{i_1}$.
For parallel $B_{\bj}1_\nu,B_{\bi}1_\nu$ choose one reduced drawing
$D$ of each compatible matching. Mark each of its $l$ arcs away
from crossings and critical points. Write $D(v_1^{n_1}\cdots v_l^{n_l})$
for $D$ with $n_s$ dots at the $s$th mark. Before completion,
\[
\begin{aligned}
 R_\nu&=\End_{\Ui}(1_\nu)
 =\C\bigl[z_i^{(r)}\ (i\in J),\ z_\rho^{(2r-1)}\ (\rho\in S)\mid r\ge1\bigr],\\
 \Hom_{\Ui}(B_{\bj}1_\nu,B_{\bi}1_\nu)
 &=\bigoplus_{D,\ n_1,\ldots,n_l\ge0}
 D(v_1^{n_1}\cdots v_l^{n_l})\,R_\nu .
\end{aligned}
\]
Here $R_\nu$ is a polynomial algebra acting in the rightmost region.
The sum is empty if the two word lengths have different parities.
The remaining bubble coefficients follow from
\[
 z_{\tau i}(u)=z_i(-u)\iv\quad(i\in J),\qquad
 2z_\rho^{(2r)}=\sum_{s=1}^{2r-1}(-1)^{s+1}z_\rho^{(s)}z_\rho^{(2r-s)}
 \quad(\rho\in S,\ r\ge1).
\]

For $e<\infty$ these formulas follow from
\cite[Definition~5.8, Lemma~5.9 and Theorem~5.10]{BWW} since
the pairing is perfect and the parameters are geometric.
For $e=\infty$ take a finite $\tau$-stable set $T$ of colours and
a finite $\tau$-stable set $U$ containing $T$, its neighbours and
the supports of the chosen weight lifts. Use
\[
 X_U=\bigoplus_{i\in U}\Z\Lambda_i,\qquad
 Y_U=\Hom_\Z(X_U,\Z),\qquad
 \al_j=\sum_{i\in U}c_{ij}\Lambda_i\quad(j\in T).
\]
Only $T$ indexes the simple roots and coroots. The coordinate projection
splits $X_U\hookrightarrow X$ equivariantly, hence also after quotienting
by $1+\tau$. For $j\in T$ we have $\al_j\in X_U$.
The restricted characters $\fc_j|_{X_U}$ therefore give the same
parameters, and all weight shifts and relations are unchanged.
Every diagram lies in such a finite realization, so the finite-rank
theorem gives its matching expansion.
Conversely, a dependence among the dotted matchings with bubble
monomials would be a finite sum of instances of the defining
relations. Enlarging $T,U$ to contain all colours and weight supports
in that sum would give the same dependence in finite rank,
contrary to \cite[Theorem~5.10]{BWW}.

\subsection{Oriented notation}\label{sec:oriented}
For $i\in J$ put $\sE_i=B_i$, $\sF_i=B_{\tau i}$ and $h_i=-\nu_i$.
Then $d_i=h_i+\ka_i$. Since $Q_{i,\tau i}(u,-u)=(2u)^{\delta_i}$,
\eqref{eq:prod} gives
\begin{equation}\label{eq:Hi}
 \cH_i(u)=a_i(\nu)\iv B_i(\nu;u)=u^{h_i+\ka_i}z_i(u),\qquad
 \cH_i^{\op}(u)=-a_i(\nu)B_{\tau i}(\nu;-u)
 =\frac{(2u)^{\delta_i}}{\cH_i(u)} .
\end{equation}
For $\rho\in S$ write $F_\rho 1_\nu=B_\rho 1_\nu$ and
$\si_\rho=(-1)^{p_\rho(\nu)}$. Then $d_\rho=-1$,
$a_\rho(\nu)=-\si_\rho/2$ and \eqref{eq:FB} gives
\[
 z_\rho(u)=-2u\si_\rho B_\rho(\nu;u),\qquad
 C_\rho(\nu;u)=\frac{1_\nu-\si_\rho z_\rho(u)}{2u}.
\]

For $i,j\in J$ we have $t_{i,\tau j}=1$, so \eqref{eq:gammashift}
gives $a_i(\nu\pm\ba\al_j)=t_{ij}a_i(\nu)$. In particular
$a_i(\nu\pm\ba\al_i)=a_i(\nu)$. We rescale the left
adjunction and keep the right one.
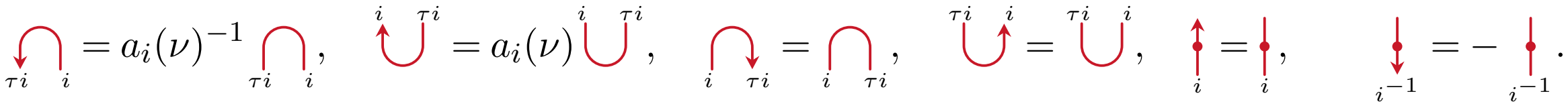
\begin{flown}{eq:arrows}
\CA[c=r,a=l,bl=\tau i,br=i]\eq a_i(\nu)\iv\CA[c=r,bl=\tau i,br=i]\nxs
\CU[c=r,a=l,tl=i,tr=\tau i]\eq a_i(\nu)\CU[c=r,tl=i,tr=\tau i]\nxs
\CA[c=r,a=r,bl=i,br=\tau i]\eq\CA[c=r,bl=i,br=\tau i]\nxs
\CU[c=r,a=r,tl=\tau i,tr=i]\eq\CU[c=r,tl=\tau i,tr=i]\nxs
\I[c=r,a=u,bl=i,ydr]\eq\I[c=r,bl=i,ydr]\nx\I[c=r,a=d,bl={i^{-1}},ydr]\eq-\,\I[c=r,bl={i^{-1}},ydr].
\end{flown}
The minus sign on the downward dot cancels the sign in
\eqref{eq:dotbend}. Use $\psi_{ij}$ for the upward crossing,
its partial mates for the mixed crossings and $t_{ij}\iv$ times
its full right mate for the downward crossing. By \eqref{eq:rot},
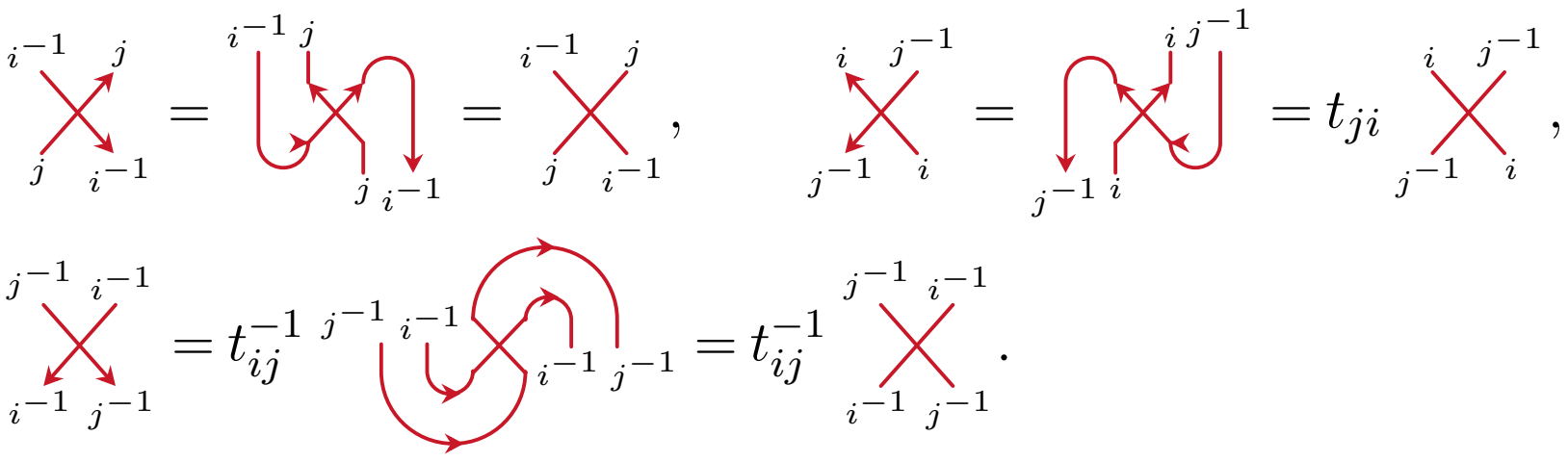
\begin{flown}{eq:arrcross}
\X[x=r,a=ud,E={j,i^{-1};i^{-1},j}]\eq\RR[x=r,c=r,a=rr,aa=uu,E={j,i^{-1};i^{-1},j}]\eq\X[x=r,E={j,i^{-1};i^{-1},j}]\nx
\X[x=r,a=du,E={j^{-1},i;i,j^{-1}}]\eq\RL[x=r,c=r,a=ll,aa=uu,E={j^{-1},i;i,j^{-1}}]\eq t_{ji}\,\X[x=r,E={j^{-1},i;i,j^{-1}}]\nx
\X[x=r,a=dd,E={i^{-1},j^{-1};j^{-1},i^{-1}}]\eq t_{ij}\iv\;\MR[x=r,c=r,a=rr,E={i^{-1},j^{-1};j^{-1},i^{-1}}]\eq t_{ij}\iv\;\X[x=r,E={i^{-1},j^{-1};j^{-1},i^{-1}}].
\end{flown}
In the second identity the cup and cap contribute
\[
 \frac{a_j(\nu)}{a_j(\nu+\ba\al_j-\ba\al_i)}
 =\frac{a_j(\nu)}{a_j(\nu-\ba\al_i)}=t_{ji}.
\]

\section{The affine Kauffman category and spectral coordinates}\label{sec:kauffman}
\subsection{The affine Kauffman presentation}
We keep the notation of Section~\ref{sec:coideal} and reverse
the tensor factors in \cite[Definition~1.3]{GRS1} as in
\cite[Definition~3.1 and Remark~3.2]{SW}. Number the strands
from left to right and write $1_n$ for the identity of $n$.

\begin{definition}\label{def:AK}
The affine Kauffman category $\AK$ is the strict
$\C[t,t\iv]$-linear monoidal category with objects $n\ge0$,
tensor product given by addition and generating morphisms
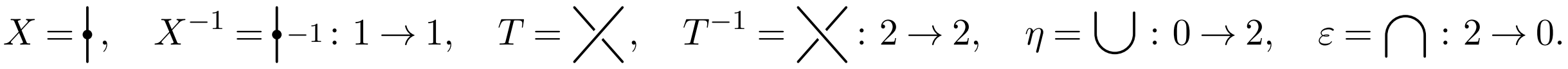
\begin{flow}
{X=\I[dr],\quad X\iv=\I[dr={-1}]\colon1\to1}\nxs
{T=\X,\quad T\iv=\X[x=n]\colon2\to2}\nxs
{\eta=\CU\colon0\to2}\nxs{\varepsilon=\CA\colon2\to0}.
\end{flow}
Put $E=\eta\varepsilon$, $X_1=X\otimes1_1$, $X_2=1_1\otimes X$,
$T_1=T\otimes1_1$ and $T_2=1_1\otimes T$. The defining relations are
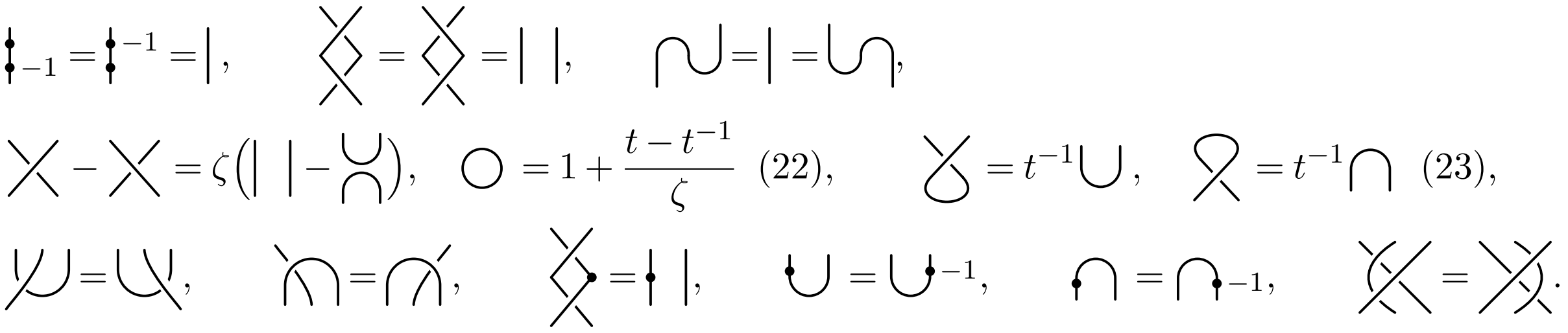
\begin{flow}
\IT{}{-1}\eq\IT{-1}{}\eq\I\nx\XX[x=np]\eq\XX[x=pn]\eq\II\nx\SN{r}\eq\I\eq\SN{l}\nx
{\X\mi\X[x=n]\eq\ze\Bigl(\II-\CC[nj]\Bigr)\nxs\OO=1+\frac{t-t\iv}\ze\inum{eq:skein}}\nx
{\XU\eq t\iv\CU\nxs\XA=t\iv\CA\inum{eq:untwist}}\nx
{\KU{l}=\KU{r}}\nx{\KA{l}=\KA{r}}\nx{\XX[x=pp,dr]=\II[dl]}\nx{\CU[dl]=\CU[dr={-1}]}\nx{\CA[dl]=\CA[dr={-1}]}\nx{\BR[x=p]{l}=\BR[x=p]{r}}.
\end{flow}
\end{definition}

Write $\AK'$ for the presentation without the braid relation.
Evaluate Laurent polynomial labels at the dots. Substituting
$T\iv=T-\ze(1_2-E)$ in $X_2T=T\iv X_1$ and $TX_2=X_1T\iv$ gives
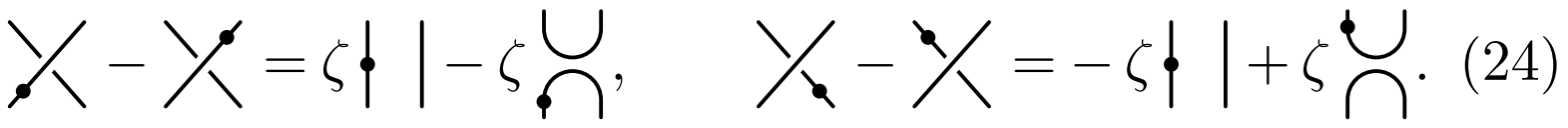
\begin{flow}
\X[dbl]\mi\X[dtr]\eq\ze\,\II[dl]\mi\ze\,\CC[nj,dbl]\nx\X[dbr]\mi\X[dtl]\eq-\,\ze\,\II[dl]\pl\ze\,\CC[nj,dtl].\inum{eq:slide1}
\end{flow}
In particular, for $j\ge1$ the first slide gives
\[
 TX_1^j-X_2^jT=\ze\sum_{a=0}^{j-1}X_2^a(1_2-E)X_1^{j-a}.
\]
Set $\omega_a=\varepsilon X_2^a\eta$ for $a\in\Z$.
Closing with $\varepsilon$ and $\eta$ gives, by
\eqref{eq:skein}--\eqref{eq:untwist}, the recursion \cite[Lemma~1.6]{GRS1}
\[
 t\omega_{-j}-t\iv\omega_j
   =\ze\sum_{a=1}^{j-1}(\omega_{2a-j}-\omega_a\omega_{a-j}).
\]
By \cite[Theorem~1.9]{GRS1} the positive circles are algebraically
independent over $\C[t^{\pm1}]$ and
\[
 Z_{\mathrm K}=\End_{\AK}(0)=\C[t^{\pm1},\omega_1,\omega_2,\ldots].
\]
Let $Z_{\mathrm K}$ act by $c\cdot D=D\otimes c$. For $n\ge1$,
$\End_{\AK}(n)$ is the affine BMW algebra over $Z_{\mathrm K}$
with universal parameters $\omega_a$ \cite[Theorem~5.3]{GRS1}.

\subsection{Actions and nilpotence}\label{sec:actions}
An action of $\AK$ on $\cM$ is a $\C$-linear monoidal functor
$\AK\to\End(\cM)$. Its generating functor $G$ is self-adjoint
with unit $\eta$ and counit $\varepsilon$. The natural automorphism
$t\in\End(\Id_{\cM})^\times$ satisfies $t_{GV}=G(t_V)$.

A $2$-representation of $\Ui$ assigns to each weight $\nu$ a
$\C$-linear category $\cM_\nu$, to each $B_i1_\nu$ a linear functor
$B_i\colon\cM_\nu\to\cM_{\nu-\ba\al_i}$ and to the generators of
Table~\ref{tab:gen} natural transformations satisfying the defining
relations. We use strict actions and forget the grading unless
specified. Morphisms of actions are linear functors with coherent
isomorphisms intertwining the generating functors and natural
transformations. They preserve the weight and branch labels when given.
For an $\AK$-intertwiner $J\colon\cM\to\cM'$ we also require
$J(t_V)=t'_{J(V)}$ for every $V\in\cM$.

A \emph{locally Schurian} category is equivalent to the category
of locally finite-dimensional modules over a locally unital algebra
$H$ with pairwise orthogonal idempotents $e_a$, where
\[
 H=\bigoplus_{a,b}e_aHe_b,\qquad V=\bigoplus_a e_aV,\qquad
 \dim_\C e_aHe_b,\ \dim_\C e_aV<\infty .
\]
Every $V$ is the filtered union of its finitely generated submodules.
For $U$ finitely generated, a surjection
$\bigoplus_{j=1}^m He_{a_j}\twoheadrightarrow U$ gives
$\Hom_H(U,V)\hookrightarrow\bigoplus_{j=1}^m e_{a_j}V$.

A \emph{locally finite Abelian} category is a $\C$-linear Abelian
category with finite-dimensional morphism spaces and finite-length
objects. Every object is finitely generated.
For a family of weight categories of the same kind put
\[
 \cM=
 \begin{cases}
 \prod_\nu\cM_\nu &\text{in the locally Schurian case},\\
 \bigoplus_\nu\cM_\nu &\text{in the locally finite Abelian case}.
 \end{cases}
\]
The product corresponds to the locally unital algebra
$\bigoplus_\nu H_\nu$. In either case finitely generated objects
have finite weight support and finitely generated components.

\begin{definition}\label{def:nilp}
Put $\supp_I(V)=\{r\in I:B_rV\ne0\}$ for $V\in\cM_\nu$.
A $2$-representation is \emph{generalized nilpotent} if for each
weight $\nu$ and each finitely generated $V\in\cM_\nu$,
\[
 |\supp_I(V)|<\infty,\qquad
 (y_r)_V^{\,N(r,V)}=0\quad\text{on }B_rV\quad(r\in I)
\]
for some positive integers $N(r,V)$. It is \emph{nilpotent} if,
in addition, $|\supp_I(V)|<\infty$ for all $V\in\cM_\nu$
at every weight.
\end{definition}
The two notions agree for finite $I$ or locally finite Abelian
weight categories. Compare \cite[Definition~3.6]{GRS3} and
\cite[Definition~2.5]{GRSW}.

A $2$-subrepresentation consists of full replete additive
subcategories $\cN_\nu\subseteq\cM_\nu$ stable under the $B_r$.
In the relative construction we take $\cN=\bigoplus_\nu\cN_\nu$
with all objects finitely generated in the ambient categories,
of finite colour support and with nilpotent dots.

\begin{lemma}[Finite evaluation and extension]\label{lem:finite}
Biadjoint functors between locally Schurian categories are exact
and preserve finite generation and filtered unions.
In a generalized nilpotent action the finitely generated objects
form a nilpotent $2$-subrepresentation, and
$G=\bigoplus_{r\in I}B_r$ is a self-adjoint endofunctor of $\cM$.
On $\cN$ the sum is finite on each object.
Natural transformations between composites of $G$ and the $B_r$
on the full subcategory of finitely generated objects extend
uniquely to $\cM$, preserving their relations.
\end{lemma}
\begin{proof}
Let $F\dashv F^*\dashv F$. Both functors are exact and preserve
existing colimits. For $P_a=He_a$,
\[
 \Hom(FP_a,-)\cong\Hom(P_a,F^*(-))\cong e_aF^*(-)
\]
preserves filtered unions. Hence $1_{FP_a}$ factors through a
finitely generated subobject of $FP_a$. Finite sums and quotients
give the assertion for all finitely generated objects.

Apply this to $B_r$ and $B_{r\iv}$ by \eqref{eq:snake}.
At a target idempotent $e_a$ we have
\[
 e_a\Bigl(\bigoplus_r B_r V\Bigr)
 \cong\bigoplus_r\Hom(B_{r\iv}P_a,V).
\]
Only the terms with $r\iv\in\supp_I(P_a)$ contribute. Each is
finite-dimensional and preserves filtered unions in $V$.
Thus $G$ is defined on $\cM$ and preserves filtered unions.
On finitely generated objects it is a finite sum with finitely
generated values. For composites $F_1,F_2$ as in the statement,
the extension of $\theta\colon F_1\Rightarrow F_2$ is
\[
 \theta_V=\varinjlim_{U\subseteq V,\ U\ {\rm f.g.}}\theta_U .
\]
Images of finitely generated subobjects are finitely generated,
giving naturality. Uniqueness and the relations follow by restriction
to the $U$. In particular the sums of the cups and caps satisfy
the two snake identities by \eqref{eq:snake}.
\end{proof}

\subsection{Spectral and bubble coefficients}\label{sec:spectral}
Let $\AK$ act on a locally Schurian or locally finite Abelian
category $\cM$. We allow all periods of Section~\ref{sec:coideal}.

\begin{lemma}[Spectral summands]\label{lem:spectral}
If $V$ is finitely generated, so is $GV$ and
$\dim_\C\End(GV)<\infty$. Write the monic minimal polynomial of
$X_V$ as
\[
 m_V(u)=\prod_{\rho\in S_V}(u-\rho)^{\eps_\rho(V)},\qquad
 S_V\subset\C^\times,
\]
with $m_V=1$ if $GV=0$ and $\eps_\rho(V)=0$ off $S_V$.
The generalized eigensummands are functorial and satisfy
\[
 G=\bigoplus_{\rho\in\C^\times}G[\rho],\qquad
 G[\rho]\dashv G[\rho\iv]\dashv G[\rho].
\]
The sum is finite on finitely generated objects and locally finite
at each $e_a$ in the module case.
\end{lemma}
\begin{proof}
For $V$ finitely generated the first assertion follows from
Lemma~\ref{lem:finite} and self-adjointness in the module case,
and from the definition otherwise. Invertibility gives $m_V(0)\ne0$.
Set
\[
 G[\rho]V=\im e_{\rho,V}(X_V),\qquad
 e_{\rho,V}(u)\equiv\delta_{\rho,\sigma}
 \pmod{(u-\sigma)^{\eps_\sigma(V)}}\quad(\sigma\in S_V).
\]
For $g\colon V\to W$ the Chinese remainder projectors for $m_Vm_W$
intertwine $G(g)$ by naturality of $X$.

Put $\check m_V(u)=m_V(0)\iv u^{\deg m_V}m_V(u\iv)$.
For any polynomial $P$ the dot relations give
\[
 P(X_{GV})\eta_V=G(P(X_V\iv))\eta_V,\qquad
 \varepsilon_VP(X_{GV})=\varepsilon_VG(P(X_V\iv)).
\]
Take $P$ to be the $\rho$-projector for $m_{GV}\check m_V$.
It selects $\rho$ on the first leg and $\rho\iv$ on the second.
Restricting the snakes gives the biadjunctions.
Extend by filtered unions. Each $e_aGV$ is finite-dimensional,
so the decomposition is locally finite.
\end{proof}

\head{The circle series.}
A label $\rho$ on a strand denotes the projector to $G[\rho]$.
For a finitely generated $W$ the image of $Z_{\mathrm K}$ in
$\End(W)$ is a finite-dimensional commutative algebra.
Its local factors cut out the \emph{central primary summands} $V$ of $W$.
Write $R_V$ for the corresponding local algebra. It has residue
field $\C$ and nilpotent maximal ideal $\fm_V$. On $GV$ the
coefficients act through $G$ and commute with $X_V$.

Set $p_\pm(u)=u^2\pm\ze u-1$, so $p_-(u)=(u-q)(u+q\iv)$.
For $V$ nonzero and finitely generated put
\[
 \Omega_V(u)=\sum_{j\ge0}(\omega_j)_V u^{-j}
 =\OO[dr={\tl{\frac{u}{u-x}}}]\Big|_V .
\]
Following \cite[(3.12)]{SW}, define
\begin{equation}\label{eq:OV}
 \cO_V(u)=\frac{\ze(u^2-1)}{p_-(u)}
 \left(\Omega_V(u)+\frac{t_V\iv}{\ze}-\frac{u^2}{u^2-1}\right),
 \qquad n_V(u)=t_V\iv p_-(u)\cO_V(u)m_V(u).
\end{equation}
Since $m_V(x)=0$ on the strand, $m_V(u)\Omega_V(u)$ is the circle
with polynomial label $u(m_V(u)-m_V(x))/(u-x)$.
Using $\Omega_V(0)=0$ and \eqref{eq:skein} we obtain
\[
 \cO_V(\infty)=t_V,\qquad \cO_V(0)=t_V\iv,\qquad
 n_V(0)=-t_V^{-2}m_V(0).
\]
In particular $n_V$ is monic of degree $\deg m_V+2$.

\head{Transport.}
The bubble slide of \cite[Proposition~3.9, (3.15)]{SW} is
\begin{equation}\label{eq:transport}
 \cO_{G[\rho]V}(u)=\cR(u,X_V)\,G[\rho](\cO_V(u)),\qquad
 \cR(u,x)=\frac{(u-x)^2(u-Q/x)(u-Q\iv/x)}
                   {(u-x\iv)^2(u-Qx)(u-Q\iv x)} .
\end{equation}
Here $X_V$ acts on the nonzero summand $G[\rho]V$.
In $\AK$ put $\Omega=\sum_{j\ge0}\omega_ju^{-j}$ and close
the first strand by
\[
 \operatorname{cl}(D)=(\varepsilon\otimes1_1)(1_1\otimes D)
                      (\eta\otimes1_1).
\]
Write
\[
 a=\frac u{u-X_1},\quad b=\frac u{u-X_2},\quad
 \bar b=\frac u{u-X_2\iv},\quad
 L=\Omega\otimes1_1,\quad R=1_1\otimes\Omega.
\]
Use $b,\bar b$ also on the open strand. The cup and cap relations give
\[
 \operatorname{cl}(a)=L,\quad
 \operatorname{cl}(T b T\iv)=R,\quad
 \operatorname{cl}(T\iv)=t\iv,\quad
 \operatorname{cl}(E)=1_1,\quad \operatorname{cl}(E b E)=R.
\]
For the second identity use
$(\varepsilon\otimes1_1)T_2=(1_1\otimes\varepsilon)T_1\iv$
and $T_2\iv(\eta\otimes1_1)=T_1(1_1\otimes\eta)$.
By \eqref{eq:slide1} and \eqref{eq:skein},
\[
\begin{aligned}
 Tb-aT&=u\iv a(TX_2-X_1T)b=-\ze(a-1)(1-E)b,\\
 bT\iv-T\iv a&=u\iv b(X_2T\iv-T\iv X_1)a=-\ze(b-1)(1-E)a .
\end{aligned}
\]
Sliding dots over the cup and cap gives $aE=\bar b E$, $Ea=E\bar b$
and $\operatorname{cl}(aT\iv)=\operatorname{cl}(T\iv a)$.
Close the second slide without and with $E$ on the left to get
\[
\begin{aligned}
 \operatorname{cl}((a-1)T\iv)
    &=(b-1)\bigl(t\iv+\ze(L-\bar b)\bigr),\\
 \operatorname{cl}(E bT\iv)
    &=\bar b\bigl(t-\ze(b-1)+\ze(R-\omega_0)\bigr)
     =\bar b\bigl(t\iv+\ze(R-b)\bigr).
\end{aligned}
\]
Multiply the first slide by $T\iv$ on the right and close to obtain
\[
 R-L=-\ze b\operatorname{cl}((a-1)T\iv)
        +\ze(\bar b-1)\operatorname{cl}(E bT\iv).
\]
Since $b\bar b=d(b+\bar b-1)$ for $d=u^2/(u^2-1)$, this becomes
\[
 \bigl(1-\ze^2 b(b-1)\bigr)(L+t\iv/\ze-d)
 =\bigl(1-\ze^2\bar b(\bar b-1)\bigr)(R+t\iv/\ze-d).
\]
Now $(u-x)^2-\ze^2 ux=(u-Qx)(u-Q\iv x)$ and \eqref{eq:OV}
give \eqref{eq:transport}.

In BMW notation $X^{[k]}$ is the dot on the $k$th strand from
the right. Put $d_{a,n}=\omega_a\otimes1_n$ and
$E^{[k]}=E\otimes1_{k-1}$. On $k+1$ strands,
\[
 E^{[k]}(X^{[k]})^aE^{[k]}=E\otimes d_{a,k-1}.
\]
The map $D\mapsto E\otimes D$ takes distinct basis diagrams to
distinct basis diagrams \cite[Theorems~1.9 and~1.15]{GRS1}. Thus in a $\mathbf u$-admissible
cyclotomic quotient $d_{a,k-1}$ is $\omega_k^{(a)}$ of
\cite[Lemma~2.5, (2.6)]{RX} for $a\ge0$.
The same multiplier occurs in \cite[Theorem~3.4, (3.21)]{DRV}
with $i=1$, $z=t$, $Y_1=X^{[1]}$, and in \cite[Lemma~7.4]{BB}.

If $V$ is central primary and $G[\rho]V\ne0$, the coefficients
on the right of \eqref{eq:transport} lie in the image of
\[
 R_V[w]/(w^{\eps_\rho(V)})\longrightarrow\End(G[\rho]V),
 \qquad c\longmapsto G[\rho](c),\quad w\longmapsto X_V-\rho .
\]
The image is local with residue field $\C$ and contains the image of
$Z_{\mathrm K}$ by \eqref{eq:OV}. Thus $G[\rho]V$ is central primary,
with character obtained by reducing \eqref{eq:transport} modulo
$\fm_V$ and setting $x=\rho$.

\head{Reciprocity.}
The identity of \cite[Proposition~3.6 and Remark~3.7]{SW} reads
\begin{equation}\label{eq:recip}
 \cO_V(u)\cO_V(u\iv)=1.
\end{equation}
Indeed, write $\Delta_j=(\omega_j)_V$. Inverting $u$ in the
rational function before expanding gives
\[
 \frac{u\iv}{u\iv-x}=1-\frac{u}{u-x\iv},\qquad
 \Omega_V(u\iv)=\Delta_0-\sum_{j\ge0}\Delta_{-j}u^{-j}.
\]
Substituting in \eqref{eq:OV} and collecting powers of $u\iv$ gives
\[
 \frac{p_-(u)p_+(u)}{\ze^2(u^2-1)^2}
       \bigl(\cO_V(u)\cO_V(u\iv)-1\bigr)
 =\sum_{j\ge1}\left(
 \frac{t_V\iv\Delta_j-t_V\Delta_{-j}}{\ze}
 +\sum_{a=1}^{j-1}(\Delta_{2a-j}-\Delta_a\Delta_{a-j})
 \right)u^{-j}=0
\]
by the recursion after \eqref{eq:slide1}.
Compare \cite[(2.30)]{RX} and \cite[Lemma~2.8]{GH}.

\head{Local coordinates.}
Set $h(z)=(2+z)/(2-z)$ and $\chi=\chi_1$. Then
\begin{equation}\label{eq:chi}
 z=\chi_\rho(X)=\frac{2(X-\rho)}{X+\rho},\qquad
 X=\rho h(z),\qquad
 \chi_{\rho\iv}(X\iv)=-z,\qquad \chi'_\rho(u)=\frac{4\rho}{(u+\rho)^2}.
\end{equation}
On $G[\rho]V$ with $V$ finitely generated,
$X+\rho$ is invertible, $z$ is nilpotent and its mate is
$-\chi_{\rho\iv}(X)$.

Solving \eqref{eq:OV} for the resolvent gives
\begin{equation}\label{eq:DV}
 D_V(u)=\OO[dr={\tl{\frac1{u-x}}}]\Big|_V
 =L_V^+(u)+\frac u{u^2-1}-\frac{t_V\iv}{\ze u},\qquad
 L_V^+(u)=\frac{p_-(u)\cO_V(u)}{\ze u(u^2-1)}
 =\frac{t_V n_V(u)}{\ze u(u^2-1)m_V(u)} .
\end{equation}
Write $D_V=\sum_\rho D_{V,\rho}$ by projecting the right leg to $\rho$.

\begin{lemma}[Local evaluation and closure]\label{lem:closure}
Let $V$ be a central primary summand of a finitely generated object,
$\rho\in\C^\times$ and $f(u)\in R_V[[u-\rho]]$. Then
\begin{equation}\label{eq:close}
 \OO[rr=\rho,dr=f(x)]\Big|_V
 =\cf{f(u)D_V(u)}{(u-\rho)\iv}
 =\cf{f(u)L_V^+(u)}{(u-\rho)\iv}
     +\tfrac12\bone_{\rho^2=1} f(\rho).
\end{equation}
\end{lemma}
\begin{proof}
Write $x=\rho+n$ with $n^k=0$ on the projected strand.
For $f(\rho+w)=\sum_{j\ge0}f_jw^j$,
\[
 f(x)=\sum_{j=0}^{k-1}f_j n^j,\qquad
 \frac1{u-x}=\sum_{j=0}^{k-1}\frac{n^j}{(u-\rho)^{j+1}} .
\]
All other summands of $D_V$ are regular at $\rho$. This gives
the first equality. The second follows from \eqref{eq:DV} and
$u/(u^2-1)=\tfrac12((u-1)\iv+(u+1)\iv)$.
\end{proof}

\head{Endpoint poles.}
Put $v=u-\rho$. For commuting nilpotent increments $a,b$ expand
$(v-a)\iv=\sum_{r\ge0}a^rv^{-r-1}$ and similarly for $b$.
For $H(v)=\sum_{m\le d}H_mv^m$ the same expansion at infinity gives
\begin{equation}\label{eq:coalesce}
 \Cf{\frac{H(v)}{(v-a)(v-b)}}{v\iv}
  =\sum_{m\ge1}H_m\sum_{r=0}^{m-1}a^rb^{m-1-r}
  =\partial H_{\ge0}(a,b),
 \qquad \partial f(a,b)=\frac{f(a)-f(b)}{a-b}.
\end{equation}
Form the divided difference before evaluation, so
$\partial f(a,a)=f'(a)$. For a local Laurent series the same
calculation applies modulo $(a^{A+1},b^{B+1})$ at every order.
Indeed, for $H\in v^{-m}R_V[[v]]$, $m\ge0$, the pole order
of the product is at most $m+A+B+2$. A regular multiplier is
therefore needed only modulo $v^{m+A+B+2}$, with one extra
Taylor order for a divided difference. Under a change of
coordinate include the Jacobian as in Lemma~\ref{lem:residue}.

For an independent output variable $z$ the two expansions are
\[
 \Cf{\frac1{v(z-v)}}{v\iv}=
 \begin{cases}
 z\iv &\text{in }\C((z))((v)),\\
 0 &\text{in }\C((v))((z)).
 \end{cases}
\]
The first omits the moving pole $v=z$ as in Step~5 of the proof of
Proposition~\ref{prop:before-evaluation}. The second includes it as
in the exchanged blocks of Lemma~\ref{lem:untwist}.
Only the combined regular expression is evaluated at the dots.

\head{Scalar characters.}
A simple object $L$ is finitely generated. Thus $\End(L)$ is
a finite-dimensional division algebra over $\C$, hence equals $\C$. Write $a=\deg m_L$ and $M=m_L(0)$.
In our conventions the character formula of
\cite[Proposition~5.4 and Theorem~5.6]{SW} is
\begin{equation}\label{eq:OL}
 \cO_L(u)=t_L\frac{(u-q^{s_L})(u+q^{b_L})}{p_-(u)}
                \frac{\check m_L(u)}{m_L(u)},\qquad
 \begin{array}{c|cccc}
 a\bmod2&0&0&1&1\\
 M/t_L&q&-q\iv&1&-1\\ \hline
 (s_L,b_L)&(1,1)&(-1,-1)&(1,-1)&(-1,1)
 \end{array}
\end{equation}
For $a>0$ these are the $\mathbf u$-admissible parameters of
\cite[Definition~2.20(2) and Lemma~2.28]{RX} for the roots of $m_L$,
with $\delta=\ze$ and $\varrho=t_L\iv$.

We prove \eqref{eq:OL}. Abbreviate $m=m_L$, $f=\check m_L$,
$n=n_L$, $t=t_L$. For $P\in\C[u]$ the adjunction gives
\[
 P(X_1)\eta_L=0\ \Longleftrightarrow\
 P(X_L\iv)=0\ \Longleftrightarrow\ f\mid P.
\]
For left closure $\ell$ with dot $w$ we have
$\ell((u-w\iv)\iv)=D_L(u)$. The power slide after \eqref{eq:slide1} gives
\[
 0=Tf(X_1)\eta_L=A(X_1)\eta_L,\qquad
 A(u)=t\iv f(u\iv)+\ze u\,\partial f(u,u\iv)
       -\ze\ell\bigl(w\,\partial f(w,u\iv)\bigr).
\]
Indeed, $X_2^j\eta_L=X_1^{-j}\eta_L$ and
$EX_1^j\eta_L=\ell(w^j)\eta_L$.
Since $f(w)$ vanishes on the cup and $w/(w-u\iv)=u/(u-w\iv)$,
\[
 \ell\bigl(w\,\partial f(w,u\iv)\bigr)=-u f(u\iv)D_L(u).
\]
Since $u^a A(u)$ is a polynomial, $f$ divides $P(u)=Mu^a A(u)$.
By $Mu^af(u\iv)=m(u)$ and \eqref{eq:DV},
\[
 \begin{aligned}
 P(u)&=m(u)\left(t\iv+\ze uD_L(u)-\frac{\ze u^2}{u^2-1}\right)
             +\frac{\ze M u^{a+2}f(u)}{u^2-1}\\
     &=\frac{t n(u)+\ze M u^{a+2}f(u)}{u^2-1}.
 \end{aligned}
\]
Thus $n=fg$ for a monic quadratic $g$. After cancelling $f$
we obtain $(u^2-1)P/f=t g+\ze M u^{a+2}$, whence
\[
 g(0)=-N^2,\qquad g(\pm1)=-\ze N(\pm1)^a,\qquad N=M/t.
\]
Here $g(0)=n(0)/f(0)=-t^{-2}M^2$. Comparing coefficients gives
\[
 \begin{array}{c|cc}
  &g(u)&\text{condition on }N\\ \hline
 a\ \text{even}&u^2-N^2&N^2-\ze N-1=0\\
 a\ \text{odd}&u^2-\ze Nu-1&N^2=1
 \end{array}
\]
Factoring $g$ gives \eqref{eq:OL}. This includes $GL=0$,
when $m=f=1$ and $t=q\iv$ or $-q$.

\begin{lemma}\label{lem:sign}
For $L$ simple and $f=\pm1$ we have
$\cO_L(f)=f(-1)^{\eps_f(L)}$. Both parities are constant on
the simple subquotients of a central primary summand.
\end{lemma}
\begin{proof}
Write $m_L(u)=(u-f)^kp(u)$ with $p(f)\ne0$. Since
$u\iv-f=-f(u-f)/u$,
\[
 \left.\frac{\check m_L(u)}{m_L(u)}\right|_{u=f}
 =\left.\frac{(-f)^ku^{a-k}p(u\iv)}{Mp(u)}\right|_{u=f}
 =\frac{(-1)^k f^a}{M}.
\]
Now $g(f)=-\ze(M/t_L)f^a$ and $p_-(f)=-\ze f$ give the result.
All simple subquotients have the same residue character of
$Z_{\mathrm K}$.
\end{proof}

\head{Primary factors.}
From now on assume $S_V\subseteq I$ for each finitely generated $V$,
where $I=I_0:=Q^\Z$ or $I=I_{1/2}:=qQ^\Z$.
At finite period we index the summands by distinct spectral values.
Let $V$ be a nonzero finitely generated central primary object.
Choose a simple quotient $L$, which exists by finite generation.
Then $m_L\mid m_V$ by exactness and $\ba\cO_V=\cO_L$ by naturality.
Reducing \eqref{eq:OV} modulo $\fm_V$ and using \eqref{eq:OL} gives
\begin{equation}\label{eq:nbar}
 \begin{aligned}
 \ba n_V(u)&=(u-q^{s_L})(u+q^{b_L})
               \check m_L(u)\frac{m_V(u)}{m_L(u)}\\
   &=(u-q^{s_L})(u+q^{b_L})
       \prod_{r\in I}(u-r)^{\eps_r(V)-\eps_r(L)+\eps_{r\iv}(L)} .
 \end{aligned}
\end{equation}
In particular,
\[
 \ord_{u=r}\ba n_V
 =\eps_r(V)-\eps_r(L)+\eps_{r\iv}(L)
    +\delta_{r,q^{s_L}}+\delta_{r,-q^{b_L}}\quad(r\in I),
 \qquad
 \ord_{u=f}\ba n_V=\eps_f(V)\quad(f\in S).
\]

Disjoint groups of residual roots give unique monic factors of $n_V$,
compatible with base change. Indeed, for $\ba n_V=AB$ with $A,B$ monic and coprime, the map
\[
 (P_1,P_2)\longmapsto P_1 B+A P_2,\qquad
 \deg P_1<\deg A,\quad \deg P_2<\deg B,
\]
is an isomorphism onto the polynomials of degree $<\deg(AB)$
by coprimality and dimension. Tensoring with
$\fm_V^j/\fm_V^{j+1}$ gives the unique correction at each step.
The lifting terminates by nilpotence.

For $\beta\in\{q^{s_L},-q^{b_L}\}\setminus I$ the lifted factor
is exactly $u-\beta$.
In fact, \eqref{eq:recip} gives
\[
 t_V^2n_V(u)n_V(u\iv)
 =p_-(u)p_-(u\iv)m_V(u)m_V(u\iv).
\]
At $u=\beta$ the right side vanishes. Since $\beta\iv\notin I$
and $Q^2\ne1$, $\beta\iv$ is neither auxiliary root.
Thus $n_V(\beta\iv)$ is a unit by \eqref{eq:nbar} and $n_V(\beta)=0$.

For a map $V\to W$ between objects of the same character use the
coefficient algebra of $V\oplus W$ and a common scalar annihilator.
By \eqref{eq:OV}, replacing $m_V$ by $hm_V$ for $h$ monic replaces
$n_V$ by $hn_V$. The ratios of corresponding primary factors are
unchanged by uniqueness of the lifts. They are therefore natural,
being restrictions of the same central coefficients on $V\oplus W$.

\head{Central characters.}
For finitely generated primary objects $V,W$ with different
characters, $\Hom(V,W)=0$ by coprimality of the minimal polynomials
of a separating central element.
In the locally Schurian case, for an arbitrary module $V$ put
\[
 V_\la=\bigcup_{U\subseteq V,\ U\ {\rm f.g.}}U_\la,\qquad
 V=\bigoplus_\la V_\la ,
\]
where $U_\la$ denotes the primary summand of character $\la$.
The sum is direct since each finite set of vectors lies in some $U$.
Conversely, given a family $(V_\la)_\la$ of such modules, we have
\[
 e_aV_\la\cong\Hom_H(P_a,V_\la)
            \cong\Hom_H(P_{a,\la},V_\la).
\]
Indeed, any map from $P_a$ has finitely generated image.
Only finitely many $P_{a,\la}$ are nonzero, so $\bigoplus_\la V_\la$
is locally finite-dimensional. Thus $\cM\simeq\prod_\la\cM_\la$.
The character shift in \eqref{eq:transport} extends by
Lemma~\ref{lem:finite}.

\head{Integral characters.}
Let $e=\infty$ and $I=Q^\Z$. For $L$ simple put
$h_i=\eps_{i\iv}(L)-\eps_i(L)$ for $i\in J$,
$k=\eps_1(L)$, $C=\prod_{i\in J}i^{h_i}$ and $(s,b)=(s_L,b_L)$.
Pairing inverse roots in \eqref{eq:OL} gives
\[
 \frac{\check m_L(u)}{m_L(u)}
   =\prod_{i\in J}\left(\frac{u-i}{u-i\iv}\right)^{h_i},
 \qquad a\equiv k+\sum_{i\in J}h_i\pmod2,\qquad
 M=(-1)^a C\iv .
\]
Since $M/t_L=sq^{(s+b)/2}$ and $sb=(-1)^a$,
\[
 t_L=bq^{-(s+b)/2}C\iv,\qquad
 (-1)^k=sb(-1)^{\sum_i h_i},\qquad
 h_i=\ord_{u=i}(p_-\cO_L).
\]
The two zeros of $p_-\cO_L$ outside $I$ determine $s,b$.
This is the branch character in \eqref{eq:branch}.

We take $e=\infty$ in Sections~\ref{sec:local}, \ref{sec:typeA},
\ref{sec:recdots}, \ref{sec:reccross}, \ref{sec:comparison}
and~\ref{sec:cyclotomic}, except for the dot identities in
Section~\ref{sec:three}. Section~\ref{sec:finite} treats finite period.

\section{Integral and half-integral local constructions}\label{sec:local}
\subsection{The integral quantum \texorpdfstring{$\Gamma$}{Gamma} function}\label{sec:gamma}
Let $\AK$ act on $\cM$ as in Section~\ref{sec:kauffman}, with $e=\infty$.
Until Section~\ref{sec:half} take
\[
 I=Q^\Z,\qquad F=G[1],\qquad E_j=G[Q^j]\quad(j\ne0).
\]
Fix a nonzero finitely generated central primary object $V$.
Write $t_{V,a}$ for the monic factor of $n_V$ with residual root $a$
and put $t_{V,a}=1$ if $a$ is absent. We write $x\sim i$ for a dot
of residue $i$ and suppress $G[i]$ on coefficients acting to its right.

For $1\le r\le s$ set
\begin{equation}\label{eq:HPG}
 \begin{aligned}
 H_{V,s}(u)&=\frac{t_{V,Q^{-s}}(u)}{(u-Q^{-s})^{\eps_{Q^{-s}}(V)}},
 \qquad d_s=\deg H_{V,s},\qquad P(u,a)=(u-a)(u\iv-a),\\
 G_{V;s,r}(u)&=Q^{-2(r-s)d_s}H_{V,s}(Q^{r-s}u)H_{V,s}(Q^{r-s}u\iv).
 \end{aligned}
\end{equation}
\begin{equation}\label{eq:Gamma}
 \Gamma_V(u)=P(u,Q\iv)^{-\sum_{s\ge1}sd_s}
 \prod_{s\ge2}\frac{G_{V;s,1}(u)^{s-1}}{\prod_{r=2}^sG_{V;s,r}(u)}.
\end{equation}
Here $\deg$ is numerator degree minus denominator degree. Only finitely
many $H_{V,s}$ differ from $1$. For the additive formulas see
\cite[Definition~4.4, Lemmas~4.11 and~5.2, and (5.4)]{GRSW}.

\begin{proposition}\label{prop:Gamma}
We have $\Gamma_V(u)=\Gamma_V(u\iv)\in R_V[[u-1]]^\times$.
For $j\ge1$,
\begin{flown}{eq:Gammaslide}
\Gamma_{E_jV}(u)\,\I[bl=Q^j]\eq\I[bl=Q^j,dl={\tl{\frac{Q^2P(u,x)}{P(u,Qx)}}}]\,\Gamma_V(u)\nx\Gamma_{E_{-j}V}(u)\,\I[bl=Q^{-j}]\eq\I[bl=Q^{-j},dl={\tl{\frac{P(u,Q^{-1}x)}{P(u,x)}}}]\,\Gamma_V(u)\nx\Gamma_{FV}(u)\,\I[bl=1]\eq\I[bl=1]\,\Gamma_V(u).
\end{flown}
\end{proposition}
\begin{proof}
Each $G_{V;s,r}$ is invariant under $u\mapsto u\iv$ and
\[
 \ba H_{V,s}(v)=(v-Q^{-s})^{d_s},\qquad
 \ba G_{V;s,r}(u)=P(u,Q^{-r})^{d_s},\qquad P(1,Q^{-r})\ne0 .
\]
For $x\sim Q^j$, comparison of the monic factors at $Q^{-s}$
in \eqref{eq:transport} gives
\[
 \frac{H_{E_jV,s}(u)}{H_{V,s}(u)}
  =(u-Q^{j-s}x\iv)^{a_s},\qquad
 a_s=\delta_{s,j-1}-2\delta_{s,j}+\delta_{s,j+1},\qquad
 \sum_{s\ge1}sa_s=0 .
\]
Thus $G_{V;s,r}$ acquires the factor $P_r^{a_s}$, where
$P_r=P(u,Q^{j-r}x\iv)$. Put $K_s=P_1^s/\prod_{r=1}^s P_r$
for $s\ge0$. Since $K_0=K_1=1$, \eqref{eq:Gamma} gives
\[
 \frac{\Gamma_{E_jV}(u)}{\Gamma_V(u)}
 =\prod_{s\ge1}K_s^{a_s}
 =\frac{K_{j+1}K_{j-1}}{K_j^2}
 =\frac{P_j}{P_{j+1}}
 =Q^2\frac{P(u,x)}{P(u,Qx)}
\]
by $P(u,a\iv)=a^{-2}P(u,a)$. For $x\sim Q^{-j}$ replace
$(x\iv,a_s)$ by $(x,-a_s)$. For $x\sim1$ only $H_{V,1}$ changes,
by the degree-zero factor $(u-Q\iv x\iv)/(u-Q\iv x)$.
\end{proof}

\subsection{Fixed-point cups, caps and bubbles}
\subsubsection{Primary factors and the adjunction labels}
Group the monic factors according to their residual roots in
$\mathcal P_+$, $\mathcal P_-$ and $\{1\}$. By \eqref{eq:nbar}, for $\epsilon=\pm1$,
\[
 \mathcal P_\epsilon=\{Q^{\epsilon s}\mid s\ge1\}\cup\{\pm q^\epsilon\},\qquad
 \begin{aligned}
 n_V&=n_{V,+}n_{V,-}n_{V,0},\\
 m_V&=m_{V,+}m_{V,-}(u-1)^N,
 \end{aligned}
 \qquad N=\eps_1(V)=\deg n_{V,0}.
\]
Set
\begin{flown}{eq:AV}
c_V^{\pm}(u)\eq\frac{n_{V,\pm}(u)}{m_{V,\pm}(u)}\nx d_+(V)\eq\deg c_V^+\nx A_V(u)\eq u^{(d_+(V)+1)/2}\,\frac{\Gamma_V(u)}{c_V^+(u)}.
\end{flown}
We expand $u^a=\sum_{k\ge0}\binom ak(u-1)^k$ at $1$.
Throughout, we choose square roots with residue $1$.

\begin{lemma}\label{lem:A}
Let $j\ge1$ and $\delta=\delta_{j,1}$. Then
\begin{flown}{eq:Aslide}
{A_{FV}(u)\,\I[bl=1]=\I[bl=1,dl={L_0(u,x)}]\,A_V(u)}\nx{A_{E_jV}(u)\,\I[bl=Q^j]=\I[bl=Q^j,dl={L_j^+(u,x)}]\,A_V(u)}\nx{A_{E_{-j}V}(u)\,\I[bl=Q^{-j}]=\I[bl=Q^{-j},dl={L_j^-(u,x)}]\,A_V(u)}\nx
L_0(u,x)\eq\frac{u-Qx}{u-Qx\iv}\nxs L_j^+(u,x)\eq u^{\delta/2}\frac{Q(u-x\iv)(u-Q\iv x)^{1-\delta}}{(u-x)(u-Q\iv x\iv)}\nxs L_j^-(u,x)\eq u^{-\delta/2}\frac{(u-Q\iv x)(u-x\iv)}{Q(u-x)(u-Q\iv x\iv)^{1-\delta}}.
\end{flown}
In particular, $L_j^+(u,x\iv)L_j^-(u,x)=1$ and $L_0(u,x)L_0(u,x\iv)=1$.
\end{lemma}
\begin{proof}
Taking the $\mathcal P_+$-part of \eqref{eq:transport} gives
\[
 \renewcommand{\arraystretch}{1.55}
 \begin{array}{c|ccc}
 W&FV&E_jV&E_{-j}V\\ \hline
 c_W^+(u)/c_V^+(u)
 &\dfrac{u-Qx\iv}{u-Qx}
 &\dfrac{(u-x)^2}{(u-Qx)(u-Q\iv x)^{1-\delta}}
 &\dfrac{(u-Qx\iv)(u-Q\iv x\iv)^{1-\delta}}{(u-x\iv)^2}\\
 d_+(W)-d_+(V)&0&\delta&-\delta
 \end{array}
\]
Substitute in \eqref{eq:AV} and use \eqref{eq:Gammaslide}.
\end{proof}

Define the fixed cup, cap and dot by
\begin{flown}{eq:redbend}
\CU[c=r,tl=1,tr=1]\eq\CU[dl={A_{FV}(x)^{-1}},tl=1,tr=1]\Big|_V\nx\CA[c=r,bl=1,br=1]\eq\CA[dr={A_V(x)},bl=1,br=1]\Big|_V\nx\I[c=r,bl=1,ydr=y]\eq\I[bl=1,dr=\chi(x)]\eq\I[bl=1,dr={\tl{\frac{2(x-1)}{x+1}}}].
\end{flown}
In $(\varepsilon\otimes1)(1\otimes\eta)$ the two labels cancel on
$FV$. In $(1\otimes\varepsilon)(\eta\otimes1)$ the dots satisfy
$x_1=x_2\iv=x_3$, so \eqref{eq:Aslide} gives
\[
 \frac{A_V(x_3)}{A_{F^2V}(x_1)}
 =\frac{A_V(x_3)}{A_V(x_1)L_0(x_1,x_2)L_0(x_1,x_3)}=1 .
\]
This proves \eqref{eq:snake}. The dot relations \eqref{eq:dotbend}
follow from $\chi(x\iv)=-\chi(x)$. Put
\begin{flown}{eq:SbV}
S(u)\eq\frac{(Q-1)u^2}{Q-u^2}\nx b_V(u)\eq\frac{S(u)}{A_V(u)}\nx e_V(u,v)\eq b_V(u)A_V(v\iv)\nx e_V^{\circl}(u)\eq e_V(u\iv,u\iv)\eq\frac{A_V(u)}{A_V(u\iv)}\frac{Q-1}{Qu^2-1}.
\end{flown}
The factor $\Gamma_V(v\iv)/\Gamma_V(u)$ in $e_V(u,v)$ cancels
on the diagonal. Since $L_0(u,u\iv)\iv=S(u)$, moving the labels
to the left legs gives


\begin{flown}{eq:redblack}
\CU[c=r,tl=1,tr=1]\eqy{\eqref{eq:Aslide}}\CU[mid={L_0(x_1,x_2)^{-1}A_V(x_1)^{-1}},tl=1,tr=1]\eq\CU[dl=b_V(x),tl=1,tr=1]\nx\CA[c=r,bl=1,br=1]\eq\CA[dl={A_V(x^{-1})},bl=1,br=1]\nx\CC[c=r,nj,e=1]\eq e_V(x_1,x_2)\,\CC[e=1].
\end{flown}

\subsubsection{Actual bubbles at the fixed vertex}
Moving the left label to the right leg gives




\begin{flown}{eq:circ}
\OO[c=r,in=1,ydr=r]\eq\OO[in=1,dl=b_V(x),dr={A_V(x)\chi(x)^r}]\eq\OO[in=1,dr={b_V(x^{-1})A_V(x)\chi(x)^r}]\eq\OO[in=1,dr={e_V^{\mathrm{circ}}(x)\chi(x)^r}].
\end{flown}
Let $L$ be a simple quotient of $V$ and
$\si_V=(-1)^{\eps_1(L)}=\cO_L(1)$, independent of $L$ by
Lemma~\ref{lem:sign}. With $N=\eps_1(V)$ put
\begin{flown}{eq:NV}
N_V(z)\eq\frac{(2-z)^Nn_{V,0}(h(z))}{(-1)^Nn_{V,0}(-1)}\nx\cH_{V,0}(z)\eq\frac{N_V(z)}{z^N}\nx h(z)\eq\frac{2+z}{2-z}.
\end{flown}

\begin{proposition}\label{prop:fixbubble}
We have $\cH_{V,0}(z)\cH_{V,0}(-z)=1$ and
\begin{flown}{eq:BV}
C_{1,V}(z)\,:=\,\sum_{r\ge0}\OO[c=r,in=1,ydr=r]\Big|_V z^{-r-1}\eq\frac{1-\si_V\cH_{V,0}(z)}{2z}.
\end{flown}
In particular, the undotted bubble is $(1-\si_V)/2$.
\end{proposition}
\begin{proof}
For a monic polynomial $P$ with $P(0)$ invertible put
$\check P(u)=u^{\deg P}P(u\iv)/P(0)$ and extend this operation to
quotients. By \eqref{eq:OV} and \eqref{eq:recip},
\[
 \frac{n_V(u)n_V(u\iv)}{m_V(u)m_V(u\iv)}
 =t_V^{-2}p_-(u)p_-(u\iv)
 =-t_V^{-2}u^{-2}(u^2-Q)(u^2-Q\iv).
\]
Clearing denominators and comparing the monic $\mathcal P_-$-factors
gives $c_V^-\check c_V^+=u^2-Q\iv$. Thus, for
$d=d_+(V)$ and $k_V=c_V^+(0)$,
\begin{equation}\label{eq:cc}
 c_V^-(u)c_V^+(u\iv)=k_Vu^{-d}(u^2-Q\iv).
\end{equation}
Put $H_0(u)=n_{V,0}(u)/(u-1)^N$ and
$V_q(u)=-p_-(u)/(\ze u)=1-(u-u\iv)/\ze$.
By \eqref{eq:AV}, \eqref{eq:SbV} and \eqref{eq:cc},
\begin{equation}\label{eq:eVO}
 e_V^{\circl}(u)V_q(u)\cO_V(u)
 =-\frac{t_Vu^d}{\ze}\frac{Q-1}{Qu^2-1}
       c_V^+(u\iv)c_V^-(u)H_0(u)
 =-\frac{t_Vk_V}{q}H_0(u).
\end{equation}
With $c_0=(-1)^Nn_{V,0}(-1)/2^N$ and $\la=-t_Vk_Vc_0/q$ we have
\[
 H_0(h(z))=c_0\cH_{V,0}(z),\qquad
 V_q(u)V_q(u\iv)=1-\frac{(u-u\iv)^2}{\ze^2}
 =\frac1{e_V^{\circl}(u)e_V^{\circl}(u\iv)} .
\]
Multiply \eqref{eq:eVO} at $u=h(z)$ and $u\iv=h(-z)$. By
\eqref{eq:recip},
\[
 1=\la^2\cH_{V,0}(z)\cH_{V,0}(-z),\qquad \la^2=1 ,
\]
the second equality following from the constant term at infinity
since $N_V$ is monic. By \eqref{eq:nbar},
$\ba H_0=1$ and $\ba c_0=1$. Reducing \eqref{eq:eVO} before
setting $u=1$ gives
$\ba\la=\cO_L(1)=\si_V$. Hence $\la+\si_V$ is a unit and
$\la=\si_V$. We obtain
\begin{equation}\label{eq:sigmaH}
 e_V^{\circl}(h(z))V_q(h(z))\cO_V(h(z))=\si_V\cH_{V,0}(z),
 \qquad
 e_V^{\circl}(u)L_V^+(u)=-\frac{\si_V\cH_{V,0}(\chi(u))}{u^2-1}.
\end{equation}
Finally, $e_V^{\circl}(1)=1$ and $h'(z)/(h(z)^2-1)=1/(2z)$.
By \eqref{eq:circ}, \eqref{eq:close} and Lemma~\ref{lem:residue},
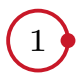
\[
 \OO[c=r,in=1,ydr=r]\Big|_V
 =\Cf{\chi(u)^r e_V^{\circl}(u)L_V^+(u)}{(u-1)\iv}
       +\frac{\delta_{r,0}}2
 =\Cf{z^r\,\frac{1-\si_V\cH_{V,0}(z)}{2z}}{z\iv}.
\]
This proves \eqref{eq:BV}.
\end{proof}

\subsection{A crossing at the fixed vertex}
\subsubsection{Coefficients and dot slides}\label{sec:slides}
For $x,y,u,v\sim1$ put
\begin{align}
 a(x,y)&=\frac{(x+1)(y+1)\sqrt{y/x}}{4(qx-q\iv y)},
 & d(x,y)&=\frac{(x+1)(y+1)(q\sqrt x+q\iv\sqrt y)}
                   {4(\sqrt x+\sqrt y)(qx-q\iv y)},\label{eq:ad}\\
 H(u,v)&=\frac{4\ze uv}{(u+1)(v+1)},
 & C_V(u,v)&=\frac{H(u,v)a(v,v\iv)-e_V(u,v)}
                     {\chi(u)+\chi(v)}.\label{eq:HC}
\end{align}
The last quotient is regular since
\[
 \chi(u)+\chi(v)=\frac{4(uv-1)}{(u+1)(v+1)},\qquad
 H(v\iv,v)a(v,v\iv)=\frac{Q-1}{Qv^2-1}=e_V(v\iv,v).
\]
For the rotation we record
\begin{equation}\label{eq:L0a}
 L_0(x\iv,y)a(y,x\iv)
 =\frac{y(qxy-q\iv)}{qx-q\iv y}
       \frac{(x+1)(y+1)}{4(qxy-q\iv)\sqrt{xy}}
 =a(x,y).
\end{equation}
Define the crossing at the fixed vertex by
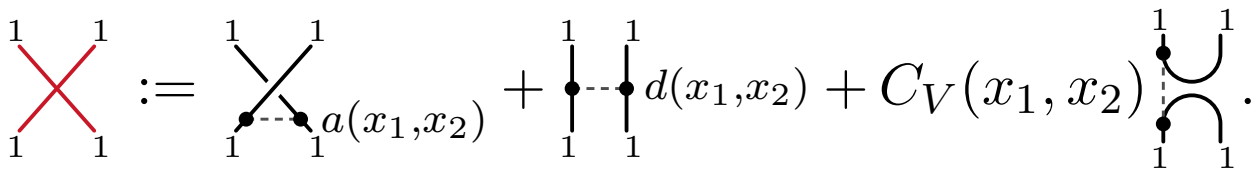
\begin{flown}{eq:psiV}
\X[x=r,e=1]\,:=\,\X[e=1,low={a(x_1,x_2)}]\pl\II[e=1,mid={d(x_1,x_2)}]\pl C_V(x_1,x_2)\CC[e=1].
\end{flown}
On a cup--cap $x_1,x_2$ are the left dots of the cup and cap,
respectively. Thus a label below the cap restricts to
$a(x_2,x_2\iv)$, as in \eqref{eq:recfixcross}.
With $\partial f(s,t)=(f(s)-f(t))/(s-t)$, \eqref{eq:slide1} gives
\begin{flown}{eq:slideT}
\X[e=1,dbl=f(x)]\mi\X[e=1,dtr=f(x)]\eq\ze x_1\partial f(x_1,x_2)\II[e=1,mid]\mi\ze x_2\partial f(x_2,x_1\iv)\CC[e=1]\nx
\X[e=1,dbr=f(x)]\mi\X[e=1,dtl=f(x)]\eq-\ze x_1\partial f(x_1,x_2)\II[e=1,mid]\pl\ze x_1\partial f(x_1,x_2\iv)\CC[e=1]\nx
\X[e=1,low={f(x_1,x_2)}]\mi\X[e=1,up={f(x_2,x_1)}]\eq\ze x_1\frac{f(x_1,x_2)-f(x_2,x_1)}{x_1-x_2}\II[e=1,mid]\mi\ze x_1x_2\frac{f(x_2,x_2\iv)-f(x_1\iv,x_1)}{x_1x_2-1}\CC[e=1]\nx
\X[x=n,e=1,up={f(x_1,x_2)}]\mi\X[x=n,e=1,low={f(x_2,x_1)}]\eq\ze x_2\frac{f(x_1,x_2)-f(x_2,x_1)}{x_1-x_2}\II[e=1,mid]\pl\ze\,\frac{f(x_2\iv,x_2)-f(x_1,x_1\iv)}{x_1x_2-1}\CC[e=1].
\end{flown}
For a monomial the first two formulas follow by sliding one dot at a
time. Apply them successively to a product of one-variable labels for
the third, then use \eqref{eq:skein} for the fourth. Polynomial labels
give the same identities before projection. On the fixed summands
they extend to power series by nilpotence, taking divided differences
before evaluation.

\begin{lemma}\label{lem:fixslide}
The crossing \eqref{eq:psiV} satisfies the dot relations \eqref{eq:dotslide},
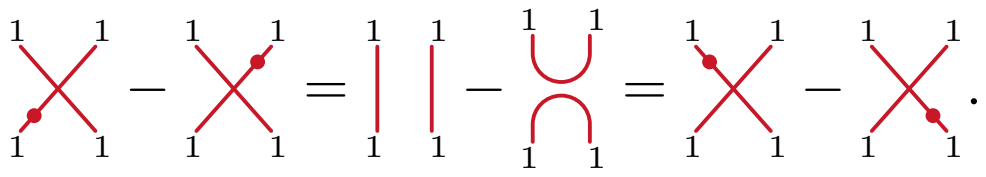
\begin{flown}{eq:fixslide}
\X[x=r,e=1,ydbl]\mi\X[x=r,e=1,ydtr]\eq\II[c=r,e=1]\mi\CC[c=r,nj,e=1]\eq\X[x=r,e=1,ydtl]\mi\X[x=r,e=1,ydbr].
\end{flown}
\end{lemma}
\begin{proof}
Since $\partial\chi(x,y)=4/((1+x)(1+y))$, the first two slides
in \eqref{eq:slideT} give the same coefficients in both differences.
For the identity and cup--cap, respectively, these are
\[
 \begin{aligned}
 \ze x\,\partial\chi(x,y)a(x,y)+(\chi(x)-\chi(y))d(x,y)
 &=\frac{\ze\sqrt{xy}+(q\sqrt x+q\iv\sqrt y)(\sqrt x-\sqrt y)}
         {qx-q\iv y}=1,\\
 -H(x,y)a(y,y\iv)+(\chi(x)+\chi(y))C_V(x,y)&=-e_V(x,y).
 \end{aligned}
\]
Now apply \eqref{eq:redblack}.
\end{proof}

\subsubsection{Cup and cap annihilation}
\begin{proposition}\label{prop:kill}
We have $\XU[x=r,tl=1,tr=1]=0$ and $\XA[x=r,bl=1,br=1]=0$.
\end{proposition}
\begin{proof}
Let $p$ project to $(1,1)$, $T_0=pTp$, $\eta_1=p\eta$ and
$\varepsilon_1=\varepsilon p$. Write $x$ for the left endpoint dot,
$w$ for the left dot of a circle and $\ell,\ell_1$ for closure over
all colours and over colour $1$, respectively. Put
\[
 z=\chi(x),\qquad k(x,w)=\frac{\ze xw}{xw-1},\qquad
 P(x)=\frac{\ze x^2}{x^2-1},\qquad
 B(x)=t_V\iv+\ze xD_V(x).
\]
The right dot is $w\iv$, so \eqref{eq:DV} and \eqref{eq:circ} give
\[
 \ell(k(x,w))=\ze xD_V(x),\qquad
 \ell_1\left(\frac{e_V(w,w)}{z+\chi(w)}\right)=C_{1,V}(z).
\]

\step{Polynomial labels.}
Let $\Sigma$ consist of $1$ and the finitely many colours occurring
on these strands. Take $N$ with $(X-j)^N=0$ on each colour $j$.
For $f\in R_V[[s-1]]$ the Chinese remainder theorem gives
$\widehat f\in R_V[s]$ with
\[
 \widehat f(s)\equiv f(s)\pmod{(s-1)^{2N}},\qquad
 \widehat f(s)\equiv0\pmod{(s-j)^N}\quad(j\in\Sigma\setminus\{1\}).
\]
Then $\partial(\widehat f-f)(s,t)\in((s-1)^N,(t-1)^N)$,
so the divided differences agree on two fixed strands.
With $x$ independent and $f_j=\delta_{j,1}f$, we have on $w\sim j$
\[
 \partial\widehat f(w,x\iv)
 \equiv\frac{f_j(w)-f(x\iv)}{w-x\iv}\pmod{(x-1)^N}.
\]
Indeed, $(w-x\iv)\iv$ is regular for $j\ne1$ and has pole order
at most $N$ for $j=1$ after expanding in $w-1$. Thus we may close the two terms separately, also with extra
parameters, and evaluate their regular sum.

\step{The two slides.}
For $f,g\in R_V[[s-1]]$ apply \eqref{eq:slideT} before projection
to $T\widehat f(X_1)\eta$ and $\varepsilon\widehat g(X_2)T$. Untwist
$p\widehat f(X_2)T\eta$ and $\varepsilon T\widehat g(X_1)p$
by \eqref{eq:untwist}. The circle terms in the two slides are
\[
 \begin{aligned}
 -\ell\bigl(k(x,w)(\widehat f(w)-f(x\iv))\bigr)
   &=\ze xD_V(x)f(x\iv)-\ell_1(k(x,w)f(w)),\\
 \ell\bigl(k(x,w)(g(x)-\widehat g(w\iv))\bigr)
   &=\ze xD_V(x)g(x)-\ell_1(k(x,w)g(w\iv)).
 \end{aligned}
\]
Consequently, with all endpoint labels on the left legs,
\[
 \begin{aligned}
 T_0 f(X_1)\eta_1
 &=\bigl[B(x)f(x\iv)+\ze x\,\partial f(x,x\iv)
                -\ell_1(k(x,w)f(w))\bigr]\eta_1,\\
 \varepsilon_1g(X_2)T_0
 &=\varepsilon_1\bigl[B(x)g(x)-\ze x\,\partial g(x,x\iv)
                -\ell_1(k(x,w)g(w\iv))\bigr].
 \end{aligned}
\]

\step{The red cup and cap.}
Take $f(x)=b_V(x)a(x,x\iv)$ and $g(x)=A_V(x)$.
By \eqref{eq:HC} and \eqref{eq:redblack},
\[
 \begin{aligned}
 C_V(x,w)b_V(w)
 &=k(x,w)f(w)-b_V(x)\frac{e_V(w,w)}{z+\chi(w)},\\
 g(w\iv)C_V(w,x)
 &=k(x,w)g(w\iv)a(x,x\iv)-g(x\iv)\frac{e_V(w,w)}{z+\chi(w)}.
 \end{aligned}
\]
The $k$-terms cancel those in the two slides. Substitution in
\eqref{eq:psiV} gives
\begin{equation}\label{eq:Pcup}
 \XU[x=r,tl=1,tr=1]=
 \bigl[B(x)f(x\iv)+\ze x\,\partial f(x,x\iv)
        +b_V(x)(d(x,x\iv)-C_{1,V}(z))\bigr]\eta_1
\end{equation}
and
\[
 \XA[x=r,bl=1,br=1]=\varepsilon_1
 \bigl[(B(x)g(x)-\ze x\,\partial g(x,x\iv))a(x,x\iv)
        +g(x\iv)(d(x,x\iv)-C_{1,V}(z))\bigr].
\]
Now $B(x)-P(x)=\ze xL_V^+(x)$ by \eqref{eq:DV}, and
\[
 \frac{f(x\iv)}{b_V(x)}
 =\frac{g(x)a(x,x\iv)}{g(x\iv)}
 =e_V^{\circl}(x)\frac{a(x\iv,x)}{S(x)}
\]
since $a(x,x\iv)/S(x\iv)=a(x\iv,x)/S(x)$.
By \eqref{eq:ad},
\begin{equation}\label{eq:halfz}
 \begin{aligned}
 \frac{\ze x\,a(x\iv,x)}{S(x)(x^2-1)}
 &=\frac{x+1}{4(x-1)}=\frac1{2z},\\
 P(x)a(x,x\iv)+d(x,x\iv)
 &=\frac{(x+1)^2}{4(qx^2-q\iv)}
     \frac{\ze x+(qx+q\iv)(x-1)}{x^2-1}
 =\frac1{2z}.
 \end{aligned}
\end{equation}
After removing the units $b_V(x)$ and $g(x\iv)$, respectively,
both coefficients equal
\[
 \frac{(x^2-1)e_V^{\circl}(x)L_V^+(x)+1}{2z}-C_{1,V}(z)
 =\frac{1-\si_V\cH_{V,0}(z)}{2z}-C_{1,V}(z)=0
\]
by \eqref{eq:sigmaH} and \eqref{eq:BV}.
\end{proof}
Together with rotation (Proposition~\ref{prop:rotfix}) this gives
\eqref{eq:curl}, since $\cf{(-1/(2u))(u+y)\iv}{u\iv}=0$.

\subsubsection{The quadratic relation at the fixed vertex}
\begin{proposition}\label{prop:square}
On every finitely generated $V$ we have $\XX[x=rr,e=1]=0$.
\end{proposition}
\begin{proof}
Keep the notation $p,T_0,k,P,B,\ell,\ell_1$ of
Proposition~\ref{prop:kill} and omit $V$. Write
$\mathcal E[f]=f(x_1,x_2)\CC[e=1]$, with the first variable on
the cup and the second on the cap. Thus
\[
 \mathcal E[f]\mathcal E[g]
 =\mathcal E\bigl[\ell_1(f(x_1,w)g(w,x_3))\bigr].
\]
For the additive calculation see
\cite[Lemma~6.7, Remark~6.8 and Lemma~8.31]{GRSW}.

\step{Step 1. Removing the square roots.}
Write $f^s(x,y)=f(y,x)$ and put
\[
 \nu(x)=\sqrt{\frac{x+1}{2\sqrt x}},\qquad U(x,y)=\frac{\nu(x)}{\nu(y)},
 \qquad a_*=\frac{(y+1)^2}{4(qx-q\iv y)},\qquad
 d_*=\frac{(qx+q\iv)(y+1)}{4(qx-q\iv y)}.
\]
Since $\nu(x)=\nu(x\iv)$, we have $U(x,x\iv)=1$ and
$U^s=U\iv$. Put $\psi_*=T_0a_*+d_*p+\mathcal E[C]$.
By \eqref{eq:slideT},
\[
 U\iv\psi_*U
 =T_0a_*U^2+
 \left(d_*-\ze x a_*\frac{U^2-1}{x-y}\right)p+\mathcal E[C]
 =\X[x=r,e=1].
\]
Indeed $a_*U^2=a$ and
\[
 \frac{U^2-1}{x-y}
 =\frac{\sqrt{xy}-1}{(y+1)\sqrt x(\sqrt x+\sqrt y)},\qquad
 (qx+q\iv)(\sqrt x+\sqrt y)-\ze(x\sqrt y-\sqrt x)
 =(x+1)(q\sqrt x+q\iv\sqrt y).
\]

\step{Step 2. The two normalizations.}
Let $\beta(x,y)=(qx+q\iv)/(y+1)$,
$\gamma=-\ze-\beta^s$ and $z_i=\chi(x_i)$. Then
\begin{equation}\label{eq:RL}
 \begin{aligned}
 \psi_*a_*\iv&=T_0+\beta p+\mathcal E[R],
 &R(x,y)&=k(x,y)-\frac{e(x,y)}{a(y,y\iv)(\chi(x)+\chi(y))},\\
 (a_*^s)\iv\psi_*&=T_0+\gamma p+\mathcal E[L],
 &L(x,y)&=k(x,y)-\frac{e(x,y)}{a(x\iv,x)(\chi(x)+\chi(y))}.
 \end{aligned}
\end{equation}
The first line follows from $d_*=\beta a_*$ and
$a_*(y,y\iv)=a(y,y\iv)$. For the second, move $a_*$ up by
\eqref{eq:slideT}. The two coefficients before division are
\[
 \begin{aligned}
 d_*+\ze x\frac{a_*-a_*^s}{x-y}
 &=\frac{(x+1)(y+1)}{4(x-y)}
      -\frac{\ze x a_*^s}{x-y}=\gamma a_*^s,\\
 C(x,y)-k(x,y)\bigl(a(y,y\iv)-a(x\iv,x)\bigr)&=a(x\iv,x)L(x,y).
 \end{aligned}
\]
In particular $R,L$ are regular.

\step{Step 3. Expansion.}
Put $x_{\bar i}=x_i\iv$ and write $f_{ij}=f(x_i,x_j)$.
Use $x_1,x_3$ on the outer cup and cap and $x_2$ on the intervening
circle. Write $\beta_3=\beta_{3\bar3}$, $\gamma_1=\gamma_{1\bar1}$
and $K_\beta=-k_{13}(\beta_3+\gamma_1+\ze)$.
In $T_0\beta$ the cup--cap coefficient is $K_\beta$ by
\eqref{eq:slideT}. Since $\beta^s+\gamma=-\ze$ and
\[
 \ze x\frac{\beta-\beta^s}{x-y}+\gamma\beta
 =\frac{\ze(qxy-q\iv)-(qx+q\iv)(qy+q\iv)}{(x+1)(y+1)}=-1,
\]
multiplication of the two lines of \eqref{eq:RL} gives
\begin{equation}\label{eq:nine}
 \begin{aligned}
 (a_*^s)\iv\psi_*^2a_*\iv
 &=T_0^2-\ze T_0-p+T_0\mathcal E[R]+\mathcal E[L]T_0\\
 &\quad+\mathcal E\bigl[L_{13}\beta_3+K_\beta+\gamma_1R_{13}
                              +\ell_1(L_{12}R_{23})\bigr].
 \end{aligned}
\end{equation}
We keep the endpoints independent and close only the middle variable.
The localization of $R_V[[x_1-1,x_3-1]]$ at
$x_1-1,x_3-1,x_1-x_3,x_1x_3-1$ is injective since each is a
formal coordinate. We evaluate only regular sums at the dots.

\step{Step 4. The intermediate colours.}
Let $p_{ij}$ project to $(i,j)$. By \eqref{eq:slide1},
\[
 TX_1X_2-X_1X_2T=\ze\bigl((1-E)X_1X_2-X_1X_2(1-E)\bigr)=0 .
\]
Thus only pairs $(j,j\iv)$ occur between the crossings.
For $j\ne1$ the identity term in the first slide vanishes and
$x_2-x_1\iv$ is a unit. Hence
\begin{flown}{eq:colourchange}
\X[E={j,j^{-1};1,1}]\eq-\frac{\ze x_2}{x_2-x_1\iv}\CC[E={j,j^{-1};1,1}]\eq-k(x_1,x_2)\CC[E={j,j^{-1};1,1}]\nx\X[E={1,1;j,j^{-1}}]\eq-k(x_1,x_2)\CC[E={1,1;j,j^{-1}}].
\end{flown}
By \eqref{eq:skein} and \eqref{eq:untwist},
$T\iv T=T^2-\ze T+\ze t\iv E$. Hence
\[
 \begin{aligned}
 T_0^2-\ze T_0-p
 &=p(T\iv T-1_2)p-\ze t\iv pEp
      -\sum_{j\ne1}pTp_{j,j\iv}Tp\\
 &=\mathcal E\bigl[-\ze t\iv-\ell(k_{12}k_{23})
                              +\ell_1(k_{12}k_{23})\bigr].
 \end{aligned}
\]
The sum is finite on $V$. In the full circle the right dot is
$x_2\iv$, so
\[
 \ell(k_{12}k_{23})
 =\ell\left(\frac{\ze^2x_1x_3}{(x_1-x_2\iv)(x_3-x_2\iv)}\right)
 =\ze^2x_1x_3\,\frac{D(x_1)-D(x_3)}{x_3-x_1}.
\]

\step{Step 5. The two single crossings.}
Take $f(w)=R(w,x_3)$ and $g(w)=L(x_1,w\iv)$ in the two
slides of Proposition~\ref{prop:kill}. With $P_i=P(x_i)$ we get
\[
 \begin{aligned}
 T_0\mathcal E[R]
 &=\mathcal E\bigl[B(x_1)R_{\bar1 3}
        +P_1(R_{13}-R_{\bar1 3})-\ell_1(k_{12}R_{23})\bigr],\\
 \mathcal E[L]T_0
 &=\mathcal E\bigl[B(x_3)L_{1\bar3}
        +P_3(L_{13}-L_{1\bar3})-\ell_1(L_{12}k_{23})\bigr].
 \end{aligned}
\]

\step{Step 6. Cancellation.}
Group the thirteen terms of \eqref{eq:nine} after Steps~4 and~5.
Put
\[
 a_1=a_{\bar1 1},\qquad a_3=a_{3\bar3},\qquad
 M=\frac{e_{13}}{a_1a_3},\qquad \Delta=z_1-z_3 .
\]
Since $e_{12}e_{23}=e_{13}e_{22}$, the four fixed-circle terms give
\[
 \ell_1\bigl((L_{12}-k_{12})(R_{23}-k_{23})\bigr)
 =M\ell_1\left(\frac{e_{22}}{(z_1+z_2)(z_2+z_3)}\right)
 =-\frac M\Delta\bigl(C_1(z_1)-C_1(z_3)\bigr).
\]
In the remaining terms substitute $R$ and $L$ from \eqref{eq:RL}.
The terms with $k$ cancel by
\[
 \begin{aligned}
 B(x_1)k_{\bar1 3}+B(x_3)k_{1\bar3}
 &=\ze\,\frac{x_3B(x_1)-x_1B(x_3)}{x_3-x_1}
   =\ze t\iv+\ell(k_{12}k_{23}),\\
 P_1k_{\bar1 3}+P_3k_{1\bar3}
 &=\frac{\ze^2x_1x_3(x_1x_3+1)}{(x_1^2-1)(x_3^2-1)}
   =(P_1+P_3-\ze)k_{13}.
 \end{aligned}
\]
Since $B(x_i)-P_i=\ze x_i L^+(x_i)$, the nine terms thus reduce to
\[
 \ze x_1 L^+(x_1)\frac{e_{\bar1 3}}{a_3\Delta}
 -\ze x_3 L^+(x_3)\frac{e_{1\bar3}}{a_1\Delta}
 -\frac{M}{z_1+z_3}
    \bigl(a_1(P_1+\gamma_1)+a_3(P_3+\beta_3)\bigr).
\]
Directly,
\[
 a_1(P_1+\gamma_1)
 =a_1\frac{qx_1\iv-q\iv x_1}{x_1^2-1}=\frac1{2z_1},\qquad
 a_3(P_3+\beta_3)
 =a_3\frac{x_3^2(qx_3-q\iv x_3\iv)}{x_3^2-1}=\frac1{2z_3}.
\]
Also $e_{\bar1 3}=e_{13}e^{\circl}(x_1)/S(x_1)$ and
$e_{1\bar3}=e_{13}e^{\circl}(x_3)/S(x_3\iv)$. Thus
\eqref{eq:halfz} at $x_1$ and $x_3\iv$ gives
\[
 \frac{\ze x_1 e_{\bar1 3}}{a_3}
 =M\frac{(x_1^2-1)e^{\circl}(x_1)}{2z_1},\qquad
 \frac{\ze x_3 e_{1\bar3}}{a_1}
 =M\frac{(x_3^2-1)e^{\circl}(x_3)}{2z_3}.
\]
Thus the sum of the thirteen terms is $M$ times the divided
difference of the coefficient in Proposition~\ref{prop:kill},
\begin{equation}\label{eq:Lambda}
 \begin{aligned}
 (a_*^s)\iv\psi_*^2a_*\iv
 &=\mathcal E\left[M\frac{\Phi(x_1)-\Phi(x_3)}{z_1-z_3}\right]=0,\\
 \Phi(x)&=\frac{(x^2-1)e^{\circl}(x)L^+(x)+1}{2\chi(x)}
           -C_1(\chi(x))=0
 \end{aligned}
\end{equation}
by \eqref{eq:sigmaH} and \eqref{eq:BV}. Since $a_*,a_*^s,U$
are units, the assertion follows.
\end{proof}

\subsubsection{Rotation of the fixed crossing}
\begin{proposition}\label{prop:rotfix}
We have $\RL[x=r,c=r,e=1]=\X[x=r,e=1]$. In particular,
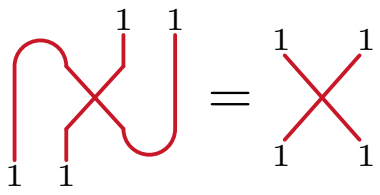
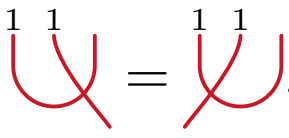
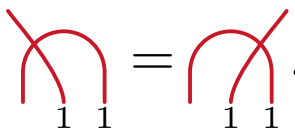
\begin{flow}
\KU[c=r,tl=1,tr=1]{r}\eq\KU[c=r,tl=1,tr=1]{l}\nx\KA[c=r,bl=1,br=1]{l}\eq\KA[c=r,bl=1,br=1]{r}.
\end{flow}
\end{proposition}
\begin{proof}
In the rotation of \eqref{eq:psiV} the cup, crossing and cap act
on $V,FV,F^2V$, respectively. Move the cap label to $V$ by
\eqref{eq:Aslide},
\[
 A_{F^2V}(s)=L_0(s,x_2)L_0(s,x_3)A_V(s).
\]
By \eqref{eq:redblack},
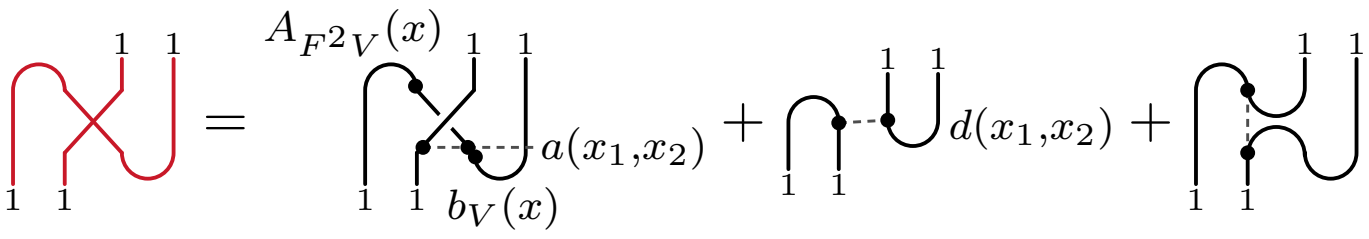
\begin{flow}
\RL[x=r,c=r,e=1]\eq\RL[x=p,e=1,capr={A_{F^2V}(x)},cupl={b_V(x)},low={a(x_1,x_2)}]\pl\CJ[e=1,mid={d(x_1,x_2)}]\pl\RC[e=1].
\end{flow}
The last two diagrams have the same outer labels as the first,
with $C_{FV}$ on the inner cup--cap in the third.

\step{The straight strands and the cup--cap.}
Write $x=x_1$, $y=x_2$. The two factors $L_0(y\iv,x)$ and
$L_0(y\iv,x\iv)$ cancel on the bent strands. Straightening gives
\[
 \CJ[e=1,mid={d(x_1,x_2)}]=e_V(x,y)d(y\iv,x)\CC[e=1],
 \qquad
 \RC[e=1]=M C_{FV}(x\iv,y)\II[e=1,mid],
\]
where
\[
 M=b_V(y\iv)A_V(x\iv)L_0(x\iv,x)L_0(x\iv,y).
\]
Since $S(s)L_0(s,s\iv)=1$, \eqref{eq:Aslide} gives
\[
 M e_{FV}(x\iv,y)
 =S(x\iv)L_0(x\iv,x)\,S(y\iv)L_0(y\iv,y)=1 .
\]
Using \eqref{eq:HC} we obtain
\begin{equation}\label{eq:MC}
 M C_{FV}(x\iv,y)
 =\frac{M H(x\iv,y)a(y,y\iv)-1}{\chi(y)-\chi(x)}
 =\frac1{\chi(x)-\chi(y)}-\frac{\ze y M a(y,y\iv)}{x-y}.
\end{equation}

\step{The crossing.}
Black rotation gives the negative crossing. Keep the upper dots
$p,r$ independent of the lower dots $x,y$.
\begin{flow}
\RL[x=p,e=1,capr={A_{F^2V}(x)},cupl={b_V(x)},low={a(x_1,x_2)}]\eq\X[x=n,e=1,up={p,\,r},low={x,\,y}]\;G(p,r;x,y)\nx
G(p,r;x,y)\eq L_0(x\iv,p)L_0(x\iv,r)A_V(x\iv)a(y,r\iv)b_V(r\iv).
\end{flow}
In the last slide of \eqref{eq:slideT} the four values of $G$
are, by \eqref{eq:L0a} and $b_VA_V=S$,
\[
 \begin{aligned}
 G(y,x;x,y)&=L_0(x\iv,y)a(y,x\iv)=a(x,y),\\
 G(x,y;x,y)&=M a(y,y\iv),\\
 G(y\iv,y;y,y\iv)&=L_0(y\iv,y\iv)a(y\iv,y\iv)=a(y,y\iv),\\
 G(x,x\iv;y,y\iv)&=e_V(x,y)a(y\iv,x).
 \end{aligned}
\]
Thus the first diagram is
\[
 \X[x=n,e=1,low={a(x,y)}]
 +\frac{\ze y}{x-y}\bigl(Ma(y,y\iv)-a(x,y)\bigr)\II[e=1,mid]
 +\frac{\ze}{xy-1}\bigl(a(y,y\iv)-e_V(x,y)a(y\iv,x)\bigr)\CC[e=1].
\]
Replace the negative crossing by \eqref{eq:skein} and add the other
two diagrams. The terms in $M$ cancel by \eqref{eq:MC}.
The identity coefficient is
\begin{equation}\label{eq:dagain}
 \frac1{\chi(x)-\chi(y)}-\frac{\ze x\,a(x,y)}{x-y}
 =\frac{(x+1)(y+1)(q\sqrt x+q\iv\sqrt y)(\sqrt x-\sqrt y)}
         {4(x-y)(qx-q\iv y)}
 =d(x,y).
\end{equation}
Using \eqref{eq:dagain} at $(y\iv,x)$, the cup--cap coefficient is
\[
 \frac{\ze xy}{xy-1}a(y,y\iv)
 +e_V(x,y)\left(d(y\iv,x)-\frac{\ze\,a(y\iv,x)}{xy-1}\right)
 =\frac{H(x,y)a(y,y\iv)-e_V(x,y)}{\chi(x)+\chi(y)}=C_V(x,y).
\]
This recovers \eqref{eq:psiV}. Attaching a cup or cap and applying
\eqref{eq:snake} gives \eqref{eq:rot}.
\end{proof}

\subsection{Crossings involving a fixed strand and a nonfixed strand}\label{sec:mixed}
\subsubsection{Adjacent nonreciprocal colours}
Suppose $i,j\in Q^{\Z}$ are adjacent and $ij\ne1$. Put
\begin{equation}\label{eq:aij}
 \begin{aligned}
 D_{ij}(x,y)&=\frac{(x+i)(y+j)}{4ij},\\
 \X[x=r,E={i,j;j,i}]&:=\X[E={i,j;j,i},low={a_{ij}(x_1,x_2)}],
 \end{aligned}
 \qquad
 a_{ij}(x,y)=
 \begin{cases}
 \dfrac{x-y}{qj},&i=Qj,\\[5pt]
 -\dfrac{x-y}{q\iv x-qy}D_{ij}(x,y)\iv,&j=Qi.
 \end{cases}
\end{equation}
This preliminary normalization will be used for $1,Q^{\pm1}$ in
either order. The dots here are the unoriented $\chi_i(x)$.
For a downward arrow the oriented dot is $-\chi_i(x)$ by
\eqref{eq:arrows}. We use \eqref{eq:arrcross} and \eqref{eq:aall}
for two negative colours.

\begin{proposition}\label{prop:adj}
The crossing \eqref{eq:aij} interchanges the two dot actions and satisfies




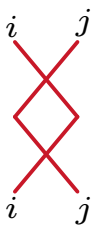




\begin{flown}{eq:quadadj}
\X[x=r,ydbl,E={i,j;j,i}]\eq\X[x=r,ydtr,E={i,j;j,i}]\nx\X[x=r,ydbr,E={i,j;j,i}]\eq\X[x=r,ydtl,E={i,j;j,i}]\nx\XX[x=rr,E={i,j;i,j}]\eq\begin{cases}\II[c=r,ydl,bl=i,br=j]\mi\II[c=r,ydr,bl=i,br=j],&j=Qi,\\\II[c=r,ydr,bl=i,br=j]\mi\II[c=r,ydl,bl=i,br=j],&i=Qj.\end{cases}
\end{flown}
\end{proposition}
\begin{proof}
For $i\ne j$, $ij\ne1$, write $T_{rs,ij}=p_{rs}Tp_{ij}$.
Since $Ep_{ij}=0$, \eqref{eq:slide1} gives for $B=T_{rs,ij}$,
$(r,s)\ne(i,j)$,
\[
 X_1B=BX_2,\qquad X_2B=BX_1.
\]
Thus $B=0$ unless $(r,s)=(j,i)$, and the exchanged component
interchanges all labels. The diagonal component satisfies
\[
 T_{ij,ij}X_1-X_2T_{ij,ij}=\ze X_1p_{ij},
 \qquad T_{ij,ij}=\frac{\ze X_1}{X_1-X_2}p_{ij}.
\]
Indeed, $B\mapsto BX_1-X_2B$ on this block is $i-j$ plus a
nilpotent. Taking the diagonal component of $T^2=1_2+\ze T-\ze ET$
gives
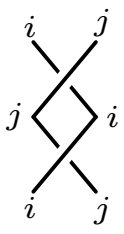
\begin{equation}\label{eq:QHblack}
 \begin{aligned}
 \XX[x=pp,E={i,j;i,j},ml=j,mr=i]
 &=p_{ij}+\ze T_{ij,ij}-T_{ij,ij}^2
   =\QH(x_1,x_2)\II[bl=i,br=j,mid],\\
 \QH(x,y)&=1-\frac{\ze^2xy}{(x-y)^2}
        =\frac{(qx-q\iv y)(q\iv x-qy)}{(x-y)^2}.
 \end{aligned}
\end{equation}
For $j=Qi$ the double red crossing has coefficient
\[
 a_{ij}(x,y)a_{ji}(y,x)\QH(x,y)
 =\frac{qx-q\iv y}{qiD_{ij}(x,y)}
 =\frac{4(jx-iy)}{(x+i)(y+j)}
 =\chi_i(x)-\chi_j(y).
\]
Interchange $(i,x)$ and $(j,y)$ for $i=Qj$.
\end{proof}

\subsubsection{Adjunctions at nonfixed vertices}
Let $i=Q^j$, $j\ge1$. Write
\[
 m_{V,i}(u)=\frac{m_V(u)}{(u-i)^{\eps_i(V)}},\qquad
 n_{V,i}=\frac{n_V}{t_{V,i}},\qquad
 \phi_i(V)=\deg t_{V,i},\qquad d_{V,i}=\phi_i(V)-\eps_i(V).
\]
Set
\begin{equation}\label{eq:bVi}
 \begin{aligned}
 s_i(u)&=\frac{u+i}{2i},\qquad
 \ka_{V,i}=\frac{(-2i)^{\phi_i(V)}}{t_{V,i}(-i)},\\
 b_{V,i}(u)&=i^{-d_{V,i}-1}\ka_{V,i}s_i(u)^{-d_{V,i}-2}
        \frac{\ze u(u^2-1)m_{V,i}(u)}{t_Vn_{V,i}(u)}.
 \end{aligned}
\end{equation}
This is a unit at $u=i$. Define the two adjunctions by
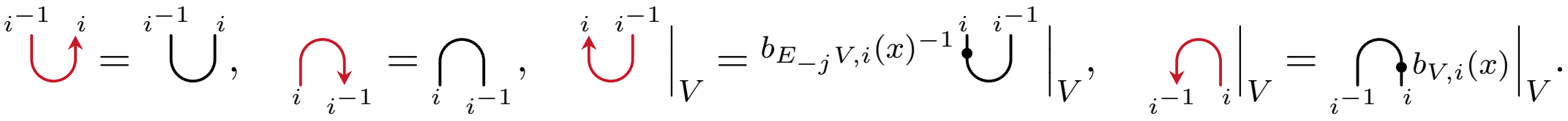
\begin{flown}{eq:redarrow}
\CU[c=r,a=r,tl={i^{-1}},tr=i]\eq\CU[tl={i^{-1}},tr=i]\nxs\CA[c=r,a=r,bl=i,br={i^{-1}}]\eq\CA[bl=i,br={i^{-1}}]\nxs\CU[c=r,a=l,tl=i,tr={i^{-1}}]\Big|_V\eq\CU[tl=i,tr={i^{-1}},dl={b_{E_{-j}V,i}(x)^{-1}}]\Big|_V\nxs\CA[c=r,a=l,bl={i^{-1}},br=i]\Big|_V\eq\CA[bl={i^{-1}},br=i,dr={b_{V,i}(x)}]\Big|_V.
\end{flown}
The right adjunction is unchanged. In the left snakes the labels
cancel by naturality. Indeed, across two strands joined by a cap
the factors are $S_{ii}(u,x)\iv S_{ii}(u,x)=1$ by
Lemma~\ref{lem:transport} below.

\begin{proposition}\label{prop:Sj0}
For $x\sim1$ and $j\ge1$ we have
\begin{flown}{eq:Sj0}
b_{FV,Q^j}(u)\,\I[bl=1]\eq\I[bl=1,dl={S_{j0}(u,x)}]\,b_{V,Q^j}(u)\nx S_{j0}(u,x)\eq\begin{cases}\dfrac{(Qu-x)(ux-1)^2}{(u-x)^2(Qux-1)},&j=1,\\[6pt]\cR(u,x)\iv,&j\ge2.\end{cases}
\end{flown}
The multiplier is a regular unit at $(Q^j,1)$ and satisfies $S_{j0}(u,x\iv)S_{j0}(u,x)=1$ and $S_{j0}(u,x)=L_j^+(x,u)/L_j^+(x\iv,u)$.
\end{proposition}
\begin{proof}
By \eqref{eq:transport} the part of $\cR(u,x)$ at $i=Q^j$ is
\[
 P_{j0}(u,x)=\left(\frac{u-Q/x}{u-Qx}\right)^{\delta_{j,1}} .
\]
Put $h=\eps_i(FV)-\eps_i(V)$. Comparing primary factors and
evaluating the first identity at $-i$ gives
\[
 \frac{t_{FV,i}(u)}{t_{V,i}(u)}=(u-i)^hP_{j0}(u,x),\qquad
 \frac{\ka_{FV,i}}{\ka_{V,i}}=\frac1{P_{j0}(-i,x)},\qquad
 d_{FV,i}=d_{V,i}.
\]
Thus \eqref{eq:bVi} gives
\[
 S_{j0}(u,x)=\frac{P_{j0}(u,x)}{P_{j0}(-i,x)\cR(u,x)},\qquad
 P_{10}(-Q,x)=x\iv .
\]
This yields \eqref{eq:Sj0}. Both $P_{j0}$ and $\cR$ are inverted
by $x\mapsto x\iv$. For the last assertion, \eqref{eq:Aslide} gives
\[
 \begin{aligned}
 \frac{L_1^+(x,u)}{L_1^+(x\iv,u)}
 &=x\,\frac{(x-u\iv)(x\iv-u)(x\iv-Q\iv u\iv)}
              {(x-u)(x-Q\iv u\iv)(x\iv-u\iv)}
   =\frac{(ux-1)^2(Qu-x)}{(u-x)^2(Qux-1)},\\
 \frac{L_j^+(x,u)}{L_j^+(x\iv,u)}
 &=\frac{x-Q\iv u}{x(x\iv-Q\iv u)}S_{10}(u,x)
   =\cR(u,x)\iv\qquad(j\ge2).
 \end{aligned}
\]
These ratios are units at $(u,x)=(Q^j,1)$.
\end{proof}

\subsubsection{Normalizing the adjacent crossings for adjunction}
To preserve \eqref{eq:quadadj} and impose \eqref{eq:rot}, rescale
the two crossings by inverse factors. For $x\sim1$ set
\[
 \omega(x,y)=\frac{1-xy}{x-y},\qquad
 \begin{aligned}
 g_+(x,y)&=q\sqrt{\frac{(Q+y)(x+1)}{4Q\sqrt x}} &&(y\sim Q),\\
 g_-(x,y)&=\frac{\omega(x,y)}{Qy\,g_+(x,y\iv)} &&(y\sim Q\iv).
 \end{aligned}
\]
For $j=Q^{\pm1}$ put
\begin{equation}\label{eq:hat}
 \begin{aligned}
 \ha_{1j}(x,y)&=a_{1j}(x,y)g_\pm(x,y),
 &\X[x=r,E={1,j;j,1}]&:=\X[E={1,j;j,1},low={\ha_{1j}(x_1,x_2)}],\\
 \ha_{j1}(y,x)&=a_{j1}(y,x)g_\pm(x,y)\iv,
 &\X[x=r,E={j,1;1,j}]&:=\X[E={j,1;1,j},low={\ha_{j1}(x_1,x_2)}].
 \end{aligned}
\end{equation}
The product of the two labels is unchanged. On the exchanged
component for distinct nonreciprocal colours, \eqref{eq:skein}
gives $T\iv=T$ and \eqref{eq:slide1} interchanges the dots.
Thus after black rotation we may read all labels at the input.

\begin{lemma}\label{lem:fixbend}
For $j=Q^{\pm1}$ the mate along the fixed strand is $\RR[x=r,c=r,E={j,1;1,j}]=\X[x=r,E={j,1;1,j}]$.
\end{lemma}
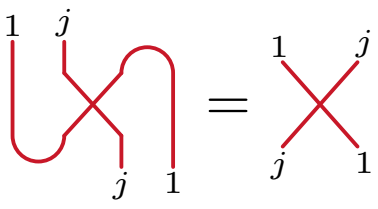
\begin{proof}
By \eqref{eq:Aslide} the cup on $E_{\pm1}FV$ carries
\[
 A_{FE_{\pm1}FV}(u)\iv
 =\frac{A_V(u)\iv}{L_0(u,v)L_1^\pm(u,y)L_0(u,x)},
 \qquad y\sim j,\quad x\sim1,
\]
where $u,v$ are the cup dots. On straightening,
$(u,v)=(x,x\iv)$, the two $L_0$-factors cancel and the cap
contributes $A_V(x)$. Hence
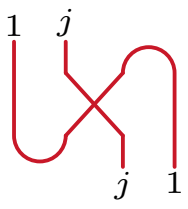
\begin{flow}
\RR[x=r,c=r,E={j,1;1,j}]\eq\RR[x=p,E={j,1;1,j},low={\ha_{1j}(x_1,x_2)},cupl={A_{FE_{\pm1}FV}(x)^{-1}},capr={A_V(x)}]\eq\frac{\ha_{1j}(x\iv,y)}{L_1^\pm(x,y)}\X[low,E={j,1;1,j}].
\end{flow}
We need
\begin{flow}
\frac{\ha_{1,Q}(x\iv,y)}{L_1^+(x,y)}\eq\ha_{Q,1}(y,x)\inum{eq:fb1}\nx\frac{\ha_{1,Q\iv}(x\iv,y)}{L_1^-(x,y)}\eq\ha_{Q\iv,1}(y,x).\inum{eq:fb2}
\end{flow}
Since $\omega(x\iv,y)\omega(x,y)=1$ and $g_+(x\iv,y)=g_+(x,y)$,
substitution of \eqref{eq:aij} and \eqref{eq:Aslide} gives
\[
 \begin{aligned}
 \frac{L_1^+(x,y)a_{Q,1}(y,x)}{a_{1,Q}(x\iv,y)}
 &=\frac{(Q+y)(x+1)}{4\sqrt x}
   =g_+(x\iv,y)g_+(x,y),\\
 \frac{L_1^-(x,y)a_{Q\iv,1}(y,x)}{a_{1,Q\iv}(x\iv,y)}
 &=\frac{4\sqrt x}{Q^2y(x+1)(Qy+1)}
   =g_-(x\iv,y)g_-(x,y).
 \end{aligned}
\]
These are \eqref{eq:fb1} and \eqref{eq:fb2}.
\end{proof}

\begin{proposition}\label{prop:fullmates}
The right and left full mates of the adjacent crossings agree.
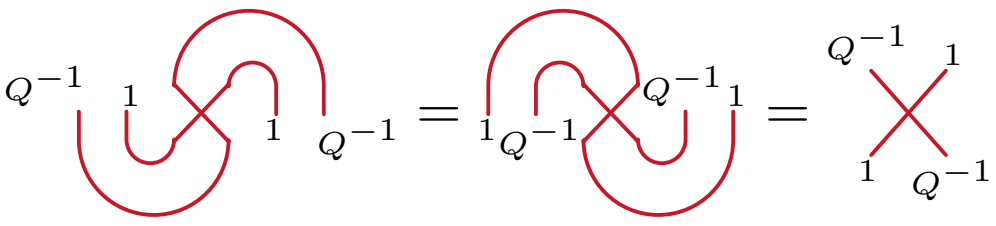
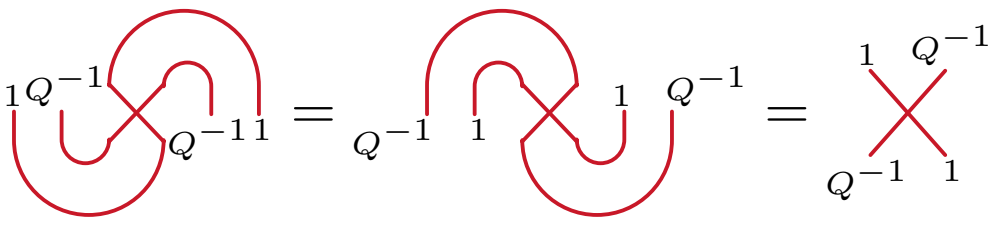
\begin{flow}
\MR[x=r,c=r,E={1,Q^{-1};Q^{-1},1}]\eq\ML[x=r,c=r,E={1,Q^{-1};Q^{-1},1}]\eq\X[x=r,E={1,Q^{-1};Q^{-1},1}]\nx\MR[x=r,c=r,E={Q^{-1},1;1,Q^{-1}}]\eq\ML[x=r,c=r,E={Q^{-1},1;1,Q^{-1}}]\eq\X[x=r,E={Q^{-1},1;1,Q^{-1}}].
\end{flow}
In each identity the $Q,Q\iv$ pair uses the right adjunction in the
first diagram and the left adjunction in the second.
\end{proposition}
\begin{proof}
Let $x\sim1$ and $y\sim Q\iv$. The two crossings in the middle
carry $\ha_{1,Q}(x\iv,y\iv)$ and $\ha_{Q,1}(y\iv,x\iv)$,
respectively. The additional factors from the cups and caps in
the first identity are
\[
 \begin{aligned}
 \frac{A_{E_{-1}V}(x)}{A_V(x)}&=L_1^-(x,y),\\
 \frac{b_{FW,Q}(y\iv)A_W(x\iv)}{b_{W,Q}(y\iv)A_{E_1W}(x\iv)}
 &=\frac{S_{10}(y\iv,x\iv)}{L_1^+(x\iv,y\iv)}
   =\frac1{L_1^+(x,y\iv)}=L_1^-(x,y),
 \qquad W=E_{-1}FV ,
 \end{aligned}
\]
by \eqref{eq:Aslide} and Proposition~\ref{prop:Sj0}.
In the second identity both ratios are inverted, with $W=FE_{-1}V$.
It remains to check
\begin{flow}
\ha_{1,Q\iv}(x,y)\eq L_1^-(x,y)\,\ha_{1,Q}(x\iv,y\iv)\inum{eq:fm1}\nx\ha_{Q\iv,1}(y,x)\eq L_1^-(x,y)\iv\,\ha_{Q,1}(y\iv,x\iv).\inum{eq:fm2}
\end{flow}
Put $g=g_+(x,y\iv)=g_+(x\iv,y\iv)$ and $L=L_1^-(x,y)$.
By \eqref{eq:aij} and \eqref{eq:Aslide},
\[
 \begin{aligned}
 L\,a_{1,Q}(x\iv,y\iv)g^2
 &=\frac{q(1-xy)}{Qy}
   =a_{1,Q\iv}(x,y)\frac{\omega(x,y)}{Qy},\\
 a_{1,Q}(x\iv,y\iv)a_{Q,1}(y\iv,x\iv)
 &=\frac{4Q(x-y)^2}{(y-Qx)(Qy+1)(x+1)}
   =a_{1,Q\iv}(x,y)a_{Q\iv,1}(y,x).
 \end{aligned}
\]
Since $g_-=\omega/(Qyg)$, the first line gives \eqref{eq:fm1}.
Cancel $\ha_{1,Q\iv}(x,y)$ in the second to get \eqref{eq:fm2}.
\end{proof}

\begin{corollary}\label{cor:nonfixbend}
The adjacent crossings satisfy the mate identities along the nonfixed strand.
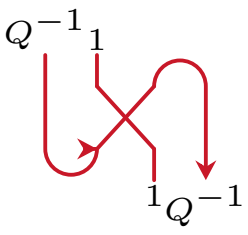

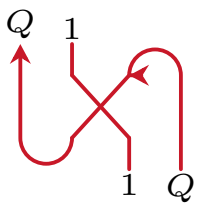





\begin{flow}
\RR[x=r,c=r,a=rr,E={1,Q^{-1};Q^{-1},1}]\eq\X[x=r,E={1,Q^{-1};Q^{-1},1}]\nx\RR[x=r,c=r,a=ll,E={1,Q;Q,1}]\eq\X[x=r,E={1,Q;Q,1}]\nx\text{hence}\quad\KU[c=r,tl=i,tr=j]{r}\eq\KU[c=r,tl=i,tr=j]{l}\nx\KA[c=r,bl=j,br=i]{l}\eq\KA[c=r,bl=j,br=i]{r}\quad(\{i,j\}=\{1,Q^{\pm1}\}).
\end{flow}
\end{corollary}
\begin{proof}
The first mate uses the unlabelled adjunction. In the second,
naturality moves the cup label past the crossing and the cap.
The transports across the two joined strands cancel by
Lemma~\ref{lem:transport}, leaving the ratio
$b_{V,Q}(x_2)/b_{FV,Q}(x_2)=S_{10}(x_2,x_1)\iv$. Thus
\begin{flow}
\RR[x=r,c=r,a=rr,E={1,Q^{-1};Q^{-1},1}]\eq\ha_{Q,1}(x_2\iv,x_1)\X[low,E={1,Q^{-1};Q^{-1},1}]\eq\ha_{1,Q\iv}(x_1,x_2)\X[low,E={1,Q^{-1};Q^{-1},1}]\nx\RR[x=r,c=r,a=ll,E={1,Q;Q,1}]\eq\frac{\ha_{Q\iv,1}(x_2\iv,x_1)}{S_{10}(x_2,x_1)}\X[low,E={1,Q;Q,1}]\eq\ha_{1,Q}(x_1,x_2)\X[low,E={1,Q;Q,1}].
\end{flow}
Indeed, by \eqref{eq:fb1}--\eqref{eq:fm1} and Proposition~\ref{prop:Sj0},
\begin{flow}
\ha_{1,Q\iv}(x,y)\eq L_1^-(x,y)\ha_{1,Q}(x\iv,y\iv)\eq L_1^-(x,y)L_1^+(x,y\iv)\ha_{Q,1}(y\iv,x)\eq\ha_{Q,1}(y\iv,x)\nx
\ha_{Q\iv,1}(y\iv,x)\eq\frac{\ha_{1,Q\iv}(x\iv,y\iv)}{L_1^-(x,y\iv)}\eq L_1^+(x,y)L_1^-(x\iv,y\iv)\ha_{1,Q}(x,y)\eq\frac{L_1^+(x,y)}{L_1^+(x\iv,y)}\ha_{1,Q}(x,y)\eq S_{10}(y,x)\ha_{1,Q}(x,y).
\end{flow}
Apply Lemma~\ref{lem:fixbend} and straighten a snake. The scalars in
\eqref{eq:arrows} cancel by \eqref{eq:gammashift} at the fixed neighbour.
\end{proof}

\subsubsection{Colours away from the fixed vertex}\label{sec:away}
Let $j=Q^k$ with $k>1$. For $x\sim1$ and $y$ on the nonfixed
strand, use the input labels
\begin{equation}\label{eq:hatk}
 \begin{aligned}
 \ha_{1,j}(x,y)&=-\frac{Q(x-y)}{x-Qy},
 &\ha_{j,1}(y,x)&=-\frac{x-y}{Qx-y},\\
 \ha_{1,j\iv}(x,y)&=-\frac{xy-1}{Qxy-1},
 &\ha_{j\iv,1}(y,x)&=-\frac{Q(x-y)^2(Qxy-1)}{(Qx-y)(x-Qy)(xy-1)}.
 \end{aligned}
\end{equation}
All denominators are units. For $r=j,j\iv$ we have
\[
 \ha_{1,r}(x,y)\ha_{r,1}(y,x)
 =\frac{Q(x-y)^2}{(x-Qy)(Qx-y)}=\QH(x,y)\iv .
\]
Thus \eqref{eq:QHblack} gives the identity for the double crossing.

\begin{proposition}\label{prop:awaybend}
These crossings satisfy the mate identities \eqref{eq:rot} for colours $1,Q^{\pm k}$ with $k>1$.
\end{proposition}
\begin{proof}
As in Lemma~\ref{lem:fixbend} and Corollary~\ref{cor:nonfixbend},
it suffices to take the four mates. By \eqref{eq:Aslide},
\eqref{eq:Sj0} and \eqref{eq:hatk},
\[
 \begin{aligned}
 \RR[x=r,c=r,E={j,1;1,j}]
 &=\frac{\ha_{1,j}(x_2\iv,x_1)}{L_k^+(x_2,x_1)}\X[low,E={j,1;1,j}]
 =\X[x=r,E={j,1;1,j}],
 &\RR[x=r,c=r,E={j^{-1},1;1,j^{-1}}]
 &=\frac{\ha_{1,j\iv}(x_2\iv,x_1)}{L_k^-(x_2,x_1)}\X[low,E={j^{-1},1;1,j^{-1}}]
 =\X[x=r,E={j^{-1},1;1,j^{-1}}],\\
 \RR[x=r,c=r,a=rr,E={1,j^{-1};j^{-1},1}]
 &=\ha_{j,1}(x_2\iv,x_1)\X[low,E={1,j^{-1};j^{-1},1}]
 =\X[x=r,E={1,j^{-1};j^{-1},1}],
 &\RR[x=r,c=r,a=ll,E={1,j;j,1}]
 &=\cR(x_2,x_1)\ha_{j\iv,1}(x_2\iv,x_1)\X[low,E={1,j;j,1}]
 =\X[x=r,E={1,j;j,1}].
 \end{aligned}\qedhere
\]
\end{proof}
The braid relation is proved in Section~\ref{sec:comparison}.


\subsection{The half-integral spectrum}\label{sec:half}
\subsubsection{Weights and parity}
Let $I=qQ^\Z$, $J=\{qQ^a\mid a\ge0\}$ and $\delta_i=\delta_{i,q}$ for $i\in J$.
For a simple object $L$ put $a=\deg m_L$, $\ba a=a\bmod2\in\{0,1\}$,
$M=m_L(0)$ and $(s,b)=(s_L,b_L)$. By \eqref{eq:OL},
\[
 M=(-1)^a\prod_{i\in J}i^{\eps_i(L)-\eps_{i\iv}(L)},\qquad
 M/t_L=sq^{(s+b)/2},\qquad s=b(-1)^a .
\]
Since $M\in(-1)^a q^{a+2\Z}$, we have $t_L\in bq^{2\Z+1}$.

\begin{hypothesis}\label{hyp:tL}
In the half-integral case we assume $t_L\in q^{2\Z+1}$ for every simple object $L$.
\end{hypothesis}
The two signs give $G$-stable summands since $t_{GV}=G(t_V)$.
On the summand with $b=-1$ the involution
$(X,T,t)\mapsto(X\iv,-T\iv,-t\iv)$ in the proof of
Corollary~\ref{cor:cyc-other} gives $t'_L=-t_L\iv\in q^{2\Z+1}$.
We retain the sign to recover the original action.

For either sign put $R_r(u)=(u-r)/(u-r\iv)$ and
\[
 \begin{aligned}
 h_i&=\ord_{u=i}\cO_L(u)
     =\eps_{i\iv}(L)-\eps_i(L)-\tfrac{1-s}{2}\delta_i,
 &d_i&=\ord_{u=i}(p_-\cO_L)=h_i+\delta_i,\\
 \la&=\nu(L)=-\sum_{i\in J}h_i\ba\Lambda_i,
 &C_\la&=\prod_{i\in J}i^{h_i}.
 \end{aligned}
\]
Call $\nu$ \emph{even} if $\sum_{i\in J}\nu_i$ is even.
The \emph{even subcategory} of $\Ui$ is the full $2$-subcategory
on these weights. It is a union of weight components, since
$\sum_{a\ge0}(2a+1)\nu_{qQ^a}$ has the same parity and is invariant
under root shifts. Indeed, $\ba\al_q=3\ba\Lambda_q-\ba\Lambda_{qQ}$,
the other positive roots give second differences, and
$\ba\al_{j\iv}=-\ba\al_j$. Let $\cM_\nu$ be the full subcategory
supported on the central blocks of weight $\nu$ as in Section~\ref{sec:kauffman}.

\begin{lemma}\label{lem:weights}
Under Hypothesis~\ref{hyp:tL}, $\la=\nu(L)$ is even and
$G[j]\cM_\nu\subseteq\cM_{\nu-\ba\al_j}$ for $j\in I$. Moreover,
\[
 C_\la=(qt_L)\iv,\qquad
 \cO_L(u)=\cO_\la(u):=\frac{1}{qC_\la}R_{-q}(u)
                              \prod_{i\in J}R_i(u)^{h_i}.
\]
\end{lemma}
\begin{proof}
Pairing inverse roots in \eqref{eq:OL} gives, for either sign,
\[
 C_\la=\frac{(-1)^a q^{-(1-s)/2}}{M},\qquad
 \sum_i h_i\equiv a-\tfrac{1-s}{2}\pmod2,\qquad
 \cO_L=t_L R_{-q}^{(1+b)/2}\prod_i R_i^{h_i}.
\]
Thus
\[
 \begin{array}{c|cccc}
 b & (1-s)/2 & \sum_i h_i\bmod2 & t_L &
             \text{factor of }n_L\text{ outside }I\\ \hline
  1 & \ba a   &0 &(qC_\la)\iv &u+q\\
 -1 & 1-\ba a &1 &-C_\la\iv   &u+q\iv
 \end{array}
\]
In the first case \eqref{eq:nbar} gives, for $i\in J$,
\[
 \phi_i(L):=\ord_{u=i}n_L=\ord_{u=i\iv}m_L+(1-\ba a)\delta_{i,q},
 \qquad \phi_q(L)-\eps_{q\iv}(L)=1-\ba a .
\]
For the parity calculation in the additive case see
\cite[Corollary~4.27]{GRS3}.

On a nonzero $G[j]V$ with $V$ primary of character $\cO_\la$,
\eqref{eq:transport} gives the character $\cO_\la(u)\cR(u,j)$.
Since $\ord_{u=i}\cR(u,j)=c_{ij}-c_{i\iv,j}$, the weight shift
follows from \eqref{eq:nui} and Lemma~\ref{lem:finite}.
\end{proof}

\subsubsection{The oriented generators}
From now on we index nonfixed strands on both chains by spectral values.
For $i\in J$ write $E_i=G[i]$, $F_i=G[i\iv]$, where
\[
 (J,\delta_i)=
 \begin{cases}
 (Q^{\Z_{>0}},0),& I=Q^\Z,\\
 (qQ^{\Z_{\ge0}},\delta_{i,q}),& I=qQ^\Z .
 \end{cases}
\]
Thus $E_{Q^k},F_{Q^k}$ replace $E_k,E_{-k}$ for $k>0$.
Use \eqref{eq:bVi} and \eqref{eq:redarrow} for the labels and adjunctions.
The unoriented dot of colour $r$ is $\chi_r(x)$, so the downward
dot of colour $i\iv$ is $-\chi_{i\iv}(x)=\chi_i(x\iv)$.
Use $D_{ij}$ and the adjacent labels $a_{ij}$ of \eqref{eq:aij} on
both chains. For $i,j\in J$ set
\begin{flown}{eq:aall}
a_{ij}(x,y)\eq-\frac{x-y}{q\iv x-qy}\quad(c_{ij}=0)\nx A_i(x,y)\eq\frac{i\,D_{ii}(x,y)}{qx-q\iv y}\nx
\X[x=r,a=uu,E={i,i;i,i}]\eq\X[E={i,i;i,i},low={A_i(x_1,x_2)}]\pl q\iv\II[bl=i,br=i,mid={A_i(x_1,x_2)}]\nx\X[x=r,a=uu,E={i,j;j,i}]\eq\X[E={i,j;j,i},low={a_{ij}(x_1,x_2)}]\quad(i\ne j).
\end{flown}
Take the mates in \eqref{eq:arrcross}, inverting the spectral
label on each bent strand. For the additive generators and bubbles
see \cite[Definitions~5.7 and~5.9, Lemmas~5.4 and~5.5]{GRS3}.

\subsubsection{Transport along a nonfixed strand}
By \eqref{eq:transport},
\[
 \cR(u,x)=\frac{(u-x)^2(ux-Q)(ux-Q\iv)}
                {(ux-1)^2(u-Qx)(u-Q\iv x)}=\cR(x,u).
\]
For $i,j\in J$ set
\begin{flown}{eq:Sij}
S_{ij}(u,x)\eq\frac{(\chi_i(u)-\chi_j(x))^{c_{ij}}\,(\chi_i(u)+\chi_j(x))^{\delta_{ij}\delta_i}}{\cR(u,x)}\nx S_{ij}(u,x)\eq(-1)^{c_{ij}}S_{ji}(x,u).
\end{flown}

\begin{lemma}\label{lem:transport}
For $i,j\in J$, $S_{ij}(u,x)$ is a unit at $(i,j)$ and
\begin{flow}
b_{E_jV,i}(u)\,\I[bl=j]\eq\I[bl=j,dl={S_{ij}(u,x)}]\,b_{V,i}(u)\nx b_{F_jV,i}(u)\,\I[bl={j^{-1}}]\eq\I[bl={j^{-1}},dl={S_{ij}(u,x^{-1})^{-1}}]\,b_{V,i}(u).
\end{flow}
\end{lemma}
\begin{proof}
Write $H_{V,i}(u)=t_{V,i}(u)/(u-i)^{\eps_i(V)}$.
Then $d_{V,i}=\deg H_{V,i}$ and
$\ka_{V,i}=(-2i)^{d_{V,i}}/H_{V,i}(-i)$.
Multiplication of $H_{V,i}$ by $u-r$, $r\sim i$, multiplies
$i^{-d_{V,i}-1}\ka_{V,i}s_i(u)^{-d_{V,i}-2}$ in \eqref{eq:bVi} by
\begin{flown}{eq:oneroot}
\frac1i\,\frac{-2i}{-i-r}\,\frac{2i}{u+i}\eq\frac{4i}{(u+i)(r+i)}\eq\frac{\chi_i(u)-\chi_i(r)}{u-r}.
\end{flown}
A denominator contributes the inverse factor. For $x\sim j$, clear
denominators in \eqref{eq:transport} and compare monic primary factors
at $i$ over the local coefficient algebra. The multipliers of
$H_{V,i}$ and $m_{V,i}/n_{V,i}$ on $E_jV$ are respectively
\[
 P_{ij}(u,x)=(u-ix/j)^{c_{ij}}(u-Q/x)^{\delta_{ij}\delta_i},
 \qquad P_{ij}(u,x)/\cR(u,x).
\]
By \eqref{eq:oneroot} each $u-r$ in $P_{ij}$ is replaced by
$\chi_i(u)-\chi_i(r)$. Since
$\chi_i(ix/j)=\chi_j(x)$, $\chi_q(Q/x)=-\chi_q(x)$ and $t_{GV}=G(t_V)$,
the multiplier of $b_{V,i}$ is $S_{ij}$. It is a unit by
\eqref{eq:oneroot}, as all remaining factors of $\cR$ are units at
$(i,j)$. The second formula follows from $\cR(u,x\iv)=\cR(u,x)\iv$.
\end{proof}
Cancel $(u-x)^2$ in $S_{ii}(u,x)$ before setting $x_1=x_2\iv$
on the left cup. Then\nopagebreak



\begin{flown}{eq:Ci}
\CU[c=r,a=l,tl=i,tr={i^{-1}}]\Big|_V\eq\CU[tl=i,tr={i^{-1}},dl={b_{F_iV,i}(x)^{-1}}]\Big|_V\eq\CU[tl=i,tr={i^{-1}},mid={S_{ii}(x_1,x_2^{-1})\,b_{V,i}(x_1)^{-1}}]\Big|_V\eq\CU[tl=i,tr={i^{-1}},dl={S_i^{\Delta}(x)\,b_{V,i}(x)^{-1}}]\Big|_V\nx
S_i^{\Delta}(u)\,:=\,S_{ii}(u,u)\eq\frac{(u-u\iv)^2(u-Qu)(u-Q\iv u)}{(u-Q/u)(u-Q\iv/u)}\chi_i'(u)^2(2\chi_i(u))^{\delta_i}\eq-\frac{\ze^2u^2(u^2-1)^2}{(u^2-Q)(u^2-Q\iv)}\chi_i'(u)^2(2\chi_i(u))^{\delta_i}.
\end{flown}
At $i=q$ we use $2\chi_q(u)/(u^2-Q)=4/(u+q)^2$.

\subsection{The two oriented bubbles}
On either chain fix $i\in J$ and write
$\eps_i=\eps_i(V)$, $\phi_i=\phi_i(V)$ and $d_i=\phi_i-\eps_i$.
Set
\begin{flown}{eq:HVi}
P^+_{V,i}(z)\eq\frac{(2-z)^{\phi_i}\,t_{V,i}(i\,h(z))}{(-1)^{\phi_i}\,t_{V,i}(-i)}\nx\cH_{V,i}(z)\eq z^{-\eps_i}P^+_{V,i}(z).
\end{flown}

\subsubsection{The two labels and a change of variable}
\begin{lemma}\label{lem:legs}
Put $L_V^-(u)=-u^{-2}L_V^+(u\iv)$. For $g(u)\in R_V[[u-i]]$ we have
\begin{flown}{eq:legs}
\OO[rr=i,dr=g(x)]\Big|_V\eq\cf{g(u)L_V^+(u)}{(u-i)\iv}\nx\OO[l=i,dl=g(x)]\Big|_V\eq\cf{g(u)L_V^-(u)}{(u-i)\iv}\nx L_V^-(u)\eq-\frac{(u^2-Q)(u^2-Q\iv)}{\ze^2u^2(u^2-1)^2L_V^+(u)}.
\end{flown}
\end{lemma}
\begin{proof}
The first identity is \eqref{eq:close}. Move $g$ to the right leg
and use $v=u\iv$ in Lemma~\ref{lem:residue} below to obtain
\[
 \cf{g(v\iv)L_V^+(v)}{(v-i\iv)\iv}
   =\cf{-u^{-2}g(u)L_V^+(u\iv)}{(u-i)\iv}.
\]
Now apply \eqref{eq:recip} and \eqref{eq:DV}, using
$p_-(u)p_-(u\iv)=-u^{-2}(u^2-Q)(u^2-Q\iv)$.
\end{proof}

\begin{lemma}\label{lem:residue}
Let $R$ be a commutative $\mathbb Q$-algebra,
$\psi\in vR[[v]]$ with $\psi'(0)\in R^\times$, and $F\in R((w))$. Then
\[
 \cf{F(w)}{w\iv}=\cf{F(\psi(v))\psi'(v)}{v\iv}.
\]
\end{lemma}
\begin{proof}
It suffices to take $F(w)=w^n$. For $n\ne-1$,
$\psi^n\psi'=(\psi^{n+1}/(n+1))'$ has zero residue.
For $n=-1$, $\psi'/\psi-v\iv=(\psi/v)'/(\psi/v)$ is regular.
\end{proof}

\begin{lemma}\label{lem:monic}
The polynomial $P^+_{V,i}(z)$ is monic of degree $\phi_i$, and
\begin{flown}{eq:bL}
b_{V,i}(u)\,L_V^+(u)\eq\chi_i'(u)\,\cH_{V,i}(\chi_i(u)).
\end{flown}
\end{lemma}
\begin{proof}
Clearing denominators in $t_{V,i}(ih(z))$ gives leading coefficient
$(-1)^{\phi_i}t_{V,i}(-i)$, a unit since $\ba t_{V,i}=(u-i)^{\phi_i}$.
In particular $\ba P^+_{V,i}=z^{\phi_i}$. As
$2-\chi_i(u)=2/s_i(u)$ and $\chi_i(u)=(u-i)/(i s_i(u))$, we get
\[
 \cH_{V,i}(\chi_i(u))=
 \ka_{V,i}\, i^{-d_i}s_i(u)^{-d_i}
                  \frac{t_{V,i}(u)}{(u-i)^{\eps_i}}.
\]
Multiply by $\chi_i'(u)=1/(i s_i(u)^2)$ and use
\eqref{eq:DV} and \eqref{eq:bVi}.
\end{proof}

\subsubsection{The label on the cap}
\begin{proposition}\label{prop:plus}
For $r\ge0$ we have

\begin{flow}
\OO[c=r,a=l,ydr=r,rr=i]\Big|_V\eq\cf{\cH_{V,i}(v)}{v^{-r-1}}.
\end{flow}
In particular, the value is $0$ for $r<-d_i-1$ and $1$ for $r=-d_i-1$.
\end{proposition}
\begin{proof}
By \eqref{eq:redarrow}, \eqref{eq:legs} and \eqref{eq:bL}, with
$v=\chi_i(u)$ in Lemma~\ref{lem:residue},
\begin{flow}
\OO[c=r,a=l,ydr=r,rr=i]\Big|_V\eq\OO[rr=i,dr={\chi_i(x)^r\,b_{V,i}(x)}]\Big|_V\eq\cf{\chi_i(u)^r\,b_{V,i}(u)L_V^+(u)}{(u-i)\iv}\eq\cf{v^r\cH_{V,i}(v)}{v\iv}.
\end{flow}
The leading term of $\cH_{V,i}(v)$ is $v^{d_i}$ by Lemma~\ref{lem:monic}.
\end{proof}

\subsubsection{The label on the cup}
\begin{proposition}\label{prop:minus}
For $r\ge0$ we have

\begin{flow}
\OO[c=r,a=r,ydl=r,l=i]\Big|_V\eq\Cf{\frac{(2v)^{\delta_i}}{\cH_{V,i}(v)}}{v^{-r-1}}.
\end{flow}
In particular, the value is $0$ for $r<d_i-\delta_i-1$
and $2^{\delta_i}$ for $r=d_i-\delta_i-1$.
\end{proposition}
\begin{proof}
By \eqref{eq:Ci}, \eqref{eq:legs} and \eqref{eq:bL},
\[
 \frac{S_i^\Delta(u)L_V^-(u)}{b_{V,i}(u)}
 =\frac{\chi_i'(u)^2(2\chi_i(u))^{\delta_i}}{b_{V,i}(u)L_V^+(u)}
 =\chi_i'(u)\frac{(2\chi_i(u))^{\delta_i}}{\cH_{V,i}(\chi_i(u))}.
\]
Thus, with the same change of variable,

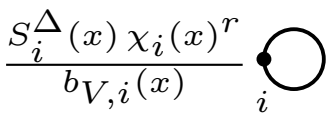
\begin{flow}
\OO[c=r,a=r,ydl=r,l=i]\Big|_V\eq\OO[l=i,dl={\frac{S_i^\Delta(x)\,\chi_i(x)^r}{b_{V,i}(x)}}]\Big|_V\eq\Cf{\frac{\chi_i(u)^r\,S_i^\Delta(u)L_V^-(u)}{b_{V,i}(u)}}{(u-i)\iv}\eq\Cf{\frac{v^r(2v)^{\delta_i}}{\cH_{V,i}(v)}}{v\iv}.
\end{flow}
At $i=q$ the factor $2v$ is $\chi_q(u)+\chi_q(x)$ on the diagonal.
Since $\cH_{V,i}(v)=v^{d_i}(1+N)$ with
$N\in v\iv\fm_V[v\iv]$ nilpotent, the reciprocal is a Laurent
polynomial with leading term $v^{-d_i}$. If $F_iV=0$, then
$L_V^+$ is regular at $i\iv$ by \eqref{eq:DV}, so both residues vanish.
\end{proof}

\subsubsection{The complete bubble series}
For $V\in\cM_\nu$ put $a_i=a_i(\nu)$ and define
\[
 B_i(\nu;z)|_V=a_i\cH_{V,i}(z),\qquad
 B_{\tau i}(\nu;-z)|_V=-\frac{(2z)^{\delta_i}}{a_i\cH_{V,i}(z)} .
\]
By \eqref{eq:arrows}, the oriented circles in
Propositions~\ref{prop:plus} and~\ref{prop:minus} are respectively
$a_i\iv$ and $(-1)^r a_i$ times the unoriented circles of colours
$i$ and $\tau i$. These are precisely the rescalings in \eqref{eq:Hi},
since $(-z)^{-r-1}=(-1)^{r+1}z^{-r-1}$.

By \eqref{eq:nbar}, $d_i=\phi_i-\eps_i=h_i+\delta_i$ on both chains.
As $\vs_i=\ka_i=\delta_i$, $\vs_{\tau i}=0$ and
$h_i=-\nu_i=\nu_{\tau i}$, \eqref{eq:eps} and \eqref{eq:ga} give
\[
 a_i a_{\tau i}=(-1)^{\ka_i+1}t_{\tau i,i}2^{\delta_i}(-1)^{\nu_i}
               =(-1)^{h_i+1}2^{\delta_i}.
\]
Hence the leading terms are $a_i z^{d_i}$ and $a_{\tau i} z^{-h_i}$
for $B_i(\nu;z)$ and $B_{\tau i}(\nu;z)$, respectively. Finally,
\[
 B_i(\nu;z)B_{\tau i}(\nu;-z)=-(2z)^{\delta_i}1_\nu
                             =-R_{i,\tau i}(z,-z)1_\nu .
\]
Replacing $z$ by $-z$ gives the reverse product.
This proves \eqref{eq:lead} and \eqref{eq:prod}.

\subsection{Recovering the half-integral black generators}\label{sec:halfrec}
Let $\cN$ be a nilpotent $2$-subrepresentation of finitely generated
objects in a locally Schurian action of the even subcategory of $\Ui$.
Fix $0\ne V\in\cN_\la$ and put $h_i=-\la_i$. Choose finitely
supported $e_i,f_i\ge0$ such that
$y^{e_i}=0$ on $\sE_iV$ and $y^{f_i}=0$ on $\sF_iV$.
Evaluating \eqref{eq:Hi} on $V$, put
\[
 \begin{aligned}
 P_i^+(z)&=z^{e_i}\cH_i(z),
 &p_i^+&=e_i+h_i+\delta_i,\\
 P_i^-(z)&=2^{-\delta_i}z^{f_i}\cH_i^{\op}(z)
          =z^{f_i+\delta_i}\cH_i(z)\iv,
 &p_i^-&=f_i-h_i .
 \end{aligned}
\]
The negative powers vanish by the dot bounds on the two circles.
Thus $P_i^\pm$ are monic polynomials of degrees $p_i^\pm$ and
\[
 P_i^+(z)P_i^-(z)=z^{e_i+f_i+\delta_i}.
\]
Both factors are units at $z=\pm2$. Define
\begin{equation}\label{eq:halfdef}
 \begin{aligned}
 t_{V,i}(u)&=\frac{(u+i)^{p_i^+}P_i^+(\chi_i(u))}{P_i^+(2)},
 &t_{V,i\iv}(u)&=\frac{(u+i\iv)^{p_i^-}P_i^-(-\chi_{i\iv}(u))}{P_i^-(-2)},\\
 m_V(u)&=\prod_{i\in J}(u-i)^{e_i}(u-i\iv)^{f_i},
 &n_V(u)&=(u+q)\prod_{i\in J}t_{V,i}(u)t_{V,i\iv}(u),\\
 C_\la&=\prod_{i\in J}i^{h_i},
 &\Theta_V&=\prod_{i\in J}(-1)^{p_i^+}\frac{P_i^+(-2)}{P_i^+(2)},\\
 t_V&=(qC_\la\Theta_V)\iv.
 \end{aligned}
\end{equation}
The first formula inverts \eqref{eq:HVi} since $i\,h(\chi_i(u))=u$
and $\chi_i(\infty)=2$. At $u=0$ it gives
$\Theta_V=\prod_i t_{V,i}(0)/(-i)^{p_i^+}$.
In each local factor of the finite-dimensional commutative algebra
generated by the bubble coefficients, the product identity gives
$\ba P_i^\pm=z^{p_i^\pm}$. Hence
\[
 \ba t_{V,i}(u)=(u-i)^{p_i^+},\qquad
 \ba t_{V,i\iv}(u)=(u-i\iv)^{p_i^-},\qquad
 \ba\Theta_V=1,\qquad \ba t_V=(qC_\la)\iv\in q^{2\Z+1}
\]
by evenness of $\la$.

\begin{lemma}\label{lem:exponents}
The rational function $n_V/m_V$, the parameter $t_V$ and the labels $b_{V,i}$ are independent of the annihilating exponents.
\end{lemma}
\begin{proof}
Increasing $e_i$ or $f_i$ by one multiplies $P_i^+$ or $P_i^-$
by $z$, respectively. The corresponding factors of $n_V$ and $m_V$
are multiplied by the same linear polynomial, since
\[
 \frac{(u+i)\chi_i(u)}2=u-i,\qquad
 \frac{(u+i\iv)(-\chi_{i\iv}(u))}{-2}=u-i\iv .
\]
In $\Theta_V$ the extra sign cancels $(-2)/2$.
In \eqref{eq:bVi} the primary quotients and their degrees are
unchanged, as are the complementary ratios.
Taking componentwise maxima compares any two choices and gives
common bounds on the source and target of each morphism.
\end{proof}

\head{The generators.}
Put $G=\bigoplus_{i\in J}(\sE_i\oplus\sF_i)$. For $r\in I$ and
$i,j\in J$ use the unoriented dot $y$ in
\begin{flown}{eq:recT}
\I[bl=r,dr=x]\eq\I[c=r,bl=r,ydr={r\,h(y)}]\nxs\CU[tl={i^{-1}},tr=i]\eq\CU[c=r,a=r,tl={i^{-1}},tr=i]\nxs\CA[bl=i,br={i^{-1}}]\eq\CA[c=r,a=r,bl=i,br={i^{-1}}]\nxs\CU[tl=i,tr={i^{-1}}]\Big|_V\eq\CU[c=r,a=l,tl=i,tr={i^{-1}},dl={b_{\sF_iV,i}(x)}]\Big|_V\nxs\CA[bl={i^{-1}},br=i]\Big|_V\eq\CA[c=r,a=l,bl={i^{-1}},br=i,dr={b_{V,i}(x)^{-1}}]\Big|_V\nx
\X[E={i,i;i,i}]\eq\X[x=r,a=uu,E={i,i;i,i},low={A_i(x_1,x_2)^{-1}}]\mi q\iv\II[bl=i,br=i]\nx\X[E={i,j;j,i}]\eq\X[x=r,a=uu,E={i,j;j,i},low={a_{ij}(x_1,x_2)^{-1}}]\nx\X[E={i,j;i,j}]\eq\frac{\ze x_1}{x_1-x_2}\II[bl=i,br=j,mid]\quad(i\ne j).
\end{flown}
For the other components use \eqref{eq:recip1}, \eqref{eq:recmixed}
and \eqref{eq:same} of Section~\ref{sec:reccross} with its oriented
dots and $\delta_i=\delta_{i,q}$. For example, take the partial mate of
the equal-colour crossing in \eqref{eq:recT}. Its identity term
becomes a cup--cap. On $(i,i\iv)\to(i\iv,i)$ the identity in the skein
relation vanishes, giving
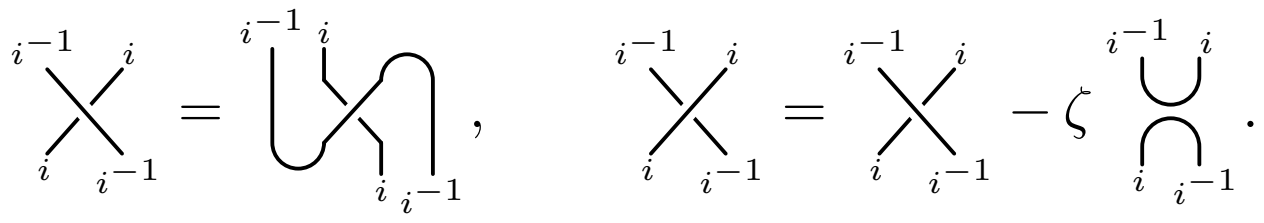
\begin{flow}
\X[x=n,E={i,i^{-1};i^{-1},i}]\eq\RR[x=p,E={i,i^{-1};i^{-1},i}]\nx\X[E={i,i^{-1};i^{-1},i}]\eq\X[x=n,E={i,i^{-1};i^{-1},i}]\mi\ze\,\CC[nj,E={i,i^{-1};i^{-1},i}].
\end{flow}
Sum the listed components, including those between distinct reciprocal
pairs. All others vanish.

\begin{theorem}[Half-integral comparison]\label{thm:half}
Suppose $q$ has infinite order.
\begin{enumerate}[label=(\roman*)]
\item On a locally Schurian module category or a locally finite
Abelian category, an affine Kauffman action with spectrum in
$I_{1/2}$ satisfying Hypothesis~\ref{hyp:tL} gives a generalized
nilpotent $2$-representation of the even subcategory of $\Ui$.
It is nilpotent on finitely generated objects, hence on the whole
category in the locally finite Abelian case.
\item Conversely, on the nilpotent $2$-subrepresentation $\cN$
of finitely generated objects fixed at the start of Section~\ref{sec:halfrec},
the recovered generators give an $\AK$-action with spectrum in $I_{1/2}$.
\end{enumerate}
\end{theorem}

We prove Theorem~\ref{thm:half} in Section~\ref{sec:comparison}
as the half-integral case of Theorem~\ref{thm:actions}.
There we verify the black relations in the completed red category,
including the braid relation and the mixed relations at $q,q\iv$,
and identify the inverse on generators.

\section{Type A comparison and reconstruction}\label{sec:rec}
\subsection{Two coordinates on the upward strands}\label{sec:typeA}
\subsubsection{The linear and the Cayley coordinates}
Let $e=\infty$ and $J=Q^{\Z_{>0}}$ or $qQ^{\Z_{\ge0}}$. Put $E_i=G[i]$ for $i\in J$.
Since $J\cap J\iv=\varnothing$, the cup--cap vanishes on
$\bigoplus_{i,j\in J}E_iE_jV$. By the two dot slides, a nondiagonal
component of the crossing interchanges the colours. Thus on this
sum we have the affine Hecke relations
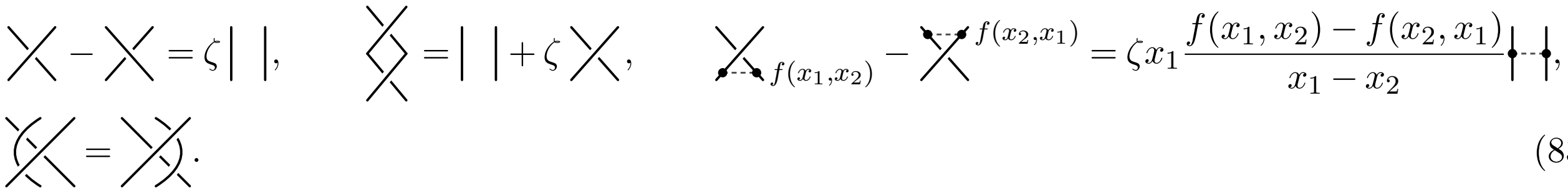
\begin{flown}{eq:hecke}
\X\mi\X[x=n]\eq\ze\,\II\nx\XX[x=pp]\eq\II\pl\ze\,\X\nx\X[low={f(x_1,x_2)}]\mi\X[up={f(x_2,x_1)}]\eq\ze x_1\frac{f(x_1,x_2)-f(x_2,x_1)}{x_1-x_2}\II[mid]\nx\BR[x=p]{l}\eq\BR[x=p]{r}.
\end{flown}
The divided difference is taken before evaluation. We use blue for the
linear dot $z=x/i-1$ of \cite{BSW1,BSW2} and red for $y=\chi_i(x)$.
On $(i,j)$ put $z_1=x_1/i-1$ and $z_2=x_2/j-1$. Then
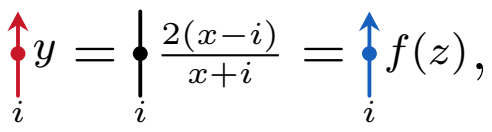
\begin{flown}{eq:zcoord}
\I[c=r,a=u,bl=i,ydr=y]\eq\I[bl=i,dr={\frac{2(x-i)}{x+i}}]\eq\I[c=b,a=u,z,bl=i,dr={f(z)}]\nx f(z)\eq\frac{2z}{2+z}\nx1+\frac z2\eq\frac{x+i}{2i}\eq\frac1{1-y/2}\nx D_{ij}(x_1,x_2)\eq\Bigl(1+\frac{z_1}2\Bigr)\Bigl(1+\frac{z_2}2\Bigr)\nx z_1-z_2\eq\frac{y_1}{1-y_1/2}-\frac{y_2}{1-y_2/2}\eq D_{ij}(x_1,x_2)\,(y_1-y_2).
\end{flown}
Keep the black right adjunction. In the positive crossing convention
the linear generators of \cite[Theorem~4.11]{BSW1} and
\cite[(8.19)--(8.21)]{BSW2} take the form
\begin{flown}{eq:linear}
\X[x=b,a=uu,E={i,i;,}]\eq\X[E={i,i;i,i},low={\frac{i}{qx_1-q^{-1}x_2}},sh=.86]\pl q\iv\II[bl=i,br=i,mid={\frac{i}{qx_1-q^{-1}x_2}}]\nx\X[x=b,a=uu,E={i,j;,}]\eq\begin{cases}\X[E={i,j;j,i},low={\frac{x_1-x_2}{qj}},sh=.86],&i=Qj,\\-\,\X[E={i,j;j,i},low={\frac{x_1-x_2}{q^{-1}x_1-qx_2}},sh=.86],&i\notin\{j,Qj\}.\end{cases}
\end{flown}
By \eqref{eq:aij} and \eqref{eq:aall},
\begin{flown}{eq:redblue}
\X[x=r,a=uu,E={i,j;,}]\eq\X[x=b,a=uu,E={i,j;,},z,low={\gamma_{ij}(x_1,x_2)}]\nx\gamma_{ii}\eq D_{ii}\nx\gamma_{ij}\eq D_{ij}\iv\quad(j=Qi)\nx\gamma_{ij}\eq1\quad\text{otherwise}.
\end{flown}

\subsubsection{Completing the dot algebras}
Fix $\al=\sum_{j\in J}n_j\al_j$ of height $n$.
Let $R_\al(z)$ be the quiver Hecke algebra on $J$ with linear dots
and polynomials $Q_{ij}$ of Section~\ref{sec:weights}. Let $H_\al$
be the affine Hecke algebra on $n$ strands with relations \eqref{eq:hecke}.
For $\bi=(i_1,\dots,i_n)$ of content $\al$ and $e_r$ the elementary
symmetric functions, put
\[
 \begin{aligned}
 \fm_0&=(e_r(z))_{r=1}^n,
 &\hR_\al(z)&=\varprojlim_N R_\al(z)/\fm_0^N R_\al(z),\\
 \fm_\al&=(e_r(X)-e_r(\bi))_{r=1}^n,
 &\hH_\al&=\varprojlim_N H_\al/\fm_\al^N H_\al .
 \end{aligned}
\]
The two ideals are taken in the symmetric polynomial and symmetric
Laurent polynomial rings, respectively. Both act centrally.

\begin{lemma}\label{lem:BK}
There is an isomorphism $\varphi:\hR_\al(z)\to\hH_\al$ which sends the idempotent of $\bi$ to the spectral projection of $\bi$, the blue dot on a strand of colour $i$ to $x/i-1$, and the blue crossings to \eqref{eq:linear}.
\end{lemma}
\begin{proof}
Suppose $n>0$, the case $n=0$ being clear. The two completed dot
algebras are identified by $z_r=X_r/i_r-1$ on $\bi$. Write
\[
 D=\prod_{\operatorname{cont}(\bi)=\al}D_{\bi},\qquad
 D_{\bi}=\C[[X_1-i_1,\ldots,X_n-i_n]],\qquad
 K=\prod_{\bi}\operatorname{Frac}(D_{\bi}).
\]
Indeed, $z_r^n\in\fm_0\C[z_1,\ldots,z_n]$, and modulo $\fm_\al$
each $X_r$ is a root of $\prod_s(t-i_s)$. Thus the quotient of the Laurent
polynomial ring by $\fm_\al$ is finite dimensional. Its points are
the distinct permutations of $\bi$ and its radical is nilpotent.
The Chinese remainder theorem now gives $D$.

Let $s_r$ interchange the variables and colours in positions $r,r+1$.
On the output component $\bi$ of $K$ put
\[
 T_r=a_{r,r+1}+b_{r,r+1}s_r,\qquad
 a_{rt}=\frac{\ze X_r}{X_r-X_t},\qquad
 b_{rt}=\begin{cases}
 q-a_{rt}&i_r=i_t,\\
 -q\iv-a_{rt}&i_r\ne i_t.
 \end{cases}
\]
These operators preserve $D$ since for equal colours
$T_r=qs_r+a_{r,r+1}(1-s_r)$. The slide in \eqref{eq:hecke} is
immediate. For the quadratic and braid relations use
\[
 a_{rt}+a_{tr}=\ze,\qquad b_{rt}b_{tr}=1+\ze a_{rt}-a_{rt}^2.
\]
Moving the permutations to the right gives
\[
 \begin{aligned}
 T_1^2&=1+\ze T_1,\\
 T_1T_2T_1-T_2T_1T_2
 &=\bigl(a_{12}a_{23}-a_{13}(a_{12}+a_{23}-\ze)\bigr)(T_1-T_2)=0 .
 \end{aligned}
\]

For $v=z$ or $y$ and $g$ supported on input colours $(i,j)$,
define in the output coordinates
\[
 B_r(v)g=
 \begin{cases}
 \dfrac{g-s_rg}{v_r-v_{r+1}}&i=j,\\[4pt]
 p_{ij}(v_r,v_{r+1})s_rg&i\ne j,
 \end{cases}
 \qquad
 p_{ij}(a,b)=\begin{cases}a-b&i=Qj,\\1&\text{otherwise}.\end{cases}
\]
The operators in \eqref{eq:linear} are $B_r(z)$. Indeed, take
$x=X_r$, $x'=X_{r+1}$ and $b=b_{r,r+1}$. Reading the labels on
the input and the coefficients on the output gives
\[
 \begin{aligned}
 (T_r+q\iv)\frac{i}{qx-q\iv x'}
   &=\frac{i}{x-x'}(1-s_r) &&(i=j),\\
 b\frac{x'-x}{qj}&=\frac{x}{j}-\frac{x'}{i} &&(i=Qj),\\
 -b\frac{x'-x}{q\iv x'-qx}&=1 &&(i\notin\{j,Qj\}).
 \end{aligned}
\]

For $B_r=B_r(v)$ the dot slides follow from the definition, and
$B_1^2=0$ for equal colours. Otherwise
\[
 B_1^2=p_{ji}(v_1,v_2)p_{ij}(v_2,v_1)=Q_{ij}(v_1,v_2).
\]
For three equal colours both braid words give
$\sum_{w\in\fS_3}(-1)^{\ell(w)}w/\prod_{1\le r<t\le3}(v_r-v_t)$.
For distinct colours they have the same three factors. If just two
neighbouring colours coincide, the product of the other two factors
is symmetric in their variables and commutes with the divided difference.
On $(i,j,i)$ with $i\ne j$, put
$P=p_{ji}(v_1,v_2)p_{ij}(v_2,v_3)$. Expanding the middle crossing gives
\[
 \begin{aligned}
 (v_1-v_3)B_1B_2B_1&=Q_{ij}(v_1,v_2)-P s_{13},\\
 (v_1-v_3)B_2B_1B_2&=Q_{ij}(v_3,v_2)-P s_{13}.
 \end{aligned}
\]
Here $s_{13}=(13)$. Subtracting gives
\[
 B_1B_2B_1-B_2B_1B_2
 =\frac{Q_{ij}(v_1,v_2)-Q_{ij}(v_3,v_2)}{v_1-v_3}
 =\begin{cases}
  1&j=Qi,\\
  -1&i=Qj,\\
  0&\text{otherwise}.
 \end{cases}
\]

Choose one reduced word for each permutation. In either algebra
the corresponding products span over the right dot algebra by the
dot slides, quadratic relations and braid moves with shorter correction
terms. In each representation the product for $w$ has leading term
$c_w w$ with $c_w\in K^\times$, all other permutations having smaller
length. The permutations are independent over $K$ on $D$. Indeed,
for $L=\sum_r rX_r$, evaluation on $1,L,\ldots,L^{n!-1}$ gives the
Vandermonde matrix on the distinct $w(L)$ in each component.
Since $w d=w(d)w$ for $d\in D$, the products are independent over
the right dot algebra. Completing the resulting finite free modules
gives one copy of $D$ per permutation. The same argument over $D$
proves faithfulness after completion.

The dot identification and \eqref{eq:linear} therefore give a
continuous homomorphism. The labels in \eqref{eq:linear} are units
on the indicated inputs, since $q\iv x-qx'$ occurs in a denominator
only for $i\ne Qj$.
For $i\ne j$ the diagonal component of $T_r$ is $a_{r,r+1}$.
Thus all $T_r$ are recovered.
The surjection between free right $D$-modules of rank $n!$ is an
isomorphism.
\end{proof}

\subsubsection{The ordinary type A relations}
\begin{proposition}\label{prop:typeA}
On the positive nonfixed strands the red upward crossings satisfy the quiver Hecke relations
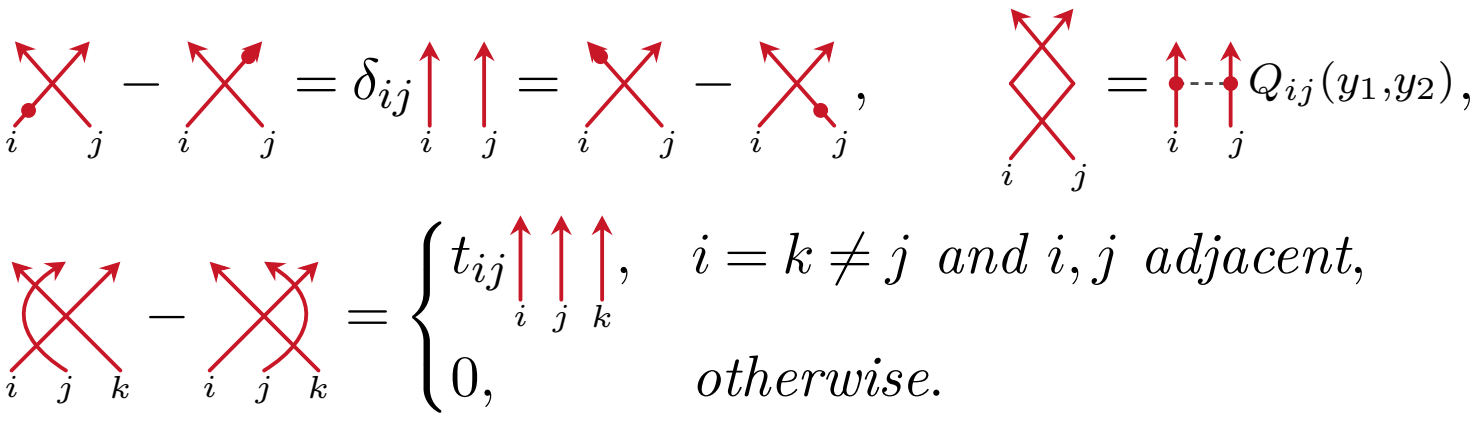
\begin{flow}
\X[x=r,a=uu,ydbl,E={i,j;,}]\mi\X[x=r,a=uu,ydtr,E={i,j;,}]\eq\delta_{ij}\II[c=r,a=uu,bl=i,br=j]\eq\X[x=r,a=uu,ydtl,E={i,j;,}]\mi\X[x=r,a=uu,ydbr,E={i,j;,}]\nx\XX[x=rr,a=uu,E={i,j;,}]\eq\II[c=r,a=uu,y,bl=i,br=j,mid={Q_{ij}(y_1,y_2)}]\nx
\BR[a=u,bl=i,br=j,tl=k]{l}\mi\BR[a=u,bl=i,br=j,tl=k]{r}\eq\begin{cases}t_{ij}\III[c=r,a=u,bl=i,br=j,tl=k],&i=k\ne j\text{ and }i,j\text{ adjacent},\\0,&\text{otherwise}.\end{cases}
\end{flow}
Here $t_{ij}=(-1)^{\bone_{i=Qj}}$ and $Q_{ij}$ is as in
Section~\ref{sec:weights}. Conversely, on either positive chain the
black generators \eqref{eq:recT} satisfy \eqref{eq:hecke}.
\end{proposition}
\begin{proof}
In the faithful representations of Lemma~\ref{lem:BK} set
\[
 w_r=1+z_r/2,\qquad W_{\bi}=\prod_{r<t,\ i_t=Qi_r}w_rw_t,
 \qquad D_{ij}=w_rw_{r+1}\quad((i_r,i_{r+1})=(i,j)).
\]
For $i=j$, $W_{\bi}$ is $s_r$-invariant and
$B_r(y)=D_{ii}B_r(z)$ by \eqref{eq:zcoord}. For $i\ne j$,
\[
 \frac{W_{s_r\bi}}{s_r(W_{\bi})}=
 \begin{cases}
 D_{ij}& i=Qj,\\
 D_{ij}\iv& j=Qi,\\
 1&\text{otherwise}.
 \end{cases}
\]
Since $D_{ij}(y_r-y_{r+1})=z_r-z_{r+1}$, in all cases
\[
 W B_r(y) W\iv=B_r(z)\,\gamma_{ij}(X_r,X_{r+1}).
\]
This is precisely \eqref{eq:redblue}, so conjugation gives all three
relations. As $z=2y/(2-y)$ and the $\gamma_{ij}$ are units, the change
of generators is invertible. Its inverse sends $x$ to $i\,h(y)$.
Solving \eqref{eq:aij} and \eqref{eq:aall} for the black crossings
and using the diagonal component $\ze x_1/(x_1-x_2)$ for $i\ne j$
gives \eqref{eq:recT}.
\end{proof}

\begin{corollary}\label{cor:theta}
For $e=\infty$, $\theta(x)=q\iv x$ identifies the ordinary type $A$
formulas on the two chains
\[
 Q\longrightarrow Q^2\longrightarrow Q^3\longrightarrow\cdots,
 \qquad q\longrightarrow qQ\longrightarrow qQ^2\longrightarrow\cdots .
\]
\end{corollary}
\begin{proof}
For $c=q\iv$ and $i\ne j$, \eqref{eq:aij} and \eqref{eq:aall} give
\[
 \chi_{ci}(cx)=\chi_i(x),\qquad
 a_{ci,cj}(cx,cy)=a_{ij}(x,y),\qquad A_{ci}(cx,cy)=A_i(x,y).
 \qedhere
\]
\end{proof}
\begin{remark}
For $3\le e=\ord(Q)<\infty$, Lemma~\ref{lem:BK} and
Proposition~\ref{prop:typeA} apply to upward strands in any
$J$ with $J\cap J\iv=\varnothing$. Indeed, $e\ge3$ separates $i=Qj$ from $j=Qi$.
\end{remark}

\subsubsection{The coordinate factor on a left cup or cap}
With the notation of \eqref{eq:bVi} put
\[
 d_i=\phi_i-\eps_i,\qquad z=u/i-1,\qquad
 H_i^{\mathrm L}(z)=i^{-d_i}\frac{t_{V,i}(i(1+z))}{(iz)^{\eps_i}} .
\]
The left adjunction in \eqref{eq:redarrow} factors as follows.
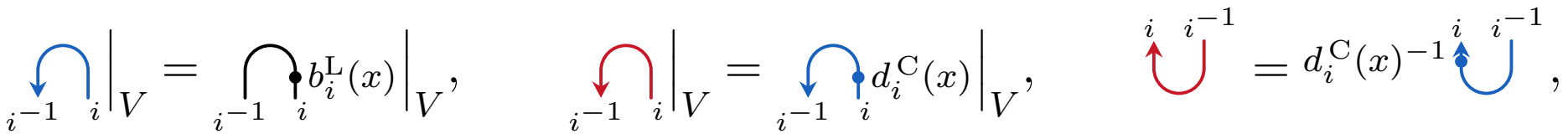
\begin{flow}
\CA[c=b,a=l,bl={i^{-1}},br=i]\Big|_V\eq\CA[bl={i^{-1}},br=i,dr={b_i^{\mathrm L}(x)}]\Big|_V\nx\CA[c=r,a=l,bl={i^{-1}},br=i]\Big|_V\eq\CA[c=b,a=l,bl={i^{-1}},br=i,z,dr={d_i^{\,\mathrm C}(x)}]\Big|_V\nx\CU[c=r,a=l,tl=i,tr={i^{-1}}]\eq\CU[c=b,a=l,tl=i,tr={i^{-1}},z,dl={d_i^{\,\mathrm C}(x)^{-1}}]\nx
b_i^{\mathrm L}(u)\eq i^{-d_i-1}\frac{\ze u(u^2-1)m_{V,i}(u)}{t_Vn_{V,i}(u)}\nx d_i^{\,\mathrm C}(u)\eq\ka_{V,i}s_i(u)^{-d_i-2}\nx b_{V,i}\eq b_i^{\mathrm L}\,d_i^{\,\mathrm C}.
\end{flow}
The labels on a cap and a cup at $V$ are evaluated at $V$ and
$\sF_iV$, respectively. By \eqref{eq:HVi},
\[
 \cH_{V,i}(f(z))\,f'(z)
 =\ka_{V,i}(1+z/2)^{-d_i-2}H_i^{\mathrm L}(z)
 =d_i^{\,\mathrm C}(i(1+z))\,H_i^{\mathrm L}(z).
\]

\subsection{Recovering the full circle series}
\subsubsection{A rational function from its principal parts}
\begin{proposition}\label{prop:principal}
Let $A$ be a finite-dimensional commutative local $\C$-algebra with maximal ideal $\fm$. For a finite set $\Sigma\subset\C^\times$ closed under inversion, put
\begin{flow}
L_\Sigma(A)\eq\{(z_\rho)_{\rho\in\Sigma}\mid z_\rho(v)\in1+v\iv\fm[v\iv],\ z_\rho(v)z_{\rho\iv}(-v)=1\}\nx G_\Sigma(A)\eq\{F(u)\in1+\fm[u,(u-\rho)\iv:\rho\in\Sigma]\mid F\text{ regular at }\infty,\ F(u)F(u\iv)=1\}.
\end{flow}
The maps
\begin{flow}
\Phi((z_\rho))(u)\eq\prod_{\rho\in\Sigma}z_\rho(\chi_\rho(u))\nx\Psi(F)_\rho(v)\eq\exp\cf{\log F(\rho h(v))}{v^{<0}}
\end{flow}
are mutually inverse. Here and below $\cf{\,\cdot\,}{v^{<0}}$ denotes
the principal part at $v=0$.
\end{proposition}
\begin{proof}
As $\fm$ is nilpotent, logarithms and exponentials are finite.
For $g_\rho=\log z_\rho$ and $f=\log F$ the maps become
\[
 f(u)=\sum_{\sigma\in\Sigma}g_\sigma(\chi_\sigma(u)),\qquad
 g_\rho(v)=\cf{f(\rho h(v))}{v^{<0}} .
\]
They preserve the two skew symmetries by
$\chi_{\rho\iv}(u\iv)=-\chi_\rho(u)$ and $h(-v)=h(v)\iv$.
Since
\[
 \chi_\sigma(u)\iv=\frac12+\frac{\sigma}{u-\sigma},\qquad
 \chi_\rho(\rho h(v))=v,
\]
the summands with $\sigma\ne\rho$ are regular at $u=\rho$.
Thus the second map recovers $g_\rho$. Conversely,
$f(u)-\sum_\rho g_\rho(\chi_\rho(u))$ is regular on $\mathbb P^1$,
hence constant and therefore zero by skew symmetry.
\end{proof}

\subsubsection{Normalizing the local bubbles}
Let $J$ represent the nonfixed orbits and $S$ be the fixed set.
Recall from Sections~\ref{sec:redrelations} and~\ref{sec:oriented} that
$z_\rho(v)=v^{-d_\rho}\widehat B_\rho(\nu;v)$. In particular,
\[
 \begin{aligned}
 z_i(v)&=v^{-h_i-\ka_i}\cH_i(v),&
 z_{i\iv}(-v)&=z_i(v)\iv &&(i\in J),\\
 z_\rho(v)&=-2v\si_\rho B_\rho(\nu;v),&
 \si_\rho&=(-1)^{p_\rho(\nu)} &&(\rho\in S).
 \end{aligned}
\]

\begin{lemma}\label{lem:zfamily}
Let $0\ne V\in\cM_\nu$ be finitely generated in a generalized
nilpotent action or in a relative subrepresentation as in
Definition~\ref{def:nilp}. The algebra $R_V\subseteq\End(V)$ generated
by the bubble coefficients is local. For
$\Sigma=\supp_I(V)\cup\supp_I(V)\iv$ and $z_{V,\rho}=z_\rho|_V$,
\[
 (z_{V,\rho})_{\rho\in\Sigma}\in L_\Sigma(R_V),\qquad
 z_{V,\rho}=1\quad(\rho\notin\Sigma).
\]
\end{lemma}
\begin{proof}
The commutative algebra $R_V$ is finite dimensional by
Section~\ref{sec:actions}. By nilpotence and \eqref{eq:FB}--\eqref{eq:prod},
\[
 z_{V,\rho}(v)\in 1+v\iv R_V[v\iv],\qquad
 z_{V,\rho}(v)z_{V,\rho\iv}(-v)=1.
\]
Modulo any maximal ideal both factors are units in $\C[v\iv]$ with
constant term $1$, hence both equal $1$. By \eqref{eq:FB} the
coefficients of the normalized bubbles generate $R_V$. Thus
\[
 \fm=(z_{V,\rho}^{(r)}\mid \rho\in I,\ r\ge1)
\]
is the unique maximal ideal of $R_V$.

Outside $\Sigma$ the actual circles vanish. For $i\in J\setminus\Sigma$
the monic polynomials $\cH_i$ and $2^{-\delta_i}\cH_i^{\op}$ have
product $v^{\delta_i}$ by \eqref{eq:Hi}. Since $\delta_i\le1$, one is
$1$ and the other is $v^{\delta_i}$. Thus $z_{V,i}=1$.
For $\rho\in S\setminus\Sigma$, \eqref{eq:FB} and \eqref{eq:lead} give
\[
 B_\rho(\nu;v)|_V=-\frac1{2v},\qquad
 -\frac{\si_\rho}{2}=a_\rho(\nu)=-\frac12,\qquad z_{V,\rho}=1 .
 \qedhere
\]
\end{proof}

\subsubsection{The scalar part and the primary factors}
In \eqref{eq:cand} and \eqref{eq:recdata} let $0\ne V\in\cM_\la$ be finitely generated,
with local algebra $R_V$ as in Lemma~\ref{lem:zfamily}.

Fix $\cO_\la\in\C(u)^\times$ with
$\cO_\la(u)\cO_\la(u\iv)=1$ and $t_\la=\cO_\la(\infty)\in\C^\times$.
Put
\begin{flown}{eq:cand}
\tO_V(u)\eq\cO_\la(u)\prod_{\rho\in I}z_{V,\rho}(\chi_\rho(u))\nx t_V\,:=\,\tO_V(\infty)\eq t_\la\prod_{\rho\in I}z_{V,\rho}(2).
\end{flown}
By Lemma~\ref{lem:zfamily} and Proposition~\ref{prop:principal}
the product is finite, $\tO_V\equiv\cO_\la\pmod\fm$ and
$\tO_V(u)\tO_V(u\iv)=1$. We identify $\tO_V$ with the series of
reconstructed circles below. For the additive case see
\cite[Definition~7.5 and Proposition~7.20]{GRS3} and
\cite[(8.13)--(8.14) and Lemma~8.18]{GRSW}.
For sufficiently large annihilating exponents $e_\rho$ set
\begin{flow}
t_{V,\rho}(u)\eq(u-\rho)^{e_\rho+D_\rho}\,\frac{z_{V,\rho}(\chi_\rho(u))}{z_{V,\rho}(2)}\nx D_\rho\eq\ord_{u=\rho}\frac{p_-(u)\cO_\la(u)}{t_\la}\nx p_-(u)\eq u^2-\ze u-1.
\end{flow}
For the characters of Lemma~\ref{lem:weights} and \eqref{eq:branch},
$D_i=h_i+\ka_i=d_i$ for $i\in J$. At a fixed vertex $f$,
reciprocity and $p_-(f)=-\ze f$ give $D_f=0$, whereas $d_f=-1$.

Choose $e_\rho+D_\rho\ge m_\rho=\deg_{v\iv}z_{V,\rho}$.
Since $\chi_\rho(u)\iv=\frac12+\rho/(u-\rho)$,
\[
 \frac{z_{V,\rho}(\chi_\rho(u))}{z_{V,\rho}(2)}
 =1+\sum_{k=1}^{m_\rho}\frac{b_k}{(u-\rho)^k},
 \qquad b_k\in\fm .
\]
Thus $t_{V,\rho}$ is monic and reduces to $(u-\rho)^{e_\rho+D_\rho}$.
In the factorization
\[
 \frac{p_-(u)\tO_V(u)}{t_V}
 =\frac{p_-(u)\cO_\la(u)}{t_\la}
   \prod_{\sigma\in I}\frac{z_{V,\sigma}(\chi_\sigma(u))}{z_{V,\sigma}(2)}
\]
the factors indexed by $\sigma\ne\rho$ are units at $\rho$.
Hence the monic primary quotient at $\rho$ is
$t_{V,\rho}(u)/(u-\rho)^{e_\rho}$. Raising $e_\rho$ by one adds a
common factor $u-\rho$. Common bounds on the direct sum of source and
target therefore give naturality by that of the bubbles. Under
Lemma~\ref{lem:finite} the coefficients extend along filtered unions.

\subsubsection{Moving the circle series past a strand}
\begin{proposition}\label{prop:zslide}
Let $I=Q^\Z$ or $qQ^\Z$, $3\le e\le\infty$, $i,j\in I$ and
$\la'=\la-\ba\al_j$. Write $E_j=B_j$ and let $y$ be its red dot.
For $V\in\cM_\la$ we have
\begin{flown}{eq:zslide}
z_{E_jV,i}(u)\;\I[c=r,bl=j]\eq\I[c=r,bl=j,ydl={(1-\frac yu)^{c_{ij}}(1+\frac yu)^{-c_{i,j^{-1}}}}]\;z_{V,i}(u).
\end{flown}
\end{proposition}
\begin{proof}
By \eqref{eq:gammashift} the normalized form of \eqref{eq:slideB} is
\[
 \widehat B_i(\la';u)\,\I[c=r,bl=j,ydr={(u-y)^{-c_{ij}}}]
 =\I[c=r,bl=j,ydl={(u+y)^{-c_{i^{-1},j}}}]\,\widehat B_i(\la;u).
\]
Substitute $\widehat B_i(\mu;u)=u^{d_i(\mu)}z_i(u)$ and cancel the
common power of $u$, using
\[
 d_i(\la')-c_{ij}=d_i(\la)-c_{i\iv,j},\qquad c_{i\iv,j}=c_{i,j\iv}.
 \qedhere
\]
\end{proof}

\begin{proposition}\label{prop:Oslide}
With the notation of Proposition~\ref{prop:zslide}, let $x=jh(y)$ and suppose that the scalar series satisfy $\cO_{\la'}(u)=\cO_\la(u)\cR(u,j)$. Then for $V\in\cM_\la$
\begin{flow}
\tO_{E_jV}(u)\;\I[bl=j]\eq\I[bl=j,dl={\cR(u,x)}]\;\tO_V(u)\nx t_{E_jV}\eq E_j(t_V).
\end{flow}
\end{proposition}
\begin{proof}
By \eqref{eq:cand} and \eqref{eq:zslide} it suffices to show that
\begin{flown}{eq:Rprod}
\prod_{r\in I}\Bigl(1-\frac y{\chi_r(u)}\Bigr)^{c_{rj}}\Bigl(1+\frac y{\chi_r(u)}\Bigr)^{-c_{r,j\iv}}\eq\frac{\cR(u,x)}{\cR(u,j)}.
\end{flown}
For $\eta=\pm1$, $k=0,\pm1$ and $r=Q^k j^\eta$, we have
\[
 x^\eta=j^\eta h(\eta y),\qquad
 \frac{u-Q^k x^\eta}{u-Q^k j^\eta}
 =\frac{1-\eta y/\chi_r(u)}{1-\eta y/2}.
\]
In $\cR(u,x)/\cR(u,j)$ the three exponents for $k=0,1,-1$ are
$\eta(2,-1,-1)$. The denominators cancel for each $\eta$, giving
\eqref{eq:Rprod} after collecting equal colours.
Evaluation at infinity gives the last assertion.
\end{proof}

\subsection{Completion of the circle coefficient algebra}\label{sec:coeff-completion}
\subsubsection{The coefficient map for a single character}
By \cite[Theorem~1.9]{GRS1} and \eqref{eq:OV},
\[
 \begin{aligned}
 Z_{\mathrm K}=\End_{\AK}(0)
 &=\C[t^{\pm1},\omega_1,\omega_2,\ldots]
  =\C[t^{\pm1},b_1,b_2,\ldots],\\
 \cO(u)&=t+\sum_{r\ge1}b_ru^{-r},\qquad
 b_r-\ze\omega_r\in\C[t^{\pm1},\omega_1,\ldots,\omega_{r-1}].
 \end{aligned}
\]
Here $\omega_r$ is the circle labelled $x^r$ and
$\omega_0=1+(t-t\iv)/\ze$.
For $z_\rho(v)=1+\sum_{r\ge1}z_\rho^{(r)}v^{-r}$ with indeterminates
of degree $\deg z_\rho^{(r)}=2r$, set
\begin{flow}
R\eq\frac{\C[z_\rho^{(r)}\mid\rho\in I,\ r\ge1]}{\bigl\langle\cf{z_\rho(v)z_{\rho\iv}(-v)}{v^{-s}}\mid\rho\in I,\ s\ge1\bigr\rangle}\nx U_{d,T}\eq R_{\ge d}+\langle z_\rho^{(r)}\mid\rho\notin T,\ r\ge1\rangle\nx\hR\eq\varprojlim_{d,T}R/U_{d,T}.
\end{flow}
Here $d\ge1$ and $T\subseteq I$ is finite and inversion-stable.
Give the quotients the discrete topology. For any
$\cO_\la(u)\in\C[[u\iv]]$ with constant term $t_\la\ne0$, define
\[
 \beta_\la:Z_{\mathrm K}\longrightarrow\hR,\qquad
 \beta_\la(\cO(u))=\cO_\la(u)\prod_{\rho\in I}z_\rho(\chi_\rho(u))
                  =\sum_{k\ge0}c_ku^{-k}.
\]
In each quotient the product is finite and $c_0$ is a unit.

\begin{theorem}\label{thm:completion}
Let $I\subseteq\C^\times$ be nonempty and closed under inversion.
Fix $\cO_\la(u)\in\C[[u^{-1}]]$ with constant term $t_\la\ne0$.
Then $\beta_\la:Z_{\mathrm K}\to\hR$ is injective with dense image.
The kernels of the composites $Z_{\mathrm K}\to\hR\to R/U_{d,T}$
define a separated linear topology on $Z_{\mathrm K}$ with
completion $\widehat Z_{\mathrm K}\simeq\hR$.
\end{theorem}
\begin{proof}
Write $\log z_\rho(v)=\sum_{r\ge1}a_\rho^{(r)}v^{-r}$.
This homogeneous triangular change of generators gives
$a_{\rho\iv}^{(r)}=(-1)^{r+1}a_\rho^{(r)}$. Thus $R=\C[a_j\mid j=(\rho,r)]$
with $\rho$ running over orbit representatives and $r\ge1$, restricted
to odd $r$ at fixed points. Put
\[
 \varphi_j(u)=
 \begin{cases}
 \chi_\rho(u)^{-r}&\rho=\rho\iv,\\
 \chi_\rho(u)^{-r}-(-1)^r\chi_{\rho\iv}(u)^{-r}&\rho\ne\rho\iv .
 \end{cases}
\]
Then
\begin{flown}{eq:logc}
\sum_{k\ge0}c_ku^{-k}\eq\cO_\la(u)\exp\Bigl(\sum_ja_j\varphi_j(u)\Bigr)\nx c_k\eq d_k+\sum_jM_{kj}a_j+\cdots\nx d_k\eq\cf{\cO_\la(u)}{u^{-k}}\nx M_{kj}\eq\cf{\cO_\la(u)\varphi_j(u)}{u^{-k}},
\end{flown}
where the omitted terms have ordinary degree at least two in the $a_j$.

\textit{Density.} Every finite set of columns of $M$ is independent.
Indeed, $\cO_\la$ is a unit at infinity, and the $\varphi_j$ for a
given representative have distinct pole orders at $u=\rho$,
while those for other orbits are regular at $\rho$.
Let $B=R/U_{d,T}$ with maximal ideal $\fn$ and let $B'$ be the image
of $Z_{\mathrm K}$. The surviving $a_j$ form a basis of $\fn/\fn^2$.
By column independence and \eqref{eq:logc}, the $c_k-d_k$ span
$\fn/\fn^2$. Hence $\fn^s\subseteq B'+\fn^{s+1}$ for $s\ge1$.
Nilpotence of $\fn$ gives $B'=B$.

\textit{Injectivity.} The first $N$ rows of $M$ are independent for
every $N$. Indeed, fix one representative $\rho$ and put
\[
 F_\ell(u)=\frac{u-u\iv}{(u+u\iv-\rho-\rho\iv)^{\ell+1}}
 =\frac{u^\ell(u^2-1)}{(u-\rho)^{\ell+1}(u-\rho\iv)^{\ell+1}}
 \qquad(0\le\ell<N).
\]
Since $F_\ell(u\iv)=-F_\ell(u)$, Proposition~\ref{prop:principal}
applied to $1+\varepsilon F_\ell$ over
$\C[\varepsilon]/(\varepsilon^2)$ with $\Sigma=\{\rho,\rho\iv\}$
gives $F_\ell\in\operatorname{span}_\C\{\varphi_{(\rho,r)}\}_r$,
also for $\rho=\rho\iv$. Now
\[
 \cO_\la(u)F_\ell(u)=t_\la u^{-\ell}+O(u^{-\ell-1}).
\]
Thus the first $N$ rows have rank $N$.

Choose $N$ columns giving an invertible minor and set the other
$a_j$ to zero. This specialization to the power series ring in
the chosen variables is continuous by degree truncation.
The images of $c_0-d_0,\ldots,c_{N-1}-d_{N-1}$ have independent
linear parts, so the lowest homogeneous term of any nonzero polynomial
in them survives. Hence $c_0,\ldots,c_{N-1}$ are algebraically
independent. Clearing powers of $t$ proves injectivity.

Finally, the maps to the $R/U_{d,T}$ are surjective with zero
intersection of kernels. Taking the inverse limit gives the assertion.
\end{proof}
\begin{remark}
Compare \cite[Lemma~9.4]{BSW3}. Let
$\fm_\la=(t-t_\la,b_k-d_k\mid k\ge1)$.
Every nonzero open quotient is finite dimensional and local with
residue field $\C$ and nilpotent maximal ideal the image of $\fm_\la$.
Every open ideal therefore contains a power of $\fm_\la$, whereas
$\fm_\la^2$ is not open since $Z_{\mathrm K}/\fm_\la^2$ is
infinite dimensional. Thus the topology is strictly coarser than the
$\fm_\la$-adic topology. The image of $\beta_\la$ is proper.
Indeed, $Z_{\mathrm K}$ has countable dimension and for any retained
$a_j$ the elements $(1-ca_j)\iv$ in $\C[[a_j]]\subseteq\hR$,
$c\in\C^\times$, are linearly independent by partial fractions.
\end{remark}

\subsubsection{Several scalar characters}
Write $\mathrm{ch}_\la:Z_{\mathrm K}\to\C$ for the character
$\cO(u)\mapsto\cO_\la(u)$.
\begin{corollary}\label{cor:several}
For pairwise distinct scalar series $\cO_{\la_1},\ldots,\cO_{\la_s}$
as in Theorem~\ref{thm:completion} with the same $I$, the map
\[
 (\beta_{\la_1},\ldots,\beta_{\la_s}):Z_{\mathrm K}\longrightarrow
 \prod_{i=1}^s\hR
\]
has dense image.
\end{corollary}
\begin{proof}
For proper open ideals $U_i\subset\hR$ set $J_i=\beta_{\la_i}\iv(U_i)$.
By Theorem~\ref{thm:completion},
\[
 Z_{\mathrm K}/J_i\simeq\hR/U_i,\qquad
 \sqrt{J_i}=\ker\mathrm{ch}_{\la_i}.
\]
The radicals are distinct maximal ideals, so the $J_i$ are pairwise
comaximal. The Chinese remainder theorem gives surjectivity onto
$\prod_i\hR/U_i$.
\end{proof}

\subsection{Reconstructing the integral dots, cups and caps}\label{sec:recdots}
\subsubsection{The scalar character on a branch}
Let $\ord(q)=\infty$, $I=Q^\Z$, $J=Q^{\Z_{>0}}$ and
$h_i=h_i(\la)=-\la_i$. For $s,b\in\{\pm1\}$ the $(s,b)$ branch
consists of the weights satisfying
\[
 \si_1(\la)=(-1)^{p_1(\la)}=sb(-1)^{\sum_{i\in J}h_i}.
\]
On the $(s,b)$ branch, group reciprocal factors as in \eqref{eq:OL} and put
\begin{flown}{eq:branch}
C_\la\eq\prod_{i\in J}i^{h_i}\nx t_\la\eq b\,q^{-(s+b)/2}C_\la\iv\nx\cO_\la(u)\eq t_\la\frac{(u-q^s)(u+q^b)}{p_-(u)}\prod_{i\in J}\Bigl(\frac{u-i}{u-i\iv}\Bigr)^{h_i(\la)}.
\end{flown}

\begin{lemma}\label{lem:branch}
We have $\cO_\la(u)\cO_\la(u\iv)=1$, $\cO_\la(1)=\si_1(\la)$ and $\cO_\la(-1)=-1$.
\end{lemma}
\begin{proof}
For $R_a(u)=(u-a)/(u-a\iv)$, $a\ne0,\pm1$, we have
\[
 R_a(u)R_a(u\iv)=a^2,\qquad R_a(1)=-a,\qquad R_a(-1)=a .
\]
Thus
\[
 \begin{aligned}
 A_{s,b}(u)&=\frac{(u-q^s)(u+q^b)}{p_-(u)}
  =R_q(u)^{(s-1)/2}R_{-q}(u)^{(b+1)/2},\\
 A_{s,b}(u)A_{s,b}(u\iv)&=q^{s+b},\qquad
 A_{s,b}(1)=s q^{(s+b)/2},\qquad A_{s,b}(-1)=-b q^{(s+b)/2}.
 \end{aligned}
\]
The assertions follow from \eqref{eq:branch}.
\end{proof}

\subsubsection{The black data from red circles}
Fix $V\in\cM_\la$ as in Lemma~\ref{lem:zfamily}.
Write $z_i=z_{V,i}$, so $z_{i\iv}(v)=z_i(-v)\iv$.
For sufficiently large annihilating exponents $N,e_i,f_i$ of
finite support put
\begin{flow}
t_V\eq t_\la z_1(2)\prod_{i\in J}\frac{z_i(2)}{z_i(-2)}\nxs n_{V,0}(u)\eq(u-1)^N\frac{z_1(\chi(u))}{z_1(2)}\nxs t_{V,i}(u)\eq(u-i)^{e_i+h_i}\frac{z_i(\chi_i(u))}{z_i(2)}\nxs t_{V,i\iv}(u)\eq(u-i\iv)^{f_i-h_i}\frac{z_i(-2)}{z_i(-\chi_{i\iv}(u))}\nxs
m_V(u)\eq(u-1)^N\prod_{i\in J}(u-i)^{e_i}(u-i\iv)^{f_i}\nxs n_V(u)\eq(u-q^s)(u+q^b)\,n_{V,0}(u)\prod_{i\in J}t_{V,i}(u)t_{V,i\iv}(u).\inum{eq:recdata}
\end{flow}
Substituting \eqref{eq:branch} and \eqref{eq:recdata} in \eqref{eq:cand} gives
\begin{flown}{eq:recO}
\tO_V(u)\eq\frac{t_Vn_V(u)}{p_-(u)m_V(u)}\nx\tO_V(u)\tO_V(u\iv)\eq\cO_\la(u)\cO_\la(u\iv)\prod_{\rho\in I}z_{V,\rho}(\chi_\rho(u))\,z_{V,\rho\iv}(-\chi_\rho(u))\eq1.
\end{flown}

\begin{lemma}\label{lem:branchshift}
If $\la$ belongs to the $(s,b)$ branch and $j\in I$, then $\la'=\la-\ba\al_j$ belongs to the same branch and $\cO_{\la'}(u)=\cO_\la(u)\cR(u,j)$.
\end{lemma}
\begin{proof}
Put $D(\la)=p_1(\la)+\sum_{i\in J}h_i(\la)$.
Since $h_i(\la')-h_i(\la)=c_{ij}-c_{i\iv,j}$,
\[
 D(\la')-D(\la)\equiv\sum_{r\in I}c_{rj}=0\pmod2,\qquad
 \frac{t_\la}{t_{\la'}}=\frac{C_{\la'}}{C_\la}
 =\prod_{r\in I}r^{c_{rj}}=\frac{j^2}{(Qj)(Q\iv j)}=1 .
\]
Using $R_{i\iv}=R_i\iv$ and $R_1=1$ gives
\[
 \frac{\cO_{\la'}(u)}{\cO_\la(u)}
 =\prod_{r\in I}R_r(u)^{c_{rj}}
 =\frac{R_j(u)^2}{R_{Qj}(u)R_{Q\iv j}(u)}=\cR(u,j).
 \qedhere
\]
\end{proof}

\subsubsection{Dots, cups and caps}
Let $G=F\oplus\bigoplus_{i\in J}(\sE_i\oplus\sF_i)$ with $F=B_1$.
Use \eqref{eq:recdata} in \eqref{eq:AV} and \eqref{eq:bVi} to define
$A_V$ and $b_{V,i}$. Take \eqref{eq:recT} on the nonfixed pairs.
At $1$ invert \eqref{eq:redbend} to obtain
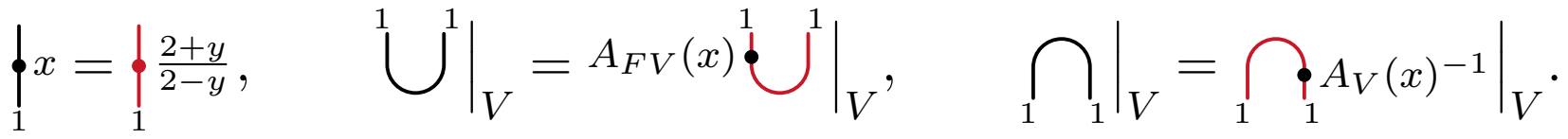
\begin{flown}{eq:recfix}
\I[bl=1,dr=x]\eq\I[c=r,bl=1,ydr={\frac{2+y}{2-y}}]\nx\CU[tl=1,tr=1]\Big|_V\eq\CU[c=r,tl=1,tr=1,dl={A_{FV}(x)}]\Big|_V\nx\CA[bl=1,br=1]\Big|_V\eq\CA[c=r,bl=1,br=1,dr={A_V(x)^{-1}}]\Big|_V.
\end{flown}
Sum over the colour components to obtain the black cup and cap.
The labels are independent of the bounds, since raising a bound
adds a common linear factor as in Lemma~\ref{lem:exponents}.
By Proposition~\ref{prop:Oslide} and Lemma~\ref{lem:branchshift},
$\tO_V$ satisfies \eqref{eq:transport}. Comparing primary factors as
in Section~\ref{sec:local} gives \eqref{eq:Aslide}, \eqref{eq:Sj0},
Lemma~\ref{lem:transport} and \eqref{eq:Ci} for these labels.
In each snake the two labels cancel on the common strand.
Across the pair joined by the cap their transport factors are
$L_0(u,x)L_0(u,x\iv)=1$ and $S_{ii}(u,x)S_{ii}(u,x)\iv=1$,
respectively. Thus \eqref{eq:snake} gives the black snake relations.
By \eqref{eq:dotbend} the black dot is inverted since
$\rho\iv h(-y)=(\rho\,h(y))\iv$.

\subsubsection{The series obtained by closing the black strands}
\begin{lemma}\label{lem:pp}
Let $A$ be a finite-dimensional commutative $\C$-algebra and
$F=P/P_0$ with $P\in A[u]$ and $0\ne P_0\in\C[u]$.
There is a unique $H\in A[u]$ such that
\[
 F(u)=H(u)+\sum_{P_0(\rho)=0}\cf{F(u)}{(u-\rho)^{<0}},
\]
where the sum is over distinct roots. If $F(\infty)=0$, then $H=0$.
\end{lemma}
\begin{proof}
Apply scalar partial fractions in a $\C$-basis of $A$.
Each principal part vanishes at infinity.
\end{proof}

\begin{proposition}\label{prop:circle}
Write $L_V^+(u)=\frac{p_-(u)\tO_V(u)}{\ze u(u^2-1)}=\frac{t_Vn_V(u)}{\ze u(u^2-1)m_V(u)}$. The reconstructed black circle has the resolvent
\begin{flown}{eq:recD}
D_V(u)\,:=\,\OO[dr={\tl{\frac1{u-x}}}]\Big|_V\eq L_V^+(u)+\frac u{u^2-1}-\frac{t_V\iv}{\ze u}.
\end{flown}
Consequently, $\cO_V=\tO_V$ and $\OO\big|_V=1+(t_V-t_V\iv)/\ze$.
\end{proposition}
\begin{proof}
We claim that for $i\in J$,
\begin{flown}{eq:threepp}
\OO[l={i^{-1}},rr=i,dr={\tl{\frac1{u-x}}}]\Big|_V\eq\cf{L_V^+(u)}{(u-i)^{<0}}\nxs\OO[l=i,rr={i^{-1}},dr={\quad\tl{\frac1{u-x}}}]\Big|_V\eq\cf{L_V^+(u)}{(u-i\iv)^{<0}}\nxs\OO[in=1,dr={\tl{\frac1{u-x}}}]\Big|_V\eq\cf{L_V^+(u)}{(u-1)^{<0}}+\frac1{2(u-1)}.
\end{flown}
For a colour $\rho$ put a label $f(x)$, regular at $\rho$, on the
right leg. Taking $f(u)=(u-\rho)^r$ for $r\ge0$ recovers each
coefficient of the principal part by nilpotence of $x-\rho$.
We use Lemma~\ref{lem:residue} for the changes of variable.

\textit{The pair $i,i\iv$.}
By \eqref{eq:HVi} and \eqref{eq:recdata},
$P^+_{V,i}(v)=v^{e_i+h_i}z_i(v)$, so $\cH_{V,i}=\cH_i|_V$.
The actual circles are the negative parts of $\cH_i$ and
$\cH_i^{\op}$. With $v=\chi_i(u)$ and $b=b_{V,i}(u)$, set
\[
 K_i^+(u)=\frac{\chi_i'(u)}{b}\cH_i(v),\qquad
 K_i^-(u)=\frac{\chi_i'(u)b}{S_i^\Delta(u)}\cH_i^{\op}(v).
\]
These are the two residue factors from the cap in \eqref{eq:recT}
and the cup in \eqref{eq:Ci}. By \eqref{eq:bL}, $K_i^+=L_V^+$.
Keeping $\delta_i$ in \eqref{eq:Hi}, we obtain from \eqref{eq:Ci}
and \eqref{eq:recO}
\[
 K_i^+K_i^-=\frac{\chi_i'(u)^2(2\chi_i(u))^{\delta_i}}{S_i^\Delta(u)}
 =-\frac{(u^2-Q)(u^2-Q\iv)}{\ze^2u^2(u^2-1)^2}
 =L_V^+(u)L_V^-(u),
 \qquad L_V^-(u)=-u^{-2}L_V^+(u\iv).
\]
Since $L_V^+$ is a unit in $R_V((u-i))$ by \eqref{eq:recO},
$K_i^-=L_V^-$. Hence
\begin{flow}
\OO[l={i^{-1}},rr=i,dr=f(x)]\Big|_V\eq\OO[c=r,a=l,l={i^{-1}},rr=i,dr={\frac{f(x)}{b_{V,i}(x)}}]\Big|_V\eq\cf{f(u)K_i^+(u)}{(u-i)\iv}\eq\cf{f(u)L_V^+(u)}{(u-i)\iv}\nx
\OO[l=i,rr={i^{-1}},dr=f(x)]\Big|_V\eq\OO[c=r,a=r,l=i,rr={i^{-1}},dl={\frac{b_{V,i}(x)f(x^{-1})}{S_i^\Delta(x)}}]\Big|_V\eq\cf{f(w\iv)K_i^-(w)}{(w-i)\iv}\eqy{w=u\iv}\cf{f(u)L_V^+(u)}{(u-i\iv)\iv}.
\end{flow}

\textit{The colour $1$.}
Put $\si=\si_1(\la)$ and $k_V=c_V^+(0)$. From \eqref{eq:recdata},
\[
 k_V=(-q)^{(1+s)/2}q^{(1+b)/2}
       \prod_{i\in J}(-i)^{h_i}\frac{z_i(-2)}{z_i(2)},\qquad
 -\frac{t_V k_V}{qz_1(2)}=sb(-1)^{\sum_i h_i}=\si .
\]
By \eqref{eq:recO} the primary factor comparison in \eqref{eq:cc}
applies. Substituting $n_{V,0}(u)/(u-1)^N=z_1(\chi(u))/z_1(2)$
in \eqref{eq:eVO} gives
\[
 e_V^{\circl}(u)L_V^+(u)=-\frac{\si z_1(\chi(u))}{u^2-1}.
\]
Now use \eqref{eq:circ}, $\chi'(u)/(2\chi(u))=1/(u^2-1)$ and
$e_V^{\circl}(1)=1$ to obtain
\begin{flow}
\OO[in=1,dr=f(x)]\Big|_V\eq\OO[c=r,in=1,dr={\frac{f(x)}{e_V^{\circl}(x)}}]\Big|_V\eq\Cf{\frac{f(u)}{e_V^{\circl}(u)}\,\frac{1-\si z_1(\chi(u))}{u^2-1}}{(u-1)\iv}\eq\cf{f(u)L_V^+(u)}{(u-1)\iv}\pl\frac{f(1)}2.
\end{flow}
This proves \eqref{eq:threepp}.

Finally, $\tO_V(0)=t_V\iv$ by \eqref{eq:recO} and
$\tO_V(-1)=\cO_\la(-1)=-1$ by Lemma~\ref{lem:branch}, since paired
factors cancel and $(1/\chi_1)(-1)=0$. The principal parts of $L_V^+$
outside $I$ are therefore
\[
 \frac{t_V\iv}{\ze u}\quad\text{at }0,\qquad
 -\frac1{2(u+1)}\quad\text{at }-1 .
\]
As $L_V^+(\infty)=0$, Lemma~\ref{lem:pp} gives
\[
 D_V(u)=L_V^+(u)-\frac{t_V\iv}{\ze u}
                +\frac1{2(u+1)}+\frac1{2(u-1)} .
\]
This is \eqref{eq:recD}. Substitution of $\Omega_V=uD_V$ in
\eqref{eq:OV} gives $\cO_V=\tO_V$, and the coefficient of $u\iv$
in $D_V$ gives the undecorated circle.
\end{proof}

\subsubsection{The half-integral circle series}\label{half:circle}
\begin{unnumberedlemma}
On the even subcategory of Section~\ref{sec:half}, the black dots,
cups and caps of \eqref{eq:recT} satisfy \eqref{eq:recD} with
the data of \eqref{eq:halfdef}. In particular, the series obtained
by closing the black strand recovers $\tO_V$ of \eqref{eq:cand}.
\end{unnumberedlemma}

\begin{proof}
By \eqref{eq:Hi}, $P_i^+(v)=v^{p_i^+}z_i(v)$ and
$P_i^-(v)=v^{p_i^-}z_i(v)\iv$. Hence \eqref{eq:halfdef} gives
\[
 \begin{aligned}
 p_i&=e_i+h_i+\delta_i,\qquad p_{i\iv}=f_i-h_i,&
 t_{V,\rho}(u)&=(u-\rho)^{p_\rho}\frac{z_\rho(\chi_\rho(u))}{z_\rho(2)},\\
 \Theta_V&=\prod_{i\in J}\frac{z_i(-2)}{z_i(2)},&
 t_V&=(qC_\la)\iv\prod_{\rho\in I}z_\rho(2).
 \end{aligned}
\]
Collecting the explicit powers of $u-q$ in $n_V(u)/(p_-(u)m_V(u))$
gives $p_q-e_q-1=h_q$, since $\delta_q=1$.
Thus
\[
 \frac{t_V n_V(u)}{p_-(u)m_V(u)}=\tO_V(u),\qquad
 \cO_\la(u)=(qC_\la)\iv R_{-q}(u)\prod_{i\in J}R_i(u)^{h_i}.
\]
By evenness and $R_a(u)R_a(u\iv)=a^2$,
$\tO_V(u)\tO_V(u\iv)=1$ and $\tO_V(\pm1)=\cO_\la(\pm1)=\pm1$.
As in Lemma~\ref{lem:branchshift}, $C_{\la'}=C_\la$ and
$\cO_{\la'}/\cO_\la=\prod_{r\in I}R_r^{c_{rj}}=\cR(u,j)$.
Proposition~\ref{prop:Oslide} gives transport, so
Lemma~\ref{lem:transport} and \eqref{eq:Ci} apply.
The labels cancel in the snakes and $\rho\iv h(-y)=(\rho h(y))\iv$.

The calculation of $K_i^\pm$ in Proposition~\ref{prop:circle}
gives both nonfixed identities in \eqref{eq:threepp}.
At $i=q$ we have $\cH_q^{\op}(v)=2v/\cH_q(v)$, and the
specialization $v=\chi_q(u)$ in \eqref{eq:Ci} uses
\[
 \frac{2\chi_q(u)}{u^2-Q}=\frac4{(u+q)^2}.
\]
There is no fixed colour. At $0,1,-1$ the principal parts of
$L_V^+=p_-\tO_V/(\ze u(u^2-1))$ are, respectively,
\[
 \frac{t_V\iv}{\ze u},\qquad
 -\frac1{2(u-1)},\qquad -\frac1{2(u+1)} .
\]
Subtracting them from $L_V^+$ gives \eqref{eq:recD} by
Lemma~\ref{lem:pp}.
\end{proof}
We now use \eqref{eq:close} and \eqref{eq:legs} on both chains.
For the half-integral chain take $\delta_i=\delta_{i,q}$ in the
nonfixed formulas of Section~\ref{sec:reccross}, using
\eqref{eq:edge-unit}--\eqref{eq:edge-residues} at $q$.
Section~\ref{sec:comparison} verifies the local relations.


\subsection{The reconstructed integral crossings}\label{sec:reccross}
Fix a finitely generated object $V$ on $I=Q^\Z$ with $e=\infty$.
Write $\ba a=a\iv$ and let $p_{ab}$ project onto $(a,b)$.
All sums at a fixed length are finite on $V$ by Lemma~\ref{lem:finite}.
\subsubsection{The crossing on each colour component}
Write $T$ for the sum of the following components, with all others
zero. Put $E=\eta\varepsilon$ and $S=T-\ze(1-E)$. We use $S$ for
the negative crossing until Proposition~\ref{prop:allinv}.
For $i\in J$ the oriented red dot is $\chi_i(x)$ on $i$ and
$\chi_i(x\iv)$ on $\ba i$. It is unchanged across a cup or cap.
In these coordinates
\begin{flown}{eq:Ppoly}
P(y_1,y_2)\,:=\,\tfrac14\bigl[q(2+y_1)(2-y_2)-q\iv(2-y_1)(2+y_2)\bigr]\nx P(y,y)\eq\frac\ze4(4-y^2)\nx A_i(x_1,x_2)\eq P(y_1,y_2)\iv\nx\frac{2+y}4\eq\frac x{x+i}\nx c_i(x)\,:=\,\frac{x+i}{4i}\eq\frac1{2-y}.
\end{flown}
For $V$ immediately to the right of the diagram put
\[
 \begin{aligned}
 b_i&=b_{V,i},&
 \al_i(x)&=\frac{S_i^\Delta(x)}{b_i(x)},\\
 f_i(x_1,x_2)&=\frac{S_{ii}(x_1\iv,x_2)}{\al_i(x_1\iv)},&
 k(x_1,x_2)&=\frac{\ze x_1x_2}{x_1x_2-1}.
 \end{aligned}
\]
On a cup--cap $x_1,x_2$ are the left dots of the cup and cap,
respectively. Set
\begin{flow}
A_R(x_1,x_2)\eq A_i(x_1\iv,x_2)\eq\frac{q(x_2+i)(1+ix_1)}{4i(Q-x_1x_2)}\nx A_L(x_1,x_2)\eq A_i(x_1,x_2\iv)\eq\frac{q(x_1+i)(1+ix_2)}{4i(Qx_1x_2-1)}.
\end{flow}
Thus $A_R\iv$ and $A_L\iv$ are both $P(y_1,y_2)$ in the respective
oriented coordinates.

\textit{Two upward strands.} Use \eqref{eq:recT} with $A_i\iv=P$.

\textit{A reciprocal pair.} For $i\in J$ set
\begin{flown}{eq:recip1}
\X[x=n,E={i,\ba i;\ba i,i}]\eq\X[x=r,a=ud,E={i,\ba i;\ba i,i},up={A_R(x_1,x_2)^{-1}}]\pl\frac\ze4(2+y_1)\CC[nj,ydtl=y_1,E={i,\ba i;\ba i,i}]\nxs\X[E={i,\ba i;\ba i,i}]\eq\X[x=n,E={i,\ba i;\ba i,i}]\mi\ze\,\CC[nj,E={i,\ba i;\ba i,i}]\nx
\X[E={\ba i,i;i,\ba i}]\eq\X[x=r,a=du,E={\ba i,i;i,\ba i},up={\frac1{\al_i(x_2^{-1})A_L(x_1,x_2)}},lowl={f_i(x_1,x_2)^{-1}},sh=.86]\mi\frac\ze4(2+y_1)\CC[nj,ydtl=y_1,E={\ba i,i;i,\ba i}].
\end{flown}
Equivalently,
\begin{flown}{eq:recip2}
\X[x=n,E={i,\ba i;\ba i,i}]\eq\X[x=r,a=ud,E={i,\ba i;\ba i,i},up={\frac{c_i(x_2)}{A_R(x_1,x_2)}},lowl={c_i(x_1)^{-1}},sh=.86]\nx\X[E={\ba i,i;i,\ba i}]\eq\X[x=r,a=du,E={\ba i,i;i,\ba i},up={\frac{c_i(x_1)}{\al_i(x_2^{-1})A_L(x_1,x_2)}},lowl={\frac1{f_i(x_1,x_2)c_i(x_2)}},sh=.86].
\end{flown}
Indeed, \eqref{eq:dotslide} in oriented dots reads
\begin{flown}{eq:slideM}
\X[x=r,a=ud,ydbl,E={i,\ba i;,}]\mi\X[x=r,a=ud,ydtr,E={i,\ba i;,}]\eq-\,\CC[c=r,nj,a=rr,E={i,\ba i;,}]\eq\X[x=r,a=ud,ydbr,E={i,\ba i;,}]\mi\X[x=r,a=ud,ydtl,E={i,\ba i;,}]\nx\X[x=r,a=du,ydbl,E={\ba i,i;,}]\mi\X[x=r,a=du,ydtr,E={\ba i,i;,}]\eq\CC[c=r,nj,a=ll,E={\ba i,i;,}]\eq\X[x=r,a=du,ydbr,E={\ba i,i;,}]\mi\X[x=r,a=du,ydtl,E={\ba i,i;,}],
\end{flown}
Slide $c_i\iv=2-y$ up in \eqref{eq:recip2} and use
$P(y,y)/(2-y)=\ze(2+y)/4$. By \eqref{eq:Ci} and \eqref{eq:redarrow},
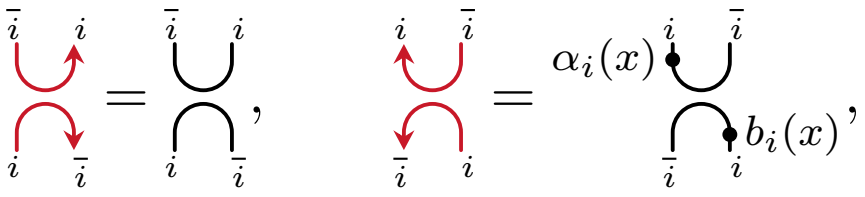
\begin{flown}{eq:Dblack}
\CC[c=r,nj,a=rr,E={i,\ba i;\ba i,i}]\eq\CC[nj,E={i,\ba i;\ba i,i}]\nx\CC[c=r,nj,a=ll,E={\ba i,i;i,\ba i}]\eq\CC[nj,dtl=\al_i(x),dbr=b_i(x),E={\ba i,i;i,\ba i}],
\end{flown}
so the extra labels in the second identity cancel by
$f_i(x\iv,x)=b_i(x)$. This gives \eqref{eq:recip1}.

\textit{A fixed strand.} With \eqref{eq:ad}--\eqref{eq:HC},
\eqref{eq:hat} and \eqref{eq:hatk}, for $j\ne1$ we have
\begin{flown}{eq:recfixcross}
\X[e=1]\eq\X[x=r,e=1,low={a(x_1,x_2)^{-1}}]\mi\frac{d(x_1,x_2)}{a(x_1,x_2)}\II[e=1,mid]\mi\frac{C_V(x_1,x_2)}{a(x_2,x_2\iv)}\CC[e=1]\nx\X[E={1,j;j,1}]\eq\X[x=r,E={1,j;j,1},low={\ha_{1j}(x_1,x_2)^{-1}}]\nx\X[E={j,1;1,j}]\eq\X[x=r,E={j,1;1,j},low={\ha_{j1}(x_1,x_2)^{-1}}].
\end{flown}
\textit{Mixed and downward strands.} For $i,j\in J$, with $i\ne j$
in the first three formulas, set
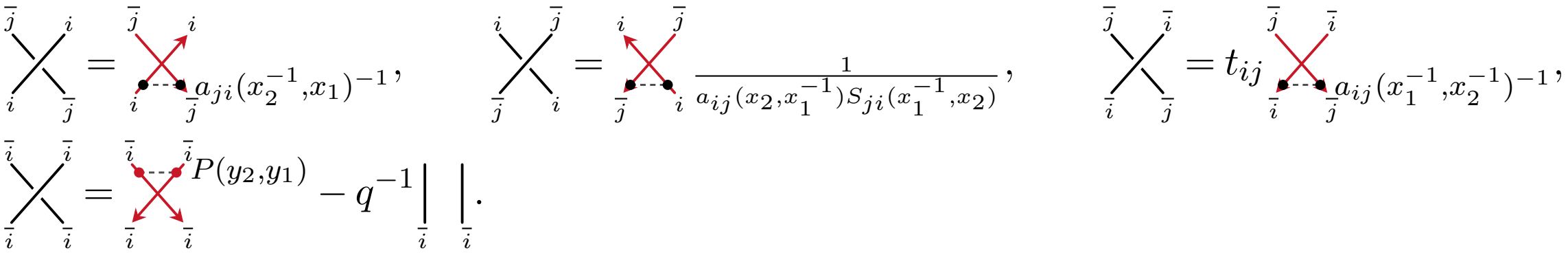
\begin{flown}{eq:recmixed}
\X[E={i,\ba j;\ba j,i}]\eq\X[x=r,a=ud,E={i,\ba j;\ba j,i},low={a_{ji}(x_2^{-1},x_1)^{-1}}]\nx\X[E={\ba j,i;i,\ba j}]\eq\X[x=r,a=du,E={\ba j,i;i,\ba j},low={\frac1{a_{ij}(x_2,x_1^{-1})S_{ji}(x_1^{-1},x_2)}},sh=.86]\nx\X[E={\ba i,\ba j;\ba j,\ba i}]\eq t_{ij}\X[x=r,a=dd,E={\ba i,\ba j;\ba j,\ba i},low={a_{ij}(x_1^{-1},x_2^{-1})^{-1}}]\nx\X[E={\ba i,\ba i;\ba i,\ba i}]\eq\X[x=r,a=dd,E={\ba i,\ba i;\ba i,\ba i},y,up={P(y_2,y_1)}]\mi q\iv\II[bl=\ba i,br=\ba i].
\end{flown}
\textit{Remaining components.} For $a,b,c\in I$ we have\nopagebreak
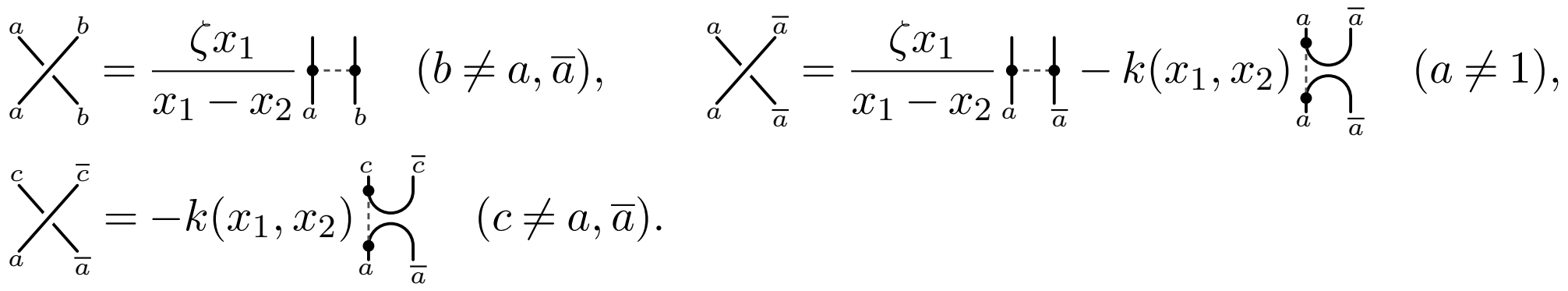
\begin{flown}{eq:same}
\X[E={a,b;a,b}]\eq\frac{\ze x_1}{x_1-x_2}\II[bl=a,br=b,mid]\quad(b\ne a,\ba a)\nx\X[E={a,\ba a;a,\ba a}]\eq\frac{\ze x_1}{x_1-x_2}\II[bl=a,br=\ba a,mid]\mi k(x_1,x_2)\CC[E={a,\ba a;a,\ba a}]\quad(a\ne1)\nx\X[E={a,\ba a;c,\ba c}]\eq-k(x_1,x_2)\CC[E={a,\ba a;c,\ba c}]\quad(c\ne a,\ba a).
\end{flown}
Here $k$ is regular on each indicated component.

\subsubsection{A mixed crossing next to a cup or cap}
Write $H=\cH_i$. On the integral chain $\delta_i=0$, so
$H^{\op}=1/H$ by \eqref{eq:Hi}. Put
\begin{flow}
N_H[g](z)\eq\Cf{\frac{H(v)g(v)}{v-z}}{v\iv}\nx K_H(a,b)\eq\Cf{\frac{H(v)}{(v-a)(v-b)}}{v\iv}\nx\frac1{v-z}\eq\sum_{n\ge0}z^nv^{-n-1}.
\end{flow}
Take the coefficient termwise in $z$ using the Taylor expansion of
$g$ at $0$. Since $H,H^{\op}$ are Laurent polynomials on $V$ by
Lemma~\ref{lem:zfamily}, evaluation at a nilpotent dot is finite.

\begin{lemma}\label{lem:curls}
For $i\in J$ and $g\in R_V[[v]]$, with coefficients acting in the
rightmost region, we have
\begin{flown}{eq:curlsN}
\XA[x=r,a=r,bl=i,br=\ba i,ydr=g(y)]\eq\CA[c=r,a=r,bl=i,br=\ba i,ydl={N_H[g](y)}]\nx\XU[x=r,a=l,tl=\ba i,tr=i,ydl=g(y)]\eq-\,\CU[c=r,a=r,tl=\ba i,tr=i,ydr={N_{H^{\mathrm{op}}}[g](y)}]\nx\XU[x=r,a=r,tl=i,tr=\ba i,ydr=g(y)]\eq\CU[c=r,a=l,tl=i,tr=\ba i,ydl={N_H[g](y)}].
\end{flown}
\end{lemma}
\begin{proof}
By \eqref{eq:rot} and \eqref{eq:curl} the three unlabelled diagrams
reduce to curls on $\ba i,i,\ba i$, respectively. Since
\[
 H_{\ge0}(v)=a_i(\nu)\iv F_i(\nu;v),\qquad
 H^{\op}_{\ge0}(v)=-a_i(\nu)F_{\ba i}(\nu;-v),
\]
we obtain
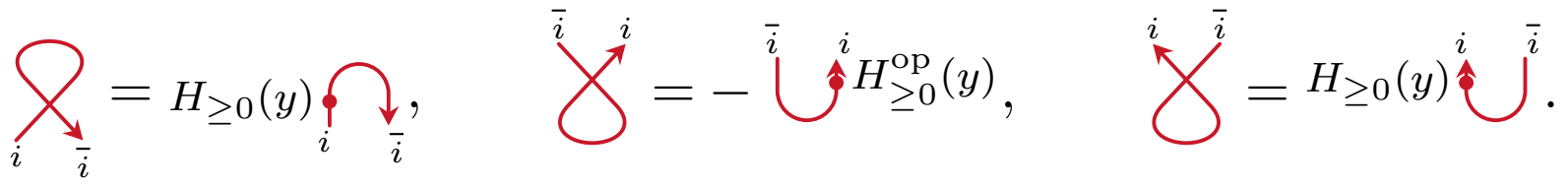
\begin{flow}
\XA[x=r,a=r,bl=i,br=\ba i]\eq\CA[c=r,a=r,bl=i,br=\ba i,ydl={H_{\ge0}(y)}]\nx\XU[x=r,a=l,tl=\ba i,tr=i]\eq-\,\CU[c=r,a=r,tl=\ba i,tr=i,ydr={H^{\mathrm{op}}_{\ge0}(y)}]\nx\XU[x=r,a=r,tl=i,tr=\ba i]\eq\CU[c=r,a=l,tl=i,tr=\ba i,ydl={H_{\ge0}(y)}].
\end{flow}
Multiply \eqref{eq:slideM} on both sides by the corresponding
resolvents. By \eqref{eq:Hi} and \eqref{eq:arrows},
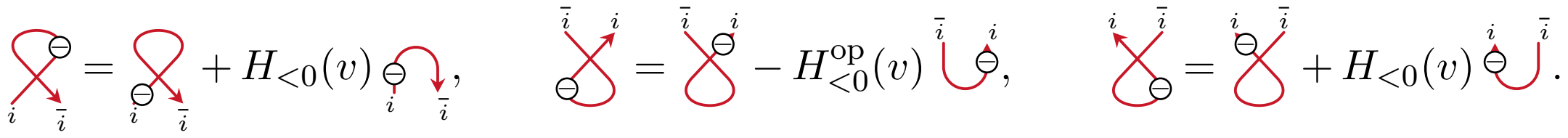
\begin{flow}
\XApm[a=r,bl=i,br=\ba i]{-}{r}\eq\XApm[a=r,bl=i,br=\ba i]{-}{b}\pl H_{<0}(v)\,\CApm[a=r,bl=i,br=\ba i]{-}{l}\nx
\XUpm[a=l,tl=\ba i,tr=i]{-}{l}\eq\XUpm[a=l,tl=\ba i,tr=i]{-}{t}\mi H^{\op}_{<0}(v)\,\CUpm[a=r,tl=\ba i,tr=i]{-}{r}\nx
\XUpm[a=r,tl=i,tr=\ba i]{-}{r}\eq\XUpm[a=r,tl=i,tr=\ba i]{-}{s}\pl H_{<0}(v)\,\CUpm[a=l,tl=i,tr=\ba i]{-}{l}.
\end{flow}
Multiply by $g(v)$ and take the coefficient of $v\iv$.
For $B=H,H^{\op}$ this gives the required labels since
\[
 \Cf{g(v)\frac{B_{\ge0}(y)+B_{<0}(v)}{v-y}}{v\iv}
 =N_B[g](y),\qquad
 \frac{B_{\ge0}(v)-B_{\ge0}(y)}{v-y}\in R_V[v,y].
 \qedhere
\]
\end{proof}
In oriented dots \eqref{eq:square} on either chain reads
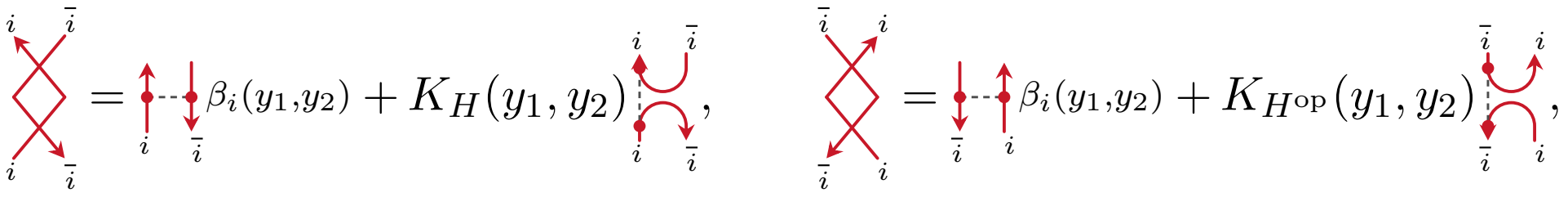
\begin{flown}{eq:mixedquad}
\XX[x=rr,a=ud,E={i,\ba i;i,\ba i}]\eq\II[c=r,a=ud,y,bl=i,br=\ba i,mid={\beta_i(y_1,y_2)}]\pl K_H(y_1,y_2)\CC[c=r,a=lr,y,E={i,\ba i;i,\ba i}]\nx\XX[x=rr,a=du,E={\ba i,i;\ba i,i}]\eq\II[c=r,a=du,y,bl=\ba i,br=i,mid={\beta_i(y_1,y_2)}]\pl K_{H^{\op}}(y_1,y_2)\CC[c=r,a=rl,y,E={\ba i,i;\ba i,i}],
\end{flown}
where $\beta_i=-1$ for $\delta_i=0$ and $\beta_i=-y_1-y_2$ for
$\delta_i=1$. Indeed, the identity coefficient in \eqref{eq:square}
is $-Q_{i,\ba i}(y_1,-y_2)$ for the first pair and
$-Q_{\ba i,i}(-y_1,y_2)$ for the second. With the left cup or cap
normalization, the formal terms are $H_{\ge0}(v)$ and
$H^{\op}_{\ge0}(v)$, using $u=-v$ in the second relation.
The negative parts times two resolvents have zero $v\iv$-coefficient.

\subsubsection{Dot slides and rotation}\label{sec:reverse-slides}
\begin{lemma}\label{lem:slides}
The reconstructed crossing satisfies both dot slides \eqref{eq:slide1}
and $\RR[x=p]=\X[x=n]$.
\end{lemma}
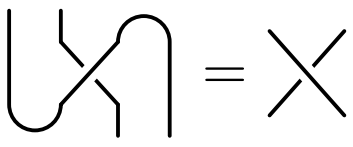
\begin{proof}
\textit{The first slide.}
Write $\Delta(B)=BX_1-X_2B$ and
$\Delta_\chi(B)=B\chi(X_1)-\chi(X_2)B$.
On $(1,1)\to(1,1)$, \eqref{eq:recfixcross}, \eqref{eq:fixslide}
and the scalar identities of Lemma~\ref{lem:fixslide} give
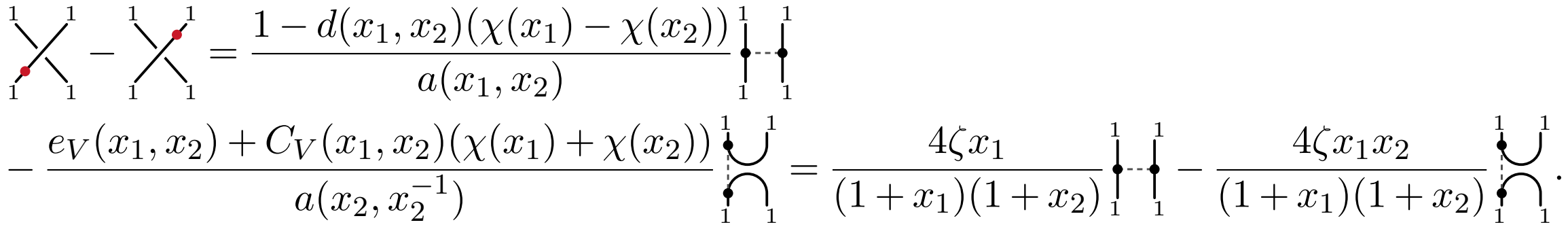
\begin{flow}
\X[e=1,ydbl]\mi\X[e=1,ydtr]\eq\frac{1-d(x_1,x_2)(\chi(x_1)-\chi(x_2))}{a(x_1,x_2)}\II[e=1,mid]\mi\frac{e_V(x_1,x_2)+C_V(x_1,x_2)(\chi(x_1)+\chi(x_2))}{a(x_2,x_2\iv)}\CC[e=1]\eq\frac{4\ze x_1}{(1+x_1)(1+x_2)}\II[e=1,mid]\mi\frac{4\ze x_1x_2}{(1+x_1)(1+x_2)}\CC[e=1].
\end{flow}
Since $\Delta_\chi(T)=4(1+X_2)\iv\Delta(T)(1+X_1)\iv$,
the two coefficients of $\Delta(T)$ are $\ze x_1$ and $-\ze x_2$.

For nonreciprocal inputs, use Proposition~\ref{prop:typeA} on two
upward strands. For distinct colours the exchanged block intertwines
the dots, and the diagonal term gives $\ze x_1$ by \eqref{eq:same}.
For $(\ba i,\ba i)$ use $x=\ba i(2-y)/(2+y)$ and
$\psi y_1-y_2\psi=-1$ for the downward crossing in \eqref{eq:recmixed}.
Thus


\begin{flow}
\X[dbl,E={\ba i,\ba i;,}]\mi\X[dtr,E={\ba i,\ba i;,}]\eq\Bigl[\frac{4\ba i\,P(y_2,y_1)}{(2+y_1)(2+y_2)}-q\iv(x_1-x_2)\Bigr]\II[bl=\ba i,br=\ba i,mid]\eq\bigl[(qx_1-q\iv x_2)-q\iv(x_1-x_2)\bigr]\II[bl=\ba i,br=\ba i,mid]\eq\ze\,\II[bl=\ba i,br=\ba i,dl].
\end{flow}
For $(a,\ba a)\to(c,\ba c)$ with $c\ne\ba a$, the coefficients
of the identity and cup--cap in \eqref{eq:same} give
\[
 \delta_{c,a}\ze x_1,\qquad -k(x_1,x_2)(x_2-x_1\iv)=-\ze x_2 .
\]
For the two exchanged components write $y,y'$ for the oriented dots
on the output cup and input cap. By \eqref{eq:recip2}--\eqref{eq:Dblack}
the common factor after sliding is
\[
 M=\frac{P(y,y)}{2-y}(2-y')=\frac\ze4(2+y)(2-y').
\]
Taking divided differences of $i\,h(y)$ and $\ba i\,h(-y)$ gives
\[
 \begin{aligned}
 (i,\ba i)\to(\ba i,i)\qquad
 \Delta(S)&=-\frac{4i M}{(2-y)(2-y')}E=-\ze X_2E,\\
 (\ba i,i)\to(i,\ba i)\qquad
 \Delta(T)&=-\frac{4\ba i M}{(2+y)(2+y')}E=-\ze E X_1 .
 \end{aligned}
\]
In the first line $T=S-\ze E$ on this component. This proves
$\Delta(T)=\ze(1-E)X_1$.

\textit{The second slide.}
Put $D=X_1X_2$. We have $DE=ED=E$.
For a red crossing $\psi$ on $(a,b)$ use the unoriented input dots
$v,w$ and output dots $v',w'$. By \eqref{eq:dotslide},
\[
 \psi v-w'\psi=C,\qquad \psi w-v'\psi=-C,\qquad
 C=\delta_{a,b}1-\delta_{a,\ba b}E^0,
\]
where $E^0$ is the red cup--cap. With $d=(2-v)(2-w)$ and
$d'=(2-v')(2-w')$,
\[
 \psi(v+w)=(v'+w')\psi,\qquad
 \psi d-d'\psi=Cw-w'C,\qquad
 (v'+w')(Cw-w'C)=0 .
\]
The last equality follows from \eqref{eq:dotbend}. Consequently
\[
 \psi(v+w)d\iv=(v'+w')(d')\iv\psi,\qquad
 D=ab\,h(v)h(w)=ab\bigl(1+4(v+w)d\iv\bigr).
\]
The endpoint labels commute with $D$, so $TD=DT$.
Multiplying the first slide on the left by $X_2\iv$ and on the
right by $X_2$ now gives
\[
 X_1T-TX_2=\ze X_1(1-E),\qquad SX_1=X_2T,\qquad TX_2=X_1S .
\]
Thus \eqref{eq:slideT} holds, using polynomial representatives for
regular labels as in Proposition~\ref{prop:kill}.

\textit{Rotation.} The right mate interchanges $\II$ and $\CC[nj]$ and
inverts the dot on the bent strand. Thus \eqref{eq:same} gives
\begin{flow}
\frac{\ze x_1}{x_1-x_2}\II[mid]\ \longmapsto\ \frac{\ze x_1\iv}{x_1\iv-x_2}\CC\eq\bigl(\ze-k(x_1,x_2)\bigr)\CC\nx-k(x_1,x_2)\CC\ \longmapsto\ -k(x_2,x_1\iv)\II[mid]\eq\Bigl(\frac{\ze x_1}{x_1-x_2}-\ze\Bigr)\II[mid].
\end{flow}
These are precisely the corresponding terms of $S$.

On the fixed block, expand \eqref{eq:rot} by \eqref{eq:psiV}.
In the proof of Proposition~\ref{prop:rotfix} the rotated black
crossing occurs once, with coefficient $G$. Keeping this term and
using \eqref{eq:slideT} on $S$ gives
\begin{flow}
0\eq\RL[x=r,c=r,e=1]\mi\X[x=r,e=1]\eq G(p,r;x_1,x_2)\Bigl(\RL[x=p,e=1]\mi\X[x=n,e=1]\Bigr),
\end{flow}
Here $p,r$ act at the output and $x_1,x_2$ at the input. These
commuting actions have nilpotent differences from $1$, so the unit
$G$ acts invertibly. Apply the inverse adjunction and
$T=S+\ze(1-E)$ to get
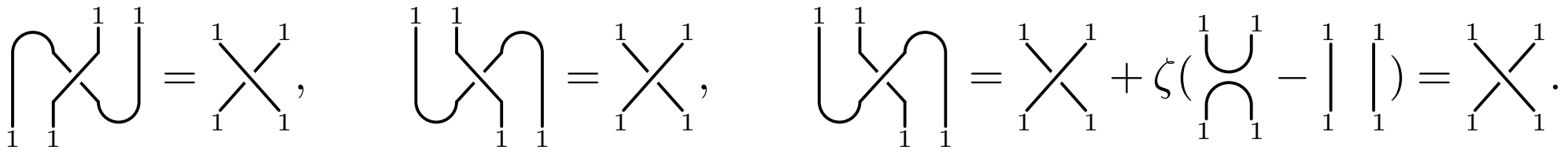
\begin{flow}
\RL[x=p,e=1]\eq\X[x=n,e=1]\nx
\RR[x=n,e=1]\eq\X[e=1]\nx
\RR[x=p,e=1]\eq\X[e=1]\pl\ze(\CC[nj,e=1]-\II[e=1])\eq\X[x=n,e=1].
\end{flow}

On the exchanged blocks with one fixed strand, $S=T$.
Use the scalar identities of Lemma~\ref{lem:fixbend},
Corollary~\ref{cor:nonfixbend} and Proposition~\ref{prop:awaybend}
with inverse labels. For example, for $j=Q^{\pm k}$, $k\ge1$, and
$E_{\pm k}=G[j]$,
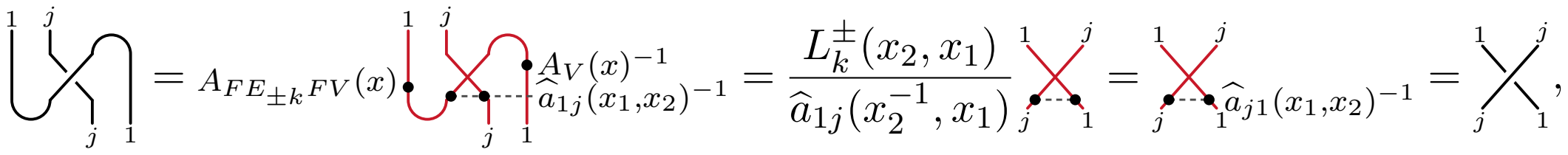
\begin{flow}
\RR[x=p,E={j,1;1,j}]\eq\RR[x=r,c=r,E={j,1;1,j},low={\ha_{1j}(x_1,x_2)^{-1}},cupl={A_{FE_{\pm k}FV}(x)},capr={A_V(x)^{-1}}]\eq\frac{L_k^\pm(x_2,x_1)}{\ha_{1j}(x_2\iv,x_1)}\X[x=r,E={j,1;1,j},low]\eq\X[x=r,E={j,1;1,j},low={\ha_{j1}(x_1,x_2)^{-1}}]\eq\X[E={j,1;1,j}],
\end{flow}

\textit{Nonfixed exchanged blocks.} For $i,j\in J$ we claim
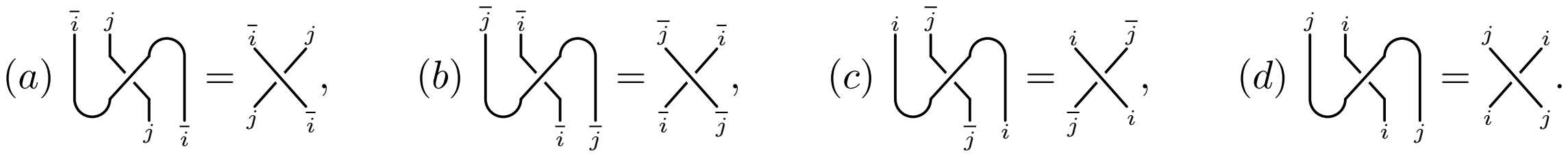
\begin{flow}
{(a)\ \RR[x=p,E={j,\ba i;\ba i,j}]=\X[x=n,E={j,\ba i;\ba i,j}]}\nx{(b)\ \RR[x=p,E={\ba i,\ba j;\ba j,\ba i}]=\X[x=n,E={\ba i,\ba j;\ba j,\ba i}]}\nx{(c)\ \RR[x=p,E={\ba j,i;i,\ba j}]=\X[x=n,E={\ba j,i;i,\ba j}]}\nx{(d)\ \RR[x=p,E={i,j;j,i}]=\X[x=n,E={i,j;j,i}]}.\inum{eq:fourarrows}
\end{flow}
Suppose $i\ne j$. Then $S=T$ on these blocks.
The right adjunction gives (a) and (b) by \eqref{eq:recmixed}.
For (c), read $b_{\sF_jV,i}$ on the upper cup and use
$t_{ij}/t_{ji}=S_{ij}(x_2,x_1\iv)/S_{ji}(x_1\iv,x_2)$ by
\eqref{eq:Sij}. With \eqref{eq:gammashift} this gives
\begin{flow}
\RR[x=p,E={\ba j,i;i,\ba j}]\eq t_{ij}\RR[x=r,c=r,a=ll,aa=dd,E={\ba j,i;i,\ba j},low={a_{ij}(x_1^{-1},x_2^{-1})^{-1}},cupl={b_{\sF_jV,i}(x)},capr={b_i(x)^{-1}}]\eq\frac{t_{ij}}{t_{ji}}\X[x=r,a=du,E={\ba j,i;i,\ba j},low={\frac1{S_{ij}(x_2,x_1^{-1})a_{ij}(x_2,x_1^{-1})}},sh=.86]\eq\X[x=r,a=du,E={\ba j,i;i,\ba j},low={\frac1{S_{ji}(x_1^{-1},x_2)a_{ij}(x_2,x_1^{-1})}},sh=.86]\eq\X[E={\ba j,i;i,\ba j}].
\end{flow}
For (d) the upper cup carries $b_{\sE_iV,j}(x_2)=S_{ji}(x_2,x_1)b_j(x_2)$.
Hence
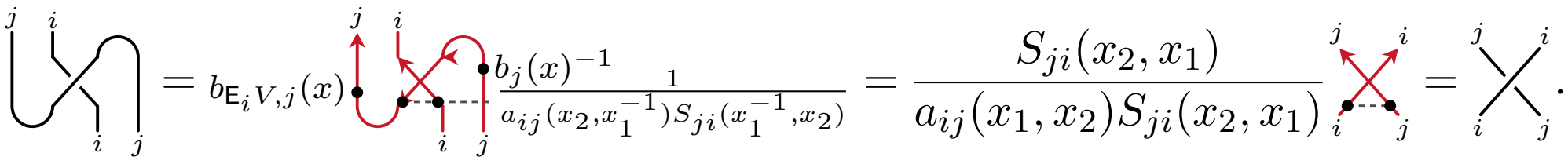
\begin{flow}
\RR[x=p,E={i,j;j,i}]\eq\RR[x=r,c=r,a=ll,aa=du,E={i,j;j,i},low={\frac1{a_{ij}(x_2,x_1^{-1})S_{ji}(x_1^{-1},x_2)}},cupl={b_{\sE_iV,j}(x)},capr={b_j(x)^{-1}}]\eq\frac{S_{ji}(x_2,x_1)}{a_{ij}(x_1,x_2)S_{ji}(x_2,x_1)}\X[x=r,a=uu,E={i,j;j,i},low]\eq\X[E={i,j;j,i}].
\end{flow}
Let $i=j$. Rotation separates the two arguments of $P$.
To bring them to the same side of the crossing we use
\eqref{eq:slideM} and the divided differences
\begin{flown}{eq:dP}
\partial_1P(y_2)\eq\tfrac14\bigl[q(2-y_2)+q\iv(2+y_2)\bigr]\nx\partial_2P(y_1)\eq-\tfrac14\bigl[q(2+y_1)+q\iv(2-y_1)\bigr].
\end{flown}
(a) Rotating \eqref{eq:recT} puts the first argument at the upper left.
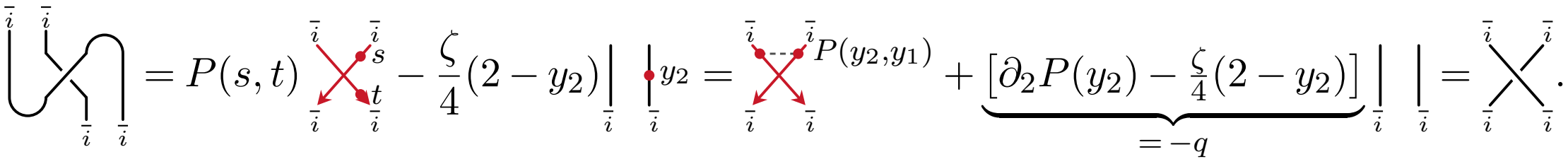
\begin{flow}
\RR[x=p,E={i,\ba i;\ba i,i}]\eq P(s,t)\,\X[x=r,a=ud,E={i,\ba i;\ba i,i},ydtl=s,ydbl=t]\mi q\iv\CC[nj,E={i,\ba i;\ba i,i}]\eq\X[x=r,a=ud,E={i,\ba i;\ba i,i},y,up={P(y_1,y_2)}]\pl\underbrace{\bigl[-\partial_2P(y_1)-q\iv\bigr]}_{=\,\frac\ze4(2+y_1)}\CC[nj,ydtl=y_1,E={i,\ba i;\ba i,i}]\eq\X[x=n,E={i,\ba i;\ba i,i}].
\end{flow}
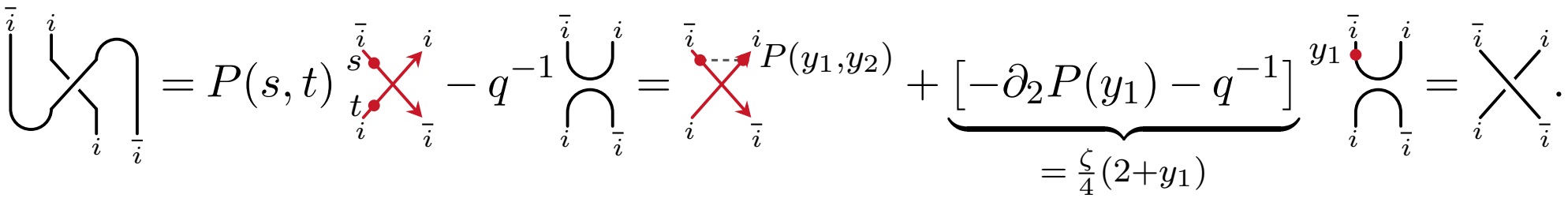
(b) In \eqref{eq:recip1} the cup--cap rotates to the identity. Hence
\begin{flow}
\RR[x=p,E={\ba i,\ba i;\ba i,\ba i}]\eq P(s,t)\,\X[x=r,a=dd,E={\ba i,\ba i;\ba i,\ba i},ydtr=s,ydbr=t]\mi\frac\ze4(2-y_2)\II[ydr=y_2,bl=\ba i,br=\ba i]\eq\X[x=r,a=dd,E={\ba i,\ba i;\ba i,\ba i},y,up={P(y_2,y_1)}]\pl\underbrace{\bigl[\partial_2P(y_2)-\tfrac\ze4(2-y_2)\bigr]}_{=\,-q}\II[bl=\ba i,br=\ba i]\eq\X[x=n,E={\ba i,\ba i;\ba i,\ba i}].
\end{flow}
(c) Put $\beta(y)=b_i(i\,h(y))$. The upper cup carries
$b_{\sF_iV,i}(x_1)=b_i(x_1)/S_{ii}(x_1,x_2\iv)$.
Slide $P(t,s)/\beta(t)$ up in the rotated crossing and $f_i\iv$
up in \eqref{eq:recip1}. On a cap $f_i\iv=\beta(y')\iv$.
With $y,y'$ on the cup and cap, \eqref{eq:Dblack} gives
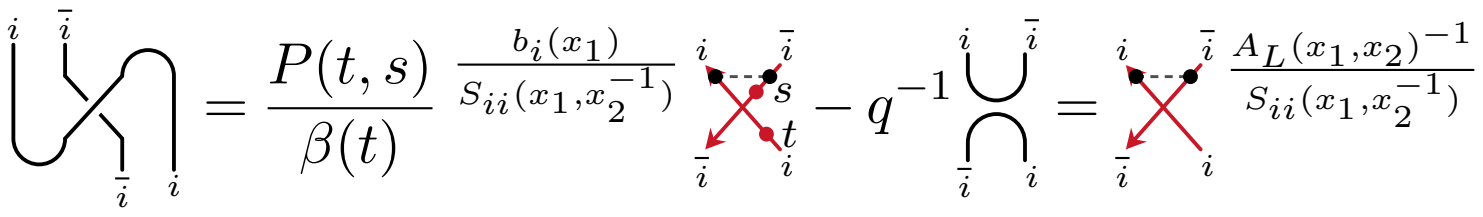
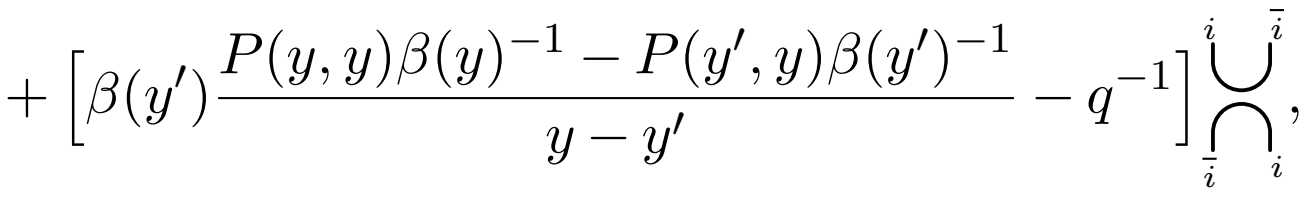
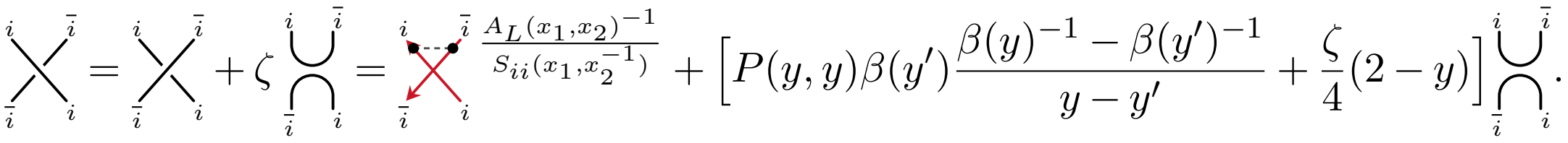
\begin{flow}
\RR[x=p,E={\ba i,i;i,\ba i}]\eq\frac{P(t,s)}{\beta(t)}\,\X[x=r,a=du,E={\ba i,i;i,\ba i},upl={\frac{b_i(x_1)}{S_{ii}(x_1,x_2^{-1})}},ydbr=t,ydmtr=s,sh=.86]\mi q\iv\CC[nj,E={\ba i,i;i,\ba i}]\eq\X[x=r,a=du,E={\ba i,i;i,\ba i},up={\frac{A_L(x_1,x_2)^{-1}}{S_{ii}(x_1,x_2^{-1})}},sh=.86]\pl\Bigl[\beta(y')\frac{P(y,y)\beta(y)\iv-P(y',y)\beta(y')\iv}{y-y'}-q\iv\Bigr]\CC[nj,E={\ba i,i;i,\ba i}]\nx
\X[x=n,E={\ba i,i;i,\ba i}]\eq\X[E={\ba i,i;i,\ba i}]\pl\ze\,\CC[nj,E={\ba i,i;i,\ba i}]\eq\X[x=r,a=du,E={\ba i,i;i,\ba i},up={\frac{A_L(x_1,x_2)^{-1}}{S_{ii}(x_1,x_2^{-1})}},sh=.86]\pl\Bigl[P(y,y)\beta(y')\frac{\beta(y)\iv-\beta(y')\iv}{y-y'}+\frac\ze4(2-y)\Bigr]\CC[nj,E={\ba i,i;i,\ba i}].
\end{flow}
The brackets differ by $\partial_1P(y)-q\iv-\ze(2-y)/4=0$.

(d) In the middle block of \eqref{eq:recip1} the right region is
$\sE_iV$. Write $x_0$ for the cup dot. By Lemma~\ref{lem:transport}
and \eqref{eq:Ci}, after cancellation on the diagonal,
\[
 \begin{aligned}
 \al_{\sE_iV,i}(x_2)\iv
 &=\frac{S_{ii}(x_2,x_2)b_i(x_2)}{S_i^\Delta(x_2)}=b_i(x_2),\\
 f_{\sE_iV,i}(x_0\iv,x_1)
 &=\frac{S_{ii}(x_0,x_1)S_{ii}(x_0,x_2)b_i(x_0)}{S_i^\Delta(x_0)}
 =b_{\sF_i\sE_i\sE_iV,i}(x_0).
 \end{aligned}
\]
Thus the cap and cup labels cancel the corresponding crossing labels,
leaving



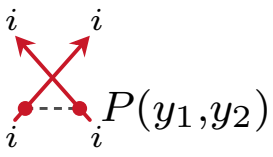
\begin{flow}
\RR[x=p,E={i,i;i,i}]\eq P(s,t)\,\X[x=r,a=uu,E={i,i;i,i},ydtr=s,ydbr=t]\mi\frac\ze4(2+y_2)\II[ydr=y_2,bl=i,br=i]\eq\X[x=r,a=uu,E={i,i;i,i},y,low={P(y_1,y_2)}]\mi\underbrace{\bigl[\partial_1P(y_2)+\tfrac\ze4(2+y_2)\bigr]}_{=\,q}\II[bl=i,br=i]\eq\X[x=n,E={i,i;i,i}].\fqed
\end{flow}
\end{proof}

\subsubsection{Untwisting the cup}
\begin{lemma}\label{lem:untwist}
The reconstructed crossing satisfies $\XU=t_V\iv\CU$.
\end{lemma}
\begin{proof}
Project to $(j,\ba j)$ and let $x$ be its left dot. By
\eqref{eq:recD} and \eqref{eq:threepp},
\[
 D_V=\sum_{r\in I}D_{V,r},\qquad
 D_{V,r}(u)=\operatorname{pp}_r L_V^+(u)+\frac{\delta_{r,1}}{2(u-1)},
 \qquad \operatorname{pp}_r F=\cf{F(u)}{(u-r)^{<0}}.
\]

\textit{Exchanged blocks.} For $i\in J$ and $p$ regular at the
colour of the left leg of the loop, we have


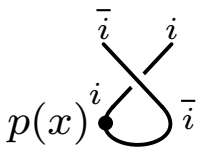

\begin{flown}{eq:closeT}
\XU[tl=i,tr=\ba i,l=\ba i,rr=i,dl=p(x)]\eq\ze x\Cf{\frac{p(u\iv)L_V^+(u)}{u-x}}{(u-i)\iv}\CU[tl=i,tr=\ba i,dl]\nx\XU[x=n,tl=\ba i,tr=i,l=i,rr=\ba i,dl=p(x)]\eq\ze\Cf{\frac{u\,p(u\iv)L_V^+(u)}{u-x}}{(u-\ba i)\iv}\CU[tl=\ba i,tr=i,dl].
\end{flown}
Expand $(u-x)\iv$ in powers of $x-j$ at the output colour $j$,
including the moving pole as in Section~\ref{sec:spectral}.
In the diagram of \eqref{eq:recip2} with output $(i,\ba i)$,
the lower label restricts to $(c_i b_i)\iv$ on the loop.
The upper label is $P(y,y)/((2-y)\al_i(x))$, with $y=\chi_i(x)$.
By \eqref{eq:curlsN}, \eqref{eq:bL} and \eqref{eq:Ci},
\begin{flow}
\XU[tl=i,tr=\ba i,l=\ba i,rr=i,dl=p(x)]\eq\frac{\ze(2+y)}{4\,\al_i(x)}\XU[x=r,a=r,tl=i,tr=\ba i,dr={\frac{p(x^{-1})}{c_i(x)b_i(x)}}]\eqy{\eqref{eq:curlsN}}\frac{\ze(2+y)}{4\,\al_i(x)}\Cf{\frac{p(u\iv)}{c_i(u)b_i(u)}\,\frac{b_i(u)L_V^+(u)}{\chi_i(u)-\chi_i(x)}}{(u-i)\iv}\CU[c=r,a=l,tl=i,tr=\ba i,dl]\eq\Cf{p(u\iv)L_V^+(u)\,\frac\ze4(2+\chi_i(x))\frac{2-\chi_i(u)}{\chi_i(u)-\chi_i(x)}}{(u-i)\iv}\CU[tl=i,tr=\ba i,dl].
\end{flow}
The last factor simplifies by
\[
 \frac{(2+\chi_i(x))(2-\chi_i(u))}{4(\chi_i(u)-\chi_i(x))}
 =\frac{x}{u-x}.
\]
For the other block put $s=x\iv$, $y=\chi_i(s)$. The lower cup
contributes $\al_i\iv$. Using $K_i^-=L_V^-$ from
Proposition~\ref{prop:circle} gives
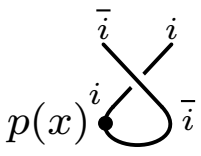
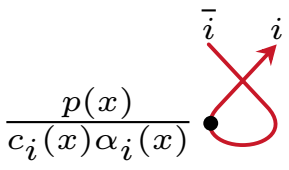


\begin{flow}
\XU[x=n,tl=\ba i,tr=i,l=i,rr=\ba i,dl=p(x)]\eq\frac{\ze(2+y)}4\XU[x=r,a=l,tl=\ba i,tr=i,dl={\frac{p(x)}{c_i(x)\al_i(x)}}]\eqy{\eqref{eq:curlsN}}-\Cf{p(w)L_V^-(w)\frac{\ze s}{w-s}}{(w-i)\iv}\CU[tl=\ba i,tr=i,dl]\eqy{w=u\iv}\ze\Cf{\frac{u\,p(u\iv)L_V^+(u)}{u-x}}{(u-\ba i)\iv}\CU[tl=\ba i,tr=i,dl].
\end{flow}
Here $L_V^-(w)\,dw=L_V^+(u)\,du$ and $-s/(w-s)=u/(u-x)$
for $w=u\iv$. Take $p=1$. Replacing $S$ by $T$ in the second
block subtracts $\ze\cf{L_V^+(u)}{(u-\ba i)\iv}$ from the
coefficient, replacing $u$ in the numerator by $x$.
For $F(u)=\sum_{n\ge-m}F_n(u-j)^n$ the expansion in \eqref{eq:closeT}
gives
\[
 \Cf{\frac{F(u)}{u-x}}{(u-j)\iv}
 =\sum_{n\ge0}F_n(x-j)^n=(F-\operatorname{pp}_jF)(x).
\]
Thus for $j\ne1$,


\begin{flown}{eq:exchcup}
\XU[tl=j,tr=\ba j,l=\ba j,rr=j]\eq\ze x\bigl(L_V^+(x)-D_{V,j}(x)\bigr)\CU[tl=j,tr=\ba j,dl]\nx D_{V,j}(x)\eq\cf{L_V^+(x)}{(x-j)^{<0}}.
\end{flown}
\textit{Nonfixed output.} For a circle with right dot $z$ of colour
$r\ne j$, the coefficient $-k(x,z\iv)=-\ze x/(x-z)$ closes to
$-\ze xD_{V,r}(x)$. By \eqref{eq:same} and \eqref{eq:exchcup},
\begin{flow}
\XU[tl=j,tr=\ba j]\eq\frac{\ze x^2}{x^2-1}\CU[dl,tl=j,tr=\ba j]\pl\XU[tl=j,tr=\ba j,l=\ba j,rr=j]\mi\sum_{r\ne j}k(x_1,x_2)\CUO[tl=j,tr=\ba j,l=\ba r,rr=r]\eq\Bigl[\frac{\ze x^2}{x^2-1}+\ze x\bigl(L_V^+(x)-D_V(x)\bigr)\Bigr]\CU[dl,tl=j,tr=\ba j]\eqy{\eqref{eq:recD}}t_V\iv\,\CU[tl=j,tr=\ba j].
\end{flow}
\textit{Fixed output.} Put $p=p_{11}$, $\eta_1=p\eta$ and
$U_1=pT\eta-t_V\iv\eta_1$. The red crossing $\psi$ kills the red
cup $\eta_1^0$, since its mate is the curl by \eqref{eq:rot} and
$\cf{(-1/(2u))(u+y)\iv}{u\iv}=0$ in \eqref{eq:curl}.

For the split kernel use only the fixed pole as in
Proposition~\ref{prop:kill}. Take $f(x)=b_V(x)a(x,x\iv)$ and its
polynomial representative $\widehat f$ there. In the first slide
retain the term
\[
 p\widehat f(X_2)T\eta=t_V\iv f(X_2)\eta_1+f(X_2)U_1 .
\]
The other terms in \eqref{eq:Pcup} use only the slides and circles
of Lemma~\ref{lem:slides} and Proposition~\ref{prop:circle}.
By \eqref{eq:halfz} their sum with the first term above gives
\[
 0=\psi\eta_1^0=f(X_2)U_1+b_V(x)\Phi(x)\eta_1,\qquad
 \Phi(x)=\frac{(x^2-1)e_V^{\circl}(x)L_V^+(x)+1}{2\chi(x)}
             -C_{1,V}(\chi(x)).
\]
As in \eqref{eq:Lambda}, $\Phi=0$ by \eqref{eq:sigmaH} and
$2zC_{1,V}(z)=1-\si_1(\la)z_1(z)$.
Since $f(1)$ is a unit, $U_1=0$.
\end{proof}

\begin{corollary}\label{cor:untwist}
We have $\XA=t_V\iv\CA$, $\XU[x=n]=t_V\CU$ and $\XA[x=n]=t_V\CA$.
\end{corollary}
\begin{proof}
Rotation interchanges $T,S$ and $1,E$ by Lemma~\ref{lem:slides} and
the skein relation. Since $t$ passes the strands by
Proposition~\ref{prop:Oslide}, the full mate gives
$\varepsilon T=t_V\iv\varepsilon$. By Proposition~\ref{prop:circle},
\[
 S\eta=\bigl(t_V\iv-\ze+\ze(1+(t_V-t_V\iv)/\ze)\bigr)\eta=t_V\eta .
\]
Taking the full mate gives $\varepsilon S=t_V\varepsilon$.
\end{proof}

\subsubsection{The inverse relation}
We prove the inverse relations
\begin{flown}{eq:inv}
\XX[x=np]\eq\II\eq\XX[x=pn].
\end{flown}
\begin{proposition}\label{prop:inverse}
On the integral chain $TS=ST$ and $\Omega=TS-1$ preserves the
ordered pairs of colours.
Its component at $(a,b)$ vanishes if $ab\ne1$ or $(a,b)=(1,1)$.
\end{proposition}
\begin{proof}
By Lemma~\ref{lem:untwist} and Corollary~\ref{cor:untwist},
$TE=ET=t_V\iv E$. Thus Lemma~\ref{lem:slides} gives
\[
 TS=ST=T^2-\ze T+\ze t_V\iv E,\qquad
 TSX_1=TX_2T=X_1ST,\qquad STX_2=SX_1S=X_2TS .
\]
Hence $\Omega=TS-1$ preserves the simultaneous generalized
eigenspaces of $X_1,X_2$.

\textit{Distinct nonreciprocal colours.} Let $a\ne b^{\pm1}$.
The intermediate pair $(a,b)$ contributes
\[
 \frac{\ze x_1}{x_1-x_2}\left(\frac{\ze x_1}{x_1-x_2}-\ze\right)
 =\frac{\ze^2x_1x_2}{(x_1-x_2)^2}=1-\QH(x_1,x_2).
\]
For the remaining pair $(b,a)$ the exchanged blocks of $S,T$ coincide.
It suffices to prove
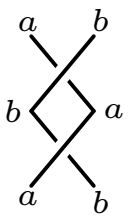

\begin{flown}{eq:QHrec}
\XX[x=pp,E={a,b;a,b},ml=b,mr=a]\eq\QH(x_1,x_2)\II[mid,bl=a,br=b]\nx\QH(x_1,x_2)\eq\frac{(qx_1-q\iv x_2)(q\iv x_1-qx_2)}{(x_1-x_2)^2}.
\end{flown}
For distinct $i,j\in J$, Proposition~\ref{prop:adj} and
\eqref{eq:aall} give
\[
 a_{ij}(u,v)a_{ji}(v,u)\QH(u,v)
 =Q_{ij}(\chi_i(u),\chi_j(v))
 =t_{ji}\bigl(\chi_j(v)-\chi_i(u)\bigr)^{-c_{ij}} .
\]
Thus \eqref{eq:square} gives \eqref{eq:QHrec} for two upward
strands. For two downward strands use \eqref{eq:arrcross},
$Q_{\ba i,\ba j}(-z,-w)=Q_{ij}(z,w)$ and
$\QH(u\iv,v\iv)=\QH(u,v)$. For one fixed strand,
\eqref{eq:hat} and \eqref{eq:hatk} give
\[
 \ha_{1j}(u,v)\ha_{j1}(v,u)=
 \begin{cases}
 a_{1j}(u,v)a_{j1}(v,u)&j=Q^{\pm1},\\
 \QH(u,v)\iv&j\in I\setminus\{1,Q,Q\iv\}.
 \end{cases}
\]

For $(i,\ba j)$ put $u=x_1$, $v=x_2\iv$. As $i,\ba j$ are not
adjacent, the oriented red double crossing equals $t_{ji}$ by
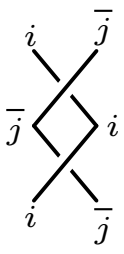
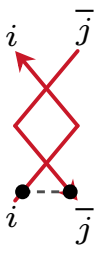
\eqref{eq:arrcross}. Hence
\begin{flow}
\XX[x=pp,E={i,\ba j;i,\ba j},ml=\ba j,mr=i]\eq\XX[x=rr,a=ud,E={i,\ba j;i,\ba j},low={\frac1{a_{ji}(v,u)a_{ij}(u,v)S_{ji}(v,u)}},sh=.86]\eq\frac{t_{ji}}{a_{ji}(v,u)a_{ij}(u,v)S_{ji}(v,u)}\II[mid,bl=i,br=\ba j]\eq\QH(u,v\iv)\II[mid,bl=i,br=\ba j].
\end{flow}
Indeed, by \eqref{eq:Sij} and \eqref{eq:transport},
\[
 S_{ji}(v,u)\cR(u,v)=(\chi_j(v)-\chi_i(u))^{c_{ij}},\qquad
 \cR(u,v)\QH(u,v)=\QH(u,v\iv).
\]
For $(\ba j,i)$ interchange $x_1,x_2$ and use symmetry of $\QH$.

\textit{Equal nonfixed colours.} Let $\psi$ be the oriented red
crossing and put $P^s=P(y_2,y_1)$. By \eqref{eq:recT} and
\eqref{eq:recmixed},
\[
 B=T+q\iv=S+q=
 \begin{cases}
 \psi P &(i,i),\\
 P^s\psi &(\ba i,\ba i).
 \end{cases}
\]
Since $\psi^2=0$ and $(P-P^s)/(y_1-y_2)=q+q\iv$, the two dot
slides, with opposite signs, give $B^2=(q+q\iv)B$ in both cases.
Thus $TS=1$.

\textit{The fixed pair.} Use the notation of
Proposition~\ref{prop:square}. For $p=p_{11}$ and $T_0=pTp$,
\eqref{eq:same} gives
\[
 T_0^2-\ze T_0-p=p\Omega p-\ze t_V\iv pEp
                         -\sum_{j\ne1}pT p_{j\ba j}Tp .
\]
Retain $p\Omega p$ in Step~4 of that proof. All other terms
of \eqref{eq:nine} use the slides, untwisting and circles proved
above. Hence \eqref{eq:Lambda} becomes
\[
 (a_*^s)\iv U\psi^2 U\iv a_*\iv
 =p\Omega p+\mathcal E\left[M\frac{\Phi(x_1)-\Phi(x_3)}{z_1-z_3}\right]
 =p\Omega p ,
\]
where $\psi$ is the fixed red crossing and $\Phi=0$ as in
Lemma~\ref{lem:untwist}. In \eqref{eq:square}, $Q_{11}=0$ and
the formal bubble $-1/(2u)$ times two resolvents has zero
$u\iv$-coefficient. Thus $\psi^2=0$ and $p\Omega p=0$.
\end{proof}

\subsubsection{The remaining reciprocal pairs}
Fix $i\in J$. For $j\in\{i,\ba i\}$ write $p_j=p_{j\ba j}$,
$\Omega_j=p_j\Omega p_j$ and
$\mathcal E_j[F]=F(r,s)\CC[E={j,\ba j;j,\ba j}]$, where $r,s$
are the upper and lower left dots, respectively. Put
\[
 (A,B,d)=
 \begin{cases}
 (T,S,r)& j=i,\\
 (S,T,s)& j=\ba i,
 \end{cases}
 \qquad
 \mathcal J_j[g]=
 \Cf{\frac{u\,g(u)L_V^+(u)}{(u-r)(u-s)}}{(u-j)\iv}.
\]
Both denominators are expanded as in \eqref{eq:closeT}.

\begin{lemma}\label{lem:exchprod}
For $j\in\{i,\ba i\}$ we have
\[
 p_j A p_{\ba j} Bp_j
 =\QH(X_1,X_2)p_j+\Omega_j+\ze^2\mathcal E_j[d\,\mathcal J_j[1]] .
\]
\end{lemma}
\begin{proof}
Put $\rho_j=L_V^+-D_{V,j}$. By the expansion in \eqref{eq:closeT},
\[
 \mathcal J_j[1]=\frac{r\rho_j(r)-s\rho_j(s)}{r-s},\qquad
 \frac{u(r-s)}{(u-r)(u-s)}=\frac r{u-r}-\frac s{u-s}.
\]
The divided difference is taken in independent variables before
evaluating at the dots.

From $p_j ABp_j=p_j+\Omega_j$ subtract all products through pairs
other than $(\ba j,j)$. By \eqref{eq:same} the two straight terms
give $(1-\QH)p_j$. Write $a_T,a_S$ for the straight coefficients
restricted to $(x,x\iv)$ and $b_T,b_S$ for the cup--cap coefficients.
Then
\[
 \begin{aligned}
 a_T(x)&=\frac{\ze x^2}{x^2-1},& a_S(x)&=\frac{\ze}{x^2-1},\\
 b_T(r,s)&=-\frac{\ze rs}{rs-1},& b_S(r,s)&=-\frac{\ze}{rs-1}.
 \end{aligned}
\]
For a middle circle with right dot $z$ this gives
\[
 \begin{aligned}
 a_A(r)b_B(r,s)+b_A(r,s)a_B(s)
    &=-\frac{\ze^2 d(r+s)}{(r^2-1)(s^2-1)},\\
 b_A(r,z\iv)b_B(z\iv,s)&=\frac{\ze^2 d z}{(r-z)(s-z)}.
 \end{aligned}
\]
Close the second line over all right colours other than $j$.
By \eqref{eq:recD} the corresponding resolvent is
\[
 D'=D_V-D_{V,j}=\rho_j+\frac{u}{u^2-1}-\frac{t_V\iv}{\ze u}.
\]
Thus the closed coefficient is
\[
 \ze^2d\,\frac{rD'(r)-sD'(s)}{s-r}
 =\frac{\ze^2d(r+s)}{(r^2-1)(s^2-1)}
   -\ze^2d\,\mathcal J_j[1].
\]
The first term cancels the two mixed products, proving the formula.
\end{proof}

\begin{proposition}\label{prop:allinv}
The reconstructed crossings satisfy \eqref{eq:inv} on every ordered pair of colours in $Q^\Z$.
\end{proposition}
\begin{proof}
By Proposition~\ref{prop:inverse} it remains to prove $\Omega_i=\Omega_{\ba i}=0$
for $i\in J$. With the notation of Lemma~\ref{lem:exchprod} put
\[
 \begin{aligned}
 A_0(x)&=A_L(x,x\iv)=A_R(x\iv,x)=\frac{(x+i)^2}{4i\ze x},\\
 g_i(x_1,x_2)&=f_i(x_1,x_2)A_R(x_1,x_2),\\
 g_{\ba i}(x_1,x_2)&=\al_i(x_2\iv)A_L(x_1,x_2),\\
 G_j(u)&=g_j(u\iv,u)=
 \begin{cases}
 b_i(u)A_0(u)&j=i,\\
 \al_i(u\iv)A_0(u\iv)&j=\ba i .
 \end{cases}
 \end{aligned}
\]
We compute $M_j=p_j A p_{\ba j}g_j(X_1,X_2)Bp_j$ in two ways.

\textit{Red crossings.} The middle labels cancel by \eqref{eq:recip2},
giving
\begin{flow}
M_i\eq\XX[x=rr,a=ud,E={i,\ba i;i,\ba i},up={\frac{c_i(x_1)}{\al_i(x_2^{-1})A_L(x_1,x_2)}},low={c_i(x_1)^{-1}},sh=.86]\nx
M_{\ba i}\eq\XX[x=rr,a=du,E={\ba i,i;\ba i,i},up={\frac{c_i(x_2)}{A_R(x_1,x_2)}},low={\frac1{f_i(x_1,x_2)c_i(x_2)}},sh=.86].
\end{flow}
For the cup--cap set
\[
 \begin{array}{c|ccccc}
 j&a&b&H_j&\ell_j&L_j\\ \hline
 i&r&s&H&b_i&L_V^+\\
 \ba i&r\iv&s\iv&H^{\op}&\al_i&L_V^-
 \end{array}
 \qquad y=\chi_i(a),\qquad y'=\chi_i(b).
\]
Since $\al_i\iv$ converts the left cup and $f_i\iv$ restricts to
$b_i\iv$ on the left cap, \eqref{eq:mixedquad} gives
\[
 M_j=-g_{\ba j}(X_1,X_2)\iv p_j
     +\mathcal E_j\left[\tfrac{\ze}4(2+y)(2-y')K_{H_j}(y,y')\right].
\]
Substitute $v=\chi_i(w)$ and use
$\chi_i'(w)H_j(\chi_i(w))=\ell_j(w)L_j(w)$ from
Proposition~\ref{prop:circle}. Since
\[
 \frac{2+y}{\chi_i(w)-y}=\frac{a(w+i)}{i(w-a)},\qquad
 \frac{2-y'}{\chi_i(w)-y'}=\frac{w+i}{w-b},
\]
we obtain
\begin{flown}{eq:kred}
\frac\ze4(2+y)(2-y')K_{H_j}(y,y')\eq
\ze^2a\Cf{\frac{w A_0(w)\ell_j(w)L_j(w)}{(w-a)(w-b)}}{(w-i)\iv}
\eq\ze^2d\,\mathcal J_j[G_j].
\end{flown}
For $j=\ba i$ the last equality uses $w=u\iv$ and
\[
 L_V^-(w)\,dw=L_V^+(u)\,du,\qquad
 \frac{aw}{(w-a)(w-b)}=\frac{su}{(u-r)(u-s)} .
\]

\textit{Black crossings.} Put $g_j^s(x_1,x_2)=g_j(x_2,x_1)$.
Slide $g_j$ down through $B$ by the last two identities in
\eqref{eq:slideT}, taking polynomial representatives as in
Lemma~\ref{lem:slides} with one extra Taylor order for divided
differences. On the exchanged block the correction is a
cup--cap with upper and lower left dots $w,s$ and label
\[
 \begin{aligned}
 \Delta_j(w,s)&=\ze\frac{G_j(s)-G_j(w\iv)}{ws-1}
      \begin{cases}1&j=i,\\ws&j=\ba i,\end{cases}\\
 \Delta_j(u\iv,s)&=\ze\frac{G_j(u)-G_j(s)}{u-s}
      \begin{cases}u&j=i,\\s&j=\ba i.\end{cases}
 \end{aligned}
\]
The second line is regular. The input label $g_j^s$ restricts to
$G_j(s)$ on the cap. Apply Lemma~\ref{lem:exchprod} to the first
term and \eqref{eq:closeT} with $p(w)=\Delta_j(w,s)$ to the correction.
Suppressing $(X_1,X_2)$ gives
\[
 \begin{aligned}
 M_j&=(\QH p_j+\Omega_j)g_j^s
  +\ze^2\mathcal E_j\left[d\bigl(G_j(s)\mathcal J_j[1]
                  +\mathcal J_j[G_j-G_j(s)]\bigr)\right]\\
 &=(\QH p_j+\Omega_j)g_j^s+\ze^2\mathcal E_j[d\,\mathcal J_j[G_j]].
 \end{aligned}
\]
Subtracting the two expressions and using \eqref{eq:kred} gives
\[
 \Omega_j g_j^s=-\bigl(g_{\ba j}\iv+\QH g_j^s\bigr)p_j .
\]

Take $(u,v)=(x_1,x_2\iv)$ for $j=i$ and $(x_2,x_1\iv)$ for
$j=\ba i$. In independent variables, \eqref{eq:transport} and
\eqref{eq:Ppoly} give
\[
 \cR(u,v)=\frac{\QH(u,v\iv)}{\QH(u,v)},\qquad
 A_i(u,v)A_i(v,u)(\chi_i(u)-\chi_i(v))^2
 =-\frac{(u-v)^2}{(u-Qv)(u-Q\iv v)}=-\QH(u,v)\iv .
\]
Hence by \eqref{eq:Sij},
\begin{flown}{eq:minusone}
g_{\ba j}g_j^s\eq S_{ii}(v,u)A_i(v,u)A_i(u,v)\eq-\frac1{\cR(u,v)\QH(u,v)}\eq-\frac1{\QH(u,v\iv)}\eq-\frac1{\QH(x_1,x_2)}.
\end{flown}
After cancellation this is an identity of units at $(u,v)=(i,i)$,
since $i=Q^k$ with $k\ge1$ and $i^2\notin\{1,Q,Q\iv\}$.
Thus $\Omega_j g_j^s=0$ and $g_j^s$ is a unit, proving $\Omega_j=0$.
\end{proof}
Section~\ref{sec:comparison} proves the local relations on both
chains before evaluation, including $(q,q\iv)$.


\section{Completed diagrams and the comparison of affine actions}\label{sec:comparison}

Assume that $q$ has infinite order, except in the dot calculation
of Section~\ref{sec:three}. We forget the grading of the actions
and fix one chain $I$. Write $\bar r=r\iv$. For $I=Q^\Z$ choose a
nonempty set $\mathscr S\subseteq\{\pm1\}^2$ of branches
of \eqref{eq:branch}. Our labels are
\[
 \Lambda=
 \begin{cases}
 \{(\nu,(s,b))\in X^\imath\times\mathscr S\mid
       \si_1(\nu)=sb(-1)^{\sum_{i\in J}h_i(\nu)}\}&I=Q^\Z,\\
 \{\nu\in X^\imath\mid\sum_{i\in J}\nu_i\in2\Z\}&I=qQ^\Z .
 \end{cases}
\]
Write $\la$ for a label. The shifts $\la\mapsto\la-\ba\al_j$
preserve $\Lambda$ and the branch by Lemma~\ref{lem:branchshift}
and Section~\ref{sec:half}. When all four branches are taken,
each integral weight $\nu$ has two labels $\la=(\nu,(s,b))$ and
$\la'=(\nu,(-s,-b))$, with $t_{\la'}=-q^{s+b}t_\la\ne t_\la$.
On the integral chain, support on $\Lambda$ includes a specified splitting
$\cM_\nu\simeq\prod_{\beta:(\nu,\beta)\in\Lambda}\cM_{\nu,\beta}$
by branch $\beta$, with
$B_i\cM_{\nu,\beta}\subseteq\cM_{\nu-\ba\al_i,\beta}$.
Intertwiners preserve these summands.

We extend Theorem~\ref{thm:completion} from circles to diagrams
by assigning one variable to each open arc. For affine Brauer
diagrams compare \cite[Lemmas~6.4, 8.11, 8.13, 8.14 and~9.1]{BSW3}
and the dot identities in
\cite[Corollaries~2.4 and~2.7 and Lemma~7.23]{GRS3}.
The Kauffman case is announced in \cite[p.~4]{BSW3}.

\begin{theorem}[Completed diagrams]\label{thm:diagrams}
Suppose $q$ has infinite order and fix $\Lambda$ as above.
The spaces $\Hom_{\AK}(m,n)$ admit separated completions
$\mathcal K(m,n)$ depending on $\Lambda$.
For $m+n=2l$ the following hold.
\begin{enumerate}[label=(\roman*)]
\item Choose the marked drawings $D$ of Section~\ref{sec:black-topology}.
An element of $\mathcal K(m,n)$ is uniquely specified by arbitrary
coefficients
\[
 f_{\la,D,\mathbf r}\in\hR_\la[[\xi_1,\ldots,\xi_l]],
 \qquad \la\in\Lambda,\quad\mathbf r\in I^l,
\]
where $\la$ labels the rightmost region, $\mathbf r$ colours the
marks and $\hR_\la$ is a copy of $\hR$ from Section~\ref{sec:coeff-completion}.
\item Composition and tensor product extend jointly continuously.
The closed span of maps factoring through $0$ consists of the
series supported on matchings without through arcs.
\item The reconstructed generators induce a bicontinuous monoidal
isomorphism $\Phi\colon\mathcal K\xrightarrow{\sim}\mathcal U$
to the completed red category of Section~\ref{sec:red-completion}.
For the filtration $F_c$ by at most $c$ crossings we have
$\Phi(F_c)=F_c$. On each matching coordinate
\[
 (\operatorname{gr}\Phi)(f)=U_{\la,D,\mathbf r}\,
  f\bigl(r_1(h(v_1)-1),\ldots,r_l(h(v_l)-1)\bigr)
\]
for a unit $U_{\la,D,\mathbf r}$.
\end{enumerate}
If $m+n$ is odd, both spaces are zero.
\end{theorem}

\begin{theorem}[Braid relation]\label{thm:black-braid}
On either infinite chain the reconstructed crossings satisfy
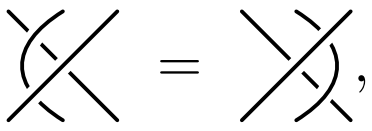
\[
 \BR[x=p]{l}\ =\ \BR[x=p]{r},
 \qquad T_1T_2T_1=T_2T_1T_2
\]
in $\mathcal U(3,3)$ for all input and output colours.
\end{theorem}

\begin{theorem}[Comparison of actions]\label{thm:actions}
Suppose $q$ has infinite order and fix $\Lambda$ as above.
Take the central characters of the chosen branches of
\eqref{eq:branch} on $Q^\Z$ and impose Hypothesis~\ref{hyp:tL}
on $qQ^\Z$. In both cases the $\Ui$-actions are supported on $\Lambda$.
\begin{enumerate}[label=(\roman*)]
\item On locally Schurian or locally finite Abelian categories
the constructions
\[
 G[i]=B_i,\qquad y_i=\chi_i(X|_{G[i]}),\qquad X|_{B_i}=i\,h(y_i)
\]
with the cups, caps and crossings of Sections~\ref{sec:local}--\ref{sec:rec}
give mutually inverse correspondences between $\AK$-actions
with spectrum in $I$ and generalized nilpotent $\Ui$-actions.
Both composites recover the generating
natural transformations under the canonical weight and colour
splittings. They respect the intertwiners of Section~\ref{sec:actions}
between categories of the same kind.
\item On a nilpotent subrepresentation $\cN$ of finitely generated
objects as in Definition~\ref{def:nilp}, the reconstructed generators
give an $\AK$-action on $\cN$. With the given splittings the forward
formulas recover the original action on $\cN$.
\end{enumerate}
\end{theorem}

We prove the local relations and Theorem~\ref{thm:black-braid}
in $\mathcal U$. The resulting functor $\AK\to\mathcal U$ extends
to $\Phi$ by triangularity. Evaluation of $\Phi$ and $\Phi\iv$
gives Theorem~\ref{thm:actions}.

\subsection{The adjacent reciprocal pair}\label{sec:edge}
Use \eqref{eq:halfdef}--\eqref{eq:recT} and the nonfixed components
of \eqref{eq:Ppoly}--\eqref{eq:same} on $qQ^\Z$. Thus
$\delta_i=\delta_{i,q}$ on this chain and $\delta_i=0$ on $Q^\Z$.
We need the following product form of \eqref{eq:minusone}.

\begin{lemma}\label{lem:edge-product}
For $i\in J$ put $d=\chi_i(u)-\chi_i(v)$ and
$B=(\chi_i(u)+\chi_i(v))^{\delta_i}$. Then
$S_{ii}\in\C[[u-i,v-i]]^\times$. Over the finite-dimensional
local coefficient algebra $A$, $S_i^\Delta$ and
$\al_i=S_i^\Delta/b_i$ are units at $i$ and $f_i$ is a unit at
$(\bar i,i)$. With $\QH$ as in
\eqref{eq:QHrec} we have
\begin{equation}\label{eq:edge-unit}
 S_{ii}(v,u)A_i(v,u)A_i(u,v)\QH(u,v\iv)=-B .
\end{equation}
\end{lemma}
\begin{proof}
In \eqref{eq:Sij} cancel $(u-v)^2$ using $d$ and, at $i=q$,
cancel $uv-Q$ using
\[
 d=\frac{4i(u-v)}{(u+i)(v+i)},\qquad
 \chi_q(u)+\chi_q(v)=\frac{4(uv-Q)}{(u+q)(v+q)} .
\]
The remaining factors are units. In particular
$S_{qq}(q,q)=-(Q-1)^3/(Q(Q+1))$ by \eqref{eq:Ci}.
The other units follow by restriction to the diagonal,
\eqref{eq:bVi} and $f_i(x,y)=S_{ii}(x\iv,y)/\al_i(x\iv)$.
Now multiply the rational identities
\[
 S_{ii}(v,u)\cR(u,v)=d^2 B,\qquad
 \cR(u,v)\QH(u,v)=\QH(u,v\iv),\qquad
 d^2 A_i(v,u)A_i(u,v)\QH(u,v)=-1
\]
from \eqref{eq:Sij}, \eqref{eq:transport} and \eqref{eq:Ppoly}.
Both sides of \eqref{eq:edge-unit} are regular even at $i=q$,
where $\QH(q,q\iv)=0$.
\end{proof}

For $(u,v)=(x_1,x_2\iv)$ and $(x_2,x_1\iv)$, respectively,
\eqref{eq:square} gives
\[
 Q^\imath_{i,\bar i}(\chi_i(u),-\chi_i(v))
 =Q^\imath_{\bar i,i}(-\chi_i(v),\chi_i(u))=-B .
\]
Also $(-1)^{c_{\bar i,i}}t_{\bar i,i}=1$ in \eqref{eq:gammashift}.
On the diagonal $B=(2\chi_i(w))^{\delta_i}$, the numerator of
$\cH_i^\op(\chi_i(w))$ in \eqref{eq:Hi}. Thus the two changes
of variable in Section~\ref{half:circle} read
\begin{equation}\label{eq:edge-residues}
 \chi_i'(w)\cH_i(\chi_i(w))=b_i(w)L^+(w),\qquad
 \chi_i'(w)\cH_i^\op(\chi_i(w))=\al_i(w)L^-(w).
\end{equation}
The first is \eqref{eq:bL}. The product of the left sides is
$S_i^\Delta L^+L^-$ by \eqref{eq:Ci} and \eqref{eq:legs}.
Cancel $b_iL^+$ in $A((w-i))$ since its reduction modulo
the nilpotent radical is nonzero.

\subsection{The completed red category}\label{sec:red-completion}
For $\la\in\Lambda$ and words $\bi\in I^m,\bj\in I^n$ write
$\mathrm{wt}(\bi)=\sum_a\ba\al_{i_a}$. Take the entry
$(\bj,\bi)$ to be zero unless the weights agree and $m+n=2l$.
For parallel words use the marked matching basis of
Section~\ref{sec:redrelations} \cite[Definition~5.8, Lemma~5.9
and Theorem~5.10]{BWW}. With $m_D=\deg D$ and $v_a$ the unoriented
dot at mark $a$, it gives
\[
 \Hom_{\Ui}(B_{\bi}1_\la,B_{\bj}1_\la)
 =\bigoplus_D R[v_1,\ldots,v_l]D,\qquad
 \deg(fv^\beta D)=\deg f+2|\beta|+m_D
\]
for homogeneous $f\in R$ in the rightmost region.
Here $D$ runs over the compatible matchings. The colour is
inverted and the dot changes sign at each cup or cap.

\head{The topology.}
For a finite inversion-stable $T_0\subset I$ and an integer $d$
the test $(T_0,d)$ reads the coefficient of $v^\beta D$ modulo
$U_{d-m_D-2|\beta|,T_0}$ of Section~\ref{sec:coeff-completion},
with $U_{a,T_0}=R$ for $a\le0$. Only finitely many coefficients
survive. For fixed $D,\beta$ the bound tends to infinity with $d$,
so the completed entry is
\begin{equation}\label{eq:red-entry}
 \mathcal U^\la_{\bj,\bi}=\prod_D\hR_\la[[v_1,\ldots,v_l]]D .
\end{equation}
Thus we may also truncate the exterior coefficients and the arc
variables separately. In particular the two marks of a cup--cap
are independent.

Take the objects of $\mathcal U$ to be the nonnegative integers and set
\[
 \mathcal U(m,n)=
 \prod_{\la\in\Lambda}\prod_{\bi\in I^m,\ \bj\in I^n}
       \mathcal U^\la_{\bj,\bi}
\]
with the product topology. For vertical and horizontal composition use
\[
 (gf)^\la_{\mathbf k,\bi}
   =\sum_{\bj\in I^n}g^\la_{\mathbf k,\bj}f^\la_{\bj,\bi},
 \qquad
 (f\otimes g)^\la_{(\bj,\mathbf b),(\bi,\mathbf a)}
   =f^{\la-\mathrm{wt}(\mathbf a)}_{\bj,\bi}
      \otimes g^\la_{\mathbf b,\mathbf a},
\]
where the pairs in the second formula list the left and right
blocks in the drawing. The intervening weight is determined by
$\mathrm{wt}(\mathbf a)=\mathrm{wt}(\mathbf b)$ for a nonzero entry.

\head{Fixed words.}
Let $b_1,b_2$ be lower bounds for the two input degrees.
For either product, homogeneity gives the bounds
\[
 \deg D_1+\deg D_2<d\quad\Longrightarrow\quad
 \deg D_1<d-b_2,\qquad \deg D_2<d-b_1
\]
on homogeneous decorated drawings. Enlarge $T_0$ by the colours
of the words involved, their inverses and the neighbours of both.
By \eqref{eq:zslide} each excluded bubble generator
passes all intervening strands unchanged and is killed by the
output test. This proves joint continuity for fixed words.

\head{Intermediate words.}
Fix an output test $(T_0,d)$ at $(\la,\mathbf k,\bi)$.
In the graph of inversion orbits let $K$ consist of the orbits
meeting $T_0$, the external words, the support of a lift of $\la$,
the fixed vertices or the exchanged edges.
For $n>0$ and $[j]=\{j,\bar j\}$ we claim that
\[
 \max_{1\le a\le n}\operatorname{dist}([j_a],K)>n
 \quad\Longrightarrow\quad
 g^\la_{\mathbf k,\bj} f^\la_{\bj,\bi}=0
 \quad\text{in the test}.
\]
Such a word misses some distance $p\in\{1,\ldots,n\}$.
Call colours at distances $<p$ near and those at distances $>p$
distant. By continuity for fixed words it suffices to take
decorated matchings with exterior coefficients. Every arc meets
a boundary of one of the matchings, so no colour has distance $p$.

For $r$ near and $s$ distant we have
\[
 r\ne s^{\pm1},\qquad c_{rs}=c_{r,\bar s}=0,\qquad
 \psi_{sr}\psi_{rs}=1 .
\]
Mixed crossings commute with dots up to permutation, and any
braid move involving both sets has zero correction in
\eqref{eq:braid}. Indeed, each divided difference then involves
a constant polynomial or has zero Kronecker factor. The double
reciprocal term requires a single orbit.
At each horizontal cut stably order the near strands before the
distant ones. Insert this shuffle and its inverse between successive
generators. Mixed crossings cancel by \eqref{eq:square}.
The shuffles pass dots, crossings and turns by
\eqref{eq:dotslide}, \eqref{eq:braid} and \eqref{eq:rot}.
The exterior coefficients stay on the right by interchange.
The distant part is closed and factors through the nonempty
distant subword of $\bj$.

Straightening it in the presentation on distant colours gives a
polynomial in their $z_r^{(a)}$ with $a>0$. Its constant term
is zero. Indeed, for these colours
\[
 \vs_r=\vs_{\bar r}=\la_r=0,\qquad
 a_r(\la)a_{\bar r}(\la)=-1
\]
by \eqref{eq:eps} and \eqref{eq:ga}. Near shifts preserve these
data by \eqref{eq:gammashift}. On this restricted presentation set
\[
 \cM_\la=\mathrm{Vect}_{\C},\qquad \cM_\mu=0\ (\mu\ne\la),
 \qquad B_r=0,\qquad B_r(\la;u)=a_r(\la).
\]
These satisfy \eqref{eq:lead} and \eqref{eq:prod}, and all other
relations involve zero functors. The evaluation takes the constant
term and kills every map through the nonempty distant word.
Each remaining monomial contains a generator excluded by $T_0$,
proving the claim.

The $n$-neighbourhood of $K$ is finite. Hence each output test
uses finitely many intermediate words, independently of the inputs.
Taking the union of their input tests proves joint continuity.
Associativity and interchange follow by density of matrices of
finite support with polynomial entries. The identities are the
diagonal matrices of identity drawings.

\head{Evaluation.}
On a finitely generated object only finitely many words of each
fixed length act nontrivially, by induction using Lemma~\ref{lem:finite}.
In the corresponding drawings the marked dots have bounded
nilpotence indices. By Lemma~\ref{lem:zfamily} only finitely many
positive-degree exterior generators act nontrivially and they
generate a nilpotent ideal on each weight summand. Thus a finite
set of tests determines evaluation. It respects both compositions
by density.

\subsection{The local relations before evaluation}\label{sec:before-evaluation}
\begin{proposition}\label{prop:before-evaluation}
On either infinite chain the generators reconstructed in
Sections~\ref{sec:local} and~\ref{sec:rec} satisfy the relations
of $\AK'$ in $\mathcal U$. The images of $T\iv$ and $t$ are
\[
 S=T-\ze(1-E),\qquad E=\eta\varepsilon,\qquad
 t=\left(t_\la\prod_{\rho\in I}z_\rho(2)\right)_{\la\in\Lambda}.
\]
We have $t\otimes1_1=1_1\otimes t$.
\end{proposition}
\begin{proof}
All calculations take place in \eqref{eq:red-entry}.
The subscript $V$ denotes the region on the right. Use
$S=T-\ze(1-E)$ until Step~6.

\head{1. Regional coefficients.}
Fix $\la$ and reduce the exterior coefficients to $A=R/U_{d,T_0}$.
The entry becomes $\prod_D A[[v_1,\ldots,v_l]]D$.
These reductions separate the entries and respect vertical
composition by interchange,
\[
 (D a)\circ(D'b)=(D\circ D')ab
 \qquad(a,b\in\End(1_\la)).
\]
For horizontal composition transport each internal coefficient
to the right by \eqref{eq:zslide} before reducing. With intervening
dots $w_1,\ldots,w_p$ we may compute over
\[
 A_{\mathbf M}=A[w_1,\ldots,w_p]/(w_1^{M_1},\ldots,w_p^{M_p})
\]
and pass to the limit. Indeed, the transported $z_r^{(k)}$ has
degree $2k$, so only degrees below $d+2\sum_a(M_a-1)$ contribute,
with the colour enlargement of Section~\ref{sec:red-completion}.

Over $A$ the $z_r^{\pm1}$ are polynomials in $v\iv$ and equal $1$
off $T_0$. As in \eqref{eq:cand}, set
$\tO(u)=\cO_\la(u)\prod_{r\in I}z_r(\chi_r(u))$.
Then $\tO(u)\tO(u\iv)=1$ by $z_r(v)z_{\bar r}(-v)=1$
and $\chi_{\bar r}(u\iv)=-\chi_r(u)$.
For $D_r=\ord_{u=r}(p_-\cO_\la)$ the monic primary quotient of
$p_-\tO/t$ at $r$ is
\[
 (u-r)^{D_r}\frac{z_r(\chi_r(u))}{z_r(2)},\qquad
 \chi_\rho(u)\iv=\frac12+\frac{\rho}{u-\rho}.
\]
Indeed, the other normalized factors are units at $r$.
Clearing the denominator by $(u-r)^{e_r}$ gives the primary
polynomials of \eqref{eq:halfdef} and \eqref{eq:recdata}.
Increasing $e_r$ adds a common factor and leaves the labels in
\eqref{eq:HPG}--\eqref{eq:AV} and \eqref{eq:bVi} unchanged.
For $i\in J$ the factor $(u-i)^{d_i}z_i(\chi_i(u))$ cancels
in $\chi_i'\cH_i(\chi_i)/L^+$ by \eqref{eq:bL}, where
\[
 d_i=h_i+\delta_i,\qquad
 L^+(u)=\frac{p_-(u)\tO(u)}{\ze u(u^2-1)},\qquad
 L^-(u)=-u^{-2}L^+(u\iv).
\]
At $1$, \eqref{eq:NV} gives $z_1$ and the factors in
\eqref{eq:Gamma} are units by $P(1,Q^{-r})\ne0$ for $r\ge1$.
The labels are compatible over all $A$, hence give series over
$\hR_\la$. The same calculation over $A_{\mathbf M}$ treats
internal labels since its radical is nilpotent.

For a strand of colour $j$ with dot $w$ put $x=jh(w)$.
By \eqref{eq:zslide}--\eqref{eq:Rprod}, Lemma~\ref{lem:branchshift}
and Section~\ref{half:circle}, moving to the right multiplies
$\tO(u)$ and $\cH_i(v)$ by
\[
 \cR(u,x),\qquad (v-w)^{c_{ij}}(v+w)^{-c_{i,\bar j}},
\]
respectively. Evaluation at infinity gives the assertion about $t$.
Their ratio (second to first) at $v=\chi_i(u)$ gives the
multipliers of $b_i$ in \eqref{eq:Sj0} and Lemma~\ref{lem:transport}.
Taking primary parts of $\cR(u,x)$ gives \eqref{eq:Gammaslide}
and \eqref{eq:Aslide} by the same monic factor comparisons.
In the snakes the labels cancel on the common strand by
\eqref{eq:redbend} and \eqref{eq:redarrow}. Across a pair joined
by the cap the two transport factors have product
$L_0(u,x)L_0(u,x\iv)=1$ or $S_{ii}(u,x)S_{ii}(u,x)\iv=1$.
The black dot is inverted at a turn by \eqref{eq:dotbend} and
$h(-w)=h(w)\iv$.

\head{2. Circles.}
Write $\eta_j^0$ for the unoriented red cup with left colour $j$
and $\varepsilon_j^0$ for the cap with right colour $j$.
The black components are $u_j(x)\eta_j^0$ and
$\varepsilon_j^0 v_j(x)$, with $x$ on the indicated leg.
By \eqref{eq:arrows}, \eqref{eq:redblack}, \eqref{eq:Ci},
\eqref{eq:recT} and \eqref{eq:recfix},
\[
 \renewcommand{\arraystretch}{1.35}
 \begin{array}{c|ccc}
 j&i\in J&\bar i&1\\ \hline
 u_j(x)&a_i(\la)b_i(x)/S_i^\Delta(x)&1&A_V(x)/S(x)\\
 v_j(x)&1/(a_i(\la)b_i(x))&1&A_V(x)\iv
 \end{array}
 \qquad S(x)=\frac{(Q-1)x^2}{Q-x^2}.
\]
The last column applies on $Q^\Z$. Denote the three series in
\eqref{eq:FB} by $\mathcal C_j,\mathcal F_j,\mathcal B_j$ and put
\[
 W_j(x)=u_{\bar j}(x\iv)v_j(x),\qquad
 K_j(x)=\chi_j'(x)W_j(x)\mathcal B_j(\chi_j(x)).
\]
We claim $K_j=L^+$ at every colour. For $i\in J$ use
$\chi'_{\bar i}(x)=x^{-2}\chi'_i(x\iv)$, \eqref{eq:Hi}
and \eqref{eq:edge-residues} to get
\[
 K_i(x)=\frac{\chi_i'(x)}{b_i(x)}\cH_i(\chi_i(x))=L^+(x),
 \qquad K_{\bar i}(x)=-x^{-2}L^-(x\iv)=L^+(x).
\]
For $j=1$ put $\si=\si_1(\la)$. Substituting \eqref{eq:recdata}
in \eqref{eq:cc}--\eqref{eq:eVO} as in Proposition~\ref{prop:circle} gives
\[
 -\frac{t c^+(0)}{q z_1(2)}=sb(-1)^{\sum_i h_i}=\si,\qquad
 e^{\circl}(x)L^+(x)=-\frac{\si z_1(\chi(x))}{x^2-1}.
\]
Now $W_1(x)=1/e^{\circl}(x)$ by \eqref{eq:SbV} and
$\mathcal B_1(z)=-\si z_1(z)/(2z)$, proving the claim.

Over $A$ only finitely many $\mathcal C_j$ are nonzero and
each is a polynomial in $v\iv$ by \eqref{eq:lead}--\eqref{eq:prod}
and the finite weight support. For the black resolvent $D_j$
with right colour $j$, Lemma~\ref{lem:residue} gives
\[
 D_j(u)=\operatorname{pp}_j
   \bigl(\chi'_j(u)W_j(u)\mathcal C_j(\chi_j(u))\bigr)
 =\operatorname{pp}_j L^+(u)+\frac{\delta_{j,1}}{2(u-1)} .
\]
Here $\operatorname{pp}_j$ denotes the principal part at $j$.
The correction comes from $\mathcal F_1(z)=-1/(2z)$,
$W_1(1)=1$ and $\chi'(u)/(2\chi(u))=1/(u^2-1)$.
By \eqref{eq:cand} and reciprocity, $\tO(0)=t\iv$ and
$\tO(r)=r$ for $r\in\{1,-1\}\setminus I$. The principal parts
of $L^+$ off $I$ are therefore $t\iv/(\ze u)$ at $0$ and
$-1/(2(u-r))$ at these $r$. Since $L^+(\infty)=0$, Lemma~\ref{lem:pp} gives
\begin{equation}\label{eq:closed-resolvent}
 D(u):=\sum_jD_j(u)=L^+(u)+\frac{u}{u^2-1}-\frac{t\iv}{\ze u},
 \qquad \varepsilon\eta=1+(t-t\iv)/\ze .
\end{equation}
The last equality is the coefficient of $u\iv$.

\head{3. Dot slides.}
We prove
\begin{equation}\label{eq:two-slides}
 TX_1-X_2T=\ze(1-E)X_1,\qquad X_1T-TX_2=\ze X_1(1-E).
\end{equation}
As in Lemma~\ref{lem:slides}, write $\partial(B)=BX_1-X_2B$.
For input $(r,s)$ put $(x,y)=(rh(v),sh(w))$. Distinct nonreciprocal
colours give zero on the exchanged block and $\ze x$ on the
identity by \eqref{eq:same}. For $r=s\ne1$ use \eqref{eq:recT}
or \eqref{eq:recmixed} with $P(-w,-v)=P(v,w)$ to get
\[
 \frac{4rP(v,w)}{(2-v)(2-w)}-q\iv(x-y)=\ze x .
\]
On a cup--cap let $u,l$ be the upper and lower left dots.
For $(r,\bar r)\to(c,\bar c)$ with $c\ne\bar r$ the coefficients are
$\delta_{c,r}\ze x$ and $-k(u,l)(l-u\iv)=-\ze l$.
On the fixed block use \eqref{eq:ad}--\eqref{eq:HC} and
\eqref{eq:recfixcross}. The coefficients of
$T\chi(X_1)-\chi(X_2)T=4(1+X_2)\iv\partial(T)(1+X_1)\iv$ are
\[
 \frac{1-d(x,y)(\chi(x)-\chi(y))}{a(x,y)}
 =\frac{4\ze x}{(1+x)(1+y)},\qquad
 -\frac{e_V(u,l)+C_V(u,l)(\chi(u)+\chi(l))}{a(l,l\iv)}
 =-\frac{4\ze ul}{(1+u)(1+l)} .
\]
Thus $\partial(T)$ has coefficients $\ze x$ and $-\ze l$.

On the exchanged reciprocal blocks let $a,b$ be the \emph{oriented}
dots on the cup and cap. In \eqref{eq:recip2}--\eqref{eq:Dblack}
the labels cancel by $f_i(l,l\iv)=b_i(l\iv)$, leaving the common
factor $M=P(a,a)(2-b)/(2-a)=\ze(2+a)(2-b)/4$. By \eqref{eq:slideM},
\[
 \begin{aligned}
 (i,\bar i)\to(\bar i,i)&\qquad
 \partial(S)=-\frac{4i M}{(2-a)(2-b)}E=-\ze X_2E,\\
 (\bar i,i)\to(i,\bar i)&\qquad
 \partial(T)=-\frac{4\bar i M}{(2+a)(2+b)}E=-\ze EX_1 .
 \end{aligned}
\]
In the first line $T=S-\ze E$, proving the first slide.
As in Lemma~\ref{lem:slides}, \eqref{eq:dotbend} and
\eqref{eq:dotslide} give $[T,X_1X_2]=0$ using
$h(v)h(w)=1+4(v+w)/((2-v)(2-w))$.
Multiplying the first slide on the left by $X_2\iv$ and on the
right by $X_2$ gives the second. In particular
$SX_1=X_2T$ and $TX_2=X_1S$.

\head{4. Rotation.}
Let $F_c$ be the closed span of matchings with at most $c$ crossings,
with $F_{-1}=0$. Straightening as in \cite[Lemma~5.9]{BWW} gives
\[
 F_a\circ F_b\subseteq F_{a+b},\qquad
 F_a\otimes F_b\subseteq F_{a+b}.
\]
Indeed, moving dots to marks, rotating a crossing and applying a
braid move preserve the matching in the leading term.
By \eqref{eq:snake}--\eqref{eq:braid} all corrections, curls and
double crossings have fewer crossings. Removing circles by
\eqref{eq:FB} and \eqref{eq:slideB} adds none. Continuity gives
the inclusions on the completions.

We record a consequence for endpoint dots. Suppose $0\ne Z\in F_c$
and $ZX_a=X_bZ$. If $D$ has coefficient $f_D\ne0$ in
$F_c/F_{c-1}$, then input $a$ and output $b$ lie on the same arc.
Otherwise move both dots to their marks. With endpoint colours
$r,s$ and signed independent variables $v,w$, we get
\[
 \bigl(rh(v)-sh(w)\bigr)f_D=0,\qquad
 h(v)-h(w)=\frac{4(v-w)}{(2-v)(2-w)} .
\]
For $r\ne s$ the factor is a unit. For $r=s$ it is a unit times
$v-w$, which acts injectively by a linear change of variables,
also over $A$. Both contradict $f_D\ne0$.

Put $U_1=\eta\otimes1$, $U_2=1\otimes\eta$ and let $V_1,V_2$
be the corresponding caps. For $M=T_1U_2-S_2U_1$,
\eqref{eq:two-slides} and $E_1U_2=U_1$, $E_2U_1=U_2$ give
\begin{equation}\label{eq:middle-dot}
 X_2M=(S_1U_2-T_2U_1)X=MX .
\end{equation}
It suffices to compare the unique matching joining the input to
output $2$. It has one crossing, with input $r$ and output
$(s,r,\bar s)$ carrying black dots $x$ and $(y,x,y\iv)$, respectively.

Let $\ell_{rs}(x,y)$ be the leading coefficient of the unoriented
crossing in $T$ or $S$, in input order. Put $\mathsf a_{ii}=A_i$
and $\mathsf a_{ij}=a_{ij}$ for $i\ne j$ in $J$. By
\eqref{eq:arrcross}, \eqref{eq:recT}, \eqref{eq:recip1} and
\eqref{eq:recfixcross}--\eqref{eq:recmixed},
\begin{equation}\label{eq:top-labels}
\begin{array}{ll}
 \ell_{ij}=\mathsf a_{ij}(x,y)^{-1},&
 \ell_{\bar i,\bar j}=\mathsf a_{ij}(x^{-1},y^{-1})^{-1},\\[2pt]
 \ell_{i,\bar j}=\mathsf a_{ji}(y^{-1},x)^{-1},&
 \ell_{\bar i,j}=\dfrac{t_{ij}}{\mathsf a_{ji}(y,x^{-1})S_{ij}(x^{-1},y)},\\[4pt]
 \ell_{11}=a(x,y)^{-1},&
 \ell_{rs}=\widehat a_{rs}(x,y)^{-1}\quad\text{if exactly one index is }1 .
\end{array}
\end{equation}
The two scalars for downward crossings cancel. In the fourth
entry for $i=j$, $f_i(x,y)\al_i(x\iv)=S_{ii}(x\iv,y)$.
Thus all entries are scalar units independent of the right region.

Transport the cup label in $U_1$ across the strand of colour
$r$ and compare it with the label in $U_2$. Write
\[
 u_s^{\la-\ba\al_r}(y)\;\I[c=r,bl=r]
   =\I[c=r,bl=r,ydl={M_{s|r}(y,x)}]\;u_s^\la(y).
\]
By \eqref{eq:rot} the crossing terms agree precisely when
\begin{equation}\label{eq:rotation-ratio}
 \ell_{rs}(x,y)=M_{s|r}(y,x)\ell_{\bar s,r}(y^{-1},x).
\end{equation}
For $i,j\in J$, Step~2, \eqref{eq:gammashift} and
Lemma~\ref{lem:transport} give
\[
 M_{\bar j|r}=1,\qquad
 M_{j|i}=\frac{S_{ji}(y,x)}{t_{ji}},\qquad
 M_{j|\bar i}=\frac{t_{ji}}{S_{ji}(y,x^{-1})}.
\]
These are the quotients in \eqref{eq:top-labels} since
$t_{ij}/S_{ij}(x\iv,y)=t_{ji}/S_{ji}(y,x\iv)$ by \eqref{eq:Sij}.
For $j=Q^k$, $k\ge1$, \eqref{eq:Aslide} and \eqref{eq:Sj0}
give the middle column below.
\[
\begin{array}{ccl}
(s,r)&M_{s|r}&\text{identity for the crossing labels}\\
\hline
(1,1)&L_0(y,x)& a(y^{-1},x)=L_0(y,x)a(x,y)\\
(1,Q^{\pm k})&L_k^\pm(y,x)&
 \widehat a_{1r}(y^{-1},x)=L_k^\pm(y,x)\widehat a_{r1}(x,y)\\
(j,1)&S_{k0}(y,x)&
 \widehat a_{\bar j,1}(y^{-1},x)=S_{k0}(y,x)\widehat a_{1j}(x,y)\\
(\bar j,1)&1&\widehat a_{j1}(y^{-1},x)=\widehat a_{1,\bar j}(x,y).
\end{array}
\]
The last column follows from \eqref{eq:L0a} at $(y\iv,x)$,
\eqref{eq:fb1}--\eqref{eq:fb2}, Corollary~\ref{cor:nonfixbend}
and Proposition~\ref{prop:awaybend}. This proves
\eqref{eq:rotation-ratio}, hence $M=0$ by \eqref{eq:middle-dot}
and the endpoint argument.

Attaching a cap to $T_1U_2=S_2U_1$ and $S_1U_2=T_2U_1$ gives
\[
 \operatorname{Rot}(C)=(1_2\otimes\varepsilon)
    (1\otimes C\otimes1)(\eta\otimes1_2),\qquad
 \operatorname{Rot}(T)=S,\quad \operatorname{Rot}(S)=T .
\]
By the snakes, $g\mapsto(1\otimes g)(\eta\otimes1_2)$ is injective
on maps $3\to1$. It sends $V_2T_1$ and $V_1S_2$ to
$\operatorname{Rot}(T)$ and $S$. Thus $V_2T_1=V_1S_2$ and,
interchanging $T,S$, $V_2S_1=V_1T_2$.

\head{5. Untwisting.}
Move the label $\ell_{rs}$ to the input of $\psi_{rs}$.
Denote the straight coefficient of $T$ on $(r,s)$ by $d_{rs}(x,y)$
and the black cup--cap coefficient from $(r,\bar r)$ to
$(j,\bar j)$ by $k_{jr}(x,l)$, with $x,l$ the upper and lower
left dots. We have
\begin{equation}\label{eq:lower-labels}
\begin{aligned}
 d_{rs}(x,y)
 &=\frac{\zeta x}{x-y}
     -\delta_{rs}\frac{\ell_{rs}(x,y)}{\chi_r(x)-\chi_s(y)},\\
 k_{jr}(x,l)
 &=-\frac{\zeta l}{l-x^{-1}}
   +\delta_{j,\bar r}
      \frac{\ell_{r,\bar r}(l,l^{-1})}
      {(\chi_r(l)-\chi_r(x^{-1}))\,u_j(x)v_j(l^{-1})}.
\end{aligned}
\end{equation}
Terms with zero Kronecker symbol are omitted. Indeed, in the
first slide of \eqref{eq:two-slides} the contributions of
$\psi_{rs}\ell_{rs}$ to the identity and the unoriented cup--cap
are, by \eqref{eq:dotslide},
\[
 \delta_{rs}\ell_{rs}(x,y)\frac{x-y}{\chi_r(x)-\chi_s(y)},
 \qquad
 -\delta_{j,\bar r}\ell_{r,\bar r}(l,l\iv)
        \frac{l-x\iv}{\chi_r(l)-\chi_r(x\iv)} .
\]
For $j=\bar r$ divide the latter by $u_j(x)v_j(l\iv)$ to pass to
the black cup--cap. Solving for $d_{rs},k_{jr}$ gives
\eqref{eq:lower-labels} since $x-y$ and $l-x\iv$ act injectively
on the respective pairs of arcs. The poles cancel by
\begin{equation}\label{eq:diagonal-labels}
 \ell_{rr}(x,x)=\zeta x\chi'_r(x),\qquad
 \ell_{\bar j,j}(x^{-1},x)=\zeta x\chi'_j(x)u_j(x)v_j(x).
\end{equation}
Indeed $P(z,z)=\ze(4-z^2)/4=\ze x\chi'_j(x)$ for $z=\chi_j(x)$.
By \eqref{eq:top-labels} and \eqref{eq:ad} the extra multiplier
in the second equality is $1/S_i^\Delta(x)$, $1$ or $1/S(x)$
for $j=i,\bar i$ or $1$, respectively, as in Step~2.

\textit{Closing the crossing.}
Fix the output cup $(j,\bar j)$ with left dot $x=jh(z)$.
For the incoming cup $(\bar j,j)$ with right dot $u=jh(v)$ set
\[
 g(v)=\ell_{\bar j,j}(u\iv,u)\,u_{\bar j}(u\iv),\qquad
 \operatorname{cl}^0_j\bigl((z-v)\iv\bigr)=\mathcal C_j(z),
\]
where $\operatorname{cl}^0_j$ closes the unoriented red strand.
By \eqref{eq:rot} the unlabelled curl is on the right leg of
colour $\bar j$ with dot $-z$. Hence \eqref{eq:curl} gives
\[
 \psi_{\bar j,j}\eta^0_{\bar j}
  =\left[\frac{\mathcal F_j(w)}{w-z}\right]_{w^{-1}}\eta^0_j
  =(\mathcal F_j)_{\ge0}(z)\,\eta^0_j .
\]
With label $g$ the coefficient on $\eta_j^0$ is
\begin{equation}\label{eq:raw-closure}
 g(z)(\mathcal F_j)_{\ge0}(z)
 +\operatorname{cl}^0_j\!\left(\frac{g(v)-g(z)}{v-z}\right)
 -\delta_{j,1}\frac{g(z)-g(-z)}{2z}.
\end{equation}
Indeed, sliding $v$ to the upper left gives the correction
$E^0-\delta_{j,1}1$ by \eqref{eq:dotslide}, with $E^0$ the
unoriented cup--cap. Iterating on $v^n$ gives
$\sum_{a=0}^{n-1}v^az^{n-1-a}$. On the identity the right dot
is $-z$. Continuity gives the formula for $g$.

Over $A$ the closure factors through $A[v]/(v^M)$ for some $M$
by Step~2. In $A((z))[v]/(v^M)$ we have
\[
 (z-v)\iv=\sum_{a=0}^{M-1}v^az^{-a-1}.
\]
Thus in splitting the divided difference we keep $z$ free and
omit the moving pole $v=z$. In the second term of $k_{j,\bar j}$
put $l=u\iv$. Then $\chi_{\bar j}(l)-\chi_{\bar j}(x\iv)=z-v$.
The cup and cap cancel $u_j(x)v_j(u)$, so the two closures add to
\[
 \operatorname{cl}^0_j\left(\frac{g(v)-g(z)}{v-z}
                  +\frac{g(v)}{z-v}\right)=g(z)\mathcal C_j(z).
\]
At $j=1$ the second term of $d_{j,\bar j}$ contributes
$-g(-z)/(2z)$ since $g(-z)=\ell_{11}(x,x\iv)u_1(x)$.
Together with the last term of \eqref{eq:raw-closure} this is
$-g(z)/(2z)=g(z)\mathcal F_1(z)$. Thus the sum on the red cup
is $g(z)\mathcal B_j(z)$.

By \eqref{eq:diagonal-labels} and $K_j=L^+$ in Step~2,
the corresponding coefficient on the black cup is
\begin{equation}\label{eq:curl-label}
 \frac{g(z)\mathcal B_j(z)}{u_j(x)}
 =\zeta x\chi'_j(x)u_{\bar j}(x^{-1})v_j(x)\mathcal B_j(z)
 =\zeta x L^+(x).
\end{equation}
The first terms of $d_{j,\bar j}$ and of the $k_{jr}$ contribute
$\ze x^2/(x^2-1)$ and $-\ze xD(x)$, respectively, since
$l/(l-x\iv)=x/(x-l\iv)$. By \eqref{eq:closed-resolvent},
\[
 \ze x L^+(x)+\frac{\ze x^2}{x^2-1}-\ze xD(x)=t\iv .
\]
As $A[[z]]\hookrightarrow A((z))$, this gives $T\eta=t\iv\eta$
over every $A$ and hence in $\mathcal U$. Two rotations fix $T$
by Step~4. Taking mates and using Step~1 gives
$\varepsilon T=t\iv\varepsilon$, so $TE=ET=t\iv E$.

\head{6. Inversion.}
Let $\mathcal J_{\mathrm{cc}}\subseteq\mathcal U(2,2)$ be the closed
span of maps factoring through $0$. It is a two-sided ideal for
vertical composition. It consists precisely of the cup--cap
coordinates, since each decorated cup--cap monomial factors through
$0$ and the converse follows by continuity from polynomial entries.

Modulo $\mathcal J_{\mathrm{cc}}$ put $D=X_1-X_2$ and
$P_0=DT-\ze X_1$. By \eqref{eq:two-slides},
\[
 P_0X_1=X_2P_0,\qquad P_0X_2=X_1P_0,\qquad TD=-DT+2\ze X_1 .
\]
Expanding gives
\begin{equation}\label{eq:intertwiner-square}
 P_0^2=-D^2(T^2-\zeta T)+\zeta^2X_1X_2 .
\end{equation}
Put $v=\chi_r(x)$ and $w=\chi_s(y)$.
For $r\ne s$ the straight term cancels by \eqref{eq:lower-labels},
giving
\[
 P_0^2=-(x-y)^2\ell_{rs}(x,y)\ell_{sr}(y,x)Q^\imath_{rs}(v,w)
      =-(x-y)^2\QH(x,y).
\]
By \eqref{eq:top-labels} the second equality for positive
colours is $a_{ij}(x,y)a_{ji}(y,x)\QH(x,y)=Q_{ij}(v,w)$ by
\eqref{eq:aall} and \eqref{eq:QHrec}. On two negative colours invert
both dots and use $Q_{\bar i,\bar j}(-v,-w)=Q_{ij}(v,w)$.
For one fixed colour use \eqref{eq:hat} at a neighbour
and $\ha_{rs}(x,y)\ha_{sr}(y,x)=\QH(x,y)\iv$ by \eqref{eq:hatk}
otherwise.

For $(r,s)=(i,\bar j)$ put $u=x$, $u'=y\iv$ and
$\Delta=\chi_j(u')-\chi_i(u)$. If $i\ne j$, then
\[
 a_{ij}(u,u')a_{ji}(u',u)\QH(u,u')=t_{ji}\Delta^{-c_{ij}},
 \qquad
 S_{ji}(u',u)\cR(u,u')=\Delta^{c_{ij}} .
\]
Now $\cR(u,u')\QH(u,u')=\QH(x,y)$. If $i=j$, the required
identity is \eqref{eq:edge-unit} with $Q^\imath_{i,\bar i}(v,w)=-B$.
The product is unchanged on reversing the order.

For $r=s$ put $\delta=v-w$, $C=\delta/(x-y)$ and
$\theta=1-\delta\psi_{rr}$. The series $C$ is a symmetric unit.
By \eqref{eq:dotslide} and \eqref{eq:square} in the quotient,
\[
 \psi_{rr}\delta+\delta\psi_{rr}=2,\qquad
 \psi_{rr}^2=0,\qquad \theta^2=1,\qquad
 \theta f(x,y)=f(y,x)\theta .
\]
Thus \eqref{eq:lower-labels} gives
\[
 P_0=-C\iv\theta\ell_{rr}(x,y),\qquad
 P_0^2=\frac{\ell_{rr}(x,y)\ell_{rr}(y,x)}{C^2}
      =-(x-y)^2\QH(x,y).
\]
Indeed, $\delta=4r(x-y)/((x+r)(y+r))$ and the numerator is
$-\delta^2\QH(x,y)$ by \eqref{eq:ad} and \eqref{eq:Ppoly},
inverting both arguments on the negative side.

Hence $P_0^2=-D^2+\ze^2X_1X_2$ in all cases.
By \eqref{eq:intertwiner-square}, $D^2(T^2-\ze T-1)=0$.
The two output dots lie on distinct arcs of every through matching,
so multiplication by $D$ is injective on the quotient by the
leading term argument of Step~4. Thus $\Omega=TS-1$ lies in
$\mathcal J_{\mathrm{cc}}$. Step~5 gives $TS=ST$, whence
\[
 TSX_1=TX_2T=X_1ST,\qquad \Omega X_1=X_1\Omega .
\]
On a cup--cap the two left endpoints are on different arcs.
Step~4 gives $\Omega=0$. Thus $S=T\iv$ and $TX_2T=X_1$.
\end{proof}

\subsection{The three-strand calculation}\label{sec:three}
In $\AK'$ at any period, number the strands from the left and put
\[
 A=T_1,\quad B=T_2,\quad E=E_1,\quad F=E_2,\quad
 x=X_1,\quad y=X_2,\quad z=X_3,\qquad \Delta=ABA-BAB .
\]

\begin{unnumberedlemma}[Dot identities for the braid difference]
In $\AK'$ we have $\Delta X_a=X_{4-a}\Delta$ for $a=1,2,3$, that is,
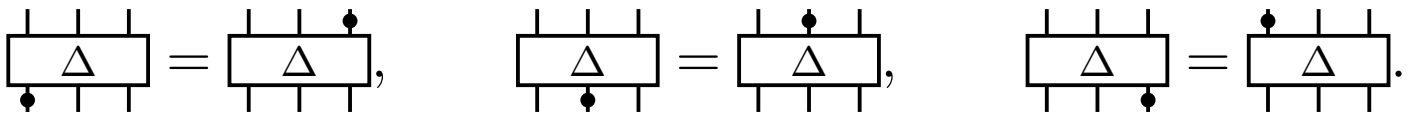
\[
 \braidbox{1}{0}=\braidbox{0}{3},\qquad
 \braidbox{2}{0}=\braidbox{0}{2},\qquad
 \braidbox{3}{0}=\braidbox{0}{1}.
\]
\end{unnumberedlemma}
\begin{proof}
Let $U_j,V_j$ be the cup and cap at $j,j+1$. Put $p=1-E$,
$r=1-F$. By rotation and \eqref{eq:skein},
\[
 AU_2=B\iv U_1,\quad BU_1=A\iv U_2,\qquad
 V_2A=V_1B\iv,\quad V_1B=V_2A\iv .
\]
Indeed, $pU_2+rU_1=0$ and $V_2p+V_1r=0$ by the snakes.
Since $E=U_1V_1$ and $F=U_2V_2$ we obtain
\[
 FAB=ABE=U_2V_1,\qquad EBA=BAF=U_1V_2,\qquad
 AFA\iv=B\iv EB .
\]
In particular $ABp=rAB$ and $ArA\iv=B\iv pB$.
Using $Ax=yA+\ze px$, $By=zB+\ze ry$ and $yA=A\iv x$ gives
\[
 \begin{aligned}
 ABAx-zABA&=\ze(ArA\iv+ABp)x,\\
 BABx-zBAB&=\ze(rA\iv B+BpB)x,\\
 \Delta x-z\Delta
 &=\ze\bigl((B\iv-B)p+r(A-A\iv)\bigr)Bx=0 .
 \end{aligned}
\]
Reversing products, fixing the dots and crossings and interchanging
$U_j,V_j$ preserves the snakes, rotations, skein relations,
$AyA=x$ and $BzB=y$. It fixes $\Delta$, giving $\Delta z=x\Delta$.
Finally $Axy=Ayx=xA\iv x=xyA$ and similarly $Byz=yzB$.
Thus $\Delta$ commutes with $xyz$. Since
$\Delta xz=z\Delta z=xz\Delta$ and $xz$ is invertible,
$\Delta y=y\Delta$.
\end{proof}

\begin{proof}[Proof of Theorem~\ref{thm:black-braid}]
By Proposition~\ref{prop:before-evaluation} the dot identities
hold in $\mathcal U$. Fix an entry with input $(i,j,k)$.
By Step~4 of Section~\ref{sec:before-evaluation}, any term using
a straight or cup--cap component lies in $F_2$, including those
changing a reciprocal pair. The same holds for their sum over
intermediate colours since $F_2$ is closed.

In the remaining term each pair of original strands crosses once,
in the orders $(12,13,23)$ and $(23,13,12)$, respectively.
The output is $(k,j,i)$. Move the labels of \eqref{eq:top-labels}
to the input by \eqref{eq:dotslide}. They are independent of the
region, so for $L=\ell_{ij}(x,y)\ell_{ik}(x,z)\ell_{jk}(y,z)$ we have
\[
 T_1T_2T_1\equiv\psi_1\psi_2\psi_1L,\qquad
 T_2T_1T_2\equiv\psi_2\psi_1\psi_2L\pmod{F_2},
\]
where $\psi_a$ crosses the current red strands at $a,a+1$.
By \eqref{eq:braid} their difference lies in $F_2$.

\begin{figure}[htbp]
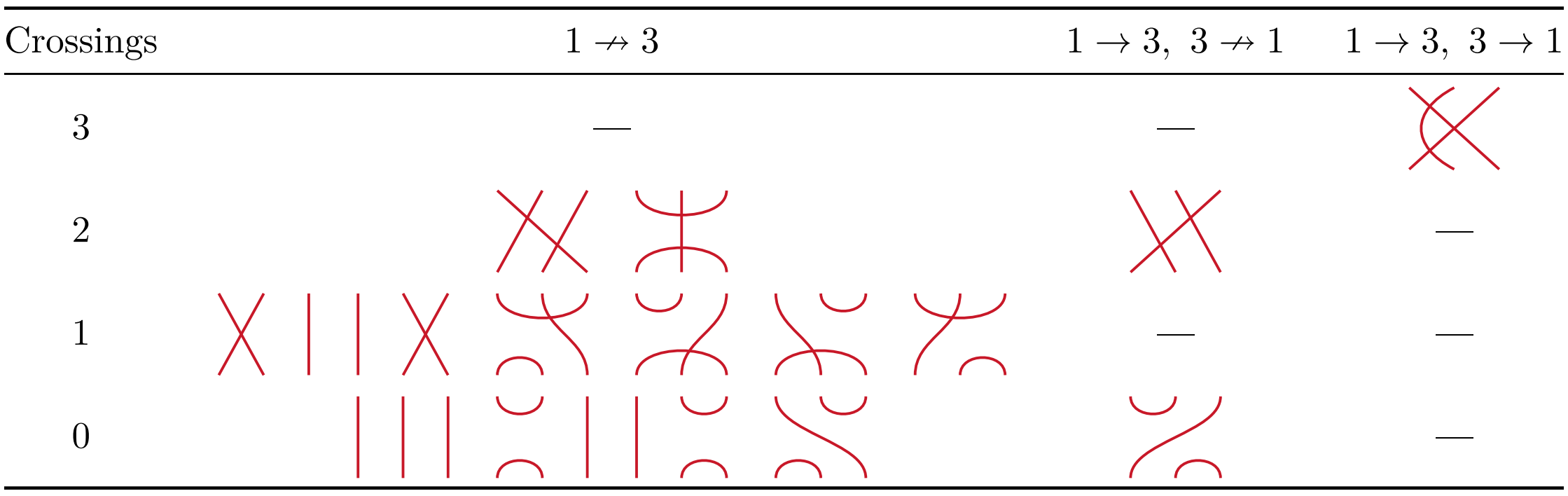

\centering
\small
\setlength{\tabcolsep}{8pt}
\newcommand{\mskiparc}{\hspace{4.4mm}}
\begin{tabular}{@{}cccc@{}}
\toprule
Crossings & $1\nrightarrow3$ & $1\to3,\ 3\nrightarrow1$ & $1\to3,\ 3\to1$\\
\midrule
3 & --- & --- & \matchperm{3}{2}{1}\\\addlinespace[5pt]
2 & \matchperm{2}{3}{1}\mskiparc\matchturn{2}{2} & \matchperm{3}{1}{2} & ---\\\addlinespace[5pt]
1 & \matchperm{2}{1}{3}\mskiparc\matchperm{1}{3}{2}\mskiparc
    \matchturn{3}{2}\mskiparc\matchturn{2}{3}\mskiparc
    \matchturn{2}{1}\mskiparc\matchturn{1}{2} & --- & ---\\\addlinespace[5pt]
0 & \matchperm{1}{2}{3}\mskiparc\matchturn{3}{3}\mskiparc
    \matchturn{1}{1}\mskiparc\matchturn{3}{1} & \matchturn{1}{3} & ---\\
\bottomrule
\end{tabular}
\caption{The fifteen matchings on three strands. We write $a\to b$ when
input $a$ and output $b$ lie on the same arc. Only matchings compatible
with the boundary colours occur.}\label{fig:braid-matchings}
\end{figure}

If this entry of $\Delta$ is nonzero, take a matching of maximal
crossing number with nonzero coefficient. By the endpoint argument
of Step~4,
\[
 \Delta X_1=X_3\Delta\ \Longrightarrow\ 1\to3,\qquad
 \Delta X_3=X_1\Delta\ \Longrightarrow\ 3\to1 .
\]
These two arcs force the reversal, the unique matching with
three crossings (Figure~\ref{fig:braid-matchings}). This contradicts
$\Delta\in F_2$.
\end{proof}

By continuous evaluation the reconstructed generators now give
an $\AK$-action on each relative subrepresentation of
Theorem~\ref{thm:actions}(ii).

\subsection{The topology on black diagrams}\label{sec:black-topology}
The characters $\cO_\la$ separate the labels on each chain.
Indeed, for $i\in J$,
\[
 \ord_{u=i}(p_-\cO_\la)=h_i+\delta_i .
\]
On $Q^\Z$ the two zeros off $I$ are $q^s,-q^b$ and
$\si_1(\la)=sb(-1)^{\sum_i h_i}$. The two chains must be treated
separately, since the integral zero weight on the $(1,1)$ branch
and the half-integral zero weight both give $q\iv R_{-q}$.

For $m+n=2l$ choose a reduced totally descending drawing $D$
of each matching as in \cite[Definitions~1.3 and~1.7]{GRS1},
reversing the tensor order as in Definition~\ref{def:AK}.
Thus $TX_2T=X_1$, $z=\ze$, $\delta=t$ and
$\omega_0=1+(t-t\iv)/\ze$. A partial closure of $T$ gives $t$
by rotation and $T\iv\eta=t\eta$. Put the free loops on the far
right with positive dots on the right leg. By
\cite[Definition~1.7(e)--(f)]{GRS1} the marks on the open arcs are
\[
 \begin{array}{c|ccc}
 \text{arc}&\text{through strand}&\text{bottom cap}&\text{top cup}\\ \hline
 \text{mark}&\text{bottom}&\text{right end}&\text{left end}.
 \end{array}
\]
Use monotone through strands and a single turn on each cup or cap.
For a matching without through arcs draw the top and bottom
separately. Forget the overpasses for the corresponding red drawing.
Writing $X_a$ for the dot at mark $a$, \cite[Theorem~1.9]{GRS1} gives
\begin{equation}\label{eq:black-basis}
 \Hom_{\AK}(m,n)=
 \bigoplus_D Z_{\mathrm K}[X_1^{\pm1},\ldots,X_l^{\pm1}]D .
\end{equation}
For odd $m+n$ both diagram spaces vanish.

Give \eqref{eq:black-basis} the topology induced by the Taylor maps
\[
 fD\longmapsto
 (\beta_\la f)(r_1+\xi_1,\ldots,r_l+\xi_l)D
 \quad(\la\in\Lambda,\ \mathbf r\in I^l)
\]
to the product of series rings, truncating the exterior coefficients
and the $\xi_a$ separately. By Theorem~\ref{thm:completion} each
$\beta_\la$ is injective, as is Taylor expansion at nonzero colours.
The completion is
\begin{equation}\label{eq:black-entry}
 \mathcal K(m,n)=
 \prod_{\la\in\Lambda}\prod_D\prod_{\mathbf r\in I^l}
       \hR_\la[[\xi_1,\ldots,\xi_l]]D .
\end{equation}
Indeed, for finite $L\subset\Lambda$, $C\subset I$ and a common
bound $M$ we have surjections
\[
 Z_{\mathrm K}\twoheadrightarrow\prod_{\la\in L}R/U_{d,T_0},
 \qquad
 \C[X_a^{\pm1}]\twoheadrightarrow
     \prod_{r\in C}\C[\xi_a]/(\xi_a^M)
\]
by Corollary~\ref{cor:several} and the Chinese remainder theorem.
Their tensor product gives simultaneous interpolation in every
finite set of tests.

\subsection{The triangular comparison}\label{sec:triangular}
Proposition~\ref{prop:before-evaluation} and
Theorem~\ref{thm:black-braid} give a monoidal functor
$\Phi_0\colon\AK\to\mathcal U$. By \eqref{eq:closed-resolvent}
and \eqref{eq:OV}, its restriction to $Z_{\mathrm K}$ is
$\prod_{\la\in\Lambda}\beta_\la$.

\begin{proof}[Proof of Theorem~\ref{thm:diagrams}]
\textit{Continuity.}
Fix $D$ and a red entry $\mathsf e=(\la,\bj,\bi)$.
Read $r_a$ at the boundary position of mark $a$ of $D$ and put
$Y_{\mathsf e}=(\Phi_0 D)_{\mathsf e}$. Even when $D$ is incompatible
with the entry, lower terms can contribute to $Y_{\mathsf e}$.
Let $L_a$ be precomposition at an input mark or postcomposition
at an output mark with $X-r_a$. These operators commute with one
another and with the exterior coefficients. If
\[
 (\beta_\la f)(\mathbf r+\boldsymbol\xi)
     =\sum_{\al\in\N^l}f_{\mathsf e,\al}\boldsymbol\xi^\al ,
\]
then
\begin{equation}\label{eq:boundary-Taylor}
       (\Phi_0(fD))_{\mathsf e}
       =\sum_{\alpha} f_{\mathsf e,\alpha}L_1^{\alpha_1}\cdots
               L_l^{\alpha_l}Y_{\mathsf e} .
\end{equation}
Indeed, at this endpoint $X-r_a=2r_a v/(2-v)$, so $L_a$ raises
degree by at least two by homogeneity, also in the correction
terms. For a nonempty entry put $m_{\mathsf e}=\min_{D'}m_{D'}$
over its compatible matchings. A test $(T_0,d)$ needs only
\[
 2|\al|<d-m_{\mathsf e},\qquad
 f_{\mathsf e,\al}\bmod U_{d-m_{\mathsf e}-2|\al|,T_0}.
\]
Exterior coefficients stay on the right by interchange.
Thus the Taylor series converges, including for negative powers
of $X_a$, and \eqref{eq:boundary-Taylor} follows first for
monomials and then by linearity. For each $D$ this test uses only
the single coordinate $(\la,D,\mathbf r)$ of \eqref{eq:black-entry}.
Taking the union over the finitely many drawings gives the
continuous linear extension $\Phi\colon\mathcal K(m,n)\to\mathcal U(m,n)$.

\head{Leading coefficients.}
By Step~4 of Section~\ref{sec:before-evaluation} the leading term
for either overpass is the red crossing with coefficient
\eqref{eq:top-labels}. Colours follow arcs and invert at turns.
Thus a colouring of the marks determines a unique compatible
boundary colouring and conversely. The right label determines
all region labels. Move the leading labels to the marks and the
exterior, changing the sign of the dot at each turn.
By \eqref{eq:zslide} positive degrees stay positive, so the product
$U=U_{\la,D,\mathbf r}$ of all crossing, cup and cap labels has
nonzero scalar term. The diagonal map and its inverse are
\[
 \begin{aligned}
 \mathcal D f&=U f\bigl((r_a(h(v_a)-1))_{a=1}^l\bigr),\\
 \mathcal D\iv g&=(U\iv g)\bigl((2\xi_a/(2r_a+\xi_a))_{a=1}^l\bigr).
 \end{aligned}
\]
Both are continuous for the finite degree tests.

Under this identification of coordinates put
$N=\mathcal D\iv\Phi-1$ and $b=\binom l2$.
Every correction lowers the crossing number on the dense subspace
of uncompleted diagrams in each $F_c$. Since $F_{c-1}$ is closed,
\[
 N(F_c)\subseteq F_{c-1},\qquad F_b=\mathcal K(m,n),\qquad
 N^{b+1}=0 .
\]
Hence $\Phi(F_c)=F_c$ and the continuous inverse is
\begin{equation}\label{eq:comparison-inverse}
          \Phi^{-1}=\left(\sum_{a=0}^{b}(-N)^a\right)
                      \mathcal D^{-1}.
\end{equation}
Transport both compositions along $\Phi$. They are jointly
continuous by Section~\ref{sec:red-completion} and extend the
original operations since $\Phi_0$ is monoidal. Density gives
uniqueness.

\head{Maps through zero.}
For $D$ without through arcs and separate drawings
$D=D_{\rm top}D_{\rm bot}$, a product through $0$ has coordinate
\[
 (ab)_{\la,D,\mathbf r}
   =a_{\la,D_{\rm top},\mathbf r_{\rm top}}(\boldsymbol\xi_{\rm top})
    \,b_{\la,D_{\rm bot},\mathbf r_{\rm bot}}(\boldsymbol\xi_{\rm bot}).
\]
All through coordinates vanish. This holds first for uncompleted
diagrams and then by continuity. Conversely every decorated monomial
on $D$ is such a product, so interpolation gives the claimed
closed span. Already for a single cup--cap, after fixing the label
and colours and reducing the exterior coefficients to scalars,
finite sums of products have finite coefficient rank, whereas
$\sum_{a\ge0}\xi_{\rm top}^a\xi_{\rm bot}^a$ has infinite rank.
\end{proof}

\subsection{Extending a given black action}\label{sec:extend-black}
Let $K$ be an $\AK$-action as in Theorem~\ref{thm:actions}(i).
We work first on finitely generated objects.

\head{Exterior coefficients.}
For a nonzero central primary summand $V$ with character $\la$
set $F_V=\cO_V/\cO_\la$ and $\fm=\fm_V\subset R_V$.
By \eqref{eq:OV} and \eqref{eq:recip},
\[
 F_V\equiv1\pmod{\fm},\qquad F_V(u)F_V(u\iv)=1,\qquad
 F_V(\infty)=t_V/t_\la .
\]
The factors of $n_V$ off $I$ are precisely $(u-q^s)(u+q^b)$ on
$Q^\Z$ and $u+q$ on $qQ^\Z$ by the lifting argument after
\eqref{eq:nbar}. They cancel against those of $p_-\cO_\la$.
Thus the finite poles of $F_V$ lie in $I$.
Proposition~\ref{prop:principal} gives a unique family, with
$z_{V,r}=1$ for almost all $r$, such that
\begin{equation}\label{eq:primary-series}
 F_V(u)=\prod_{r\in I} z_{V,r}(\chi_r(u)),\qquad
 z_{V,r}\in 1+v^{-1}\mathfrak m[v^{-1}],\qquad
 z_{V,r}(v)z_{V,\bar r}(-v)=1.
\end{equation}
Suppose $\fm^b=0$ and $\deg_{v\iv}z_{V,r}\le k$ for all $r$.
Take $d>2k(b-1)$ and $T_0$ containing the active colours and
their inverses. Then $Z_{\mathrm K}$ acts on $V$ by
\[
 Z_{\mathrm K}\xrightarrow{\beta_\la}\hR_\la
 \twoheadrightarrow R/U_{d,T_0}
 \xrightarrow{\,z_r^{(a)}\mapsto z_{V,r}^{(a)}\,}R_V\subseteq\End(V).
\]
Indeed, each surviving monomial has at most $b-1$ factors of
positive degree, each of degree at most $2k$.

For a common annihilator with sufficiently large exponents $e_r$,
the monic primary factor at $r$ of the numerator in \eqref{eq:OV} is
\[
 (u-r)^{e_r+D_r}\frac{z_{V,r}(\chi_r(u))}{z_{V,r}(2)},\qquad
 D_r=\ord_{u=r}(p_-\cO_\la).
\]
This follows from \eqref{eq:primary-series} by uniqueness of
primary factors as in Step~1 of Section~\ref{sec:before-evaluation}.
Substitution into \eqref{eq:HVi} and \eqref{eq:NV} gives
$\cH_{V,i}(v)=v^{h_i+\delta_i}z_{V,i}(v)$ for $i\in J$ and
$\cH_{V,0}=z_{V,1}$ on the integral chain.

\head{Evaluation at the boundary.}
All marks in \eqref{eq:black-basis} act by precomposition on
$G^mV$ or postcomposition on $G^nV$. These objects are finitely
generated. The operators commute and each has a scalar annihilator
by Lemma~\ref{lem:spectral}. For a fixed drawing the joint labels
therefore act through a quotient
\[
 R/U_{d,T_0}\otimes_\C
 \bigotimes_{a=1}^l\C[X_a^{\pm1}]/(m_a(X_a)),\qquad
 m_a(X_a)=\prod_{r\in C_a}(X_a-r)^{N_{a,r}}
\]
with $C_a\subset I$ finite. By the Chinese remainder theorem this
is a finite test in \eqref{eq:black-entry}. Taking common bounds
on finite sums extends evaluation uniquely to a continuous map
\[
 \widehat K_V\colon\mathcal K(m,n)\longrightarrow
 \Hom(G^mV,G^nV)
\]
with discrete target. Common approximants on $V\oplus W$ give
naturality for a map $V\to W$. For vertical composition approximate
both factors on $V$. For horizontal composition approximate the left
factor on $G^aV$ when the right factor has source $a$.
Continuity and density give both composition laws.

\head{The red generators.}
Use $\widehat K\Phi\iv$. In lengths zero and one there are
no lower terms and the undecorated through strand has multiplier
$1$. Interpolation therefore sends the characteristic functions
of $\la$ and $r$ to the central primary projector and the
generalized $r$-eigenprojector, respectively.
Tensoring recovers the word projectors, with successive shifts
given by \eqref{eq:transport}. On the corresponding summands,
\[
 B_r=G[r],\qquad y_r=\chi_r(X),\qquad
 b_{r,n}(\la)|_V=\cf{a_r(\la)v^{d_r}z_{V,r}(v)}{v^{d_r-n}}
 \quad(0\le n\le d_r).
\]
At a fixed vertex $\mathcal F_1(v)=-1/(2v)$.
For cups with left leg $j$ and caps with right leg $j$ we obtain
\[
 \eta_j^0=u_j(x)\iv\eta_j,\qquad
 \varepsilon_j^0=\varepsilon_j v_j(x)\iv
\]
by Step~2 of Section~\ref{sec:before-evaluation}. These give
\eqref{eq:redbend} and, after \eqref{eq:arrows}, \eqref{eq:redarrow}.
For $T^\times_{rs}\colon(r,s)\to(s,r)$, solving
\eqref{eq:recT} and \eqref{eq:recfixcross} gives
\[
\begin{aligned}
 \psi_{ii}&=(T^\times_{ii}+q^{-1})A_i,&
 \psi_{ij}&=T^\times_{ij}a_{ij} &&(i\ne j,\ i,j\in J),\\
 \psi_{11}&=T^\times_{11}a+d+C_V E_{11},&
 \psi_{rs}&=T^\times_{rs}\widehat a_{rs} &&(\text{exactly one of }r,s=1).
\end{aligned}
\]
The second line applies on $Q^\Z$ with $C_V$ evaluated at the
two left legs of $E_{11}$ as in \eqref{eq:psiV}.
Taking mates and removing the scalars of \eqref{eq:arrcross}
gives all remaining unoriented crossings. The relations
\eqref{eq:lead}--\eqref{eq:braid} follow by restriction along $\Phi\iv$.

\subsection{The two composites and their domain}\label{sec:both-actions}
\begin{proof}[Proof of Theorem~\ref{thm:actions}]
Let $\iota\colon\AK\to\mathcal K$ be the inclusion, so that
$\Phi\iota=\Phi_0$. Write $\widehat U$ for the evaluation of a
red action $U$ in Section~\ref{sec:red-completion}.
On finitely generated objects the two constructions are
\[
 \mathsf F(K)=\operatorname{res}_{\rm entries}(\widehat K\Phi\iv),
 \qquad \mathsf R(U)=\widehat U\Phi_0 .
\]
Restriction takes the summands given by the weight and word
projectors. Their direct sum recovers the matrix evaluation.

By Lemma~\ref{lem:spectral} and \eqref{eq:chi}, the red action
$\mathsf F(K)$ is generalized nilpotent. In the locally Schurian
case split each $He_a$ into its finitely many primary summands
$He_{a,\la}$, using orthogonal idempotents of $e_aHe_a$.
By Section~\ref{sec:spectral},
\[
 e_{a,\la}He_{b,\mu}=0\quad(\la\ne\mu),\qquad
 H=\bigoplus_{\la\in\Lambda}H_\la,\qquad
 H_\la=\bigoplus_{a,b}e_{a,\la}He_{b,\la}.
\]
This gives the product of locally Schurian weight categories in
Section~\ref{sec:actions}. In the locally finite Abelian case the
primary decomposition is a finite direct sum on every object.

Conversely, let $V\in\cM_\la$ be nonzero and finitely generated.
For $\mathsf R(U)$ the action of $Z_{\mathrm K}$ on $V$ factors
through $\beta_\la$. By Lemma~\ref{lem:zfamily} the positive-degree
normalized bubble coefficients generate the nilpotent maximal
ideal $\fm_V$ of $R_V$. The characters $\cO_\la$ are distinct by
Section~\ref{sec:black-topology}, and $X-r=2ry_r/(2-y_r)$ is
nilpotent on $B_rV$. Thus the primary and colour splittings
recover the given ones. In the half-integral case
\[
 t\equiv(qC_\la)\iv\pmod{\fm_V},\qquad
 (qC_\la)\iv\in q^{2\Z+1}
\]
by \eqref{eq:cand} and evenness of $\sum_i h_i$, giving
Hypothesis~\ref{hyp:tL} on simples.

By continuity and density, $\widehat{\mathsf R(U)}=\widehat U\Phi$
on the same summands. Hence
\[
 \widehat K\Phi\iv\Phi_0=\widehat K\iota=K,\qquad
 \widehat{\mathsf R(U)}\Phi\iv=\widehat U\Phi\Phi\iv=\widehat U .
\]
These identities recover every generating natural transformation
under the canonical splittings. On a relative family $\cN$ use
$\widehat U\Phi$ with its given weight and colour summands. The
same identities hold on $\cN$.

For a full locally Schurian category write
$V=\bigcup_\gamma V_\gamma$ with $V_\gamma$ finitely generated.
By Lemma~\ref{lem:finite}, for each finite composite $P$ of the
strand functors, including $G=\bigoplus_rB_r$, we have
$P(V)=\bigcup_\gamma P(V_\gamma)$. Thus both identifications and
their compatibility with the generators extend uniquely to $V$.

\head{Intertwiners.}
We show that the intertwiners of Section~\ref{sec:actions}
preserve the completed evaluations. In a locally finite Abelian
category and on the relative family, polynomial approximants
stabilize on each object. For full locally Schurian categories
we use two facts about a $\C$-linear functor $J$.

First, $J$ preserves countable locally finite direct sums.
For $Y=\bigoplus_{n\ge1}Y_n$ let $D|_{Y_n}=n\,1_{Y_n}$.
At a target idempotent $e$ choose $0\ne p\in\C[t]$ with
$p(J(D))|_{eJ(Y)}=0$. For $Y'=\bigoplus_{p(n)\ne0}Y_n$ the map
$p(D)|_{Y'}$ is invertible. Hence $eJ(Y')=0$ and the inclusions give
\[
 eJ(Y)=\bigoplus_{p(n)=0}eJ(Y_n)=\bigoplus_{n\ge1}eJ(Y_n).
\]

Second, if $f_n\colon V\to W$ vanish eventually on every finitely
generated subobject of $V$, then
\[
 \sum_n f_n\colon V\xrightarrow{(f_n)_n}
 \bigoplus_n\im f_n\xrightarrow{\ \sum_n\mathrm{incl}_n\ }W,
 \qquad J\Bigl(\sum_n f_n\Bigr)=\sum_n J(f_n).
\]
Indeed, each finite-dimensional $e_aV$ lies in a finitely generated
subobject. Thus only finitely many $e_a\im f_n$ are nonzero,
so the middle sum exists and the first assertion applies.
The last sum is finite on each target fibre.

The weights and colours are countable, so the tests on both
completions have a countable cofinal sequence. Approximate by
uncompleted black diagrams or red matrices of finite support
with polynomial entries. For a map on $G^mV$ the successive
differences vanish eventually on each $G^mV_\gamma$, hence on
every finitely generated subobject of $G^mV$. Applying the second
assertion to these differences proves compatibility with the limit.
The first assertion identifies the sums over weights and words.
Thus black intertwiners preserving $t$ restrict to the indicated
summands, and red intertwiners preserving the labels assemble on
the total category. The two operations preserve composition and
identities and are inverse under the same splittings.
This proves Theorem~\ref{thm:half} by Lemma~\ref{lem:weights}
and completes the proof of Theorem~\ref{main:affine} for $e=\infty$.
\end{proof}

\section{Cyclotomic quotients and gradings}\label{sec:cyclotomic}
Suppose $q$ has infinite order. For the objects $X_n$ of the
Introduction let $\Hom_{\mathcal X}(m,n)=\Hom_{\mathcal Q}(X_m,X_n)$.
We prove Theorems~\ref{main:grading} and~\ref{main:tower} by constructing
the isomorphisms
\[
 \mathcal C\xrightarrow{\ \sim\ }\mathcal X
       \xleftarrow{\ \sim\ }\mathcal B_{\epsilon\mathbf a},
 \qquad
 \chi_{q^{2r}}(X)\longleftrightarrow y\longleftrightarrow\epsilon x-r
\]
with the indicated dot correspondence on primary summands.

\subsection{Cyclotomic parameters and the vacuum weight}\label{sec:cyc-parameters}
Fix $I=Q^\Z$ or $qQ^\Z$, $\ell\ge1$ and
$\mathbf u=(u_1,\ldots,u_\ell)\in I^\ell$. Put
\[
 M(u)=\prod_{j=1}^{\ell}(u-u_j)=\prod_{r\in I}(u-r)^{m_r},
 \qquad P=\prod_{j=1}^{\ell}u_j,\qquad
 \check M(u)=M(0)^{-1}u^\ell M(u^{-1}).
\]
Let $a=\ell\bmod 2$, $b=\pm1$ and $s=(-1)^\ell b$.
On $qQ^\Z$ take $b=1$ until Section~\ref{sec:cyc-other}.
Set
\begin{equation}\label{eq:cyc-framing}
 t_*=bq^{-(s+b)/2}P,\qquad
 \cO_*(u)=t_*\frac{(u-q^s)(u+q^b)}{p_-(u)}
                    \frac{\check M(u)}{M(u)}.
\end{equation}
Thus $M(0)/t_*=s q^{(s+b)/2}$ as in \eqref{eq:OL}. The vacuum
weight is
\begin{equation}\label{eq:cyc-weight}
 \lambda_*=
 \begin{cases}
  \displaystyle\sum_{r\in I}m_r\ba\Lambda_r,& I=Q^\Z,\\[4pt]
  \displaystyle\sum_{r\in I}m_r\ba\Lambda_r+a\ba\Lambda_q,& I=qQ^\Z .
 \end{cases}
\end{equation}
On $Q^\Z$ attach the branch $(s,b)$ to $\lambda_*$.
Grouping reciprocal factors gives, for $h_i=-(\lambda_*)_i$,
\[
 \frac{\check M(u)}{M(u)}=
 \prod_{i\in J}\left(\frac{u-i\iv}{u-i}\right)^{m_i-m_{i\iv}},
 \qquad
 \begin{array}{c|cc}
 I&h_i&C_{\lambda_*}\\ \hline
 Q^\Z&m_{i\iv}-m_i&P\iv\\
 qQ^\Z&m_{i\iv}-m_i-a\delta_{i,q}&q^{-a}P\iv .
 \end{array}
\]
In the first row $p_1(\lambda_*)\equiv m_1\equiv
\ell-\sum_i h_i\pmod2$. In the second,
$(u-q^s)/(u-q)=((u-q\iv)/(u-q))^a$ and $\sum_i h_i$ is even.
Thus $t_*=t_{\lambda_*}$ and $\cO_*=\cO_{\lambda_*}$ by
\eqref{eq:branch} and Lemma~\ref{lem:weights}.
Take $\Lambda$ as in Section~\ref{sec:comparison} with $\lambda_*\in\Lambda$.

Define the circle parameters by the expansions at infinity
\begin{equation}\label{eq:cyc-circles}
 \begin{aligned}
 \Omega_*(u):=\sum_{j\ge0}\omega_j^*u^{-j}
   &=\frac{u^2}{u^2-1}-\frac{1}{\zeta t_*}
          +\frac{p_-(u)\cO_*(u)}{\zeta(u^2-1)},\\
 \sum_{j\ge1}\omega_{-j}^*u^{-j}&=-\Omega_*(u^{-1}),
 \end{aligned}
\end{equation}
where we invert $u$ before expanding. These formulas follow from
\eqref{eq:OV} and $1-u\iv/(u\iv-X)=u/(u-X\iv)$. In particular
$\omega_0^*=1+(t_*-t_*\iv)/\ze$.

\head{Admissibility.}
In \cite[Definitions~2.20(2) and~2.27]{RX} take $\delta=\ze$ and
$\varrho=t_*\iv$. We have
\[
 \frac{t_*}{P}\in
 \begin{cases}\{1,-1\}&\ell\text{ odd},\\
 \{q\iv,-q\}&\ell\text{ even},\end{cases}
 \qquad
 g(u)=\begin{cases}1&\ell\text{ odd},\\-u&\ell\text{ even}.\end{cases}
\]
Put $Z(u)=P\check M(u)/M(u)$. Since $Z(u\iv)=Z(u)\iv$,
$g(u\iv)=g(u)\iv$ and
\[
 t_*(u-q^s)(u+q^b)
    =P\bigl((P/t_*)(u^2-1)+\ze u g(u)\bigr),
\]
substitution in \eqref{eq:cyc-circles} gives
\[
 \begin{aligned}
 \Omega_*(u)&=\frac{u^2}{u^2-1}-\frac1{\ze t_*}
       +\left(\frac P{\ze t_*}+\frac{ug(u)}{u^2-1}\right)Z(u),\\
 -\Omega_*(u\iv)&=\frac1{u^2-1}+\frac1{\ze t_*}
       -\left(\frac P{\ze t_*}-\frac{u}{g(u)(u^2-1)}\right)Z(u)\iv .
 \end{aligned}
\]
This verifies $\mathbf u$-admissibility in
\cite[Assumption~1.12 and Definition~1.13]{GRS1}, including
repeated roots, cf.\ \cite[Lemmas~2.23 and~2.28]{RX}.
The negative series in \cite[Section~5.2]{SW} includes $\omega_0^*$.

Let $\mathcal C=\AK/\mathcal I$, where $\mathcal I$ is the left
tensor ideal generated by
\begin{equation}\label{eq:cyc-black-ideal}
 (t-t_*)1_0,\qquad
 \varepsilon X_2^j\eta-\omega_j^*1_0\quad(j\in\Z),\qquad M(X)\in\End_{\AK}(1).
\end{equation}
In this left $\AK$-module category the circles are evaluated in
the rightmost region and $M(X)=0$ on the rightmost strand.

\subsection{Evaluation on the cyclotomic Kauffman category}\label{sec:cyc-black}
Put $K_n=\End_{\mathcal C}(n)$ and write $X^{[k]}$ for the
$k$th dot from the right. For $d\ge0$ set
\[
 S_d=\{Q^c u_j^{\pm1}\mid |c|\le d,\ c\in\Z,\ 1\le j\le\ell\}.
\]

\begin{lemma}\label{lem:cyc-black}
For $n\ge1$, $K_n$ is the cyclotomic BMW algebra $W_{\ell,n}$
of \cite{GRS1}. We have
\begin{equation}\label{eq:cyc-black-dim}
 \dim_{\C}\Hom_{\mathcal C}(m,n)=
 \begin{cases}
   \ell^d(2d-1)!!&m+n=2d,\\
   0&m+n\text{ odd}.
 \end{cases}
\end{equation}
Here $(-1)!!=1$. In particular $K_0=\C$ and
$K_1=\C[X^{\pm1}]/(M(X))$. For $n\ge1$,
\[
 \operatorname{Spec}_{K_n} X^{[k]}\subseteq S_{k-1}\quad(1\le k\le n),
 \qquad
 \bigcup_{n\ge1}\operatorname{Spec}_{K_n}X^{[n]}=I .
\]
The quotient maps extend uniquely to continuous surjections
\[
 \pi_{\mathrm K}\colon\mathcal K(m,n)\twoheadrightarrow
                      \Hom_{\mathcal C}(m,n)
\]
with discrete targets, preserving identities, composition and
$f\mapsto1_a\otimes f$. On exterior coefficients $\pi_{\mathrm K}$
takes the constant term at $\lambda_*$. On the identity matching
it sends the characteristic functions of the colour tuples at
$\lambda_*$ to the joint primary idempotents of the dots.
\end{lemma}
\begin{proof}
Reverse the tensor order in \cite[Definition~1.11]{GRS1} as in
Section~\ref{sec:black-topology}. This places the polynomial and
circle relations on the right and preserves the dot exponents.
With $\delta=t_*$ and $z=\ze$, \cite[Theorem~1.15 and
Corollary~6.22]{GRS1} give \eqref{eq:cyc-black-dim} and the BMW
identification. For the rank of $K_n$ see also
\cite[Theorem~4.19, pp.~2285--2286]{RX}. By \eqref{eq:black-basis}
the map $\C[X^{\pm1}]/(M)\to K_1$ is onto. Both sides have
dimension $\ell$, so $M$ is the minimal polynomial.

\emph{Spectra.}
In the left regular module of $K_n$ every nonzero joint primary
space contains a common eigenvector. We induct on $k$, starting
with $M(X^{[1]})=0$. Suppose a common eigenvector $w$ has
eigenvalues $x\notin S_{k-1}$ and $y\in S_{k-2}$ at positions
$k,k-1$. Locally write $X_1,X_2$ from left to right. Then
\[
 x\notin\{y,y\iv,Qy,Q\iv y\},\qquad
 (xy-1)Ew=0,\qquad Ew=0 .
\]
Set $w'=(T-\ze x/(x-y))w$. By \eqref{eq:slide1} and
\eqref{eq:skein}, $T^2w=w+\ze Tw$ and
\[
 X_1w'=yw',\qquad X_2w'=xw',\qquad
 \left(T-\frac{\ze y}{y-x}\right)w'
   =\frac{(x-Qy)(x-Q\iv y)}{(x-y)^2}w\ne0 .
\]
Thus $w'\ne0$ has eigenvalue $x$ at position $k-1$, contrary to
the induction hypothesis.

Conversely, for $c=q,-q\iv$ the assignments
\[
 T_j\mapsto c,\qquad E_j\mapsto0,\qquad
 X^{[k]}\mapsto c^{2(k-1)}u_i
\]
give a character of $K_n$ for each $i$ by
\cite[Definition~5.2 and Section~6]{GRS1}, since
$c-c\iv=\ze$ and $M(u_i)=0$. Varying $c,n$ gives the entire
chain at the leftmost position.

\emph{Evaluation.}
Write $\operatorname{aug}$ for the constant term in $\hR$
of Section~\ref{sec:coeff-completion}.
On $Z_{\mathrm K}$ the quotient character is
$\operatorname{aug}\circ\beta_{\lambda_*}$, since by
\eqref{eq:OV} and \eqref{eq:cyc-circles} the two agree on
$t^{\pm1}$ and all positive circles. These generate $Z_{\mathrm K}$,
so the negative circles also have the prescribed images.

For each marked drawing of \eqref{eq:black-basis} the marks act
by precomposition or postcomposition at the boundary.
These actions commute. By the spectrum bound the $j$th mark has
an annihilator $\prod_{r\in A_j}(X_j-r)^{N_{jr}}$ with $A_j\subset I$
finite. Joint evaluation factors through
\[
 \bigotimes_{j=1}^d
   \left(\prod_{r\in A_j}\C[\xi_j]/(\xi_j^{N_{jr}})\right)
 \qquad (X_j\mapsto(r+\xi_j)_{r\in A_j})
\]
by the Chinese remainder theorem. These are finite tests in
\eqref{eq:black-entry}. They give the stated idempotents, possibly
zero, and a unique continuous extension. It is onto already on
$\AK$. The composition laws follow by density and
Theorem~\ref{thm:diagrams}.

On the rightmost $r$-primary summand, $X+r$ and $X-u_j$
for $u_j\ne r$ are units. Thus by \eqref{eq:chi},
\[
 M(X)=0\quad\Longleftrightarrow\quad (X-r)^{m_r}=0
       \quad\Longleftrightarrow\quad \chi_r(X)^{m_r}=0 .
\]
In particular this summand vanishes if $m_r=0$.
\end{proof}

\subsection{The cyclotomic quotient of the principal \texorpdfstring{$2$}{2}-representation}
\label{sec:cyc-red}
The principal $2$-representation at $\lambda_*$ has weight
categories $\mathcal P(\nu)=\Hom_{\Ui}(\lambda_*,\nu)$, with
action by horizontal composition on the left. We retain the branch
label and use $\bigoplus_{d\in\Z}\Hom^d$ when forgetting the grading.
In Sections~\ref{sec:cyclotomic} and~\ref{sec:finite} write words in
the order drawn and number the positions from the right,
\[
 \bi=(i_n,\ldots,i_1),\qquad B_{\bi}=B_{i_n}\cdots B_{i_1},\qquad
 M_{\bi}=B_{\bi}1_{\lambda_*}\in
     \mathcal P(\lambda_*-\mathrm{wt}(\bi)),\qquad
 M_{\varnothing}=1_{\lambda_*}.
\]
Write $y_k$ for the dot on $i_k$. In local two-strand formulas
$X_1,X_2$ still run from left to right.

\begin{definition}\label{def:cyc-red}
Let $\mathcal J$ be the smallest family of ideals of $\mathcal P$
stable under grading shifts and left horizontal composition with
identities and containing
\[
 R_{>0}\subset R=\End_{\Ui}(1_{\lambda_*}),\qquad
 y_1^{m_r}1_{M_{(r)}}\quad(r\in I).
\]
Set $\mathcal Q(\nu)=\mathcal P(\nu)/\mathcal J(\nu)$ and
$\mathcal Q=\bigoplus_\nu\mathcal Q(\nu)$, taking finite direct
sums and zero morphisms between distinct weights. Denote the image
of $M_{\bi}$ again by $M_{\bi}$.
\end{definition}

For the Brauer case see \cite[Definition~2.3]{BrauerIC},
\cite[Definition~10.3 and Remark~10.4]{GRSW} and
\cite[Section~8.2]{GRS3}. For the half-integral exponents see
\cite[Lemmas~4.2 and~4.8, Remark~4.11]{BrauerIC}.

Between words in $\mathcal P$ we have
\[
 \mathcal J(M_{\bi},M_{\bj})
 =\operatorname{span}_{\C}\{g(1_{B_{\mathbf a}}\otimes d)f\},
\]
where $d$ runs over the generators in Definition~\ref{def:cyc-red},
$\mathbf a$ over all words and $f,g$ over composable morphisms.
Indeed these spans are stable under left translation and extend
entrywise to direct sums. By interchange the action descends to
$\mathcal Q$, and homogeneity gives the grading. At the boundary,
\[
 y_1^{m_{i_1}}1_{M_{\bi}}=0,\qquad
 z_r(v)=1,\qquad B_r(\lambda_*;v)=a_r(\lambda_*)v^{d_r(\lambda_*)}.
\]
Thus $M_{\bi}=0$ if $m_{i_1}=0$. At a fixed vertex $\rho$,
\eqref{eq:FB} gives $C_\rho(\lambda_*;v)=p_\rho(\lambda_*)/v$
with $p_\rho(\lambda_*)\in\{0,1\}$.

\begin{lemma}\label{lem:cyc-red-finite}
For $n\ge0$ put $\mathcal W_n=\{\bi\in I^n\mid M_{\bi}\ne0\text{ in }\mathcal Q\}$,
$N_1=\max_r m_r$ and $N_{k+1}=2N_k+2$. For $n\ge1$ and $\bi\in I^n$,
\[
 \mathcal W_n\subseteq S_{n-1}\times\cdots\times S_0,\qquad
 y_k^{N_k}1_{M_{\bi}}=0\quad(1\le k\le n).
\]
In particular each $\mathcal W_n$ is finite and the morphism spaces
between finite sums of the $M_{\bi}$ are finite-dimensional.
\end{lemma}
\begin{proof}
Compare \cite[Proposition~8.5]{GRS3} and
\cite[Lemmas~10.5--10.6]{GRSW}. If $M_{(i,\bi)}\ne0$ with
$|\bi|=k$, then $M_{\bi}\ne0$ and
\[
 i\in\{u_1,\ldots,u_\ell\}\cup
     \bigcup_{a=1}^k\{i_a,i_a\iv,Qi_a,Q\iv i_a\}.
\]
Otherwise each crossing moving $i$ to the right is invertible by
\eqref{eq:square} and the resulting word is zero. Induction gives
the support bound.

The boundary relation gives $y_1^{N_1}=0$.
Assume $x^N=0$ at position $k$ on all words, with $x=y_k$, $N=N_k$.
Write $y$ for the dot at $k+1$. Let $s=\psi_{ij}$ cross these two
strands of colours $i,j$ from left to right. Use primes for the
dots at the same positions after crossing and for the reverse
crossing $s'$. Write $E$ for the cup--cap from $(i,j)$ to $(j,i)$
if $i=\tau j$ and $0$ otherwise. By
\eqref{eq:dotbend} and \eqref{eq:dotslide},
\[
 sy-x's=y's-sx=\delta_{ij}1-E,\qquad
 E(x+y)=(x'+y')E=0,\qquad s(x+y)=(x'+y')s .
\]
Put
\[
 U=\begin{cases}s&i\ne j,\\ 1-(y-x)s&i=j,\end{cases}
 \qquad T=(x'+y')U
\]
and define $T'$ on the reversed pair. Then
\[
 Ty=x'T,\qquad
 T'T=(x+y)^2
    \begin{cases}Q^\imath_{ij}(y,x)&i\ne j,\\1&i=j.\end{cases}
\]
Indeed, for $i\ne j$ the factor $x+y$ kills all cup--cap terms
in \eqref{eq:square}. For $i=j$ identify source and target and put
$d=y-x$. By \eqref{eq:square}, $s^2=0$ since $Q_{ii}=0$
and at a fixed vertex the product of
two resolvents with $-1/(2u)$ has zero $u\iv$ coefficient. Thus
\[
 sd+ds=2(1-E),\qquad Uy-xU=dE,\qquad U^2=1-2dEs .
\]
Multiplication by $x+y$ gives the two assertions.

Now $Ty^N=(x')^NT=0$. Applying $T'$ gives, up to a nonzero scalar,
\[
 y^N(x+y)^2(y-x)^\delta=0,\qquad
 \delta=\bone_{c_{ij}=-1}.
\]
This relation is homogeneous and monic in $y$ of degree
$D=N+2+\delta$. Reducing $y^{D+N-1}$ gives monomials of
$y$-degree $<D$, hence divisible by $x^N$. Thus $y^{2N+2}=0$.

In the basis of Section~\ref{sec:redrelations} mark each arc
at a boundary end. The bubble coefficients reduce to scalars and
at position $k$ fewer than $N_k$ dots suffice. This gives the
finite-dimensionality.
\end{proof}

For $n\ge0$ put $X_n=\bigoplus_{\bi\in\mathcal W_n}M_{\bi}$.
Write $\mathcal U_{\rm fin}(m,n)$ for the dense subspace of
matrices of finite support, including the right weight in the
index, with uncompleted entries.

\begin{lemma}\label{lem:cyc-red-eval}
On $\mathcal U_{\rm fin}(m,n)$ the map
\[
 F\longmapsto
 (F^{\lambda_*}_{\bj,\bi}\bmod\mathcal J)_{\bj\in\mathcal W_n,\ \bi\in\mathcal W_m}
\]
extends uniquely to a continuous surjection
$\pi_{\mathrm U}\colon\mathcal U(m,n)\twoheadrightarrow
\Hom_{\mathcal Q}(X_m,X_n)$ with discrete target.
It preserves identities and composition, and satisfies
\[
 \begin{aligned}
 \pi_{\mathrm U}(1_a\otimes F)
   &=\bigoplus_{\mathbf r\in I^a}B_{\mathbf r}\bigl(\pi_{\mathrm U}(F)\bigr),\\
 \ker\pi_{\mathrm U}
   &=\overline{\{F\in\mathcal U_{\rm fin}(m,n)\mid
          F^{\lambda_*}_{\bj,\bi}\in\mathcal J\text{ for all }\bi,\bj\}} .
 \end{aligned}
\]
\end{lemma}
\begin{proof}
Each morphism in the target lifts entrywise to a finite matrix.
By Lemma~\ref{lem:cyc-red-finite} only finitely many entries occur
and their graded quotients vanish in all sufficiently high degrees.
The boundary augmentation kills $R_{>0}$. Thus a finite test of
Section~\ref{sec:red-completion} determines the image, giving the
continuous extension. Identity matrices restrict to the diagonals,
and every product through a zero word vanishes in the quotient.
This proves compatibility with composition by density.

By left stability,
$X_{a+n}=\bigoplus_{\mathbf r\in I^a}B_{\mathbf r}X_n$
up to ordering and omission of zero summands. This gives the first
formula entrywise and then by continuity. Entries through zero words already lie in $\mathcal J$.
The kernel is open and closed, hence is the closure of its
intersection with $\mathcal U_{\rm fin}$.
\end{proof}

\subsection{The cyclotomic comparison and the grading}\label{sec:cyc-comparison}
Recall that $\mathcal X$ has objects $n\ge0$ and morphism
spaces $\Hom_{\mathcal Q}(X_m,X_n)$.
For $\bi=(i_n,\ldots,i_1)$ let $e_{\bi}\in K_n$ be the joint
primary idempotent of the $X^{[k]}$ at $i_k$ and let
$1_{\bi}\in\End_{\mathcal Q}(X_n)$ project onto $M_{\bi}$.
Set $1_{\bi}=0$ for $\bi\notin\mathcal W_n$.

\begin{theorem}[Cyclotomic comparison]\label{thm:cyclotomic}
For the parameters of Section~\ref{sec:cyc-parameters} and all
$m,n$, the map $\Phi$ of Theorem~\ref{thm:diagrams} satisfies
\begin{equation}\label{eq:cyc-kernels}
 \Phi(\ker\pi_{\mathrm K})=\ker\pi_{\mathrm U}.
\end{equation}
It induces an isomorphism of $\C$-linear categories
$\overline\Phi\colon\mathcal C\xrightarrow{\sim}\mathcal X$
fixing the objects. Its inverse $\Theta$ satisfies
\begin{equation}\label{eq:cyc-projections}
 \Theta(1_{\bi})=e_{\bi},\qquad
 \Theta(y_a1_{\bi})=\chi_{i_a}(X^{[a]})e_{\bi}.
\end{equation}
Thus $n\mapsto X_n$ induces an equivalence of the additive
idempotent completions of $\mathcal C$ and $\mathcal Q$ after
forgetting the grading.
\end{theorem}
\begin{proof}
Put $L=\pi_{\mathrm K}\Phi\iv$. At length zero write
$p_*$ for the idempotent supported at $\lambda_*$ and put
$\alpha((f_\lambda)_\lambda)=\operatorname{aug}(f_{\lambda_*})$.
By Lemmas~\ref{lem:cyc-black} and~\ref{lem:cyc-red-eval},
\[
 L(f)=\alpha(f)1_0,\qquad
 \pi_{\mathrm U}(f)=\alpha(f)1_{M_\varnothing}
 \qquad\left(f\in\prod_{\lambda\in\Lambda}\hR_\lambda\right).
\]
The first equality holds on the dense subalgebra $\Phi(Z_{\mathrm K})$.
Since $L$ preserves left tensoring by identities,
\[
 L\bigl(F(1_m\otimes p_*)\bigr)=L(F)(1_m\otimes L(p_*))=L(F)
 \qquad(F\in\mathcal U(m,n)).
\]

\emph{Boundary relations.}
Both maps kill the positive-degree coefficients at the vacuum.
On a single strand $\Phi$ substitutes $X=rh(v)$, so
\begin{equation}\label{eq:cyc-factor}
 M(rh(v))=v^{m_r}
 \left(\frac{2r}{2-v}\right)^{m_r}
 \prod_{j:\,u_j\ne r}(rh(v)-u_j).
\end{equation}
The multiplier of $v^{m_r}$ is a unit. Thus $\pi_{\mathrm U}\Phi$
kills $M(X)$ by Definition~\ref{def:cyc-red}. By the length-zero
calculation it also kills $(t-t_*)1_0$ and the circle relations.
These vanishings persist under left tensoring with identities
and vertical composition. Since
$g\otimes f=(g\otimes1_n)(1_a\otimes f)$ for $f\colon m\to n$
and $g$ with source $a$, they give
\[
 \ker\pi_{\mathrm K}=\overline{\mathcal I(m,n)}
       \subseteq\ker(\pi_{\mathrm U}\Phi) .
\]
Here $\ker\pi_{\mathrm K}$ is open and closed and intersects
$\Hom_{\AK}(m,n)$ in $\mathcal I(m,n)$.

\emph{The reverse inclusion.}
Write $[f]$ for the matrix with single entry $f$ at $\lambda_*$
and put $p_{\bi}=[1_{M_{\bi}}]$ before taking the quotient.
On the identity matching $\Phi$ substitutes
$X^{[a]}=i_a h(y_a)$ by interpolation in the dots. Hence
Lemma~\ref{lem:cyc-black} gives
\[
 L(p_{\bi})=e_{\bi},\qquad
 L([y_a1_{M_{\bi}}])=\chi_{i_a}(X^{[a]})e_{\bi}.
\]
In particular $L([y_1^{m_r}1_{M_{(r)}}])=0$, including $m_r=0$.
For either generator $d$ of $\mathcal J$ on a word $\bi$ and
$|\mathbf a|=k$,
\[
 L([1_{B_{\mathbf a}}\otimes d])
  =L(p_{\mathbf a\bi})\,(1_k\otimes L([d]))\,L(p_{\mathbf a\bi})=0 ,
\]
where $\bi=\varnothing$ for a bubble.
Thus $L$ kills every entry in $\mathcal J$ at $\lambda_*$ and
ignores all other right labels by the formula for $p_*$.
Lemma~\ref{lem:cyc-red-eval} gives $\ker\pi_{\mathrm U}\subseteq\ker L$,
proving \eqref{eq:cyc-kernels}.

Both evaluations are onto. Hence
\[
 \overline\Phi\,\pi_{\mathrm K}=\pi_{\mathrm U}\Phi,\qquad
 \Theta\,\pi_{\mathrm U}=L
\]
define inverse isomorphisms with \eqref{eq:cyc-projections}.
Each $M_{\bi}$ is a summand of $X_{|\bi|}$ and these words
generate $\mathcal Q$ under finite sums after forgetting the
grading. This proves the equivalence.
\end{proof}

Put
\[
 A_{\mathcal Q}=\bigoplus_{\bi,\bj}\Hom_{\mathcal Q}(M_{\bj},M_{\bi}),
 \qquad
 A_{\mathcal C}=\bigoplus_{m,n\ge0}\Hom_{\mathcal C}(m,n),
 \qquad q_n=\sum_{\bi\in\mathcal W_n}1_{\bi}.
\]
These are locally unital algebras under composition, with
incompatible products zero.

\begin{corollary}\label{cor:cyc-grading}
There is an isomorphism of locally unital algebras
\begin{equation}\label{eq:cyc-alg}
 \Theta\colon A_{\mathcal Q}\xrightarrow{\sim} A_{\mathcal C},
 \qquad 1_{\bi}\longmapsto e_{\bi},\qquad q_n\longmapsto 1_n .
\end{equation}
It induces a $\Z$-grading on $\mathcal C$ preserved by
$f\mapsto1_1\otimes f$. For $n\ge1$ we have graded isomorphisms
\begin{equation}\label{eq:cyc-bmw}
 W_{\ell,n}\ \cong\ \End_{\mathcal C}(n)\
 \cong\ q_n A_{\mathcal Q}q_n\
 \cong\ \End_{\mathcal Q}(X_n),
\end{equation}
where the first two algebras carry the transported grading.
\end{corollary}
\begin{proof}
At fixed ranks the sums are finite after omitting zero words.
By Theorem~\ref{thm:cyclotomic}, for $\bi\in I^n$ and $\bj\in I^m$,
\[
 \Hom_{\mathcal Q}(M_{\bj},M_{\bi})
   \xrightarrow[\ \Theta\ ]{\ \sim\ }
       e_{\bi}\Hom_{\mathcal C}(m,n)e_{\bj},\qquad
 \Hom_{\mathcal C}^d(m,n)=\Theta\bigl(q_n(A_{\mathcal Q})_d q_m\bigr).
\]
The first maps give \eqref{eq:cyc-alg} by matrix multiplication.
The second formula defines the grading since $\deg q_n=0$.
In particular $e_{\bi}$ has degree zero and
$\chi_{i_a}(X^{[a]})e_{\bi}$ has degree two.
By Lemma~\ref{lem:cyc-red-eval},
\[
 \overline\Phi(1_1\otimes f)
      =\bigoplus_{r\in I} B_r(\overline\Phi(f)).
\]
Each $B_r$ preserves degrees. Taking $m=n$ and using
Lemma~\ref{lem:cyc-black} gives \eqref{eq:cyc-bmw}.
\end{proof}

For $g\in\Hom_{\AK}(a,b)$ acting at rank $n$ we have
\[
 \overline\Phi\bigl(\pi_{\mathrm K}(g\otimes1_n)\bigr)
   =\pi_{\mathrm U}\bigl(\Phi_0(g)\otimes1_n\bigr).
\]
Both tensor products are taken before evaluation. On $M_{\bi}$
the formulas of Section~\ref{sec:comparison} use the weight
$\lambda_*-\mathrm{wt}(\bi)$.

\subsection{The half-integral case with \texorpdfstring{$b=-1$}{b = -1}}\label{sec:cyc-other}
Take $I=qQ^\Z$ and $b=-1$ in \eqref{eq:cyc-framing}. Then
$t_*\in-q^{2\Z+1}$. Use \eqref{eq:cyc-circles} and
\eqref{eq:cyc-black-ideal} to define $\mathcal C$.
The admissibility calculation applies to both signs.

\begin{corollary}\label{cor:cyc-other}
For $b=-1$ the category and algebra isomorphisms and the grading
of Theorem~\ref{thm:cyclotomic} and Corollary~\ref{cor:cyc-grading}
hold with
\[
 m'_r=m_{r\iv},\qquad
 \lambda'_*=\sum_{r\in I}m'_r\ba\Lambda_r+a\ba\Lambda_q .
\]
For $\tau\bi=(i_n\iv,\ldots,i_1\iv)$ the correspondence is
\[
 1_{\bi}\longmapsto e_{\tau\bi},\qquad
 y_k1_{\bi}\longmapsto-\chi_{i_k\iv}(X^{[k]})e_{\tau\bi}.
\]
\end{corollary}
\begin{proof}
On the generators of Definition~\ref{def:AK} put
\[
 X'=X^{-1},\qquad T'=-T^{-1},\qquad
 t'=-t^{-1},\qquad \eta'=\eta,\qquad \varepsilon'=\varepsilon .
\]
This defines a $\C$-linear monoidal involution of $\AK$.
Indeed, $T'-(T')\iv=T-T\iv$, $t'-(t')\iv=t-t\iv$ and
$T'\eta=-t\eta$, $\varepsilon T'=-t\varepsilon$.
Rotation exchanges $1$ and $E$ by the snakes, so
$T\iv=T-\ze(1-E)$ gives the rotations for $T'$.
The dot bends are preserved and $T'X'_2T'=(TX_2T)\iv=X'_1$.
Inverting the braid relation gives the one for $T'$.

Put $M'=\check M$, $t'_*=-t_*\iv$,
$p_+(u)=u^2+\ze u-1$ and $g_{s,b}(u)=(u-q^s)(u+q^b)$.
Then
\[
 M'(X')=M(0)\iv X^{-\ell}M(X),\qquad
 \Omega'_*(u)=\omega_0^*-\Omega_*(u\iv).
\]
Using $g_{s,b}g_{-s,-b}=p_-p_+$ and
$\cO_*(u)\cO_*(u\iv)=1$ in \eqref{eq:OV} gives
\[
 \cO'_*(u)=-\frac{p_+(u)}{p_-(u)}\cO_*(u\iv)
   =t'_*\frac{g_{-s,-b}(u)}{p_-(u)}
             \frac{M(u)}{\check M(u)} .
\]
Thus the involution identifies the quotients for $(M;s,b)$ and
$(\check M;-s,1)$. Apply Theorem~\ref{thm:cyclotomic} and
Corollary~\ref{cor:cyc-grading}, using
$\chi_i(X\iv)=-\chi_{i\iv}(X)$.
\end{proof}

\head{A graded involution on the half-integral chain.}
To keep the original multiplicities, combine reflection with
translation as in \cite[(3.50)]{BWW} and
\cite[Lemma~11.2]{BrauerIC}. On the full graded $2$-category
of Definition~\ref{def:coideal} put
\[
 \varpi=\ba\Lambda_q,\qquad \nu'=\varpi-\nu,\qquad
 (\nu-\ba\al_i)'=\nu'-\ba\al_{\bar i},\qquad
 d_{\bar i}(\nu')=d_i(\nu).
\]
Indeed $\ba\al_{\bar i}=-\ba\al_i$ and
$\varpi_i=\vs_i-\vs_{\bar i}$. Choose
\[
 r_i^2=(-1)^{\vs_i+1}\frac{\eps_i}{a_{\bar i}(\varpi)},
 \qquad r_{\bar i}=r_i\iv .
\]
The squares are reciprocal by \eqref{eq:ga}. Moreover
\[
 \gamma_{\bar i}(\nu')=\gamma_{\bar i}(\varpi)(-1)^{\nu_i}\gamma_i(\nu),
 \qquad -r_i^2(-1)^{d_i(\nu)}a_{\bar i}(\nu')=a_i(\nu).
\]
Send $\nu$ to $\nu'$ and $B_i$ to $B_{\bar i}$. On generators set
\[
 \begin{gathered}
 y_i\longmapsto-y_{\bar i},\qquad
 \psi_{ij}\longmapsto-\psi_{\bar i,\bar j},\qquad
 \ev_i\longmapsto r_i\ev_{\bar i},\qquad
 \coev_i\longmapsto r_i\coev_{\bar i},\\
 B_i(\nu;u)\longmapsto-r_i^2 B_{\bar i}(\nu';-u).
 \end{gathered}
\]
The last rule defines the images of the formal bubbles and agrees
with \eqref{eq:FB} on actual circles. The formulas for $d_i,a_i$
give degree preservation and \eqref{eq:lead}. The product and slide
follow from $R_{\bar i,\bar j}(-u,-v)=R_{ij}(u,v)$.
The snakes and dot slides use $r_i r_{\bar i}=1$. The dot bends
and rotations acquire the same factors on both sides.

In \eqref{eq:curl}--\eqref{eq:braid}, $u\mapsto-u$ contributes
one minus sign from extraction of $u\iv$ and one per resolvent.
The formal part $F_j$ contributes $-r_j^2$. Thus the factors are
\[
 \begin{array}{c|ccc}
 &\text{curl on }i&\text{square}&\text{braid}\\ \hline
 \text{number of resolvents}&1&2&3\\
 \text{factor on bubble terms}&-r_{\bar i}^2&1&-1 .
 \end{array}
\]
In the last two columns $F_j$ is paired with $\ev_{\bar j}$
and $\coev_{\bar j}$, so $r_j^2r_{\bar j}^2=1$.
The $Q^\imath$ are invariant under simultaneous inversion of colours
and negation of dots. Their divided differences change sign, and
the last two drawings in \eqref{eq:braid} have cup and cap factor
$r_jr_{\bar j}=1$. This verifies the relations. Squaring fixes
each generator.

The involution exchanges the two parities and preserves the
boundary augmentation. Applying it to Corollary~\ref{cor:cyc-other}
gives the odd vacuum and first-dot relations
\[
 \varpi-\lambda'_*
 =\sum_{i\in I}m_i\ba\Lambda_i+(1-a)\ba\Lambda_q,\qquad
 y_1^{m_i}1_{M_{(i)}}=0 .
\]
The two sign changes give
$1_{\bi}\mapsto e_{\bi}$ and
$y_k1_{\bi}\mapsto\chi_{i_k}(X^{[k]})e_{\bi}$.
This proves Theorem~\ref{main:grading} for $e=\infty$.

\head{The coefficients on odd weights.}
For a nilpotent subrepresentation of finitely generated objects
on odd weights, use the graded involution followed by
Theorem~\ref{thm:actions}(ii). Denote the resulting even data by
primes. On $V$ of weight $\nu$, \eqref{eq:halfdef} gives
\[
 z'_i(v)=z_{\bar i}(-v)=z_i(v)\iv,\qquad
 C_{\nu'}=q\iv C_\nu\iv,\qquad \Theta'_V=\Theta_V\iv .
\]
Now apply the black involution. With $R_j(u)=(u-j)/(u-j\iv)$
we have $p_+/p_-=R_{-q}/R_q$. Thus \eqref{eq:recip},
Lemma~\ref{lem:weights} and \eqref{eq:cand} give
\[
 \cO_V(u)=-\frac{p_+(u)}{p_-(u)\cO'_V(u)}
 =-C_\nu^{-1}
    \prod_{i\in J}R_i(u)^{-\nu_i}
    \prod_{\rho\in I}z_\rho(\chi_\rho(u)).
\]
Evaluation at infinity and primary factorization as in
\eqref{eq:halfdef} give
\[
 t_V=-(C_\nu\Theta_V)^{-1},\qquad
 n_V(u)=(u+q^{-1})\prod_{i\in J}t_{V,i}(u)t_{V,\bar i}(u).
\]
The exponents for $t_{V,i}$ and $t_{V,\bar i}$ are respectively
$e_i-\nu_i+\delta_i$ and $f_i+\nu_i$ as in Section~\ref{sec:halfrec}.

\subsection{An isomorphism between cyclotomic BMW and Nazarov--Wenzl algebras}
\label{sec:degenerate}
Let $D=\Z$ or $\tfrac12+\Z$. For
$\mathbf a=(a_1,\ldots,a_\ell)\in D^\ell$ put
\[
 \iota(r)=q^{2r},\qquad u_j=\iota(a_j),\qquad
 n_r=\#\{j:a_j=r\},\qquad m(z)=\prod_j(z-a_j).
\]
Thus $\iota$ identifies the chain on $D$ with $I$, and
$\iota(-r)=\iota(r)\iv$.

The affine Brauer category of \cite[Definition~1.2]{RS}, in the
convention of \cite[Definitions~2.1, 2.5 and Lemma~2.2]{GRS3},
is the strict $\C$-linear monoidal category generated by one
object $1$ and morphisms
\[
 \eta\colon0\to2,\qquad \varepsilon\colon2\to0,\qquad
 T\colon2\to2,\qquad x\colon1\to1 ,
\]
where $n$ denotes the $n$th tensor power. With
$f_1=f\otimes1_1$ and $f_2=1_1\otimes f$, the relations are
\[
\begin{gathered}
 \varepsilon_1\eta_2=\varepsilon_2\eta_1=1_1,\qquad
 T\eta=\eta,\qquad \varepsilon T=\varepsilon,\qquad
 T_1\eta_2=T_2\eta_1,\qquad \varepsilon_2T_1=\varepsilon_1T_2,\\
 T^2=1_2,\qquad T_1T_2T_1=T_2T_1T_2,\qquad
 (x_1+x_2)\eta=0,\qquad \varepsilon(x_1+x_2)=0,\\
 Tx_1-x_2T=x_1T-Tx_2=1_2-\eta\varepsilon .
\end{gathered}
\]
Write $x_j$ for the $j$th dot from the left and $x^{[j]}$ for
the $j$th from the right. The cyclotomic Brauer category
$\mathcal B_{\mathbf a}$ of \cite[Definition~10.1]{GRSW} and
\cite[Definition~8.2]{GRS3} is the quotient by the left tensor
ideal generated by
\[
 m(x),\qquad \varepsilon x_2^k\eta-\omega_k^{\rm B}1_0
       \quad(k\ge0),
\]
where
\begin{equation}\label{eq:degenerate-character}
 z-\frac12+\sum_{k\ge0}\omega_k^{\rm B}z^{-k}
   =\left(z-\frac{(-1)^\ell}{2}\right)
        \prod_{j=1}^\ell\frac{z+a_j}{z-a_j}.
\end{equation}
Write $A_{\mathcal B_{\mathbf a}}$ for the locally unital algebra.
By \cite[(4.45), Corollary~4.27]{RS},
\[
 NW_{\ell,n}(\mathbf a)=\End_{\mathcal B_{\mathbf a}}(n)
\]
is the cyclotomic Nazarov--Wenzl algebra of
\cite[Definition~2.13]{AMR} with $X_j\mapsto x^{[j]}$.
As in \cite[Corollary~10.9]{GRSW}, we reverse the tensor order
in \cite{RS} and keep $x$ unchanged. Thus \cite[(1.17), (1.24)]{RS}
give the displayed dot slide and circles dotted on the right leg.
The parameter identity \cite[(1.32)]{RS} is
\eqref{eq:degenerate-character}, cf.\
\cite[Definition~3.6 and Lemma~3.8]{AMR}.

\begin{samepage}
\begin{theorem}[A Brundan--Kleshchev type isomorphism in type $A_\infty$]
Let $\mathcal C$ have parameters
\eqref{eq:cyc-framing}--\eqref{eq:cyc-circles} with $b=\pm1$.\label{thm:degenerate}
There is an isomorphism of $\C$-linear categories
\[
 \Psi_{\mathbf a}\colon\mathcal C\xrightarrow{\sim}
 \mathcal B_{\epsilon\mathbf a},\qquad
 \epsilon=\begin{cases}1&D=\Z,\\ b&D=\tfrac12+\Z,\end{cases}
\]
fixing the objects and commuting with $f\mapsto1_1\otimes f$.
For the gradings induced by the common coideal quotient it gives
graded isomorphisms
\begin{equation}\label{eq:degenerate-iso}
 A_{\mathcal C}\ \cong\ A_{\mathcal B_{\epsilon\mathbf a}},\qquad
 W_{\ell,n}(q,\mathbf u,t_*)\ \cong\ NW_{\ell,n}(\epsilon\mathbf a)
 \quad(n\ge1).
\end{equation}
For $\mathbf r=(r_n,\ldots,r_1)\in D^n$ write
$e^{\rm B}_{\mathbf r}$ for the joint primary idempotent of
the $x^{[k]}$ at $r_k$. Then $\Psi_{\mathbf a}$ sends
\begin{equation}\label{eq:degenerate-dots}
 e_{\iota(\mathbf r)}\longmapsto e^{\rm B}_{\epsilon\mathbf r},\qquad
 \chi_{\iota(r_k)}(X^{[k]})e_{\iota(\mathbf r)}
       \longmapsto (\epsilon x^{[k]}-r_k)e^{\rm B}_{\epsilon\mathbf r}.
\end{equation}
\end{theorem}
\end{samepage}
\begin{proof}
For $\epsilon=1$ we construct
$\Upsilon_{\mathbf a}\colon\mathcal B_{\mathbf a}\xrightarrow{\sim}
\mathcal X$ using the unoriented generators.

\head{The vacuum.}
Use $\iota$ to index colours by $D$, so $\tau i=-i$.
Work in the completion of Section~\ref{sec:red-completion}
restricted to right weights
$\nu\in\lambda_*+\sum_{i\in D}\Z\ba\al_i$.
This set is stable under all colour shifts, so restriction preserves
both compositions and $\pi_{\mathrm U}$ factors through it.
Put
\[
 x=i+v,\qquad d_i=\vs_i-\nu_i,\qquad
 B_i(v)=B_i(\nu;v)=a_i(\nu)v^{d_i}z_i(v),
\]
where $v$ is the unoriented dot. If $0\in D$ then $d_0=-1$
and $p_0(\lambda_*)\equiv n_0\pmod2$.
For $r>0$ set $\delta_r=\bone_{r=1/2}$. By \eqref{eq:cyc-weight},
$h_r=-(\lambda_*)_r=n_{-r}-n_r-(\ell\bmod2)\delta_r$.
Thus \eqref{eq:Hi} specializes at the vacuum to
\begin{equation}\label{eq:half-deg-bubbles}
                 v^{h_r+\delta_r},\qquad 2^{\delta_r}v^{-h_r}.
\end{equation}
See \cite[(10.10)]{GRSW} and \cite[(8.7)]{GRS3}.
For $D=\tfrac12+\Z$,
\[
 \phi_{1/2}=n_{-1/2}+\bone_{\ell\ {\rm even}},\qquad
 h_{1/2}+1=\phi_{1/2}-n_{1/2},\qquad
 y_1^{m_{q^{-1}}}=y_1^{n_{-1/2}}=0 .
\]
The first formula is \cite[(8.3)]{GRS3}. The last is the relation
of Definition~\ref{def:cyc-red} on the downward strand of colour
$\tfrac12$, whose oriented dot is $-y_1$, cf.\
\cite[Lemmas~4.2 and~4.8]{BrauerIC}.

\head{The circle series.}
Set
\[
 g(u)=\begin{cases}u-(-1)^\ell/2&D=\Z,\\1&D=\frac12+\Z,\end{cases}
 \qquad O_\nu(u)=g(u)\prod_{0\ne r\in D}(u-r)^{d_r},\qquad
 L(u)=\frac{O_\nu(u)}{u}\prod_{r\in D}z_r(u-r).
\]
As in Step~1 of Section~\ref{sec:before-evaluation}, move internal
coefficients to the right before reducing the exterior ring to
$A=R/U_{d,T_0}$. The dots on open arcs remain independent variables.
Over $A$ the $z_r$ are polynomials in the inverse argument and
equal $1$ off $T_0$. The $d_r$ have finite support.
For $P(x,y)=1-(x-y)^{-2}$ we have
\[
 \begin{aligned}
 O_{\lambda_*}(u)
 &=\left(u-\frac{(-1)^\ell}{2}\right)\prod_j\frac{u+a_j}{u-a_j},\\
 \frac{O_{\nu-\ba\al_j}(u)}{O_\nu(u)}
 &=\prod_{0\ne r\in D}(u-r)^{c_{rj}-c_{-r,j}}
   =\frac{P(-u,j)}{P(u,j)} .
 \end{aligned}
\]
Indeed, on the half-integral chain the prefactor in the first
line comes from $d_{1/2}=h_{1/2}+1$ and $d_{-1/2}=-h_{1/2}$.
At zero each nonzero charge contributes $-1$ at the vacuum.
The ratio in the second line is $(-1)^{\ord_0 P(u,j)}$ there,
with exponent $-c_{0j}$ if $0\in D$ and $0$ otherwise. Thus
\[
 O_\nu(u)O_\nu(-u)=\tfrac14-u^2,\qquad
 O_\nu(0)=
 \begin{cases}
 -(-1)^{p_0(\nu)}/2&0\in D,\\
 -1/2&0\notin D.
 \end{cases}
\]
Denote transport to the right of a strand with dot $y=j+w$ by
$[j,y]$. Since $z_r(v)z_{-r}(-v)=1$, we obtain
\[
 L(x)L(-x)=P(x,-x),\qquad
 \frac{L^{[j,y]}(x)}{L(x)}
 =\frac{P(-x,j)}{P(x,j)}
 \prod_{r\in D}\frac{(1-w/(x-r))^{c_{rj}}}{(1+w/(x-r))^{c_{-r,j}}}
 =\frac{P(-x,y)}{P(x,y)}
\]
by \eqref{eq:zslide}. In transport identities one may truncate
$w$ first and pass to the limit after cancellation.

\head{Cups and caps.}
For $x=i+v$ and $y=j+w$ put
\[
 W(x,y)=\frac{P(x,y)}{R_{ij}(v,w)},\qquad
 H(x,y)=\frac{W(-x,y)}{W(x,y)},\qquad G_i(x)=\frac{L(x)}{B_i(v)}.
\]
By \eqref{eq:Rij}, $W$ is a regular unit. For $i=j$ it equals
$(v-w)^2-1$, and for $|i-j|=1$ the simple zero cancels.
It is symmetric and invariant under simultaneous negation.
In $G_i$ cancel $z_i$ first. Both $O_\nu(x)/x$ and
$B_i(v)/z_i(v)$ have order $d_i$ at $i$, and each remaining
$z_r(x-r)$ is a unit there. Thus $G_i$ is a regular unit. At $0\in D$ opposite
nonzero factors cancel and $O_\nu(0)=a_0(\nu)$, giving $G_0(0)=1$.
By \eqref{eq:prod}, \eqref{eq:slideB} and $W(x,x)=-1$,
\[
 \begin{aligned}
 G_i^{[j,y]}(x)&=G_i(x)H(x,y),&
 G_i(x)G_{-i}(-x)&=H(x,x),\\
 H(y,x)&=H(x,y),& H(-x,y)&=H(x,y)\iv .
 \end{aligned}
\]
On the right leg of colour $i$ label the red cup and cap by
$U_i(x)$ and $V_i(x)$ respectively, where
\[
 \theta_i=\tfrac12(1-\operatorname{sgn}i),\qquad
 U_i(x)=G_i(x)^{\theta_i},\qquad
 V_i(x)=G_i(x)^{1-\theta_i}.
\]
Take the square root with value $1$ at zero. Write $\eta,\varepsilon$
for the sums over colours. In the convention of
Section~\ref{sec:before-evaluation} the labels are
\[
 u_i(x)=U_{-i}(-x),\qquad v_i(x)=V_i(x),\qquad
 u_i(x)v_i(x)=H(x,x)^{1-\theta_i}.
\]
Transport of the cup gives the snake factor
$(H(x,x)H(-x,x))^{1-\theta_i}=1$. The other snake has exponent
$\theta_i$. The dot changes sign at a bend by \eqref{eq:dotbend}.

\head{The crossing.}
Let $\epsilon_{ij}=-1$ for $j=\pm i$ and $1$ otherwise.
Choose $C(x,y)^4=\epsilon_{ij}W(x,y)$ with
$C(y,x)=C(-x,-y)=C(x,y)$ and $C(i,i)=1$.
Choose the constant term on each symmetry orbit and expand by
the binomial series. Put
\[
 J_0(x,y)=C(-x,y)/C(x,y),\qquad
 \ell_{ij}(x,y)=C(x,y)^2J_0(x,y)^{2(\theta_j-\theta_i)} .
\]
Then $J_0^4=H$, $J_0(y,x)=J_0(x,y)$ and $J_0(-x,y)=J_0(x,y)\iv$.
Its constant term is $1$ if either colour is zero.
Substituting $\theta_{-i}=1-\theta_i$ gives
\[
\begin{aligned}
 \ell_{ij}(x,y)\ell_{ji}(y,x)&=\epsilon_{ij}W(x,y),&
 \ell_{ii}(x,x)&=1,\\
 \ell_{ij}(x,y)&=H(x,y)^{\theta_j-1}\ell_{-j,i}(-y,x),&
 \ell_{-i,i}(-x,x)&=u_i(x)v_i(x).
\end{aligned}
\]
Write $E=\eta\varepsilon$ and let $E_{ki}[f]$ be its component
from $(i,-i)$ to $(k,-k)$ with additional label $f(l,p)$ in the
lower and upper left dots. On input $(i,j)$ set
\[
 \begin{aligned}
 T\,1_{ij}&=\psi_{ij}\ell_{ij}(x,y)
   +\left(\frac1{x-y}-\delta_{ij}\frac{\ell_{ij}(x,y)}{v-w}\right)1_{ij}
   +\delta_{j,-i}\sum_{k\in D}E_{ki}[K_{ki}],\\
 K_{ki}(l,p)&=-\frac1{l+p}
   +\delta_{k,-i}\frac{\ell_{i,-i}(l,-l)}{(l+p)u_k(p)v_k(-l)} .
 \end{aligned}
\]
Here $1_{ij}$ is the identity on $(i,j)$ and terms with vanishing
Kronecker symbol are omitted. The two diagonal identities give
regularity at $x=y$ and $l=-p$, respectively.

\head{Slides and rotation.}
In $Tx_1-x_2T$ the red crossing contributes
$\delta_{ij}1-\delta_{i,-j}E^0$ with label $\ell_{ij}$ by
\eqref{eq:dotslide}, where $E^0$ is the unlabelled cup--cap
to $(j,i)$ when $j=-i$. The other two coefficients acquire
factors $x-y$ and $l+p$, cancelling these terms and leaving $1-E$.
Since $x_1+x_2$ passes through the crossing and vanishes at a bend,
\[
 Tx_1-x_2T=x_1T-Tx_2=1-E .
\]
Put $E_a=\eta_a\varepsilon_a$ for $a=1,2$ and
$M=T_1\eta_2-T_2\eta_1$. By the slides and snakes,
\[
 x_2M=Mx-(1-E_1)\eta_2-(1-E_2)\eta_1=Mx .
\]
Moving $u_j(y)$ past $i$ contributes $H(x,y)^{\theta_j-1}$,
so the rotation formula for $\ell_{ij}$ and \eqref{eq:rot}
cancel the one-crossing matching. In either remaining matching
the input and middle output lie on different arcs. Their dot
difference is a unit or a signed difference of independent variables,
hence acts injectively over $A$ as in Step~4 of
Section~\ref{sec:before-evaluation}. This proves $M=0$.
Taking mates gives $\varepsilon_2T_1=\varepsilon_1T_2$.

\head{Closure and untwisting.}
We claim that
\[
 D_{\rm B}(u):=\sum_{a\ge0}\varepsilon x_2^a\eta\,u^{-a-1}
    =L(u)-1+\frac1{2u}.
\]
Over $A$ only finitely many $C_i$ are nonzero and their dot
powers are bounded, since $B_i(v)=a_i(\nu)v^{d_i}z_i(v)$.
Write $\operatorname{pp}_i$ for the principal part at $i$.
Using $U_iV_i=G_i$ and
$(u-i-v)\iv=\sum_{k\ge0}v^k(u-i)^{-k-1}$ in \eqref{eq:FB},
we get the contribution at $i$
\[
 \operatorname{pp}_i\bigl(G_i(u)C_i(\nu;u-i)\bigr)
    =\operatorname{pp}_i L(u)+\frac{\delta_{i,0}}{2u}.
\]
Indeed $F_i$ is polynomial for $i\ne0$, while
$F_0=-1/(2u)$ and $G_0(0)=1$ if $0\in D$.
If $0\notin D$, the only pole of $L$ off $D$ is at zero, with
residue $O_\nu(0)=-1/2$ by cancellation of opposite factors.
Summing the principal parts and using $L(\infty)=1$ proves the claim.

For an output cup of left colour $j$ put
\[
 x=j+z,\qquad u=j+v,\qquad
 g_0(v)=\ell_{-j,j}(-u,u)u_{-j}(-u).
\]
Apply \eqref{eq:raw-closure} with fixed colour $0$.
In the second term of $K_{j,-j}$ we have $l=-u$, $p=x$.
The cup and cap labels cancel $u_j(x)v_j(u)$ and $l+p=z-v$.
Thus the closures add to
\[
 \operatorname{cl}^0_j\left(\frac{g_0(v)-g_0(z)}{v-z}
                    +\frac{g_0(v)}{z-v}\right)=g_0(z)C_j(\nu;z).
\]
Here the closed dot is truncated and $z$ is free in
$A((z))[v]/(v^N)$ for $N$ sufficiently large, as in Step~5 of
Section~\ref{sec:before-evaluation}. At $j=0$ the two identity
corrections give
\[
 -\frac{g_0(z)-g_0(-z)}{2z}-\frac{g_0(-z)}{2z}
 =-\frac{g_0(z)}{2z}.
\]
Including the red curl gives $g_0(z)B_j(z)$ on the red cup.
The first terms of the straight and cup--cap coefficients now give
the remaining two summands in
\[
 \frac{g_0(z)B_j(z)}{u_j(x)}+\frac1{2x}-D_{\rm B}(x)
   =G_j(x)B_j(z)+\frac1{2x}-D_{\rm B}(x)=1 .
\]
Hence $T\eta=\eta$ and, by rotation, $\varepsilon T=\varepsilon$.

\head{Square and braid relations.}
Work first modulo the closed ideal spanned by cup--caps,
which factor through $0$. For
$d=x_1-x_2$ and $P_0=dT-1$ the slides give
$Td+dT=2$ and $P_0^2=1-d^2T^2$. We have
\[
 P_0^2 1_{ij}=
 \begin{cases}
 -(x-y)^2\ell_{ij}(x,y)\ell_{ji}(y,x)Q^\imath_{ij}(v,w)1_{ij}&i\ne j,\\
 -W(x,y)1_{ii}&i=j
 \end{cases}
 =(1-d^2)1_{ij}.
\]
Indeed, for $i\ne j$ only the exchanged term remains in $P_0$
and $\epsilon_{ij}Q^\imath_{ij}=R_{ij}$. For $i=j$,
$P_0=-(1-d\psi_{ii})\ell_{ii}$, where $1-d\psi_{ii}$ exchanges
$v,w$ and squares to $1$ by \eqref{eq:dotslide} and \eqref{eq:square}.
On each through matching in the associated graded for the crossing
filtration, $d$ acts by a unit or a difference of independent
variables. Hence $T^2-1$ is a sum of cup--caps. Now
\[
 T^2x_1-x_1T^2=T(1-E)-(1-E)T=0 .
\]
The independent upper and lower left dots force $T^2=1$.

On three strands put $A=T_1$, $B=T_2$, $p=1-E_1$, $r=1-E_2$
and $\Delta=ABA-BAB$. As in Section~\ref{sec:three}, rotation
and the snakes give $ArA=BpB$ and $ABp=rAB$. Thus
\[
 \Delta x_1-x_3\Delta=ArA-BpB+ABp-rAB=0,\qquad
 \Delta x_3-x_1\Delta=0 ,
\]
the second equality by reversing products. The sum of the dots
commutes with $A,B$, giving $\Delta x_2=x_2\Delta$.
For the resolvent forms see \cite[Corollaries~2.4 and~2.7]{GRS3}.
On $(i,j,k)$ both braid words have leading label
$\ell_{ij}(x,y)\ell_{ik}(x,z)\ell_{jk}(y,z)$.
Hence $\Delta\in F_2$ by \eqref{eq:braid} and Step~4 of
Section~\ref{sec:before-evaluation}. On any matching of maximal crossing number with nonzero
coefficient, the endpoint argument forces $1\to3$ and $3\to1$.
Only the reversal has both arcs, and it has three crossings
(Figure~\ref{fig:braid-matchings}). Hence $\Delta=0$.

\head{The quotient.}
We have constructed a monoidal functor from the affine Brauer
category to the restricted completion. After applying
$\pi_{\mathrm U}$ we have
\[
 uD_{\rm B}(u)=O_{\lambda_*}(u)-u+\tfrac12,\qquad
 m(r+v)=v^{n_r}\prod_{a_j\ne r}(r+v-a_j)=0
\]
on circles and on the rightmost colour $r$, respectively.
This gives \eqref{eq:degenerate-character} and the polynomial
relation, including the zero summand for $n_r=0$.
Lemma~\ref{lem:cyc-red-eval} gives all their left translates,
hence a functor $\Upsilon_{\mathbf a}\colon\mathcal B_{\mathbf a}
\to\mathcal X$ fixing objects.

By Lemma~\ref{lem:cyc-red-finite}, interpolation in the additive
dots recovers the word projections and $v=x-i$ on colour $i$.
Tensor each local affine diagram with the required identities
before evaluation and project at both ends. For the word
$(j_k,\ldots,j_1)$ on its right, \eqref{eq:zslide} gives
\[
 z_i(u)=\prod_{a=1}^k
       (1-y_a/u)^{c_{i,j_a}}(1+y_a/u)^{-c_{i,-j_a}}
\]
after augmentation. Thus the bubble coefficients and all regular
labels are polynomials in nilpotent dots, as are the inverses of
the unit labels. Removing $U_i,V_i$ recovers the red cups and caps.
Subtract the straight and cup--cap terms from $T$ and multiply on
the input by $\ell_{ij}\iv$ to recover $\psi_{ij}$.
This proves fullness.

For $m'>0$, left bending sends $f\colon m'\to n$ to
$(1_1\otimes f)(\eta\otimes1_{m'-1})\colon m'-1\to n+1$.
By the snake identities its inverse sends $g$ to
$(\varepsilon\otimes1_n)(1_1\otimes g)$.
For $m'+n=2d>0$, iterating these maps identifies
$\Hom_{\mathcal B_{\mathbf a}}(m',n)$ with $NW_{\ell,d}(\mathbf a)$.
By \cite[Theorem~5.5]{AMR}, the $\ell$-regular monomials give a basis
of size $\ell^d(2d-1)!!$. Thus at level one the undotted matchings span.
For $d=0$ the empty diagram spans, and for odd $m'+n$ there are no
matchings. By Lemma~\ref{lem:cyc-black} and Theorem~\ref{thm:cyclotomic},
fullness now implies that $\Upsilon_{\mathbf a}$ is an isomorphism.

We have
\[
 \Upsilon_{\mathbf a}(e^{\rm B}_{\mathbf r})=1_{\iota(\mathbf r)},\qquad
 \Upsilon_{\mathbf a}\bigl((x^{[k]}-r_k)e^{\rm B}_{\mathbf r}\bigr)
       =y_k1_{\iota(\mathbf r)} .
\]
Thus $\Psi_{\mathbf a}=\Upsilon_{\mathbf a}\iv\overline\Phi$
gives \eqref{eq:degenerate-iso} and \eqref{eq:degenerate-dots}
with the grading from $\mathcal Q$. Both comparisons with
$\mathcal X$ send $1_1\otimes f$ to the sum of the left translates
by $B_i$ according to Lemma~\ref{lem:cyc-red-eval}. For $D=\tfrac12+\Z$
and $b=-1$, use Corollary~\ref{cor:cyc-other} and the case $b=1$
for $-\mathbf a$. On colour $q^{2r}$ this gives
\[
 \chi_{q^{2r}}(X)=-\chi_{q^{-2r}}(X\iv)\longmapsto-(x+r).
 \qedhere
\]
\end{proof}

\head{Comparison with the oriented generators.}
For $D=\tfrac12+\Z$ we give the change of generators from
\cite[Definitions~3.1--3.2]{GRS3}. Identify the weight of coordinates
$h_r$ there with the weight of coordinates $-h_r$ here.

\begin{unnumberedlemma}
Let $i=\iota(r)$ and $j=\iota(s')$ for $r,s'>0$ in $D$.
With the adjunctions of \eqref{eq:arrows}, the $2$-functor from
the oriented presentation of \cite{GRS3} to $\Ui$ is given by
\[
 \begin{array}{c|ccc}
 &\text{strand}&\text{dot}&\text{crossing on }(r,s')\\ \hline
 \uparrow &B_i&y_i&\psi_{ij}\\
 \downarrow &B_{\bar i}&-y_{\bar i}&t_{ij}\iv\psi_{\bar i,\bar j}.
 \end{array}
\]
It is surjective on $2$-morphisms between parallel composites
of generating $1$-morphisms.
\end{unnumberedlemma}
\begin{proof}
The upward relations are \eqref{eq:dotslide}, \eqref{eq:square}
and \eqref{eq:braid}. The dot signs and adjunctions follow from
\eqref{eq:dotbend} and \eqref{eq:arrows}. By \eqref{eq:gammashift},
\[
 a_i(\nu\pm\ba\al_j)=t_{ij}a_i(\nu),\qquad
 a_i(\nu\pm\ba\al_i)=a_i(\nu).
\]
Thus the full mates differ by the factor $t_{ij}/t_{ji}$ as in
\cite[(8.2)--(8.3), Lemma~8.2]{GRSW}. The first mixed crossing
of \cite[Definition~3.1(5)]{GRS3} uses the unscaled cup and cap.
The second uses the downward crossing, with total factor
\[
 t_{ij}\iv\,\frac{a_i(\nu+\ba\al_j-\ba\al_i)}{a_i(\nu)}=1 .
\]
In \eqref{eq:arrcross} the second mixed crossing is instead a
partial mate of the upward crossing. For $i\ne j$ the mixed product
in \cite{GRS3} is the identity by \eqref{eq:square}.

On one orbit set $a=a_i(\nu)$. Since
$a\,a_{\bar i}(\nu)=-2^{\delta_i}(-1)^{\nu_i}$, \eqref{eq:Hi} gives
\[
 a^{-1}B_i(w)=\widehat B_i(w),\qquad
 -a B_{\bar i}(-w)=2^{\delta_i}(-1)^{\nu_i}\widehat B_{\bar i}(-w).
\]
At $i=q$ we have $(\vs_i,\vs_{\bar i},\eps_i,\eps_{\bar i})=(1,0,1,-2)$.
Since $i\to\bar i$, \eqref{eq:Rij} gives $R_{i,\bar i}(w,-w)=2w$.
Thus \eqref{eq:prod} gives
$\widehat B_i(w)\widehat B_{\bar i}(-w)=(-1)^{\nu_i}w\,1_\nu$,
and \eqref{eq:Hi} gives $\cH_i(w)\cH_i^{\op}(w)=2w\,1_\nu$.
The signs $(-1)^{\nu_i}$ cancel, so $\cH_i^{\op}(w)$ has leading term
$2w^{\nu_i}1_\nu$ as in \cite[Definition~3.1(4b)]{GRS3}.

In \cite[Definition~3.1(5a),(5b)]{GRS3} cancel $a\iv,a$,
respectively. Bend the left input in (5a) up and the left output
in (5b) down. By \eqref{eq:rot} the left sides become the curls
on $\bar i,i$. The right sides become
\[
 \Cf{\frac{B_i(w)}{w+y_{\bar i}}}{w^{-1}},\qquad
 \Cf{\frac{B_{\bar i}(w)}{w+y_i}}{w^{-1}},
\]
since the signs are $(-1)^t$ by \eqref{eq:dotbend} in (5a) and
$-(-1)^s=(-1)^t$ for $s+t=-1$ in (5b). Only the formal parts
contribute, giving \eqref{eq:curl}.

For \cite[Definition~3.1(6)]{GRS3} the coefficients of the
identity in the unoriented dots are
\[
 \begin{array}{c|cc}
 & (a),(c)&(b),(d)\\ \hline
 \text{input}&(i,\bar i)&(\bar i,i)\\
 i\ne q&-1&-1\\
 i=q&y-x&x-y
 \end{array}
\]
as prescribed by $Q^\imath$ in \eqref{eq:square}.
In the sums the adjunction and bubble factors cancel.
The dots are on the left legs in the first order. In the second,
moving them there and including the opposite bubble gives sign
$(-1)^{s+t+u}=1$ since $s+t+u=-2$.

Finally take $(\bar i,i,\bar i)$ with $i=q$ in
\cite[Definition~3.2]{GRS3}. Write $A$ for the braid difference
in \eqref{eq:braid} and $D_1,D_2$ for the last two diagrams
there with unit labels. Put
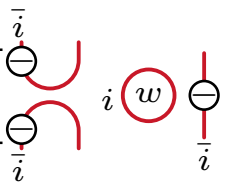
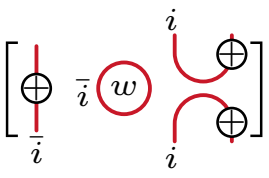
\[
 L=\Cf{\CCpm[bl=\bar i,tl=\bar i]{-}{l}\,\FB[w]{i}\,\Ipm[bl=\bar i]{-}}{w\iv},
 \qquad
 R=\Cf{\Ipm[bl=\bar i]{+}\,\FB[w]{\bar i}\,\CCpm[bl=i,tl=i]{+}{r}}{w\iv}.
\]
Then
\[
 \Delta^\imath_{\bar i,i}=1,\qquad \Delta^\imath_{i,\bar i}=-1,
 \qquad A=1+L-R+D_1+D_2 .
\]
The two undotted cup--caps in the oriented relation give $D_2,D_1$
in that order. In both sums $t,u,v\ge0$ and $s+t+u+v=-3$, so $s$ indexes
a formal bubble. In the first sum the cup cancels $a\iv$ and
the three downward dots give the resolvents of $R$. In the second,
move the power $t$ to the left leg of the lower cap. The coefficient
of $w^{-s-1}$ in $-aB_{\bar i}(-w)$ contributes $a(-1)^s$.
The cap cancels $a$, leaving $(-1)^{s+t+u+v}=-1$.
Thus the oriented relation becomes $1=A-D_2-D_1+R-L$.

Inverting the scalars recovers dots and adjunctions, taking mates
recovers all crossings, and \eqref{eq:Hi} recovers the formal
bubbles. This proves surjectivity.
\end{proof}

\head{The exponent at $-\frac12$.}
Let $D=\tfrac12+\Z$, $b=1$ and $\ell$ be even. Put
\[
 \rho=q\iv,\qquad d=m_\rho=n_{-1/2},\qquad
 \phi_{1/2}=d+1,\qquad \mathbf a'=(\mathbf a,-\tfrac12).
\]
Using $\phi_{1/2}$ from \cite[(8.8)]{GRS3} in place of $d$
in Definition~\ref{def:cyc-red} gives the quotient for
$\mathbf a'$, cf.\ \cite[Remark~4.11, (4.4)--(4.5)]{BrauerIC}.
Indeed $s'=-1$ and $M'(u)=(u-\rho)M(u)$, so
\[
 t'_* = P' = q^{-1}P = t_*,\qquad
 \lambda'_*-\lambda_*=\ba\Lambda_\rho+\ba\Lambda_q=0,\qquad
 (u-\rho)\frac{\check M'(u)}{M'(u)}
 =(u-q)\frac{\check M(u)}{M(u)}.
\]
On the Brauer side
\[
 (z+\tfrac12)\prod_{j=1}^{\ell+1}\frac{z+a'_j}{z-a'_j}
   =(z-\tfrac12)\prod_{j=1}^\ell\frac{z+a_j}{z-a_j}.
\]
Thus both circle series are unchanged. We have
$\mathcal J'\subseteq\mathcal J$, and
$\mathcal Q'\twoheadrightarrow\mathcal Q$ imposes
$y_1^d1_{M_{(\rho)}}=0$ and its left translates.

Let $P_{\rm K}\colon\mathcal C'\to\mathcal C$ and
$P_{\rm B}\colon\mathcal B_{\mathbf a'}\to\mathcal B_{\mathbf a}$
impose $M(X)=0$ and $m(x)=0$, respectively. On the rightmost
$\rho$-summand identify $v=\chi_\rho(X)$ with $x+\tfrac12$
by \eqref{eq:degenerate-dots}. Then
\[
 M(X)=v^d\left(\frac{2\rho}{2-v}\right)^d
          \prod_{u_j\ne\rho}\bigl(\rho h(v)-u_j\bigr),\qquad
 m(x)=v^d\prod_{a_j\ne-1/2}(v-\tfrac12-a_j).
\]
The factors multiplying $v^d$ are units, and $X-\rho$, $x+\tfrac12$
are units on the other summands. With common fourth roots the
affine functors are unchanged before evaluation. Reducing at
$\lambda_*$ modulo $\mathcal J$ gives
\[
 P_{\rm B}\Psi_{\mathbf a'}=\Psi_{\mathbf a}P_{\rm K}.
\]
At rank one Lemma~\ref{lem:cyc-black} and the Chinese remainder
theorem give the exact sequence of vector spaces
\[
 0\longrightarrow\C\xrightarrow{\ 1\mapsto v^d\ }
 \C[v]/(v^{d+1})\xrightarrow{\ \pi\ }\C[v]/(v^d)
 \longrightarrow0,\qquad \pi([f])=[f].
\]
Thus $M(X)$ and $m(x)$ each span the kernel in the respective
coordinates.
For $d=0$ the whole $\rho$-summand maps to zero.

For $b=-1$ Corollary~\ref{cor:cyc-other} sends
$(\mathbf a,\tfrac12)$ to $(-\mathbf a,-\tfrac12)$. In the
original Kauffman coordinates this gives
\[
 \rho=q,\qquad d=m_q=n_{1/2},\qquad
 \chi_q(X)\longmapsto-(x+\tfrac12).
\]

\head{Negating the charges.}
The involution used in Corollary~\ref{cor:cyc-other} sends
$(\mathbf u,s,b,t_*)$ to $(\mathbf u\iv,-s,-b,-t_*\iv)$.
For $D=\Z$, $\epsilon=1$ for both signs of $b$, so
Theorem~\ref{thm:degenerate} gives
$NW_{\ell,n}(\mathbf a)\cong NW_{\ell,n}(-\mathbf a)$.
For $D=\tfrac12+\Z$, $(b,\mathbf a)\mapsto(-b,-\mathbf a)$
fixes $\epsilon\mathbf a=b\mathbf a$.
For a single charge $a$, the spanning argument above and
\eqref{eq:cyc-black-dim} give the basis $1,T,E=\eta\varepsilon$
of $NW_{1,2}(a)$. Put $p_\pm=(1\pm T)/2$. By untwisting and
\eqref{eq:degenerate-character},
\[
 p_-E=Ep_-=0,\qquad p_+E=Ep_+=E,\qquad E^2=(1+2a)E.
\]
Hence
\[
 NW_{1,2}(a)\cong\C p_-\oplus\C[z]/\bigl(z(z-1-2a)\bigr),
\]
where $1,z$ in the second factor map to $p_+,E$ respectively.
Semisimplicity is equivalent to $1+2a\ne0$, a condition which
is not invariant under negation on $\tfrac12+\Z$.

\section{The three affine cases at roots of unity}\label{sec:finite}
Let $3\le e=\ord(Q)<\infty$, where $Q=q^2$. Over $\C$ we obtain
the affine and cyclotomic comparisons in Theorems~\ref{thm:finite-affine}
and~\ref{thm:finite-cyc}, respectively.
For the additive mixed case in odd characteristic see
\cite[Theorems~9.7, 9.13 and~9.14]{GRSW}.

Fix $I=cQ^\Z$ with $c=1$ or $q$ and use the datum of
Section~\ref{sec:coideal}. Write $\bar i=i^{-1}$,
$i_a=cQ^a$ and $\ka=\bone_{c=q}$. On $\Z/e\Z$ we have
$\tau a=-a-\ka$. Thus
\[
 i_a=\bar i_a\ \Longleftrightarrow\ 2a=-\ka,\qquad
 i_{a+1}=\bar i_a\ \Longleftrightarrow\ 2a=-1-\ka .
\]
\[
\begin{array}{cccccl}
\toprule
 e&c&\tau a&\text{fixed vertices}&\text{exchanged edges}&\text{type}\\
\midrule
2r+1&1&-a&0&\{r,r+1\}&\text{mixed}\\
2r+1&q&-1-a&r&\{2r,0\}&\text{mixed}\\
2r&1&-a&0,r&\varnothing&\text{two fixed vertices}\\
2r&q&-1-a&\varnothing&\{2r-1,0\},\ \{r-1,r\}&\text{two exchanged edges}\\
\bottomrule
\end{array}
\]
In the second row $k=a-r$ gives $k\mapsto-k$ and $i_a=q^eQ^k$.
For odd $e$ with $q^e=1$, the two parametrizations give the same
$I$ and interchange $J$ and $\tau J$. We use the orientation determined by the parametrization.

\subsection{The vacuum and its weight component}\label{sec:finite-vacuum}
Take $\mathbf u\in I^\ell$ and $s,b\in\{1,-1\}$ with $sb=(-1)^\ell$.
Use $M,\check M,P,m_i,t_*,\cO_*,\omega_j^*$ of
\eqref{eq:cyc-framing} and \eqref{eq:cyc-circles} for either sign of $b$.
For the affine comparison we allow $\ell=0$. Put
\[
 g_{s,b}(u)=(u-q^s)(u+q^b),\qquad
 b_i=\ord_{u=i}g_{s,b}(u),\qquad D_i=m_{\bar i}+b_i-m_i\quad(i\in I).
\]
For $f\in S$ we have $b_f=D_f=0$. The four numbers
$q,q^{-1},-q,-q^{-1}$ are distinct. For $i\ne\bar i$,
\eqref{eq:eps} gives $\vs_i=\bone_{i^2=Q}$, whence
\[
 b_i+b_{\bar i}=-c_{i,\bar i},\qquad
 \vs_i-b_i=\frac{1-s}{2}(\delta_{i,q}-\delta_{i,q^{-1}})
           +\frac{1-b}{2}(\delta_{i,-q}-\delta_{i,-q^{-1}}).
\]
Let $\lambda_*$ have $\ba D$-coordinate zero and
\begin{equation}\label{eq:finite-vacuum}
 (\lambda_*)_i=\vs_i-D_i\quad(i\in J),\qquad
 p_f(\lambda_*)=m_f\bmod 2\quad(f\in S).
\end{equation}
Then, with $\ba\Lambda_i=0$ for $i\notin I$,
\[
 \lambda_*=\sum_{i\in I}m_i\ba\Lambda_i+
             \frac{1-s}{2}\ba\Lambda_q+\frac{1-b}{2}\ba\Lambda_{-q}.
\]
For $b=1$ the correction is $(\ell\bmod2)\ba\Lambda_q$.
In both cases the first-dot exponents are $m_i$.

Set $\Lambda=\lambda_*+\sum_{j\in I}\Z\ba\al_j$. For $\nu\in\Lambda$
write $d_i=\vs_i-\nu_i$ and $\sigma_f=(-1)^{p_f(\nu)}$.
Put $s_q=s$, $s_{-q}=b$, $A_0=\{q,-q\}\setminus I$ and
$g_{\rm out}(u)=\prod_{x\in A_0}(u-x^{s_x})$. Define
\begin{equation}\label{eq:finite-profile}
 \cO_\nu(u)=\frac{t_*g_{\rm out}(u)}{p_-(u)}
                   \prod_{i\in I\setminus S}(u-i)^{d_i}.
\end{equation}
By \eqref{eq:eps}, $d_f=-1$ at each $f\in S$. Hence
$\ord_{u=i}(p_-\cO_\nu)=d_i+\bone_{i\in S}$.

\begin{lemma}\label{lem:finite-profile}
The series $\cO_\nu$ for $\nu\in\Lambda$ are pairwise distinct.
They have constant term $t_*$ at infinity and satisfy
\[
 \cO_{\lambda_*}=\cO_*,\qquad
 \cO_{\nu-\ba\al_j}(u)=\cO_\nu(u)\cR(u,j),\qquad
 \cO_\nu(u)\cO_\nu(u^{-1})=1 .
\]
After cancellation, $\cO_\nu(f)=f\sigma_f$ for $f\in I\cap\{1,-1\}$
and $\cO_\nu(f)=f$ for $f\in\{1,-1\}\setminus I$.
\end{lemma}
\begin{proof}
Grouping reciprocal factors gives
\[
 g_{s,b}\frac{\check M}{M}
   =g_{\rm out}\prod_{i\in I\setminus S}(u-i)^{D_i},\qquad
 \frac{\check M(u^{-1})}{M(u^{-1})}=P^{-2}\frac{M(u)}{\check M(u)}.
\]
Thus $\cO_{\lambda_*}=\cO_*$ and $\cO_*(u)\cO_*(u^{-1})=1$ by
\eqref{eq:cyc-framing} and
$(g_{s,b}/p_-)(u)(g_{s,b}/p_-)(u^{-1})=q^{s+b}$.
At $f=\pm1$ cancel the factors with $u_j=f$. Then
\[
 \frac{\check M}{M}(f)=\frac{(-f)^\ell(-1)^{m_f}}{P},\qquad
 \frac{g_{s,b}(f)}{p_-(f)}=q^{(s+b)/2}
 \begin{cases}s&f=1,\\-b&f=-1.\end{cases}
\]
This gives $\cO_*(f)=f(-1)^{m_f}$, taking $m_f=0$ off $I$.

By \eqref{eq:nui}, subtracting $\ba\al_j$ changes $d_i$ by
$c_{ij}-c_{\bar i,j}$. Hence
\[
 \frac{\cO_{\nu-\ba\al_j}(u)}{\cO_\nu(u)}
 =\prod_{i\in I}(u-i)^{c_{ij}-c_{\bar i,j}}
 =\frac{\QH(u^{-1},j)}{\QH(u,j)}=\cR(u,j).
\]
This multiplier preserves reciprocity and the value at infinity.
Since inversion has derivative $-1$ at $f=\pm1$,
$\cR(f,j)=(-1)^{\ord_f\QH(u,j)}$, where
$\ord_f\QH(u,j)$ is $-c_{fj}$ on $S$ and zero off $I$. This gives the asserted values
by the parity shift in Section~\ref{sec:weights}. Finally,
\[
 \nu_i=\vs_i-\ord_{u=i}(p_-\cO_\nu)\quad(i\in J),\qquad
 (-1)^{p_f(\nu)}=f\cO_\nu(f)\quad(f\in S).
\]
These coordinates determine $\nu$ since its $\ba D$-coordinate is zero.
\end{proof}

\head{Dependence on the vacuum.}
Fix the parametrization and a weight $\nu$ with $\ba D$-coordinate
zero. As the vacuum varies, the series at $\nu$ are indexed by
\[
 \biggl\{(s_x)_{x\in A_0}\in\{\pm1\}^{A_0}:
   \prod_{x\in A_0}s_x=(-1)^{p_{\rm tot}(\nu)}\biggr\},\qquad
 p_{\rm tot}(\nu)=\sum_{i\in J}\nu_i+\sum_{f\in S}p_f(\nu)\pmod2 .
\]
Since the columns of the Cartan matrix sum to zero,
$p_{\rm tot}$ is constant on $\Lambda$. By \eqref{eq:finite-vacuum},
\[
 (-1)^{p_{\rm tot}(\lambda_*)}
 =(-1)^\ell\prod_{x\in\{q,-q\}\cap I}s_x=\prod_{x\in A_0}s_x .
\]
Conversely, extend the indicated signs to $q,-q$. Subtracting
the two corrections from $\nu$ gives $\sum_i m_i\ba\Lambda_i$ with
$m_i\ge0$, since $\ba\Lambda_{\bar i}=-\ba\Lambda_i$.
The parity condition gives $(-1)^{\sum_i m_i}=sb$, realizing $\nu$
as a vacuum. The roots of $g_{\rm out}$ recover the signs on $A_0$,
and $\cO_\nu(1)$ in Lemma~\ref{lem:finite-profile} fixes the scalar
in \eqref{eq:finite-profile}. Hence the number of series is
\[
 \begin{cases}
  1 & e\text{ odd},\\
  2 & e\text{ even},\ c=1,\\
  \bone_{p_{\rm tot}(\nu)=0} & e\text{ even},\ c=q .
 \end{cases}
\]
We fix the vacuum data from now on.

\subsection{Uniform formulas for cups, caps and crossings}\label{sec:finite-local}
Use the matching basis of \cite[Theorem~5.10]{BWW} and the
completion \eqref{eq:red-entry} on $\Lambda$. At each length
the colour sums are finite, so Section~\ref{sec:red-completion}
gives both compositions. As in Step~1 of
Section~\ref{sec:before-evaluation}, move internal bubbles to
the right before reducing the exterior coefficients to $A=R/U_{d,T_0}$.
We cancel differences of dots in the independent arc variables
before evaluation.

At the right weight $\nu$ put
\[
 B_i(v)=a_i(\nu)v^{d_i}z_i(v),\qquad
 \tO(u)=\cO_\nu(u)\prod_{i\in I}z_i(\chi_i(u)),\qquad
 t=\tO(\infty),\qquad L^+(u)=\frac{p_-(u)\tO(u)}{\zeta u(u^2-1)}.
\]
Here $B_i$ is the complete bubble of \eqref{eq:FB}. Over $A$,
$z_i(v)^{\pm1}$ are polynomials in $v^{-1}$. For $x=ih(v)$ and
$y=jh(w)$ write $[j,y]$ for transport across $j$ to the right.
By $z_i(v)z_{\bar i}(-v)=1$, Lemma~\ref{lem:finite-profile} and
\eqref{eq:zslide}--\eqref{eq:Rprod},
\[
 \tO(u)\tO(u^{-1})=1,\qquad
 \tO^{[j,y]}(u)=\cR(u,y)\tO(u),\qquad
 t^{[j,y]}=t=t_*\prod_{i\in I}z_i(2).
\]

\head{Local units.}
At $(i,j)$ define
\begin{equation}\label{eq:finite-units}
 W(x,y)=\frac{\QH(x,y)}{R_{ij}(v,w)},\qquad
 H(x,y)=\frac{W(x^{-1},y)}{W(x,y)},\qquad
 G_i(x)=\frac{L^+(x)}{\chi'_i(x)B_i(v)} .
\end{equation}
For $i=j$ the factor $R_{ii}=(v-w)^{-2}$ cancels the double
pole, giving $W(x,x)=-\zeta^2x^2\chi'_i(x)^2$.
If $\alpha=i/j\in\{Q,Q^{-1}\}$, then
\[
 x-\alpha y=\frac{4i(v-w)}{(2-v)(2-w)},\qquad
 W(i,j)=\frac{i(i-\alpha^{-1}j)}{t_{ij}(i-j)^2}
       =t_{ij}\frac{i+j}{i-j}\ne0 .
\]
For distinct nonadjacent colours both $\QH$ and $R_{ij}$ are
units. Thus $W$ is a unit. By the orientation in
Section~\ref{sec:weights},
\[
 W(x,y)=W(y,x)=W(x^{-1},y^{-1}),\qquad
 H(y,x)=H(x,y)=H(x^{-1},y)^{-1}.
\]

In $G_i$ cancel $z_i(v)$ first. The scalar orders of $L^+$ and
$B_i$ at $i$ are both $d_i$, and $1/\chi_j(x)$ is regular there
for $j\ne i$, including $j=-i$. Hence $G_i$ is a unit. At $f\in S$
the other normalized factors cancel in reciprocal pairs, with
$z_{-f}(\infty)=1$ if $-f\in I$. Thus
\[
 G_f(f)=\frac{p_-(f)\cO_\nu(f)}{2\zeta f^2a_f(\nu)}
       =\frac{-\sigma_f/2}{a_f(\nu)}=1.
\]
Transport and inversion give
\begin{equation}\label{eq:finite-G}
 G_i^{[j,y]}(x)=G_i(x)H(x,y),\qquad
 G_i(x)G_{\bar i}(x^{-1})=H(x,x).
\end{equation}
By \eqref{eq:slideB} and \eqref{eq:prod},
\[
 \begin{aligned}
 \frac{G_i^{[j,y]}(x)}{G_i(x)}
 &=\frac{\QH(x^{-1},y)}{\QH(x,y)}
   \frac{R_{ij}(v,w)}{R_{\bar i,j}(-v,w)}=H(x,y),\\
 G_i(x)G_{\bar i}(x^{-1})
 &=\frac{\QH(x,x^{-1})}{-\zeta^2x^2\chi'_i(x)^2R_{i,\bar i}(v,-v)}
   =\frac{W(x^{-1},x)}{W(x,x)} .
 \end{aligned}
\]
Here $L^+(x)L^+(x^{-1})=\QH(x,x^{-1})/\zeta^2$ by reciprocity
and $\chi'_{\bar i}(x^{-1})=x^2\chi'_i(x)$. For the first identity
one may truncate $w$ and work in Laurent series in $x-i$.
Both sides are regular after cancellation, so the identity holds
in the inverse limit.

\head{Cups and caps.}
Label the red cup and cap on their right legs of colour $i$ by
\[
 \mathsf U_i(x)=G_i(x)^{\theta_i},\qquad
 \mathsf V_i(x)=G_i(x)^{1-\theta_i},\qquad
 \theta_i=\begin{cases}0&i\in J,\\1&i\in\tau J,\\
                       \tfrac12&i\in S.\end{cases}
\]
At a fixed vertex take the square root with value $1$ at $i$.
Denote the sums by $\eta,\varepsilon$. In the convention of
Section~\ref{sec:before-evaluation} the cup and cap labels are
$u_i(x)=\mathsf U_{\bar i}(x^{-1})$ on the left and
$v_i(x)=\mathsf V_i(x)$ on the right, respectively. Since
$\theta_{\bar i}=1-\theta_i$, \eqref{eq:finite-G} gives the snake multipliers
\[
 \bigl(H(x,x)H(x^{-1},x)\bigr)^{1-\theta_i}
 =\bigl(H(x,x)H(x^{-1},x)\bigr)^{\theta_i}=1
\]
after transport. Bending a strand inverts $X$ by
$h(-v)=h(v)^{-1}$.

\head{Crossings.}
Put $\epsilon_{ij}=-1$ if $j\in\{i,\bar i\}$ and $1$ otherwise.
Take a scalar series $\mathsf C$ satisfying
\[
 \mathsf C(x,y)^4=\epsilon_{ij}W(x,y),\qquad
 \mathsf C(x,y)=\mathsf C(y,x)=\mathsf C(x^{-1},y^{-1}),\qquad
 \mathsf C(i,i)^2=\zeta .
\]
Choose one scalar root for each orbit of $(i,j)$ under interchange
and simultaneous inversion, then lift by the binomial series.
The diagonal choice is possible since $i\chi'_i(i)=1$.
For $f\in S$ we have $\mathsf C(f,j)=\mathsf C(f,\bar j)$,
also for $e=3$. Distinct exchanged edges lie in distinct orbits,
as do the edges from two fixed vertices to a common neighbour
when $e=4$. Put
\[
 J_0(x,y)=\frac{\mathsf C(x^{-1},y)}{\mathsf C(x,y)},\qquad
 \ell_{ij}(x,y)=\mathsf C(x,y)^2J_0(x,y)^{2(\theta_j-\theta_i)} .
\]
Then $J_0^4=H$, $J_0(y,x)=J_0(x,y)$ and
$J_0(x^{-1},y)=J_0(x,y^{-1})=J_0(x,y)^{-1}$.
If either colour is fixed, $J_0(i,j)=1$, so $H^{1/2}=J_0^2$.
Substituting $\theta_{\bar i}=1-\theta_i$ gives
\begin{equation}\label{eq:finite-top}
\begin{aligned}
 \ell_{ij}(x,y)\ell_{ji}(y,x)&=\epsilon_{ij} W(x,y),&
 \ell_{ii}(x,x)&=\zeta x\chi'_i(x),\\
 \ell_{i,\bar j}(x,y^{-1})&=\ell_{ji}(y,x)H(x,y)^{\theta_j},&
 \ell_{\bar i,j}(x^{-1},y)&=\ell_{ji}(y,x)H(x,y)^{1-\theta_i}.
\end{aligned}
\end{equation}
In particular,
\[
 \ell_{\bar i,i}(x^{-1},x)=\zeta x\chi'_i(x)u_i(x)v_i(x),\qquad
 \frac{\ell_{ij}(x,y)}{\ell_{\bar j,i}(y^{-1},x)}
   =H(x,y)^{\theta_j-1}=\frac{u_j^{[i,x]}(y)}{u_j(y)} .
\]
The second identity gives \eqref{eq:rotation-ratio}.

Write $E=\eta\varepsilon$. Let $E_{ki}[K]$ be its component from
$(i,\bar i)$ to $(k,\bar k)$ with additional label $K(l,a)$ in
the lower and upper left dots. On input $(i,j)$ set
\[
 \begin{aligned}
 T\,1_{ij}&=\psi_{ij}\ell_{ij}(x,y)
  +\left(\frac{\zeta x}{x-y}
       -\delta_{ij}\frac{\ell_{ij}(x,y)}{v-w}\right)1_{ij}
  +\delta_{j,\bar i}\sum_{k\in I}E_{ki}[K_{ki}],\\
 K_{ki}(l,a)&=-\frac{\zeta l}{l-a^{-1}}
  +\delta_{k,\bar i}\frac{\ell_{i,\bar i}(l,l^{-1})}
     {(\chi_i(l)-\chi_i(a^{-1}))\,u_k(a)v_k(l^{-1})}.
 \end{aligned}
\]
As in \eqref{eq:lower-labels}, omit terms with zero Kronecker
symbol. Since
\[
 \frac{\chi_i(l)-\chi_i(p)}{l-p}=\frac{4i}{(l+i)(p+i)},\qquad
 \left.\frac{\ell_{i,\bar i}(l,l^{-1})}{u_{\bar i}(a)v_{\bar i}(l^{-1})}
 \right|_{a=l^{-1}}=\zeta l\chi'_i(l),
\]
the two poles at $x=y$ and $l=a^{-1}$ cancel separately by
\eqref{eq:finite-top}, even when $i=j=k$ is fixed.

\begin{proposition}\label{prop:finite-local}
With $X=ih(v)$ on colour $i$, the cups, caps and crossings defined
above satisfy the relations of $\AK'$ in the completed red category,
with parameter $t=\tO(\infty)$ and $T^{-1}$ represented by
$T-\zeta(1-\eta\varepsilon)$.
\end{proposition}
\begin{proof}
\head{Dot slides and rotation.}
Put $S_T=T-\zeta(1-E)$. In $TX_1-X_2T$ the straight and cup--cap
coefficients acquire factors $x-y$ and $l-a^{-1}$, respectively.
By \eqref{eq:dotslide} the divided differences from
$\psi_{ij}\ell_{ij}$ cancel the terms with Kronecker symbols
as in \eqref{eq:lower-labels}. The remaining coefficients
$\zeta x$ and $-\zeta l$ give $S_TX_1=X_2T$.

Write $\psi=\psi_{ij}$, $C=\delta_{ij}1-\delta_{i,\bar j}E^0$,
with $E^0$ the unlabelled red cup--cap. Use primes for output
dots and put $d=(2-v)(2-w)$. By \eqref{eq:dotslide} and
\eqref{eq:dotbend},
\[
 \psi(v+w)=(v'+w')\psi,\qquad
 \psi d-d'\psi=Cw-w'C,\qquad (v'+w')(Cw-w'C)=0 .
\]
Hence $h(v)h(w)=1+4(v+w)d^{-1}$ passes through $\psi$.
Since $X_1X_2E=E=EX_1X_2$, we get $[T,X_1X_2]=0$. Thus
$S_TX_1=X_2T$ gives $TX_2=X_1S_T$, proving \eqref{eq:two-slides}.

For $M=T_1(1\otimes\eta)-(S_T)_2(\eta\otimes1)$ the two slides
and snakes give $X_2M=MX$ by \eqref{eq:middle-dot}.
The one-crossing terms cancel by \eqref{eq:rotation-ratio}.
In either remaining matching the input and middle output lie on
distinct arcs. The difference of their black dots acts injectively
by Step~4 of Section~\ref{sec:before-evaluation}, so $M=0$.
The other cup rotation follows from $E_1(1\otimes\eta)=\eta\otimes1$
and $E_2(\eta\otimes1)=1\otimes\eta$. Taking mates gives the cap rotations.

\head{Closed resolvent.}
Over $A$, Lemma~\ref{lem:residue} and $\mathsf U_i\mathsf V_i=G_i$
give the contribution of right colour $i$ as
\[
 D^{(i)}(u)=\left[
 \frac{G_i(x)\chi'_i(x)C_i(\nu;\chi_i(x))}{u-x}
 \right]_{(x-i)^{-1}}
 =\operatorname{pp}_i L^+(u)+\frac{\delta_{i,\bar i}}{2(u-i)} .
\]
By \eqref{eq:FB} the formal part is polynomial for $i\ne\bar i$.
At $f\in S$ it is $-1/(2v)$, giving the correction since $G_f(f)=1$.
For $z_f=1$ and $\sigma_f=1$ this cancels the pole at $f$.
Off $I$, the only principal parts of $L^+$ are
\[
 \operatorname{pp}_0L^+(u)=\frac{t^{-1}}{\zeta u},\qquad
 \operatorname{pp}_fL^+(u)=-\frac1{2(u-f)}
 \quad(f\in\{1,-1\}\setminus I)
\]
since $\tO(0)=t^{-1}$ and $\tO(f)=f$ by reciprocal pairing and
Lemma~\ref{lem:finite-profile}. As $L^+(\infty)=0$, Lemma~\ref{lem:pp} gives
\[
 D(u):=\sum_{a\ge0}\varepsilon X_2^a\eta\,u^{-a-1}
 =\sum_{i\in I}D^{(i)}(u)=L^+(u)+\frac{u}{u^2-1}-\frac{t^{-1}}{\zeta u}.
\]
Thus $\varepsilon\eta=1+(t-t^{-1})/\zeta$ and \eqref{eq:OV}
recovers $\tO$.

\head{Untwisting.}
Fix the output cup $(j,\bar j)$ with left dot $x=jh(z)$. Put
$u=jh(v)$ and $g_0(v)=\ell_{\bar j,j}(u^{-1},u)u_{\bar j}(u^{-1})$.
By \eqref{eq:rot}--\eqref{eq:curl}, \eqref{eq:raw-closure} holds
with $\delta_{j,1}$ replaced by $\delta_{j,\bar j}$.
Over $A$ the closure $\operatorname{cl}^0_j$ factors through
$A[v]/(v^N)$ for some $N$ by \eqref{eq:FB} and the truncation of
$z_j$. Combining the divided difference with the second term of
$K_{j,\bar j}$ in $A((z))[v]/(v^N)$ gives
\[
 \operatorname{cl}^0_j\left(
 \frac{g_0(v)-g_0(z)}{v-z}+\frac{g_0(v)}{z-v}\right)
 =g_0(z)C_j(\nu;z).
\]
At either fixed vertex the identity correction and the second
straight term add to
\[
 -\frac{g_0(z)-g_0(-z)}{2z}-\frac{g_0(-z)}{2z}
 =-\frac{g_0(z)}{2z}.
\]
Including the undotted curl gives $g_0(z)B_j(z)$ on the red cup.
By \eqref{eq:finite-top}, the full coefficient on the black cup is
\[
 \frac{g_0(z)B_j(z)}{u_j(x)}+\frac{\zeta x^2}{x^2-1}-\zeta xD(x)
 =\zeta x\left(L^+(x)+\frac{x}{x^2-1}-D(x)\right)=t^{-1}.
\]
Here $l/(l-x^{-1})=x/(x-l^{-1})$ in the first term of $K_{ji}$.
Injectivity into Laurent series gives $T\eta=t^{-1}\eta$.
Taking mates gives $\varepsilon T=t^{-1}\varepsilon$.

\head{Inverse.}
Work modulo the closed span $\mathcal J_{\mathrm{cc}}$ of
two-strand maps factoring through $0$.
Put $P_0=(X_1-X_2)T-\zeta X_1$. By \eqref{eq:finite-top},
\[
 \begin{aligned}
 \ell_{ij}(x,y)\ell_{ji}(y,x)Q^\imath_{ij}(v,w)&=\QH(x,y)
    &&(i\ne j),\\
 \ell_{ii}(x,y)\ell_{ii}(y,x)&=-(v-w)^2\QH(x,y).
 \end{aligned}
\]
For $i=j$ the operator $1-(v-w)\psi_{ii}$ interchanges the dots
and squares to $1$ in the quotient. As in Step~6 of
Section~\ref{sec:before-evaluation}, in both cases
\[
 P_0^2=-(x-y)^2\QH(x,y)=-(x-y)^2+\zeta^2xy .
\]
By \eqref{eq:intertwiner-square} and injectivity of $X_1-X_2$
on through matchings, $TS_T-1\in\mathcal J_{\mathrm{cc}}$.
Untwisting gives $TS_T=S_TT$, so
$TS_TX_1=TX_2T=X_1S_TT$. On each cup--cap the difference of the
upper and lower left dots therefore annihilates the coefficient
of $TS_T-1$. The two dots are independent, whence $S_T=T^{-1}$
and $TX_2T=X_1$.
\end{proof}

\subsection{Affine and cyclotomic comparison}\label{sec:finite-comparison}
\subsubsection{The braid relation at finite period}\label{sec:finite-braid}
Number positions from the left, so $X_a=X^{[n+1-a]}$ on $n$ strands.
We work in \eqref{eq:red-entry} before evaluation.

\begin{unnumberedlemma}
For $3\le e=\ord(Q)<\infty$, the reconstructed crossings satisfy
$T_1T_2T_1=T_2T_1T_2$ in every three-strand entry, for either
parametrization $I=cQ^\Z$.
\end{unnumberedlemma}
\begin{proof}
Put $\Delta=T_1T_2T_1-T_2T_1T_2$. By
Proposition~\ref{prop:finite-local} and Section~\ref{sec:three},
\[
 \Delta X_a=X_{4-a}\Delta\qquad(1\le a\le3).
\]

\head{Colours and dots.}
At any position $a$ of colour $i$ with red dot $v$,
\[
 i^e=c^e,\qquad N_a:=c^{-e}X_a^e-1=h(v)^e-1=ev+O(v^2).
\]
Since $N_a^n$ raises degree by at least $2n$, in every rank we may set
\begin{equation}\label{eq:finite-splitting}
 \Xi_a=\sum_{n\ge0}\binom{1/e}{n}N_a^n,\qquad
 \Sigma_a=X_a\Xi_a^{-1},\qquad
 Y_a=2\,\frac{\Xi_a-1}{\Xi_a+1}.
\end{equation}
The divided difference of $z^e$ at $(1,1)$ is $e\ne0$, so the
$e$th root with constant term $1$ is unique, also modulo any
power of $v$. Thus on colour $i$,
\[
 \Xi_a=h(v),\qquad \Sigma_a=i,\qquad Y_a=v=\chi_i(X_a).
\]
In particular $\Sigma_a^e=c^e$, while $X_a^e=c^e(1+N_a)$.
The colour projectors are
\[
 \Pi_{a,j}=\frac1e\sum_{m=0}^{e-1}(\Sigma_a/j)^m,\qquad
 \left.\Pi_{a,j}\right|_i=\frac1e\sum_{m=0}^{e-1}(i/j)^m=\delta_{ij}.
\]
Since $c^{2e}=1$, replacing $X_a$ by
$X_a^{-1}$ sends $(\Xi_a,\Sigma_a,Y_a,\Pi_{a,j})$ to
$(\Xi_a^{-1},\Sigma_a^{-1},-Y_a,\Pi_{a,\bar j})$.
By continuity, $\Delta N_a^n=N_{4-a}^n\Delta$ gives
\begin{equation}\label{eq:finite-reverse}
 \Delta\Pi_{a,i}=\Pi_{4-a,i}\Delta,\qquad
 \Delta Y_a=Y_{4-a}\Delta\qquad(1\le a\le3).
\end{equation}

\head{The leading coefficient.}
On input $(i,j,k)$ only output $(k,j,i)$ remains by
\eqref{eq:finite-reverse}. Let $F_d$ be the closed span of
decorated matchings with at most $d$ crossings, $F_{-1}=0$.
By Step~4 of Section~\ref{sec:before-evaluation}, each term
containing a straight or cup--cap component lies in $F_2$.
A joint series in $l,a$ is a limit of sums of decorated cup--caps.
For input dots $x,y,z$ set
$L=\ell_{ij}(x,y)\ell_{ik}(x,z)\ell_{jk}(y,z)$.
The two words cross the pairs in opposite orders. Since the labels
are independent of the region, \eqref{eq:dotslide} gives
\[
 T_1T_2T_1\equiv\psi_1\psi_2\psi_1L,\qquad
 T_2T_1T_2\equiv\psi_2\psi_1\psi_2L\pmod{F_2}.
\]
Here $\psi_a$ crosses the current red strands at $a,a+1$.
Thus $\Delta\in F_2$ by \eqref{eq:braid}.

\head{The outer dots.}
For each nonreversing matching mark input $a$ and output $4-a$
on distinct arcs. In Figure~\ref{fig:braid-matchings} take $a=1$
for the twelve matchings with $1\nrightarrow3$, and $a=3$ for
the remaining two,
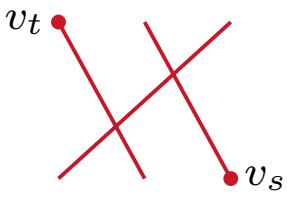
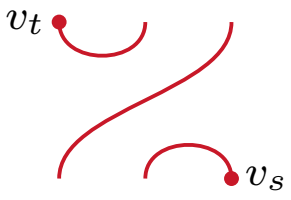
\[
 \finiteenddots{p}\quad(j=k),\qquad\qquad
 \finiteenddots{h}\quad(j=\bar k).
\]
Both are allowed when $j=k$ is fixed. If $\Delta\ne0$, choose
a matching $D$ of maximal crossing number $d\le2$ with coefficient
$f_D\ne0$. In its coordinate in $F_d/F_{d-1}$,
\eqref{eq:finite-reverse} gives
\[
 (v_s-v_t)f_D=0\qquad(s\ne t).
\]
The dots on $D$ are already at the marks. On any other matching
a dot slide contributes to $D$ only in lower crossing degree.
Since $v_s\mapsto v_s-v_t$ is an invertible change of variables
in $\hR[[v_1,v_2,v_3]]$, we get $f_D=0$, a contradiction.
\end{proof}

One can also use $\Delta X_a^e=X_{4-a}^e\Delta$ directly, since
\[
 \frac{h(v_s)^e-h(v_t)^e}{v_s-v_t}
 =\frac{4}{(2-v_s)(2-v_t)}\sum_{m=0}^{e-1}
 h(v_s)^{e-1-m}h(v_t)^m
 \in e+(v_s,v_t)\C[[v_s,v_t]] .
\]

\subsubsection{Affine actions}\label{sec:finite-actions}
\begin{theorem}\label{thm:finite-affine}
Let $3\le e=\ord(q^2)<\infty$. Fix the parametrized orbit
$I=cQ^\Z$ and the data $\mathbf u,s,b$ as in
Section~\ref{sec:finite-vacuum}, allowing $\ell=0$. Use the resulting
weight component $\Lambda$ and scalar characters $\cO_\nu$.
The above formulas induce a monoidal isomorphism
$\Phi:\mathcal K\xrightarrow{\sim}\mathcal U$ of the completed
categories \eqref{eq:black-entry} and \eqref{eq:red-entry}, continuous
in both directions. On locally Schurian or locally finite Abelian
categories they give mutually inverse constructions as in
Theorem~\ref{thm:actions} between the following two kinds of actions.
On the Kauffman side the spectrum is contained in $I$, and the
scalar character of each simple object belongs to
$\{\cO_\nu:\nu\in\Lambda\}$. On the coideal side the action
is nilpotent and supported on $\Lambda$.
\end{theorem}
\begin{proof}
\emph{Completed diagrams.}
Proposition~\ref{prop:finite-local} and Section~\ref{sec:finite-braid}
give a monoidal functor $\Phi_0\colon\AK\to\mathcal U$.
By the closed resolvent formula,
$\Phi_0|_{Z_{\mathrm K}}=\prod_{\nu\in\Lambda}\beta_\nu$.
Though $\Lambda$ may be infinite, each test uses finitely many
weights. Theorem~\ref{thm:completion}, Corollary~\ref{cor:several}
and Lemma~\ref{lem:finite-profile} give injectivity and density.

For $m+n=2l$ use the marked basis \eqref{eq:black-basis} of
\cite[Theorem~1.9]{GRS1}. Interpolation at the marks as in
Section~\ref{sec:black-topology} gives \eqref{eq:black-entry}.
At a mark of colour $i$,
$X-i=2iv/(2-v)$ raises degree by at least two. Thus
\eqref{eq:boundary-Taylor} gives a continuous extension $\Phi$.
As in Section~\ref{sec:triangular}, the diagonal map in the
crossing filtration is
\[
 \mathcal D f=U f\bigl((2r_a v_a/(2-v_a))_{a=1}^l\bigr),\qquad
 \mathcal D^{-1}g=(U^{-1}g)\bigl((2\xi_a/(2r_a+\xi_a))_{a=1}^l\bigr).
\]
Here $U$ is the product of the transported cup, cap and crossing
labels, a unit by \eqref{eq:zslide} and \eqref{eq:finite-units}.
Since $N=\mathcal D^{-1}\Phi-1$ lowers crossing number,
$N^{1+\binom l2}=0$. Thus \eqref{eq:comparison-inverse} gives
a continuous inverse. For odd $m+n$ both spaces vanish.
Transport both compositions along $\Phi$.

\emph{Evaluation.}
For a nonzero finitely generated central primary object $V$
of character $\cO_\nu$ put $F=\cO_V/\cO_\nu$. By \eqref{eq:OV},
\eqref{eq:recip} and Lemma~\ref{lem:finite-profile},
\[
 F=\frac{t_V n_V}{p_-\cO_\nu m_V}\equiv1\pmod{\fm_V},\qquad
 F(u)F(u^{-1})=1 .
\]
Let $\beta$ be a root of $g_{\rm out}$. Since
$\ba n_V=t_*^{-1}p_-\cO_\nu m_V$ by \eqref{eq:nbar} and
$\beta^{-1}$ is neither in $I$ nor a root of $g_{\rm out}$,
$n_V(\beta^{-1})$ is a unit. Hence
\[
 t_V^2 n_V(\beta)n_V(\beta^{-1})
 =p_-(\beta)p_-(\beta^{-1})m_V(\beta)m_V(\beta^{-1})=0 .
\]
Thus $g_{\rm out}\mid n_V$ in $R_V[u]$ since its roots are simple.
All finite poles of $F$ lie in $I$, so Proposition~\ref{prop:principal} gives
\[
 F(u)=\prod_{i\in I}z_{V,i}(\chi_i(u)),\qquad
 z_{V,i}(v)=\exp\cf{\log F(ih(v))}{v^{<0}} .
\]
Nilpotence of $\fm_V$ gives continuous exterior evaluation as in
Section~\ref{sec:extend-black}. By Lemma~\ref{lem:spectral},
$(X_a^e-c^e)^d=0$ on $G^nV$ for some $d$. Hence the Chinese
remainder theorem reduces boundary evaluation to finite Taylor
expansions. On the $i$-primary summand $\Xi_a=X_a/i$ by uniqueness
in \eqref{eq:finite-splitting}, so $\Pi_{a,j}=\delta_{ij}$
and $Y_a=\chi_i(X_a)$.

Conversely, Lemma~\ref{lem:zfamily} and dot nilpotence give
continuous red evaluation. Since $z_i$ has residue $1$, the
character on weight $\nu$ is $\cO_\nu$. Thus
Lemma~\ref{lem:finite-profile} recovers the weights, and
\[
 G[i]=B_i,\qquad y_i=\chi_i(X|_{G[i]}),\qquad X|_{B_i}=i\,h(y_i).
\]
Both composites recover the generators by continuity and density.
Section~\ref{sec:both-actions} applies to filtered unions and
intertwiners. The two notions in Definition~\ref{def:nilp} agree for finite $I$.
\end{proof}

This proves Theorem~\ref{main:affine} for $e<\infty$.
Given a simple $L$ for an $\AK$-action with spectrum in $I$,
use the roots of $m_L$ with multiplicity and the signs in
\eqref{eq:OL} as vacuum data. Lemma~\ref{lem:finite-profile} gives
\[
 \{\cO_\nu:\nu\in\Lambda\}
  =\cO_L\big\langle\cR(u,j):j\in I\big\rangle
  \ \subseteq\ \C(u)^\times .
\]
This includes $m_L=1$. By \eqref{eq:transport}, grouping the primary
summands by these orbits decomposes the action into stable components.

\subsubsection{Cyclotomic quotients}\label{sec:finite-quotients}
\begin{theorem}[Cyclotomic comparison at finite period]\label{thm:finite-cyc}
Fix $3\le e=\ord(q^2)<\infty$, a parametrized orbit $I=cQ^\Z$,
$\ell\ge1$ and $\mathbf u\in I^\ell$. For either admissible choice of $s,b$ above let $\mathcal C$ be
given by \eqref{eq:cyc-black-ideal} and let $\mathcal Q$ be the
quotient of Definition~\ref{def:cyc-red} at the weight
\eqref{eq:finite-vacuum}, with dot exponents $m_i$.
Use $X_n,\mathcal X,A_{\mathcal Q},A_{\mathcal C},q_n$ as in
Sections~\ref{sec:cyc-red}--\ref{sec:cyc-comparison}. There is an isomorphism of
$\C$-linear categories $\Theta:\mathcal X\xrightarrow{\sim}\mathcal C$
sending the object $n$ of $\mathcal X$ to $n$. It induces an isomorphism of locally unital
algebras and graded algebra isomorphisms
\[
 A_{\mathcal Q}\xrightarrow{\sim}A_{\mathcal C},\qquad
 W_{\ell,n}\cong q_nA_{\mathcal Q}q_n\cong\End_{\mathcal Q}(X_n)
 \quad(n\ge1)
\]
with the transported grading. For every sequence $\bi$,
\[
 \Theta(1_{\bi})=e_{\bi},\qquad
 \Theta(y_a1_{\bi})=\chi_{i_a}(X^{[a]})e_{\bi}.
\]
Adding a strand on the left corresponds to $\bigoplus_{i\in I} B_i$
and preserves degrees. The additive idempotent completions of
$\mathcal C$ and $\mathcal Q$ are equivalent after forgetting degrees.
\end{theorem}
\begin{proof}
The admissibility calculation of Section~\ref{sec:cyc-parameters}
uses only $\zeta\ne0$. Thus \cite[Theorem~1.15 and
Corollary~6.22]{GRS1} give \eqref{eq:cyc-black-dim} and the BMW
identification. Since $I$ is closed under inversion and
multiplication by $Q^{\pm1}$, the proof of
Lemma~\ref{lem:cyc-black} gives
$\operatorname{Spec}_{K_n}X^{[a]}\subseteq S_{a-1}\subseteq I$
and the continuous surjection $\pi_{\mathrm K}$.

On the red side there are only finitely many words at each length.
Put $N_1=\max_i m_i$ and $N_{k+1}=2N_k+2$.
We have $y_1^{N_1}=0$. Suppose $x^{N_k}=0$ on every word, where
$x=y_k$. For $y=y_{k+1}$ and colours $i,j$ from left to right,
the proof of Lemma~\ref{lem:cyc-red-finite} gives
\[
 y^{N_k}(x+y)^2(y-x)^\delta=0,\qquad
 \delta=\bone_{c_{ij}=-1}.
\]
At either fixed vertex the product of the two resolvents with
$-1/(2u)$ in \eqref{eq:square} has zero $u^{-1}$ coefficient.
Monic reduction in $y$ gives $y^{2N_k+1+\delta}\in(x^{N_k})$,
so $y^{N_{k+1}}=0$. Marking each arc at a boundary end gives
finite-dimensional graded morphism spaces and hence
$\pi_{\mathrm U}$ by Lemma~\ref{lem:cyc-red-eval}.

\emph{Boundary relations.}
Put $L=\pi_{\mathrm K}\Phi^{-1}$, with $\Phi$ as in
Theorem~\ref{thm:finite-affine}. Use $p_*,[d],p_{\bi}$ as in
the proof of Theorem~\ref{thm:cyclotomic}.
Since $\cO_{\lambda_*}=\cO_*$ both evaluations take the
augmentation at $\lambda_*$. By \eqref{eq:cyc-factor},
\[
 M(ih(v))=v^{m_i}\left(\frac{2i}{2-v}\right)^{m_i}
                 \prod_{j:\,u_j\ne i}(ih(v)-u_j)
          \in v^{m_i}\C[[v]]^\times .
\]
Thus $\pi_{\mathrm U}\Phi$ kills \eqref{eq:cyc-black-ideal} and
all left translates. By density and discreteness of the targets,
$\ker\pi_{\mathrm K}=\overline{\mathcal I(m,n)}
\subseteq\ker(\pi_{\mathrm U}\Phi)$.

Conversely, $L(p_*)=1_0$, so $L(F)=L(F(1_m\otimes p_*))$.
In $K_n$ each $X_a^e-c^e$ is nilpotent, so
\eqref{eq:finite-splitting} truncates under $L$. For
$\bi=(i_n,\ldots,i_1)$, counting $X^{[a]}$ from the right gives
\[
 \begin{aligned}
 L(p_{\bi})&=L\left(\prod_{a=1}^n\Pi_{n+1-a,i_a}\right)=e_{\bi},\\
 L([y_a1_{M_{\bi}}])&=L(Y_{n+1-a})e_{\bi}
          =\chi_{i_a}(X^{[a]})e_{\bi}.
 \end{aligned}
\]
On the rightmost $i$-primary summand $(X-i)^{m_i}=0$ and
$X+i$ is a unit. Thus
\[
 L([y_1^{m_i}1_{M_{(i)}}])=\chi_i(X)^{m_i}e_{(i)}=0,
 \qquad e_{(i)}=0\quad\text{if }m_i=0.
\]
For each generator $d$ of $\mathcal J$ on $\bi$ and $|\mathbf a|=k$,
\[
 L([1_{B_{\mathbf a}}\otimes d])
  =e_{\mathbf a\bi}(1_k\otimes L([d]))e_{\mathbf a\bi}=0 .
\]
Lemma~\ref{lem:cyc-red-eval} gives $\ker\pi_{\mathrm U}\subseteq\ker L$,
proving \eqref{eq:cyc-kernels}. Since both evaluations are onto,
$\Theta\,\pi_{\mathrm U}=\pi_{\mathrm K}\Phi^{-1}$ defines the required isomorphism.
The direct sums in Corollary~\ref{cor:cyc-grading} give the algebra
isomorphisms and compatibility with adding a strand. Every
$M_{\bi}$ is a summand of $X_{|\bi|}$, proving the last assertion.
\end{proof}

Taking $\Theta^{-1}$ proves Theorem~\ref{main:grading} for $e<\infty$.

\clearpage
{\small\setlength{\itemsep}{0pt}
}
\end{document}